\documentclass[11pt]{article}
\usepackage[margin=1.03in]{geometry}
\usepackage{amsmath,amssymb,amsthm,mathtools}
\usepackage{bm}
\usepackage{booktabs,longtable,array}
\usepackage{graphicx}
\usepackage{enumitem} 
\usepackage{titletoc}
\usepackage{xcolor}
\usepackage{etoolbox}
\usepackage{microtype}
\usepackage[authoryear,round]{natbib}
\usepackage{mathrsfs}
\usepackage{lmodern}
\usepackage[T1]{fontenc}
\usepackage[utf8]{inputenc}
\usepackage{setspace}
\usepackage{colortbl}
\usepackage{booktabs,tabularx}
\usepackage{multirow}
\usepackage{hyperref}
\usepackage[nameinlink,capitalise,noabbrev]{cleveref}

\hypersetup{
  colorlinks=true,
  linkcolor=blue!35!black,
  citecolor=blue!35!black,
  urlcolor=blue!35!black
}

\allowdisplaybreaks[3]
\setlist[itemize]{leftmargin=2em,itemsep=2pt,topsep=3pt}
\setlist[enumerate]{leftmargin=2em,itemsep=2pt,topsep=3pt}

\newtheorem{theorem}{Theorem}[section]
\newtheorem{lemma}[theorem]{Lemma}
\newtheorem{proposition}[theorem]{Proposition}
\newtheorem{corollary}[theorem]{Corollary}
\newtheorem{assumption}[theorem]{Assumption}

\theoremstyle{plain}

\begin{document}
\begin{center}
{\bfseries\Large
Latent Recovery in High-Dimensional Gaussian Mixtures:\\[1.5pt]
Sparsity and Separation\par
}

\vspace*{.2in}

{\large
\begin{tabular}{ccccc}
Trang Pham &
Alessandro Rinaldo &
Nhat Ho
\end{tabular}
}

\vspace*{.2in}

\begin{tabular}{c}
Department of Statistics and Data Science \\
The University of Texas at Austin
\end{tabular}

\vspace*{.2in}
\today
\end{center}
\begin{abstract}
Gaussian mixtures with sparse component means provide a parsimonious model for high-dimensional data, where only a small subset of coordinates distinguishes the components and irrelevant variables can obscure the underlying mixture structure. Although $\ell_1$-penalized likelihood is widely used for sparse estimation, its statistical properties of latent recovery have not been systematically established. This gap is particularly relevant in practice, where the true number of components $k_*$ is unknown and the fitted model allows up to $k$ components, with $k>k_*$. In this paper, we resolve this problem by showing that, under such an over-specified setting, a componentwise $\ell_1$ penalty on the means reduces the statistical cost of estimating both the mixture density and the latent mixing measure from the ambient dimension to the sparsity level, up to logarithmic factors. Specifically, our analysis demonstrates how the penalty inherently controls errors outside the true supports to obtain sparsity-dependent rates through inverse inequalities, without explicit sparsity constraints on the fitted means. Nevertheless, these inequalities weaken as component means approach one another because variations in the mixing weights can partially offset shifts in their locations, yielding nearly indistinguishable mixture densities even when the underlying mixing measures differ substantially. We quantify this effect through separation-dependent convergence rates for the density and mixing measure. For well-separated clusters, the largest cluster size determines the relevant inverse exponents, regardless of the total number of components. The theoretical results are empirically corroborated by experiments on both synthetic and real data.
\end{abstract}
\enlargethispage{4pt}

\section{Introduction}\label{sec:introduction}
Finite mixture models serve as an expressive class of distributions for analyzing heterogeneous data when observations come from several latent subpopulations with different statistical characteristics. Such data naturally arise in gene-expression studies, patient profiling, and multichannel sensing, where each observation records measurements from a subject or experimental unit. In these domains, mixture components can represent molecular subtypes, patient groups, or signal-generating populations, with weights reflecting their relative frequencies and component distributions describing their characteristic measurement profiles. Owing to this versatility, mixture models have found widespread use across statistics and machine learning, particularly in model-based clustering \citep{jeffrey93,celeux1995gaussian,fraley2002model}, multimodal density estimation \citep{roeder1990density,genovese2000rates}, latent-class analysis \citep{lazarsfeld1968latent,VermuntMagidson2002}, cell population identification in flow cytometry \citep{chan2008flow,chen2015flowgm}, and speaker recognition \citep{reynolds1995speaker,reynolds2000speaker}. Across these high-dimensional settings, however, only a small subset of coordinates typically distinguishes the subpopulations, so the component means are sparse. In turn, a central question is how accurately both the mixture density and the underlying mixing measure can be estimated from such observations with sparse means. We study this question for independent observations $X_1,\ldots,X_n\in\mathbb R^d$ drawn from a Gaussian location mixture with density 
\begin{equation}
p_{G_*}(x)=\sum_{j=1}^{k_*}\pi_j^*\phi_d(x-\theta_j^*),
\qquad
G_*=\sum_{j=1}^{k_*}\pi_j^*\delta_{\theta_j^*},
\label{eq:mixture}
\end{equation}
where $\phi_d$ denotes the standard Gaussian density on $\mathbb R^d$, $k_*$ is the number of components, and $G_*$ assigns probability $\pi_j^*>0$ to each component mean $\theta_j^*$, with $\sum_{j=1}^{k_*}\pi_j^*=1$. In practical applications, the number of underlying subpopulations $k_*$ is rarely known, and mixture models may be fitted with more components than are needed to represent the data-generating distribution. Driven by this pragmatic consideration, we study estimation over mixture models with at most $k$ components, where $k>k_*$. Concretely, given $X_1,\ldots,X_n$, we estimate the mixing measure $G_*$ by $\widehat G_n$ and use the corresponding mixture density $p_{\widehat G_n}$ to estimate $p_{\vphantom{\widehat G_n}G_*}$. Here, the discrepancy between the fitted density $p_{\widehat G_n}$ and the true density $p_{\vphantom{\widehat G_n}G_*}$ is measured by the squared Hellinger distance\footnote{We adopt the normalization without the factor $1/2$. This factor can be absorbed into the multiplicative constants in our bounds, and both conventions yield the same convergence rates.}:
\begin{equation}\label{eq:hellinger}
h^2(p_{\widehat G_n},p_{\vphantom{\widehat G_n}G_*})
=
\int_{\mathbb R^d}
\left(
\sqrt{p_{\widehat G_n}(x)}
-
\sqrt{\vphantom{p_{\widehat G_n}(x)}p_{\vphantom{\widehat G_n}G_*}(x)}
\right)^2\,dx.
\end{equation}

\noindent We write $h(p_{\widehat G_n},p_{\vphantom{\widehat G_n}G_*})=\{h^2(p_{\widehat G_n},p_{\vphantom{\widehat G_n}G_*})\}^{1/2}$ for the Hellinger distance. The corresponding recovery error for the mixing measure is the Wasserstein distance:

\begin{equation}
W_2(\widehat G_n,G_*)
=
\left\{
\inf_{\gamma\in\Gamma(\widehat G_n,G_*)}
\int_{\mathbb R^d\times\mathbb R^d}
\|u-v\|_2^2\,d\gamma(u,v)
\right\}^{1/2},
\label{eq:2-wasserstein}
\end{equation}

\noindent with $\Gamma(G,H)$ is the set of couplings with marginals $G$ and $H$, each specifying how much probability mass moves between component locations, thereby accounting for both the component means and the mixing weights in the transportation cost. In addition, we consider the Kullback--Leibler divergence in our density estimation analysis. For two densities $p$ and $q$, this divergence is defined by $\mathrm{KL}(p,q)=\int p(x)\log\{p(x)/q(x)\}\,dx$. It satisfies $h^2(p,q)\le\mathrm{KL}(p,q)$ \footnote{The inequality is proved in Appendix~\ref{proof:preliminary}, equation~\eqref{eq:hellinger-kl-comparison}.}, with $h^2(p,q)$ denoting the squared Hellinger distance in~\eqref{eq:hellinger}.

When the ambient dimension $d$ is large, achieving fast convergence under these error measures can be more challenging. Indeed, estimating the $k_*d$ unknown coordinates of the component means to a fixed level of accuracy generally requires more observations as $d$ increases, although differences among subpopulations may be confined to a small subset of the observed variables. Motivated by this phenomenon, we assume that each true component mean $\theta_j^*$ has at most $s\ll d$ nonzero coordinates, whose locations are unknown and may differ across components. Existing approaches have exploited this sparsity in mixture estimation and clustering through model-based variable selection \citep{raftery2006,maugis2009}, sparse clustering \citep{witten2010}, and penalized Gaussian-mixture estimation \citep{xie2008,ruan2011}. Within the penalized-likelihood framework, incorporating the sum of the component-mean $\ell_1$ norms into the objective as a regularizer \citep{pan2007} is a standard way to encourage sparsity while optimizing over all coordinates. Despite its popularity, whether this penalty yields convergence rates governed by the intrinsic sparsity rather than the ambient dimension remains unclear. To address this question, we establish nonasymptotic convergence rates for the componentwise $\ell_1$-penalized likelihood estimator under over-specification. If suitable regularity conditions hold, these rates depend on the sparsity of the true means, with only logarithmic dependence on the ambient dimension, even though the fitted means are not constrained to be sparse.

\begin{figure}[!t]
\centering
\includegraphics[width=\textwidth]{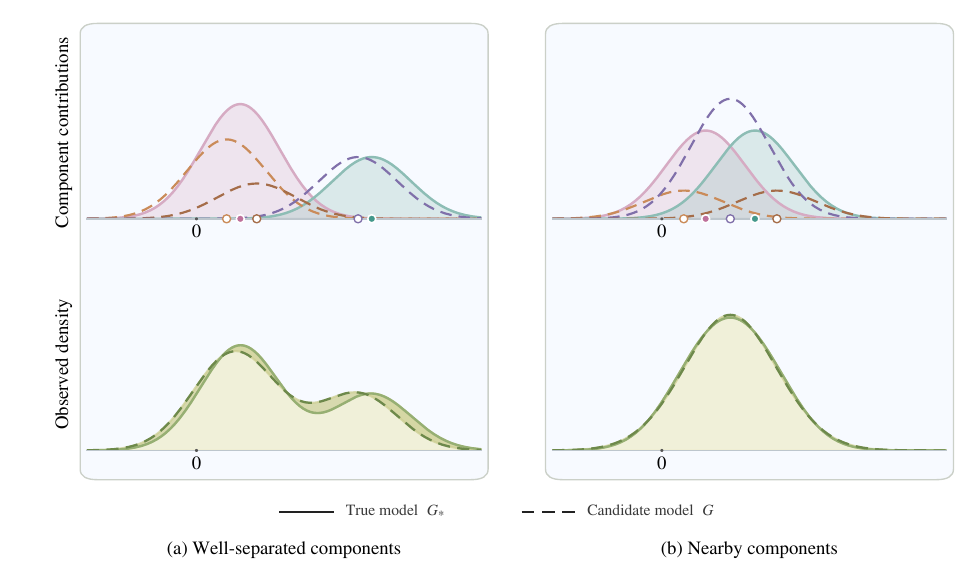}
\caption{Illustration of the effect of component separation on mixture densities, with two true components and three candidate components. Solid curves and filled circles represent the true model; dashed curves and open circles represent the candidate model. The upper row shows individual component contributions, and the lower row shows the corresponding mixture densities. (a) The true component means are well separated. (b) The true component means lie close to one another.}
\label{fig:regularization-bias}
\end{figure}

Notwithstanding this reduction in statistical cost, $\ell_1$ penalization poses two main obstacles to recovering the mixing measure. First, shrinkage toward zero induced by the penalty can pull the fitted means away from their true locations. In particular, how strongly these shifts affect the mixture density depends on the overlap among the Gaussian components via the separation between the true means. As illustrated in Figure~\ref{fig:regularization-bias}(a), even small changes in the candidate means and weights can visibly alter the density when the true means are well separated. When the true means are close together, changes in the weights can partially offset larger shifts in the candidate means, leaving the density close to the truth, as in Figure~\ref{fig:regularization-bias}(b). In light of the effect that component separation has on the mixture density, we derive mixing-measure recovery bounds that make explicit how the separation between the true component means affects the conversion from density error to Wasserstein error. The second difficulty is that, in high dimensions, the fitted means may still retain spurious nonzero entries on coordinates where all true component means are zero. Across many such dimensions, individually small errors can accumulate into a substantial Euclidean displacement. Accordingly, it is essential to control how far the fitted means move along them.
 
\subsection{Sparse Estimation in Gaussian Mixtures}

Over the past two decades, a substantial body of work on Gaussian mixtures has focused on variable selection, penalized likelihood estimation, and sparse clustering. Although their objectives differ, these approaches share a common motivation in reducing the statistical cost of high dimensionality by leveraging sparse structure. This goal also underlies our analysis of componentwise $\ell_1$ regularization for density estimation and mixing-measure recovery.

\paragraph{Variable selection and regularized estimation.}
Among model-based approaches, \citet{raftery2006} formulate variable selection as a comparison between models fitted to different subsets of variables and assess whether a variable contributes to clustering via approximate Bayes factors. Extending this framework, \citet{maugis2009} allow more flexible relationships between selected and discarded variables, so that a variable can be excluded from the clustering model without requiring it to be independent of the selected variables. As an alternative to searching over subsets, \citet{pan2007} introduce an $\ell_1$ penalty on component means under a common diagonal covariance model. Their EM algorithm applies soft thresholding to update the component means and excludes a variable from clustering if its fitted mean is zero in every component. For Gaussian mixtures with penalized component means, \citet{xie2008} further consider cluster-specific diagonal covariance matrices and introduce group lasso penalties that retain or discard sets of variables defined in advance from subject-matter knowledge. Beyond regularization of the means, \citet{ruan2011} apply an $\ell_1$ penalty to the inverse covariance matrices of the Gaussian components to estimate sparse dependence structures. Outside the mixture-likelihood framework, \citet{witten2010} formulate sparse $K$-means with a sparsity constraint on the variable weights, where a variable contributes to the clustering objective only if its weight is positive. In this line of work, sparsity can describe several aspects of the fitted model, from the choice of clustering variables to the mean and dependence structure of individual mixture components.

\paragraph{Statistical guarantees for penalized likelihood.}
With regularization incorporated into model fitting, a further issue is how the resulting estimation error depends on sparsity in the underlying model. In finite mixture regression, \citet{khalili2007} establish asymptotic guarantees for penalized variable selection with a fixed number of covariates. In high-dimensional settings where the number of covariates can exceed the sample size, \citet{stadler2010} derive oracle inequalities for $\ell_1$-penalized likelihood estimation, while \citet{meynet2013} obtains an $\ell_1$ oracle inequality for Gaussian mixture regression. More generally, Lasso oracle inequalities \citep{vandegeer2008,bickel2009} and the theory of decomposable regularizers \citep{negahban2012,buhlmann2011} relate sparsity-dependent error bounds to control of sampling fluctuations and to a lower bound on the increase in loss along sparse or approximately sparse directions. For unconditional Gaussian mixtures, we combine the bound on sampling fluctuations in the log-likelihood with the difference between the penalties at the true and fitted means. On coordinates where the corresponding true mean is zero, the fitted penalty offsets the contribution of the mean error to this bound.

\paragraph{Sparse clustering and minimax estimation.}
Theoretical work on sparse Gaussian mixtures has examined the effects of sparsity and signal strength on the feasibility and accuracy of recovering different aspects of the underlying mixture. In a two-component isotropic model, \citet{azizyan2013} characterize clustering accuracy and sample complexity under sparse mean separation. Their subsequent work \citep{azizyan2015} develops an efficient sparse clustering procedure whose sample complexity depends on relevant-feature sparsity and only logarithmically on the ambient dimension. From the complementary perspective of testing and variable identification, \citet{verzelen2017} study detection and feature-selection limits in sparse mixture models. Beyond these targets, \citet{yao2025} establish minimax guarantees for mean-matrix estimation in a jointly sparse Gaussian clustering model and obtain optimal posterior contraction for a Bayesian procedure. Nevertheless, their likelihood guarantee is derived for an estimator that restricts the admissible mean matrices to those satisfying a joint sparsity constraint. This broader literature on clustering, detection, variable selection, and mean-matrix estimation motivates a corresponding analysis of density estimation and, in particular, mixing-measure recovery. For these targets, we aim to determine how the rates depend on the sparsity of the true means and the ambient dimension when the fitted model allows extra components and the componentwise $\ell_1$-penalized likelihood estimator fits each mean over all coordinates.
 
\subsection{Density Estimation and Mixing Measure Recovery}

The density and Wasserstein guarantees sought above require both control of the error in the observed distribution and a quantitative relation between this error and recovery of the mixing measure. In the literature, established work addresses these dual objectives through density estimation bounds and inverse inequalities, with particular attention to the difficulties posed by overlapping components.

\paragraph{Density estimation.}
Under entropy conditions on normal-mixture classes, \citet{ghosal2001} derive Hellinger convergence rates for maximum likelihood and Bayesian density estimation. More specifically, the proof controls the complexity of the induced density class without first requiring bounds on individual component errors. In high-dimensional finite Gaussian location mixtures, \citet{doss2023} study both density and mixing-distribution estimation when the component means lie in a Euclidean ball of bounded radius, without imposing separation. Their minimax results give a parametric Hellinger rate for density estimation, while mixing-distribution estimation under Wasserstein distance has slower rates that also depend on the number of components. This difference shows that accurate estimation of the observed density need not yield equally accurate recovery of its component representation. These rates exhibit a dependence on the ambient dimension, whereas our analysis examines how componentwise $\ell_1$ regularization alleviates the resulting statistical cost when the true component means are sparse.

\paragraph{Inverse inequalities and latent recovery.}
Parameter estimation in finite mixtures presents fundamental challenges beyond density estimation. In early work on overfitted mixtures, \citet{chen1995} introduced strong identifiability conditions to study nonstandard estimation behavior. Using such conditions, \citet{nguyen2013} derived lower bounds on density discrepancies in terms of Wasserstein distances between mixing measures. Through these bounds, density estimation rates translate directly into guarantees for recovering component locations and weights. However, the strength of this translation depends on whether the fitted and true component counts are equal. For mixtures with component parameters such as location vectors and covariance matrices, \citet{ho2016} obtain lower bounds on the total variation distance between mixture densities in terms of $W_1$ under exact fitting and $W_2^2$ under overfitting, under the corresponding strong identifiability conditions. This square-root bound on $W_2$ under overfitting reflects the possibility that several fitted components approximate one true component, with parameter changes that partly cancel in the density. The consequences of overfitting also extend to the limiting law of the mixing-measure error, as the rescaled $W_2$ error of the maximum likelihood estimator can have a non-Gaussian limit \citep{le2026weak}. Even with the fitted component count fixed, the attainable recovery rate depends on the class of mixtures over which the guarantee must hold. In particular, \citet{heinrich2018} show that faster rates can be attained at a fixed mixing measure than uniformly over a neighborhood of that measure. The distinction between pointwise and uniform rates prompts us to assess how the recovery bound varies with the true mixing measure. In our setting, we determine how the inverse bounds deteriorate as the true component means approach one another and how this affects recovery by the penalized estimator.

\paragraph{Component geometry and separation.}
The dependence of recovery rates on component separation is part of the broader study of singularity in finite mixtures. In this framework, \citet{ho2020} relate local degeneracies of mixture models to parameter-estimation rates and minimax lower bounds. For Gaussian location mixtures, one source of difficulty is that nearby component means can shift in opposite directions, with effects that partly cancel in the mixture density. This difficulty can be quantified through moment comparisons, as distinct configurations of component means can have nearly identical low-order moments. Using polynomial interpolation, \citet{wu2020} compare moment discrepancies with Wasserstein distances and establish optimal guarantees for a denoised method-of-moments estimator. Whereas worst-case guarantees only cover the most unfavorable settings, their adaptive results give sharper $W_1$ rates for univariate Gaussian mixtures when the clusters are sufficiently separated. More generally, local recovery rates can depend on how many components are close to one another \citep{le2026vpot,pham2026hmm}. For multivariate mixtures, the projection arguments of \citet{doss2023} relate transportation distances on finite supports to lower-dimensional comparisons. These studies provide tools for quantifying how component geometry affects recovery but have not yet established how the recovery rates of the componentwise $\ell_1$-penalized likelihood estimator depend jointly on the sparsity and separation of the true component means under over-specification. This characterization is especially important because several fitted components can split the mass of a single true component, and small separation can make it difficult to determine which true component each fitted component represents, even when the true means are sparse.

\subsection{Our Contributions}
In this paper, we study latent recovery in high-dimensional Gaussian location mixtures with sparse component means. For this purpose, our analysis focuses on the componentwise $\ell_1$-penalized likelihood estimator over mixtures with at most $k$ components, where $k$ exceeds the unknown true number of components $k_*$. Under this fitting scheme, the penalty yields density estimation bounds that adapt to the sparsity of the true means even though each fitted mean is estimated over all coordinates. To translate these density bounds into mixing-measure recovery guarantees, we use inverse inequalities that make explicit how the recovery error depends on the separation between the true means. We summarize the resulting convergence guarantees below.

\begin{itemize}
\item \emph{Sparsity-adaptive rates for mixing-measure recovery and density estimation.} With the mixture regularity parameters held fixed, we obtain a $W_2$ rate of $\mathcal{O}_{\mathbb{P}}((s\log(nd)/n)^{1/4})$ for mixing-measure recovery. This rate follows from squared Hellinger and Kullback--Leibler error bounds of order $\mathcal O_{\mathbb P}(s\log(nd)/n)$. Crucially, these density bounds adapt to the sparsity of the true means, although we fit all $d$ coordinates of each component mean without prescribing the number or locations of its nonzero entries. To achieve this, we use the componentwise penalty to offset the likelihood fluctuation terms on coordinates where the corresponding true mean is zero. On the nonzero coordinates, the penalty sums the absolute fitted values within each cell. The difference between this sum and the weighted average of those absolute values helps absorb individual mean errors that can cancel in the cell's weighted mean.  Beyond exact sparsity, we refine the preceding density bound by accounting for the magnitudes of small nonzero entries in the true component means so that they incur a smaller penalty in the bound than if all nonzero entries were counted equally.

At the component level, we distinguish the accuracy of individual fitted means from that of the aggregate parameters associated with a true component. When several fitted components approximate one true component, their displacements can partly cancel in the density. Consequently, their aggregate mixing weight and weighted mean admit faster bounds than the individual component locations. In particular, a fitted component that alone represents a true component inherits the faster mean-recovery bound. These guarantees accommodate different fitted and true component counts without requiring recovery of the true number of components $k_*$.

\item \emph{Separation-dependent convergence rates.}
We derive convergence bounds that explicitly quantify how a given density error can correspond to a larger mixing-measure error as the true component means approach one another. For well-separated groups of true components, the largest group size determines the relevant inverse exponents, irrespective of the total number of components. However, if separation decreases too quickly, the conditions needed to distinguish individual true components may fail. To cover this regime, we further derive bounds independent of separation that guarantee consistency of the estimated density and mixing measure without first requiring a fitted representative for every true component.
\end{itemize}

\noindent These results establish a theoretical foundation for latent recovery in high-dimensional Gaussian mixtures under componentwise $\ell_1$ regularization, with neither $s$ nor the locations of the true nonzero coordinates specified during fitting. By quantifying the roles of sparsity and component geometry in the convergence rates, we demonstrate that recovery accuracy depends on both the number of active coordinates and the separation of the component means.

\paragraph{Notation.}
For a vector $v$, $\|v\|_1$, $\|v\|_2$, and $\|v\|_\infty$ denote its $\ell_1$, Euclidean, and maximum norms, respectively. To refer to selected coordinates of $v$, we use $(v)_U=(v_\ell)_{\ell\in U}$, where $U\subseteq\{1,\ldots,d\}$.  We write $\operatorname{supp}(v)=\{\ell:v_\ell\ne0\}$ for the set of nonzero coordinates of $v$, and $\|v\|_0=|\operatorname{supp}(v)|$ for its cardinality. If $G$ is a finitely supported mixing measure, then $\operatorname{supp}(G)=\{x:G(\{x\})>0\}$. The Dirac probability measure at $\theta$ is written as $\delta_\theta$. For functions, we write $\|f\|_1=\int |f(x)|\,dx$ and $\|f\|_2=(\int |f(x)|^2\,dx)^{1/2}$ whenever the corresponding integral is finite. Throughout, $a\wedge b=\min\{a,b\}$. We use $P_nf=\frac{1}{n}\sum_{i=1}^n f(X_i)$ for the empirical average and $Pf=\mathbb E_{p_{G_*}}[f(X)]$ for the expectation under the true mixture. For nonnegative quantities $A$ and $B$, $A\lesssim B$ means that $A\le CB$ for some constant $C$ independent of $(n,d,s)$ unless otherwise specified, and $A\asymp B$ means that both $A\lesssim B$ and $B\lesssim A$ hold. The value of $C$ can vary between inequalities and depend on the fixed quantities in our model assumptions. If a bound captures the effect of component separation, we make this dependence explicit. The notation $Z_n=\mathcal O_{\mathbb P}(r_n)$ means that $Z_n/r_n$ is bounded in probability, where $r_n>0$.

\paragraph{Paper organization.} The remainder of this paper is organized as follows. First, we introduce the sparse Gaussian mixture model and the componentwise $\ell_1$-penalized likelihood estimator in Section~\ref{sec:model}. We next turn to Section~\ref{sec:localization} to derive a preliminary density bound and establish conditions under which every true cell contains a fitted mean. Building on these results, Section~\ref{sec:rates} gives sparsity-dependent convergence rates for the estimated density and mixing measure under fixed separation. Section~\ref{sec:separation} then makes the dependence on separation explicit, examines how the rates improve for well-separated groups, and establishes Wasserstein recovery guarantees as the minimum separation tends to zero. In Section~\ref{sec:sparse-experiments}, we illustrate these theoretical results in numerical experiments and apply the penalized estimator to class-conditional density estimation for Reuters articles. We conclude in Section~\ref{sec:conclusion} with a discussion of the statistical benefits of sparsity under over-specification. The appendices contain the proofs and additional experimental details.

\section{Model and Estimators}\label{sec:model}
In this section, we first specify the assumptions on the true Gaussian mixture, including the sparsity of its component means. Next, we define the componentwise $\ell_1$-penalized likelihood estimator over mixtures with at most $k$ components, where $k > k_{*}$ and $k_*$ is the true number of components. Finally, because several fitted components may approximate a single true component, we group them by their nearest true mean. Within each cell, we compare the fitted group with its true counterpart using discrepancies that capture errors in total fitted weight and weighted mean, as well as individual mean displacements.

\subsection{Sparse Gaussian Location Mixture}
Throughout the paper, we consider the Gaussian location mixture introduced in Equation~\eqref{eq:mixture}, with common known covariance $I_d$ \footnote{For a common known diagonal covariance $\Sigma=\operatorname{diag}(\sigma_1^2,\ldots,\sigma_d^2)$, rescaling $x_\ell$ to $x_\ell/\sigma_\ell$ gives covariance $I_d$ and mean coordinates $\theta_{j\ell}/\sigma_\ell$, preserving all zero coordinates and hence sparsity. If the diagonal entries are bounded above and away from zero by fixed constants, converting back to the original coordinates changes Euclidean and Wasserstein errors only by fixed factors, preserving their convergence rates.}. In this model, the true mixture satisfies the following assumption.

\begin{assumption}[Sparse truth]\label{ass:truth}
Let $k$ be a given upper bound on the true number of components, with $1\le k_*<k$. The $k_*$ true means are distinct. Each true component mean has at most $s$ nonzero coordinates, where $1\le s\le d$. For fixed positive constants $a,M,c_\pi$, we assume that

\begin{equation}\label{eq:truth-constraints}
\theta_j^*\in[-a,a]^d,\qquad
\|\theta_j^*\|_0\le s,\qquad
\|\theta_j^*\|_2\le M,\qquad
\pi_j^*\ge c_\pi,\qquad 1\le j\le k_*.
\end{equation}
The upper bound $k$ is fixed. The estimator does not use $k_*$, $s$, or the active coordinates. For $k_*\ge2$, define the minimum separation between the true component means and its truncated version by
\[
\delta_{\mathrm{sep}}=\min_{j\ne\ell}\|\theta_j^*-\theta_\ell^*\|_2,
\qquad \Delta_{\mathrm{sep}}=1\wedge\delta_{\mathrm{sep}}.
\]
The true means and mixing weights may vary with $n$. For $k_*\ge2$, the minimum separation $\delta_{\mathrm{sep}}$ may tend to zero as $n$ grows. For $k_*=1$, set $\Delta_{\mathrm{sep}}=1$.
\end{assumption}

The sparsity bound $s$ controls the number of active coordinates in each true mean, and the Euclidean norm bound $M$ controls its magnitude independently of $d$. This separate norm bound is crucial in high dimensions, where the hypercube constraint alone merely yields a dimension-dependent bound of $a\sqrt{d}$. Meanwhile, the lower bound $c_\pi$ on the mixing weights ensures that every true component carries a positive fraction of the mixture mass as $n$ grows, even under vanishing separation between components. Because these structural constraints ($s$ and $M$) are assumed only for the true means, the fitted parameter space defined below retains only the basic hypercube constraint on the component means.

\paragraph{Fitted parameter space.}
We consider candidate mixtures with $m\in\{1,\ldots,k\}$ components and mixing weights $\pi=(\pi_1,\ldots,\pi_m)$. The corresponding component means $\theta_1,\ldots,\theta_m$ range over the full cube $[-a,a]^d$ of Euclidean radius $a\sqrt{d}$ and can have nonzero entries in all $d$ coordinates. For the mixing weights, we impose a positive lower bound $b$, which requires $\pi_j\ge b$ for every component. The weights sum to one, so this constraint is feasible exactly when $mb\le 1$. Throughout the analysis, we fix
\begin{equation}\label{eq:weight-floor}
0<b\le\min\{c_\pi,1/k\}
\end{equation}
so that the true mixing weights satisfy the lower bound and models with up to $k$ components are admissible. Under this restriction, the fitted parameter spaces are
\begin{equation}\label{eq:fitted-class}
\begin{aligned}
\Theta_m(a,b)&=\left\{(\pi,\theta_1,\ldots,\theta_m):\pi_j\ge b,\ \sum_{j=1}^m\pi_j=1,\ \theta_j\in[-a,a]^d,\ j=1,\ldots,m\right\},\\
\Theta_{\le k}(a,b)&=\left\{\vartheta=(m,\pi,\theta):1\le m\le k,\ (\pi,\theta)\in\Theta_m(a,b)\right\},
\end{aligned}
\end{equation}
where $\theta=(\theta_1,\ldots,\theta_m)$. Given $\vartheta=(m,\pi,\theta)\in\Theta_{\le k}(a,b)$, its associated mixing measure and density are
\[
G_\vartheta=\sum_{j=1}^m\pi_j\delta_{\theta_j},
\qquad
p_\vartheta(x)=\sum_{j=1}^m\pi_j\phi_d(x-\theta_j).
\]
In this representation, $G_\vartheta$ places mass $\pi_j$ at each component mean $\theta_j$, and $p_\vartheta$ uses the same weights to average the Gaussian densities centered at those means. More generally, a mixing measure $G$ induces the density $p_G(x)=\int\phi_d(x-\theta)\,dG(\theta)$. For the true mixture, let $\vartheta_*=(k_*,\pi^*,\theta^*)$, where $\pi^*=(\pi_j^*)_{j=1}^{k_*}$ and $\theta^*=(\theta_j^*)_{j=1}^{k_*}$. Within $\Theta_m(a,b)$, several fitted labels can share a mean and contribute to a single atom in $G_\vartheta$. Thus, $m$ can exceed the number of distinct atoms in $G_\vartheta$, and the constraint $\pi_j\ge b$ applies to each fitted label separately. Under Assumption~\ref{ass:truth}, the true weights satisfy $\pi_j^*\ge c_\pi\ge b$, and the true parameter belongs to $\Theta_{\le k}(a,b)$. Therefore, the minimum of the penalized objective over this class is at most its value at the true parameter.

\subsection{Penalized Likelihood Estimation and Recovery Discrepancies}

We fit a Gaussian mixture with up to $k$ components by minimizing the empirical negative log-likelihood with a componentwise $\ell_1$ penalty on the means. Specifically, we set $J(\vartheta)=\sum_{j=1}^m\|\theta_j\|_1$ and use a tuning parameter $\lambda_n>0$ to define the estimator
\begin{equation}\label{eq:estimator}
\widehat\vartheta\in
\operatorname*{arg\,min}_{\vartheta\in\Theta_{\le k}(a,b)}
\bigl\{
-P_n\log p_\vartheta
+\lambda_n\underbrace{\sum_{j=1}^{m}\|\theta_j\|_1}_{\scriptscriptstyle J(\vartheta)}
\bigr\},
\qquad
\widehat G_{\vphantom{\widehat\vartheta}n}=G_{\widehat\vartheta}.
\end{equation}

For each $m=1,\ldots,k$, we minimize the penalized objective separately. Among the resulting minimizers, we select one with the smallest objective value and denote it by $\widehat\vartheta=(\widehat m,\widehat\pi,\widehat\theta)$, where $\widehat m$ is the number of fitted labels and $\widehat\pi_i$ and $\widehat\theta_i$ are the fitted weight and mean of label $i$, respectively. With $k$ serving as an upper bound, the selected count $\widehat m$ can be smaller than, equal to, or larger than $k_*$. Since each $\Theta_m(a,b)$ is compact and the objective is continuous on it, a global minimizer exists over the full fitted class. Our statistical guarantees hold for any such minimizer.

In the penalized objective~\eqref{eq:estimator}, a larger $\lambda_n$ requires a greater improvement in empirical log-likelihood to offset a given increase in $J(\vartheta)$. Because the same upper bound $s$ on the number of nonzero coordinates applies to every true component mean, we use a common $\lambda_n$ to encourage sparsity in all fitted component means, regardless of their mixing weights. At the coordinate level, fitted means may have nonzero entries on coordinates where all true means are zero. Therefore, we separate each fitted mean into active and inactive parts to isolate the contribution of the inactive coordinates to the penalty and to the location error.

\begin{figure}[!t]
\centering
\includegraphics[width=0.90\textwidth]{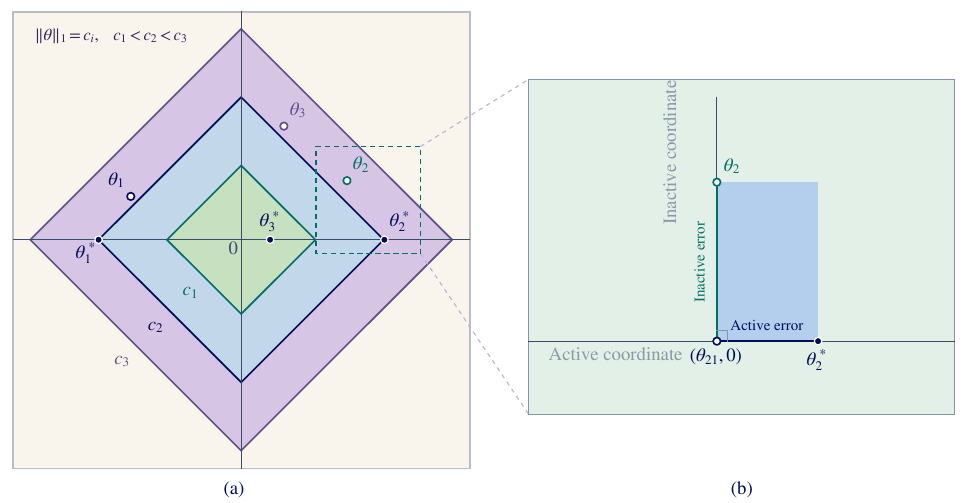}
\caption{Geometry of the $\ell_1$ penalty and the active--inactive decomposition in two dimensions. (a) The diamonds represent penalty level sets $\|\theta\|_1=c_i$, with $c_1<c_2<c_3$. Solid circles denote true means on the active coordinate axis, while hollow circles denote fitted means estimated over both coordinates. (b) For the fitted mean $\theta_2$, its projection $\mu_2=(\theta_{21},0)$ separates the location error into the active displacement $\mu_2-\theta_2^*$ and the inactive displacement $\nu_2=\theta_2-\mu_2$. By orthogonality, $\|\theta_2-\theta_2^*\|_2^2=\|\mu_2-\theta_2^*\|_2^2+\|\nu_2\|_2^2$.}
\label{fig:penalty-geometry}
\end{figure}

\paragraph{Active and inactive coordinates.}
For $j=1,\ldots,k_*$, we write $T_j=\operatorname{supp}(\theta_j^*)$ and $s_j=|T_j|$. The complement of $T_j$ is $T_j^c=\{1,\ldots,d\}\setminus T_j$. We call a coordinate active if it belongs to $A=\bigcup_{j=1}^{k_*}T_j$. Although each true mean has at most $s$ nonzero coordinates, their locations can differ across means, which means that the union $A$ can contain more than $s$ but at most $k_*s$ coordinates. We associate $A$ with the coordinate subspace $S=\{x\in\mathbb R^d:x_\ell=0\text{ for every }\ell\notin A\}$ and denote the orthogonal projections onto $S$ and its orthogonal complement $S^\perp$ by $\Pi_S$ and $\Pi_{S^\perp}$, respectively. For a candidate parameter $\vartheta=(m,\pi,\theta)$, we write $G=G_\vartheta=\sum_{i=1}^m\pi_i\delta_{\theta_i}$ and decompose the mean as
\begin{equation}\label{eq:projection}
\theta_i = \mu_i + \nu_i,
\qquad
\mu_i = \Pi_S(\theta_i),
\qquad
\nu_i = \Pi_{S^\perp}(\theta_i).
\end{equation}
Explicitly, $\mu_i$ equals $\theta_i$ on coordinates in $A$ and is zero elsewhere, whereas $\nu_i$ is zero on $A$ and equals $\theta_i$ on the remaining coordinates. Since every true mean is zero outside $A$, the vector $\nu_i$ represents fitted displacement along coordinates that are inactive in the true model. These coordinates contribute $\sum_{i=1}^m\|\nu_i\|_1$ to the fitted penalty and zero to the penalty at the truth. This decomposition serves only the analysis, and neither $A$ nor $S$ is supplied to the estimator. In Figure~\ref{fig:penalty-geometry}, we  illustrate the decomposition of mean errors into active and inactive parts and show the geometry of the componentwise penalty.

\paragraph{Cell-based discrepancies.}
Because several fitted components may approximate a single true component, we group the fitted components by their nearest true mean and compare each group with the corresponding true component. For each fitted mean $\theta_i$, define
\begin{equation}\label{eq:nearest-cells}
c(i)\in\operatorname*{arg\,min}_{1\le j\le k_*}\|\theta_i-\theta_j^*\|_2,\qquad I_j=\{i:c(i)=j\},\qquad r_j=|I_j|,
\end{equation}
choosing the smallest index in case of a tie. Here, $r_j=0$ means that the true component has no fitted representative, whereas $r_j=1$ and $r_j>1$ distinguish representation by one or several fitted components. This grouping is used only in the analysis and does not require knowledge of the true means during estimation. Moreover, the decomposition $\theta_i=\mu_i+\nu_i$ introduced above preserves the grouping, since $\theta_j^*\in S$ and $\nu_i\perp S$ give
\[
\|\theta_i-\theta_j^*\|_2^2=\|\mu_i-\theta_j^*\|_2^2+\|\nu_i\|_2^2.
\]
In this decomposition, $\theta_i$ and $\mu_i$ have the same cell assignment as $\|\nu_i\|_2^2$ is independent of $j$. Consequently, the displacement outside $S$ does not change which true component a fitted mean is assigned to, but its squared norm remains part of the location error within that cell.

\noindent To compare each group with its true component, we first define the total fitted weight and the weighted displacement in each cell:
\[
w_j=\sum_{i\in I_j}\pi_i,\qquad B_j=\sum_{i\in I_j}\pi_i(\theta_i-\theta_j^*).
\]
We then measure errors in the cell weights, cell means, and  individual fitted locations through
\begin{equation}\label{eq:cell-quantities}
D_\pi = \sum_{j=1}^{k_*}|w_j-\pi_j^*|,
\qquad
D_B = \sum_{j=1}^{k_*}\|B_j\|_2,
\qquad
V_2 = \sum_{j=1}^{k_*}\sum_{i\in I_j}
\pi_i\|\theta_i-\theta_j^*\|_2^2.
\end{equation}
In equation~\eqref{eq:cell-quantities}, $D_\pi$ measures how closely the total fitted weight in each cell matches the corresponding true component weight. If cell $j$ is empty, its fitted weight $w_j$ is zero and $B_j=0$. Therefore,  the cell contributes $\pi_j^*$ to $D_\pi$ and zero to both $D_B$ and $V_2$. Otherwise, its weighted mean $\bar\theta_j=w_j^{-1}\sum_{i\in I_j}\pi_i\theta_i$ satisfies $B_j=w_j(\bar\theta_j-\theta_j^*)$. This identity expresses $D_B$ as the sum of the errors in the nonempty cell means, weighted by their fitted masses, namely $D_B=\sum_{j:I_j\ne\varnothing}w_j\|\bar\theta_j-\theta_j^*\|_2$. Because $w_j\ge b$ in every nonempty cell, we have $\sum_{j:I_j\ne\varnothing}\|\bar\theta_j-\theta_j^*\|_2\le b^{-1}D_B$. When a cell contains several fitted components, their displacements may cancel in the weighted mean. In such cases, $V_2$ still captures individual location errors through the weighted squared distances from the fitted means to their assigned true means.

\section{Preliminary Density Bounds and Cell Recovery}\label{sec:localization}
The discrepancies defined in the preceding section measure how well the fitted means and weights in each cell approximate the corresponding true component. To control these quantities, we first use the penalized likelihood to obtain a preliminary bound on the fitted density error. From this preliminary bound, we derive a separation-dependent condition under which every true cell contains a fitted mean, which in turn enables us to apply a likelihood fluctuation bound involving the distance from each fitted mean to its assigned true mean.

\subsection{Uniform Likelihood Control}

The optimization in Equation~\eqref{eq:estimator} includes the true parameter $\vartheta_*$, so the fitted model attains a penalized log-likelihood at least as large as that at $\vartheta_*$. However, a higher penalized log-likelihood on the observed sample does not by itself imply that the fitted density is close to the truth, because the apparent improvement may reflect random variation in the sample. Fortunately, the expected log-likelihood provides a direct link to density estimation error because the difference between its values at the truth and at a candidate equals the Kullback--Leibler divergence, which bounds the squared Hellinger error from above. For a candidate $\vartheta$, the log-likelihood difference relative to the truth at a single observation $x$ is
\[
g_\vartheta(x)=\log\frac{p_\vartheta(x)}{p_{G_*}(x)}.
\]
Under the true density $p_{G_*}$, the expected difference between the log-likelihood at the truth and that at $\vartheta$ is $-Pg_\vartheta=\mathbb E_{X\sim p_{G_*}}[\log p_{G_*}(X)-\log p_\vartheta(X)]=\mathrm{KL}(p_{G_*},p_\vartheta)$. On the observed sample, the corresponding log-likelihood loss relative to the truth is $-P_ng_\vartheta=-n^{-1}\sum_{i=1}^n g_\vartheta(X_i)$. The optimality of $\widehat\vartheta$ in~\eqref{eq:estimator} gives an upper bound on this empirical loss. To relate the empirical loss to the Kullback--Leibler divergence, we write the latter as the empirical loss plus the sampling fluctuation,
\[
\mathrm{KL}(p_{G_*},p_\vartheta)=\underbrace{-P_ng_\vartheta}_{\text{empirical log-likelihood loss}}+\underbrace{(P_n-P)g_\vartheta}_{\text{sampling fluctuation}}.
\]
In this representation of the KL divergence, it remains to bound the sampling fluctuation $(P_n-P)g_{\widehat\vartheta}$. Because the fitted parameter depends on the same sample, a fluctuation bound for a candidate fixed in advance is insufficient. Therefore, we establish this bound simultaneously for all $\vartheta\in\Theta_{\le k}(a,b)$, including the parameter selected by the estimator.

Since the candidate and true mixtures may have different numbers of components, we compare each density with the common reference density $\phi_d$, obtained by setting all component means to zero irrespective ofthe component count or mixing weights. The total $\ell_1$ displacement of the means from zero is $J(\vartheta)=\sum_j\|\theta_j\|_1$, so this comparison gives a likelihood fluctuation bound that can be controlled by the penalty $\lambda_nJ(\vartheta)$. Through the decomposition $g_\vartheta=\log(p_\vartheta/\phi_d)-\log(p_{G_*}/\phi_d)$, the triangle inequality bounds $|(P_n-P)g_\vartheta|$ by the sum of the sampling fluctuations of these two log-ratios. For a fitted weight floor $0<b\le\min\{c_\pi,1/k\}$ and a failure probability $\delta\in(0,1)$, set
\begin{equation}\label{eq:likelihood-tuning}
\begin{aligned}
\eta_b&=\frac{b}{4(k+1)},\qquad
L_n=\log(C_0n^6kd/\delta),\\
\tau_n^2&=\frac{k\log(C_0kn)+\log(C_0/\delta)}{n},\\
\lambda_n&=A_{a,M,k,b}\left\{\sqrt{\frac{L_n}{n}}+
\frac{(1+a+\sqrt{L_n})L_n}{n}\right\}.
\end{aligned}
\end{equation}
With $\lambda_n$ chosen as above, the following proposition bounds $|(P_n-P)g_\vartheta|$ uniformly over all candidate mixtures in terms of $J(\vartheta)+J(\vartheta_*)$. Under a fitted-to-true assignment that covers every true component, we also obtain a bound based on the $\ell_1$ distances from fitted means to their assigned true means.

\begin{proposition}[Uniform log-likelihood ratio bounds]\label{prop:likelihood}
Under Assumption~\ref{ass:truth}, if $\lambda_n$ is chosen as in~\eqref{eq:likelihood-tuning} with sufficiently large constants $C_0$ and $A_{a,M,k,b}$, then $\mathbb P(\mathcal E_n)\ge1-\delta$ and both bounds below hold simultaneously on $\mathcal E_n$. For every $\vartheta=(m,\pi,\theta)\in\Theta_{\le k}(a,b)$,
\begin{equation}\label{eq:likelihood-truth}
\left|(P_n-P)\log\frac{p_\vartheta}{p_{G_*}}\right|
\le \eta_b\lambda_n\{J(\vartheta)+J(\vartheta_*)+2/n\}.
\end{equation}
If $m\ge k_*$, then for every surjection $c:\{1,\ldots,m\}\to\{1,\ldots,k_*\}$,
\begin{equation}\label{eq:likelihood-cells}
\left|(P_n-P)\log\frac{p_\vartheta}{p_{G_*}}\right|
\le \eta_b\lambda_n\left\{\sum_{i=1}^m\|\theta_i-\theta_{c(i)}^*\|_1+n^{-1}\right\}
+\frac14 h^2(p_\vartheta,p_{G_*})+C_{k,b}\tau_n^2.
\end{equation}
\end{proposition}

We establish the existence of such an event in Appendix~\ref{proof:likelihood}, with its explicit definition given in~\eqref{eq:likelihood-event}. Throughout the paper, whenever $\mathcal E_n$ is referred to, we mean this same common likelihood event. On $\mathcal E_n$, inequality~\eqref{eq:likelihood-truth} bounds the likelihood fluctuation in terms of the total $\ell_1$ norms of the fitted and true means. Because it holds uniformly over the entire fitted class, we use it in Corollary~\ref{cor:likelihood-preliminary} to obtain a preliminary density bound and determine when every true cell contains a fitted mean. With this condition established, we can apply~\eqref{eq:likelihood-cells} to the nearest-center assignment. In the resulting bound, the sum of the $\ell_1$ distances from each fitted mean to its assigned true mean controls the contribution from the means. On coordinates where the assigned true mean is zero, these distances include exactly the absolute values of the fitted coordinates, so the penalty can absorb their contribution to the likelihood fluctuation. The remaining terms in~\eqref{eq:likelihood-cells}, namely the squared Hellinger term and $C_{k,b}\tau_n^2$, account for the fluctuation due to changes in the mixing weights. These controls on the mean and weight fluctuations can be applied to the fitted mixture when every true cell contains a fitted mean. To this end, the corollary below gives the preliminary density bound we use to ensure that no true cell is empty.

\begin{corollary}[Preliminary density bound]\label{cor:likelihood-preliminary}
Under the assumptions and tuning of Proposition~\ref{prop:likelihood}, on $\mathcal E_n$, every global minimizer of the penalized objective over $\Theta_{\le k}(a,b)$ satisfies
\begin{equation}\label{eq:likelihood-preliminary}
h^2(p_{\widehat G_n},p_{\vphantom{\widehat G_n}G_*}) \le \mathrm{KL}(p_{\vphantom{\widehat G_n}G_*},p_{\widehat G_n})
+(1-\eta_b)\lambda_n J(\widehat\vartheta)
\le (1+\eta_b)\lambda_n J(\vartheta_*)+\frac{2\eta_b\lambda_n}{n}.
\end{equation}
\end{corollary}

The proof is given in Appendix~\ref{proof:preliminary}. Let $B_n=(1+\eta_b)\lambda_n J(\vartheta_*)+2\eta_b\lambda_n/n$. In this expression, sparsity enters through $J(\vartheta_*)$, the penalty at the true parameter. Specifically, since each true mean has at most $s$ nonzero coordinates, we apply Cauchy--Schwarz on its support and then use $\|\theta_j^*\|_2\le M$ to deduce that
\begin{equation}\label{eq:reference-penalty}
J(\vartheta_*)=\sum_{j=1}^{k_*}\|\theta_j^*\|_1
\le \sum_{j=1}^{k_*}\sqrt{s_j}\,\|\theta_j^*\|_2
\le k_*M\sqrt{s}.
\end{equation}
Thus the preliminary bound $B_n$ on the squared Hellinger error scales with $\lambda_n\sqrt{s}$ and holds even when some true cells are empty. More specifically, when two true means are close, one of their corresponding true cells may be empty because a single fitted Gaussian component in the other cell can approximate the combined contribution of both true components to the density well. However, to use the more refined likelihood bound in \eqref{eq:likelihood-cells}, we need every true cell to contain a fitted mean. In the next subsection, we show that this condition holds when the Hellinger error is small enough relative to the separation between the true means.

\subsection{Localization of Fitted Means}
Although all true means have norm at most $M$, independently of $d$, the fitted means range over the larger cube $[-a,a]^d$ and may have norms as large as $a\sqrt d$. Nevertheless, if the preliminary Hellinger bound in Corollary~\ref{cor:likelihood-preliminary} is sufficiently small, all fitted means lie in a ball whose radius is independent of $d$. Indeed, under the positive lower bound on fitted weights, a component far enough from the true support contributes at least a fixed positive amount of probability to a region where the true mixture assigns very little. This probability discrepancy prevents the fitted density from remaining arbitrarily close to the truth, so small Hellinger error excludes such remote components. The following lemma shows that all fitted mean norms are bounded by a constant depending only on $(M,b)$ whenever the fitted and true densities are sufficiently close in Hellinger distance.

\begin{lemma}[Boundedness of fitted means]
\label{lem:escape}
Suppose that Assumption~\ref{ass:truth} holds. There exist constants $\varepsilon_{\mathrm{esc}}>0$, depending only on $b$, and $R_0>0$, depending only on $(M,b)$, such that every $\vartheta\in\Theta_{\le k}(a,b)$ satisfying $h(p_{G_\vartheta},p_{G_*})\le\varepsilon_{\mathrm{esc}}$ obeys
\[
\max_{1\le i\le m}\|\theta_i\|_2\le R_0.
\]
\end{lemma}

The proof of Lemma~\ref{lem:escape} is given in Appendix~\ref{proof:escape}. Here, the radius $R_0(M,b)$ applies to every fitted mean, including additional components allowed by over-specification. Thus, although the fitted means range over a cube of radius $a\sqrt d$, small Hellinger error places them in a ball whose radius depends only on the true mean bound and the fitted weight floor. Moreover, the Hellinger threshold for this guarantee is independent of the separation between the true means. Within this ball, however, several nearby true components may still be approximated by fewer fitted means, leaving some true cells empty. The corollary below gives a separation-dependent condition that guarantees a fitted representative in every true cell. In its statement, we measure the distance between finite supports using the Hausdorff distance $d_{\mathrm H}$ \footnote{For nonempty finite sets $A,B\subset\mathbb R^d$, \(\displaystyle d_{\mathrm H}(A,B)=\max\left\{\max_{x\in A}\min_{y\in B}\|x-y\|_2,\ \max_{y\in B}\min_{x\in A}\|x-y\|_2\right\}.\)}.

\begin{corollary}[Cell recovery]
\label{lem:local-inverse}
Suppose that Assumption~\ref{ass:truth} holds, and let $G=G_\vartheta$ for $\vartheta\in\Theta_{\le k}(a,b)$. For any $\rho\in(0,1/4)$, there exists a constant $c>0$, depending only on $(k,M,b,c_\pi,\rho)$, such that if
\begin{equation}
\label{eq:explicit-cell-entry}
h(p_G,p_{G_*})\le\varepsilon_{\mathrm{id}},
\end{equation}
where $\varepsilon_{\mathrm{id}}:=\min\{\varepsilon_{\mathrm{esc}},c\Delta_{\mathrm{sep}}^{2k_*}\}$, then every true cell contains a fitted mean and
\[
\|\theta_i-\theta_{c(i)}^*\|_2\le\rho\Delta_{\mathrm{sep}},
\qquad i=1,\ldots,m.
\]
Consequently, $m\ge k_*$ and the nearest-center assignment is unique and surjective. Under the same condition,
\begin{equation}
\label{eq:inverse}
D_\pi+D_B+V_2
\le C_{k,M,b,c_\pi,\Delta_{\mathrm{sep}}}h(p_G,p_{G_*}),
\qquad
W_2^2(G,G_*)
\le C_{k,M,b,\Delta_{\mathrm{sep}}}h(p_G,p_{G_*}).
\end{equation}
If $h(p_G,p_{G_*})\le\varepsilon_{\mathrm{esc}}$, then
\begin{equation}
\label{eq:global-mean-matching}
d_{\mathrm H}(\operatorname{supp}G,\operatorname{supp}G_*)
\le C_{k,M,b,c_\pi}\Delta_{\mathrm{sep}}^{-(k_*-1)}
h(p_G,p_{G_*})^{1/2}.
\end{equation}
\end{corollary}

We defer the proof to Appendix~\ref{proof:local-inverse}. From condition~\eqref{eq:explicit-cell-entry}, we observe that the threshold decreases as the true means move closer together, which requires a smaller Hellinger error to distinguish their cells. Below this threshold, every true cell contains a fitted mean, so inequality~\eqref{eq:likelihood-cells} applies to the nearest-center assignment. To verify this condition for the estimator, we use the preliminary density bound in Corollary~\ref{cor:likelihood-preliminary} and the estimator is computed without imposing a nonempty-cell constraint. In the remainder of the paper, we take $\rho=1/8$, let $\varepsilon_{\mathrm{id}}$ be the corresponding threshold, and use $C_{\mathrm{id}}$ to denote a common constant for the bounds in~\eqref{eq:inverse}. These constants may depend on the mixture parameters and separation, but are independent of $(n,d,s)$.

\section{Convergence Rates for Densities and Mixing Measures}\label{sec:rates}

In this section, we study how the sparsity of the true component means affects estimation of the mixture density and mixing measure. Even though the fitted means are estimated over all $d$ coordinates, the componentwise $\ell_1$ penalty allows the density estimation rate to depend primarily on the true sparsity. Under the localization condition~\eqref{eq:explicit-cell-entry}, we establish density and Wasserstein rates and quantify recovery of the component weights and means after grouping fitted components within each true cell.

\subsection{Density and Mixing-Measure Estimation}
To derive the density estimation rate, we use the estimator's optimality to bound the Kullback--Leibler divergence by the penalty difference and the sampling fluctuation. We control this fluctuation through~\eqref{eq:likelihood-cells}, which introduces a sum of individual $\ell_1$ mean errors. Since $D_B$ measures weighted mean displacements and is bounded linearly by the Hellinger distance in~\eqref{eq:inverse}, it provides a natural way to relate these parameter errors to the density error. However, a direct comparison is generally invalid because displacements of fitted means within a cell may have opposite directions and cancel in their weighted sum, even though the individual distances remain positive. Our analysis overcomes this difficulty by combining the mean-error terms with the penalty difference obtained from the estimator's optimality. In more detail, the estimator's optimality gives
\[
-P_n\log p_{\widehat G_n}+\lambda_nJ(\widehat\vartheta)
\le -P_n\log p_{\vphantom{\widehat G_n}G_*}
+\lambda_nJ(\vphantom{\widehat\vartheta}\vartheta_*),
\]
which implies
\[
\mathrm{KL}(p_{\vphantom{\widehat G_n}G_*},p_{\widehat G_n})
\le \lambda_n
\underbrace{\left\{J(\vphantom{\widehat\vartheta}\vartheta_*)-J(\widehat\vartheta)\right\}}_{\text{penalty difference}}
+(P_n-P)g_{\widehat\vartheta}.
\]
The fluctuation bound in~\eqref{eq:likelihood-cells} then yields
\[
\begin{aligned}
\mathrm{KL}(p_{\vphantom{\widehat G_n}G_*},p_{\widehat G_n})
&\le \lambda_n\underbrace{\left[
J(\vphantom{\widehat\vartheta}\vartheta_*)-J(\widehat\vartheta)
+\eta_b\sum_{i=1}^{\widehat m}
\|\widehat\theta_i-\theta_{c(i)}^*\|_1
\right]}_{\text{combined penalty and mean-error term}}+\frac14h^2(p_{\widehat G_n},p_{\vphantom{\widehat G_n}G_*})
+C_{k,b}\tau_n^2+\frac{\eta_b\lambda_n}{n}.
\end{aligned}
\]
The following lemma bounds the combined penalty and mean-error term through the cell barycenter errors and the total number of nonzero coordinates across the true means. We denote this number by $S_*=\sum_{j=1}^{k_*}s_j\le k_*s$, where each coordinate is counted once for every true mean in which it is nonzero.

\begin{lemma}[Combined penalty and mean-error bound]
\label{lem:upper-penalty}
Fix $m\in\{1,\ldots,k\}$ and $(\pi,\theta)\in\Theta_m(a,b)$, and set $\vartheta=(m,\pi,\theta)$. Let $c:\{1,\ldots,m\}\to\{1,\ldots,k_*\}$ be a surjection. For each cell $I_j=\{i:c(i)=j\}$, define $B_j=\sum_{i\in I_j}\pi_i(\theta_i-\theta_j^*)$. Then, for every $0\le\eta\le\eta_b$, we have
\begin{equation}\label{eq:upper-penalty}
\begin{aligned}
&J(\vartheta_*)-J(\vartheta)
+\eta\sum_{j=1}^{k_*}\sum_{i\in I_j}
\|\theta_i-\theta_j^*\|_1\le
\frac{1+\eta k}{b}\sqrt{S_*}
\left(\sum_{j=1}^{k_*}\|B_j\|_2^2\right)^{1/2}
-(1-\eta)\sum_{j=1}^{k_*}\sum_{i\in I_j}
\|(\theta_i)_{T_j^c}\|_1.
\end{aligned}
\end{equation}
\end{lemma}

We defer the proof to Appendix~\ref{proof:upper-penalty}. More explicitly, the left-hand side of~\eqref{eq:upper-penalty} can be decomposed into the sum over coordinates where the assigned true mean is zero and the sum over coordinates where it is nonzero as shown below:
\[
\begin{aligned}
&J(\vartheta_*)-J(\vartheta)
+\eta\sum_{j=1}^{k_*}\sum_{i\in I_j}\|\theta_i-\theta_j^*\|_1\\
&\quad=
\underbrace{
\sum_{j=1}^{k_*}
\sum_{\substack{1\le\ell\le d\\\theta_{j\ell}^*\ne0}}
\left[
|\theta_{j\ell}^*|
-\sum_{i\in I_j}|\theta_{i\ell}|
+\eta\sum_{i\in I_j}|\theta_{i\ell}-\theta_{j\ell}^*|
\right]
}_{\text{nonzero true coordinates contribution}}
-
\underbrace{
(1-\eta)\sum_{j=1}^{k_*}
\sum_{\substack{1\le\ell\le d\\\theta_{j\ell}^*=0}}
\sum_{i\in I_j}|\theta_{i\ell}|
}_{\text{zero true coordinates contribution}}.
\end{aligned}
\]

\begin{itemize}
\item For zero true coordinates, the true penalty contribution $|\theta_{j\ell}^*|$ vanishes, while the absolute fitted value appears in both the fitted penalty and the mean-error term. These two contributions enter with coefficients $-1$ and $\eta<1$, respectively, so their sum is nonpositive. Thus, the fitted error on this coordinate does not increase the upper bound.

\item For nonzero true coordinates, each true value instead contributes positive $|\theta_{j\ell}^*|$ to $J(\vartheta_*)$ and enters the mean-error term through the differences $|\theta_{i\ell}-\theta_{j\ell}^*|$. When several fitted components represent one true component, their weighted mean can be close to the true mean even when the individual fitted means are not. Such individual errors may cancel in $B_j$, but every fitted mean is still counted separately in the fitted penalty, whereas the true penalty counts only one mean for the cell. To relate these terms to $B_j$, we compare the true mean with the cell's weighted mean. In this comparison, each absolute fitted coordinate is multiplied by its normalized weight within the cell, whereas in $-J(\vartheta)$ it appears with coefficient $-1$. Because each normalized weight is at most one, this comparison provides a nonpositive contribution that we use to control the part of the individual mean-error term not captured by $B_j$. For this purpose, we separate the individual errors into deviations around the cell's weighted mean and the displacement of that mean from $\theta_j^*$. Under $\pi_i\ge b$ and $\eta\le\eta_b$, the penalty difference offsets the contribution from fitted means being dispersed around the cell's weighted mean. As a consequence, the combined upper bound depends on the displacement of that weighted mean from $\theta_j^*$, which is measured by $B_j$. For each cell $j$, the Cauchy--Schwarz inequality gives $\|(B_j)_{T_j}\|_1\le\sqrt{s_j}\|B_j\|_2$. We then sum over cells and use $\sum_j\sqrt{s_j}\|B_j\|_2\le(\sum_j s_j)^{1/2}(\sum_j\|B_j\|_2^2)^{1/2}$ to obtain $\sqrt{S_*}$ in~\eqref{eq:upper-penalty}. 

\end{itemize}
It is worth noting that the lemma requires a surjective assignment, so every true component must have a fitted representative, but it does not require the fitted means to be close to their assigned true means. This additional condition is needed only when we use~\eqref{eq:inverse} to bound $D_B$ by the Hellinger distance later.

\paragraph{Density and transportation rates.}
On $\mathcal E_n$, if $B_n\le\varepsilon_{\rm id}^2$, Corollary~\ref{lem:local-inverse} applied with $G=\widehat G_n$ ensures that every true cell contains a fitted mean. Thus the surjectivity condition in Lemma~\ref{lem:upper-penalty} and the localization condition for~\eqref{eq:inverse} hold simultaneously. Accordingly, we can combine the penalty comparison with the inverse bound to obtain the density and Wasserstein rates. For the next theorem, we use the shorthand
\begin{equation}\label{eq:fixed-risk}
R_n=\tau_n^2+\frac{\lambda_n}{n}+\lambda_n^2S_*,
\end{equation}
where $\tau_n^2$ is given in~\eqref{eq:likelihood-tuning}.

\begin{theorem}[Density and Wasserstein rates under over-specification]
\label{thm:density}
Under Assumption~\ref{ass:truth}, fix $0<b\le\min\{c_\pi,1/k\}$ and choose the tuning parameters as in~\eqref{eq:likelihood-tuning}. Suppose that the preliminary density bound $B_n$ satisfies $B_n\le\varepsilon_{\rm id}^2$. Then there is a constant $C>0$, depending only on $(a,M,k,b,c_\pi,\Delta_{\mathrm{sep}})$, such that, on $\mathcal E_n$, every global minimizer $\widehat\vartheta$ of the penalized objective over $\Theta_{\le k}(a,b)$ satisfies
\begin{equation}\label{eq:main-density}
h^2(p_{\widehat G_n},p_{\vphantom{\widehat G_n}G_*})
\le \mathrm{KL}(p_{\vphantom{\widehat G_n}G_*},p_{\widehat G_n})
\le CR_n
\end{equation}
and
\begin{equation}\label{eq:main-wasserstein}
W_2(\widehat G_n,G_*)\le CR_n^{1/4}.
\end{equation}
\noindent For sample sizes $n\ge C_1(1+a)^2L_n^2$ with $C_1$ sufficiently large, these bounds simplify to
\begin{equation}\label{eq:standard-rates}
h^2(p_{\widehat G_n},p_{\vphantom{\widehat G_n}G_*})
\le \mathrm{KL}(p_{\vphantom{\widehat G_n}G_*},p_{\widehat G_n})
\le C\frac{sL_n}{n},
\qquad
W_2(\widehat G_n,G_*)
\le C\left(\frac{sL_n}{n}\right)^{1/4}.
\end{equation}
\end{theorem}

\noindent In this theorem, we show how true sparsity affects the estimation rates for both the mixture density and the mixing measure. 

\begin{enumerate}[label=(\roman*), font=\bfseries]
\item \textbf{Dependence on true sparsity.} In~\eqref{eq:fixed-risk}, the sparsity dependence enters through the term $\lambda_n^2S_*$. Because each of the $k_*$ true means has at most $s$ nonzero coordinates, their total active-coordinate count satisfies $S_*\le k_*s$, which bounds the term $\lambda_n^2S_*$ in $R_n$ by $k_*s\lambda_n^2$ and hence by $Cs\lambda_n^2$ for fixed $k$. Under the additional sample-size condition in Theorem~\ref{thm:density}, the tuning parameter $\lambda_n$ in equation~\eqref{eq:likelihood-tuning} satisfies $\lambda_n^2\asymp L_n/n$, reducing this sparsity-dependent term to order $sL_n/n$. Furthermore, $\tau_n^2+\lambda_n/n\lesssim L_n/n\le sL_n/n$ for $s\ge1$, and definition~\eqref{eq:fixed-risk} then yields $R_n\lesssim sL_n/n$. Although the optimization allows every coordinate of each fitted mean to vary, the resulting bound scales with the sparsity level $s$ and depends on the ambient dimension $d$ only logarithmically through $L_n=\log(C_0n^6kd/\delta)$.

\item \textbf{From density error to Wasserstein error.} For the mixing measure, however, a small estimation error requires the fitted components to be close to the true components, even when their combined density already approximates the true density well. For instance, fitting one true component by two components that share its weight equally and have means at distance $\varepsilon$ on opposite sides of its mean can produce a Hellinger error of order $\varepsilon^2$, while the Wasserstein error remains of order $\varepsilon$. In this example, the opposite shifts produce first-order changes that cancel in the mixture density, whereas transporting the corresponding weights back to the true mean incurs a cost proportional to the sum of their weighted squared distances. The square-root relation $W_2\lesssim h^{1/2}$ in the inverse bound~\eqref{eq:inverse} reflects this behavior and explains why the Hellinger rate $R_n^{1/2}$ in the density bound~\eqref{eq:main-density} becomes $R_n^{1/4}$ in the Wasserstein bound~\eqref{eq:main-wasserstein}.
\end{enumerate}
\noindent\emph{Proof overview for Theorem~\ref{thm:density}.} Since the true parameter is admissible in the fitted class, the penalized objective at any global minimizer is no larger than its value at the truth. On $\mathcal E_n$, Corollary~\ref{cor:likelihood-preliminary} then gives $h^2(p_{\widehat G_n},p_{\vphantom{\widehat G_n}G_*})\le B_n$. The assumption $B_n\le\varepsilon_{\rm id}^2$ therefore places $\widehat G_n$ within the scope of Corollary~\ref{lem:local-inverse}, which ensures that the nearest-center assignment is surjective and that the inverse inequalities~\eqref{eq:inverse} hold.

With surjectivity established, we apply the likelihood comparison~\eqref{eq:likelihood-cells} to sharpen the preliminary bound. By global optimality, the empirical log-likelihood loss is at most $\lambda_n\{J(\vartheta_*)-J(\widehat\vartheta)\}$. We add the sampling fluctuation to this empirical loss and use~\eqref{eq:likelihood-cells} to obtain
\begin{equation}\label{eq:overview-likelihood}
\begin{aligned}
\mathrm{KL}(p_{\vphantom{\widehat G_n}G_*},p_{\widehat G_n})
&\le \lambda_n\{J(\vartheta_*)-J(\widehat\vartheta)\}
+(P_n-P)\log\frac{p_{\widehat G_n}}{p_{\vphantom{\widehat G_n}G_*}}\\
&\le \lambda_n\left\{
J(\vartheta_*)-J(\widehat\vartheta)
+\eta_b\sum_{j=1}^{k_*}\sum_{i\in I_j}
\|\widehat\theta_i-\theta_j^*\|_1
\right\}+\frac14h^2(p_{\widehat G_n},p_{\vphantom{\widehat G_n}G_*})
+C\tau_n^2+\frac{\eta_b\lambda_n}{n}.
\end{aligned}
\end{equation}
To bound the expression in braces in~\eqref{eq:overview-likelihood}, we use Lemma~\ref{lem:upper-penalty} with $\eta=\eta_b$. This lemma gives an upper bound of $C\sqrt{S_*}\,D_B$, since $(\sum_j\|B_j\|_2^2)^{1/2}\le D_B$ and the contribution from zero true coordinates in~\eqref{eq:upper-penalty} is nonpositive. By the inverse inequality~\eqref{eq:inverse}, we have $D_B\le C_{\mathrm{id}}h(p_{\widehat G_n},p_{G_*})$. Thus, inequality~\eqref{eq:overview-likelihood} reduces to
\begin{equation}\label{eq:rate-balance}
\begin{aligned}
\mathrm{KL}(p_{\vphantom{\widehat G_n}G_*},p_{\widehat G_n})
&\le C\lambda_n\sqrt{S_*}\,
h(p_{\widehat G_n},p_{\vphantom{\widehat G_n}G_*})
+\frac14h^2(p_{\widehat G_n},p_{\vphantom{\widehat G_n}G_*})
+C\tau_n^2+C\lambda_n/n\\
&\le C\lambda_n\sqrt{S_*}\,
h(p_{\widehat G_n},p_{\vphantom{\widehat G_n}G_*})
+\frac14\mathrm{KL}(p_{\vphantom{\widehat G_n}G_*},p_{\widehat G_n})
+C\tau_n^2+C\lambda_n/n,
\end{aligned}
\end{equation}
where the second inequality uses $h^2(p_{\widehat G_n},p_{\vphantom{\widehat G_n}G_*})\le \mathrm{KL}(p_{\vphantom{\widehat G_n}G_*},p_{\widehat G_n})$.

It remains to bound $\lambda_n\sqrt{S_*}\,h(p_{\widehat G_n},p_{\vphantom{\widehat G_n}G_*})$ in~\eqref{eq:rate-balance}. For this product, Young's inequality and $h^2(p_{\widehat G_n},p_{\vphantom{\widehat G_n}G_*})\le \mathrm{KL}(p_{\vphantom{\widehat G_n}G_*},p_{\widehat G_n})$ give $C\lambda_n\sqrt{S_*}\,h(p_{\widehat G_n},p_{\vphantom{\widehat G_n}G_*})\le \frac14\mathrm{KL}(p_{\vphantom{\widehat G_n}G_*},p_{\widehat G_n})+C'\lambda_n^2S_*$. We substitute this bound into~\eqref{eq:rate-balance} and subtract the resulting $\frac12\mathrm{KL}(p_{\vphantom{\widehat G_n}G_*},p_{\widehat G_n})$ from both sides to obtain
\begin{equation}\label{eq:overview-density}
h^2(p_{\widehat G_n},p_{\vphantom{\widehat G_n}G_*})
\le \mathrm{KL}(p_{\vphantom{\widehat G_n}G_*},p_{\widehat G_n})
\le C\{\tau_n^2+\lambda_n/n+\lambda_n^2S_*\}
=CR_n.
\end{equation}
The density estimate~\eqref{eq:overview-density} also gives the mixing-measure bound, because the transportation inequality in~\eqref{eq:inverse} yields $W_2^2(\widehat G_n,G_*)\le C h(p_{\widehat G_n},p_{\vphantom{\widehat G_n}G_*})\le CR_n^{1/2}$, proving~\eqref{eq:main-wasserstein}. Finally, for $n\ge C_1(1+a)^2L_n^2$, the tuning choice~\eqref{eq:likelihood-tuning} satisfies $\lambda_n^2\lesssim L_n/n$ and $\tau_n^2+\lambda_n/n\lesssim L_n/n$. These bounds, combined with $S_*\le k_*s$ and fixed $k$, give $R_n\lesssim sL_n/n$ and hence~\eqref{eq:standard-rates}. The complete proof is given in Appendix~\ref{proof:density}.

\subsection{Recovery of Aggregate Component Parameters}
The Wasserstein bound~\eqref{eq:main-wasserstein} describes the overall accuracy of the estimated mixing measure, but does not distinguish errors in each cell's total weight and barycenter from errors in its individual fitted means. When several fitted components represent one true component, their total weight estimates the true mixing weight and their barycenter estimates the true mean, even though no single fitted component need carry that weight or have its mean at that location. The following corollary quantifies the accuracy of these group estimates and the individual fitted locations, with different recovery bounds reflecting the distinction between aggregate and individual recovery.

\begin{corollary}[Recovery of component parameters]\label{cor:cell-recovery}
Suppose that the assumptions of Theorem~\ref{thm:density} hold. On $\mathcal E_n$, the following bounds hold simultaneously for every global minimizer, with a constant $C>0$ depending only on $(a,M,k,b,c_\pi,\Delta_{\mathrm{sep}})$. For a given minimizer $\widehat\vartheta$, let $\widehat I_j$ be the set of fitted indices assigned to true cell $j$ by~\eqref{eq:nearest-cells}, and let $\widehat w_j=\sum_{i\in\widehat I_j}\widehat\pi_i$ be its total fitted weight.
\begin{subequations}\label{eq:cell-recovery}
\begin{enumerate}[label=(\alph*)]
\item The total cell weights and barycenters satisfy
\begin{equation}\label{eq:aggregate-recovery}
\sum_{j=1}^{k_*}
|\widehat w_j-\vphantom{\widehat w_j}\pi_j^*|
+\sum_{j=1}^{k_*}
\|\bar\theta_j-\vphantom{\bar\theta_j}\theta_j^*\|_2
\le C R_n^{1/2}.
\end{equation}

\item The individual fitted means satisfy
\begin{equation}\label{eq:individual-recovery}
\max_{1\le j\le k_*}\max_{i\in\widehat I_j}
\|\widehat\theta_i-\vphantom{\widehat\theta_i}\theta_j^*\|_2
\le C R_n^{1/4}.
\end{equation}
For any singleton cell $\widehat I_j=\{i\}$, the bound improves to
$\|\widehat\theta_i-\vphantom{\widehat\theta_i}\theta_j^*\|_2
\le C R_n^{1/2}$.
\end{enumerate}
\end{subequations}
\end{corollary}

The proof is given in Appendix~\ref{proof:cell-recovery}. This corollary shows that the total weight and barycenter of a fitted group admit stronger recovery bounds than its individual locations, and that an individual fitted mean satisfies the stronger barycenter bound when it is the only representative in its cell. At the group level, the bound~\eqref{eq:aggregate-recovery} guarantees accurate estimation of a true component's weight and mean through the total weight and barycenter of its fitted cell. For the mean, errors in different fitted locations can offset one another in the weighted average, so the barycenter can remain close to the true mean even if some individual fitted means are farther from the true mean. For the weight, the same aggregate bound controls the sum of the fitted weights within each cell, which estimates the proportion of observations associated with the true component. Nonetheless, accurate recovery of the total weight and barycenter does not ensure the same accuracy for every fitted location within the cell. The individual-location bound~\eqref{eq:individual-recovery} accordingly provides a slower recovery guarantee of order $R_n^{1/4}$, compared with $R_n^{1/2}$ for the aggregate parameters, since it must control the error of each fitted mean rather than the error of their weighted average. Under the additional sample-size condition in Theorem~\ref{thm:density}, these guarantees take the more explicit forms $(sL_n/n)^{1/4}$ for individual locations and $(sL_n/n)^{1/2}$ for total weights and barycenters. Consequently, for a small target error $\varepsilon$, these bounds call for a larger sample size to guarantee accurate individual locations, of order $s\varepsilon^{-4}$ compared with $s\varepsilon^{-2}$ for total weights and barycenters, up to logarithmic factors. 

By contrast, for singleton cells, the individual fitted mean coincides with the cell barycenter and automatically inherits its sharper recovery bound of order $R_n^{1/2}$. This improvement does not require every cell to be a singleton, because several fitted components may represent other true components without changing the stronger guarantee for that singleton cell. Within the same over-specified model, the individual recovery guarantees can thus differ across cells, with a bound of order $R_n^{1/2}$ for means in singleton cells and the slower general bound of order $R_n^{1/4}$ for those in cells containing several fitted components. For example, if the fitted class permits at most $k_*+1$ components, at most one true cell can contain several fitted components, because every true cell is nonempty on $\mathcal E_n$. In this case, at least $k_*-1$ cells are singletons, and their fitted means benefit from the stronger barycenter bound of order $R_n^{1/2}$.

\subsection{Coordinate Magnitudes in Density Bounds}
The density bound in Theorem~\ref{thm:density} measures the sparsity of the true component means through the total number $S_*$ of their nonzero coordinates. In the term $\lambda_n^2 S_*$, a coordinate whose value is close to zero contributes just as much as a coordinate with a much larger absolute value. As a result, the sparsity term is the same for two mixtures with the same number of nonzero coordinates, even if one has many coordinates with values close to zero. The penalty comparison allows us to distinguish these cases by bounding the contribution of small coordinates in terms of their absolute values. To incorporate this distinction, we introduce a set of indices $U_j$ for each true mean $\theta_j^*$ in the analysis. Each coordinate indexed by $U_j$ contributes $\lambda_n^2$ to the bound, while the remaining coordinates contribute $\lambda_n$ times their total absolute magnitude. The following proposition makes this tradeoff explicit by giving both contributions in a single bound that holds for the same fitted estimator for every choice of the sets $U_j$.

\begin{proposition}[Density bounds in terms of coordinate magnitudes]\label{prop:coordinate-refinement}
Suppose that the assumptions of Theorem~\ref{thm:density} hold. Then, on the event $\mathcal E_n$, every global minimizer satisfies
\begin{equation}\label{eq:coordinate-refinement}
h^2(p_{\widehat G_n},p_{\vphantom{\widehat G_n}G_*})
\le \mathrm{KL}(p_{\vphantom{\widehat G_n}G_*},p_{\widehat G_n})
\le C\left\{\tau_n^2+\frac{\lambda_n}{n}
 +\lambda_n^2\sum_{j=1}^{k_*}|U_j|
 +\lambda_n\sum_{j=1}^{k_*}\|(\theta_j^*)_{U_j^c}\|_1\right\}
\end{equation}
simultaneously for all $U_1,\ldots,U_{k_*}\subseteq\{1,\ldots,d\}$, where $C>0$ depends only on $(a,M,k,b,c_\pi,\Delta_{\mathrm{sep}})$.
\end{proposition}

The proof is given in Appendix~\ref{proof:coordinate-refinement}. When $U_j=\operatorname{supp}(\theta_j^*)$ for each $j$, the coordinates outside $U_j$ contribute zero and $\sum_j|U_j|=S_*$ and the density bound~\eqref{eq:coordinate-refinement} then recovers the $CR_n$ bound in Theorem~\ref{thm:density}. We can tighten this bound by removing from $U_j$ any index $\ell$ for which $0<|\theta_{j\ell}^*|<\lambda_n$, since excluding $\ell$ from $U_j$ replaces the contribution $\lambda_n^2$ with the smaller term $\lambda_n|\theta_{j\ell}^*|$. It follows that the right-hand side of the density bound~\eqref{eq:coordinate-refinement} is minimized by taking $U_j=\{\ell:|\theta_{j\ell}^*|\ge\lambda_n\}$ for each $j$. With this choice, the terms $\lambda_n^2\sum_{j=1}^{k_*}|U_j|$ and $\lambda_n\sum_{j=1}^{k_*}\|(\theta_j^*)_{U_j^c}\|_1$ in the density bound (28) sum to $\sum_{j=1}^{k_*}\sum_{\ell=1}^d\min\{\lambda_n^2,\lambda_n|\theta_{j\ell}^*|\}$. If a set of $m_0$ nonzero coordinates has total absolute magnitude at most $\lambda_n$, these coordinates contribute $m_0\lambda_n^2$ to the sparsity term in Theorem~\ref{thm:density}, whereas their combined contribution to the refined bound~\eqref{eq:coordinate-refinement} is at most $\lambda_n^2$.

\section{Component Separation and Estimation Rate}\label{sec:separation}
In Theorem~\ref{thm:density}, component separation is held fixed and enters the density and Wasserstein bounds only through their constants. As the true means approach one another, these constants can grow, and the same Hellinger error can conceal larger discrepancies between the fitted and true mixing measures. This raises the question of how the rates for density estimation and mixing-measure recovery depend on component separation. To answer this question, we first derive inverse inequalities based on the minimum separation over the full support and then refine them for well-separated groups, where the largest group size determines the separation exponents. Next, we combine these inequalities with the likelihood bounds to determine how accurate the fitted density must be to guarantee a representative in every true cell and to derive the estimation rates under that condition. Finally, because this condition can become more stringent at smaller separations, we derive a Wasserstein bound for the mixing measure as a whole that does not require every true cell to contain a fitted representative.

\subsection{Inverse Inequalities for Full True Support}
For the inverse bounds established below, we assume that the supports of the candidate mixing measure $G$ and the true mixing measure $G_*$ lie in a common ball. These bounds will then be applied to the estimator by taking $G=\widehat G_n$. When there are at least two true components, we measure separation by the minimum distance between distinct true component means. The following proposition shows how this distance enters the inverse bounds for discrepancies in cell masses and barycenters, weighted squared displacements, and Wasserstein distance, and gives a second Wasserstein bound uniform in the true separation. 

\begin{proposition}[Inverse inequalities with explicit separation dependence]
\label{prop:separation-inverse}
Let $G_*$ have $1\le k_*<k$ components, and let $G$ have $m\le k$ fitted labels. Suppose that every support point of $G_*$ and $G$ has Euclidean norm at most $R$. Then there exists a constant $C_{k,R}>0$, depending only on $k$ and $R$, such that
\begin{equation}\label{eq:over-separation-inverse}
\begin{aligned}
D_\pi
&\le C_{k,R}\Delta_{\mathrm{sep}}^{-2k_*}h(p_G,p_{G_*}),\\
D_B
&\le C_{k,R}\Delta_{\mathrm{sep}}^{-(2k_*-1)}h(p_G,p_{G_*}),\\
V_2+W_2^2(G,G_*)
&\le C_{k,R}\Delta_{\mathrm{sep}}^{-(2k_*-2)}h(p_G,p_{G_*}),\\
W_2(G,G_*)
&\le C_{k,R}h(p_G,p_{G_*})^{1/(2k_*)}.
\end{aligned}
\end{equation}
For $k_*=1$, $D_\pi=0$. The constant $C_{k,R}$ does not depend on the fitted weights or the distances between fitted locations.
\end{proposition}

The proof is deferred to Appendix~\ref{proof:separation-inverse}. Proposition~\ref{prop:separation-inverse} distinguishes how the cell discrepancies depend on the separation between the true means and how Wasserstein distance can be controlled uniformly over that separation. \begin{enumerate}[label=(\roman*), font=\bfseries]
\item \textbf{Dependence of cell recovery on separation.} At a fixed Hellinger error, the bound on the cell-mass discrepancy $D_\pi$ deteriorates fastest as the minimum separation between true means decreases, followed by the bounds on the weighted displacement $D_B$ and the weighted squared displacement $V_2$. For a fitted component at distance $d_{\mathrm{near}}$ from its nearest true mean, its contribution to $V_2$ is its weight times $d_{\mathrm{near}}^2$. At the fitted mean, $d_{\mathrm{near}}^2$ is one factor in the product of squared distances to all $k_*$ true means. When evaluated at a true mean, the product is zero because one factor is the squared distance from that mean to itself. As a result, the weighted average of the product is zero under $G_*$. For either mixture, this average over component means equals the expectation of the same polynomial in the observations. By Cauchy--Schwarz, the difference between these expectations is at most a constant times the Hellinger error. Since the true average is zero, this gives an upper bound on the fitted average. With the fitted average bounded above, we compare the product at each fitted mean with the squared distance $d_{\mathrm{near}}^2$ that enters $V_2$. In this comparison, the triangle inequality and the choice of the nearest true mean give a lower bound of $(\Delta_{\mathrm{sep}}/2)^2$ for each of the remaining $k_*-1$ squared-distance factors. Thus the product is bounded below by $d_{\mathrm{near}}^2(\Delta_{\mathrm{sep}}/2)^{2k_*-2}$, and the Hellinger bound on its weighted average yields $V_2\le C_{k,R}\Delta_{\mathrm{sep}}^{-(2k_*-2)}h(p_G,p_{G_*})$.

The additional inverse powers of separation for $D_B$ and $D_\pi$ arise from the error in approximating the cell indicator. To bound $D_B$ and $D_\pi$ in terms of $V_2$, which controls the sum of weighted squared distances, it suffices to establish an intermediate error bound that is quadratic in $d_{\mathrm{near}}$. For $D_B$, the displacement already carries one factor of $d_{\mathrm{near}}$, so the polynomial's first-order deviation from one, bounded by a constant times $d_{\mathrm{near}}/\Delta_{\mathrm{sep}}$, gives a quadratic bound at the cost of one inverse power of separation. For $D_\pi$, the indicator multiplies the fitted weight without a displacement factor, requiring the approximation to account for both factors of $d_{\mathrm{near}}$. Therefore, we choose the polynomial to have zero gradient at the true mean to eliminate the linear term. The resulting error of order $(d_{\mathrm{near}}/\Delta_{\mathrm{sep}})^2$ accordingly introduces two inverse powers of separation.

\item \textbf{Wasserstein recovery at small separation.} The uniform bound in~\eqref{eq:over-separation-inverse} controls the error in recovering the mixing measure as a whole even when a true cell contains no fitted component. For example, suppose two true means are a distance $g$ apart and have weights $1-w$ and $w$, respectively, while the fitted measure places all its mass at the first mean. To match the true weights, the coupling must leave mass $1-w$ at the first mean and transport the remaining mass $w$ to the second. The resulting squared cost $W_2^2(G,G_*)=wg^2$ vanishes as $g\to0$ despite the fixed mass deficit $w$ in the second cell. The example illustrates why short moves contribute little to the squared transport cost. For longer moves, the Hellinger error limits the mass that must be transported, thereby giving control over both ranges of distances independently of the minimum separation.
\end{enumerate}

\noindent\textbf{Proof overview for Proposition~\ref{prop:separation-inverse}.} To derive the inverse inequalities in~\eqref{eq:over-separation-inverse}, we need to relate discrepancies between the mixing measures to the Hellinger distance between their mixture densities. To this end, we use polynomial moments. We proceed the proof in two main steps. First, we show that the Hellinger error controls the difference between the averages of a polynomial under $G$ and $G_*$. Subsequently, we choose the polynomial according to the discrepancy we wish to bound.

For the first step, we work in the span of the fitted and true locations, whose dimension is at most $2k$. This reduction preserves all distances between support points, as well as the Hellinger distance, since the two densities share the same Gaussian factor on the orthogonal complement. In these coordinates, for any polynomial $U$ of degree at most $2k_*$, the Gaussian moment identities allow us to choose a polynomial $H_U$ whose expectation under $p_G$ equals $\int U\,dG$ and whose expectation under $p_{G_*}$ equals $\int U\,dG_*$. The difference between the two moments of $U$ is then $\int H_U(x)[p_G(x)-p_{G_*}(x)]\,dx$, to which we apply the Hellinger bound to obtain
\[
\left|\int U\,dG-\int U\,dG_*\right|
\le C_{k,R}\|U\|_{\rm coef}\,h(p_G,p_{G_*}),
\qquad \deg U\le 2k_*.
\]

For the second step, we begin with the polynomial $\Xi(x)=\prod_{\ell=1}^{k_*}\|x-\theta_\ell^*\|_2^2$.
Since $\Xi$ vanishes at every true mean, the preceding inequality directly bounds its fitted average. As explained in~(i), this average controls both the weighted squared displacement $V_2$ and the errors incurred when we approximate the mass and weighted displacement of each cell by polynomial averages. Given these approximation errors, applying the moment inequality to $K_j$ and to each coordinate of $Q_j$ yields the bounds on $D_\pi$ and $D_B$, respectively.

\noindent In terms of Wasserstein bounds, we project the supports onto a line so that the true means can be ordered and the weight discrepancy can be measured across each pair of consecutive means. We choose the direction to preserve pairwise distances up to a factor depending only on $k$, which allows us to bound the original transport cost by constructing a coupling on the line. Write $t_1<\cdots<t_{k_*}$ for the projected true means. Let $\widetilde w_\ell$ be the fitted mass assigned to the nearest projected center $t_\ell$ on the line, and let $a_\ell$ be the true mass at $t_\ell$. The excess fitted mass to the left of the $j^{\mathrm{th}}$ gap is
\[
D_j=\sum_{\ell=1}^j(\widetilde w_\ell-a_\ell).
\]
To match the true weights, the first $j$ means must send this excess to the remaining means, or receive the corresponding deficit if $D_j<0$. We bound $|D_j|$ using the moment inequality with the polynomial $A_j$, which equals one at $t_1,\ldots,t_j$ and zero at the remaining true means. Under the monotone coupling, the total mass transported across $[t_j,t_{j+1}]$ is $|D_j|$, including mass whose journey starts or ends farther away. Let $g_j=t_{j+1}-t_j$ denote the gap between consecutive projected true means. Since the distance between any two projected means is the sum of the intervening distances, the squared cost of redistribution is bounded by a constant depending only on $k$ times $\sum_{j=1}^{k_*-1}g_j^2|D_j|$. If we use the minimum separation in the moment estimate for every $|D_j|$, the third inequality in~\eqref{eq:over-separation-inverse} gives $W_2(G,G_*)\lesssim \Delta_{\rm sep}^{-(k_*-1)}h(p_G,p_{G_*})^{1/2}$. When $k_*>1$, the right-hand side of the third inequality can remain bounded away from zero as both the Hellinger error and the minimum separation tend to zero. To derive a bound independent of the minimum separation, we use the moment estimate $g_j^{2k_*}|D_j|\lesssim h(p_G,p_{G_*})$ for each gap. Because $0\le |D_j|\le 1$, we have $g_j^2|D_j|\le g_j^2|D_j|^{1/k_*}=(g_j^{2k_*}|D_j|)^{1/k_*}\lesssim h(p_G,p_{G_*})^{1/k_*}$. After summing over $j$ and accounting for the initial cost of moving each fitted mass to its nearest projected true mean, we have $W_2^2(G,G_*)\lesssim h(p_G,p_{G_*})^{1/k_*}$. The fourth inequality in~\eqref{eq:over-separation-inverse} follows by taking the square root. We defer the full proof to Appendix~\ref{proof:separation-inverse}.

\subsection{Groups of Nearby True Components}
The preceding section bounds the recovery error in terms of the minimum separation between true means, with exponents that depend on the total number $k_*$ of true components. If only two means are close and all others are well separated, that pair determines the minimum separation, but all $k_*$ components still enter the exponents. To account for this geometry, we consider true components that form well-separated groups and first show that the total weight of each group can be recovered with an error bound independent of its internal separation. Under this group structure, the bounds both for cell recovery and Wasserstein distance have exponents determined by the size of the largest group.

\noindent More precisely, suppose the true means form $J$ nonempty groups with index sets $\mathcal C_1,\ldots,\mathcal C_J$ such that, when $J\ge2$,
\begin{equation}\label{eq:cluster-inverse-geometry}
\min_{a\ne b}\ \min_{j\in\mathcal C_a,\,\ell\in\mathcal C_b}\|\theta_j^*-\theta_\ell^*\|_2 \ge D_0, \qquad \max_a \operatorname{diam}\{\theta_j^*:j\in\mathcal C_a\} \le \epsilon_k D_0,
\end{equation}
where $D_0>0$ is fixed and $\epsilon_k>0$ depends only on $k$. Here $\operatorname{diam}(A)=\max_{x,y\in A}\|x-y\|_2$ for a nonempty finite set $A$. We write $q_a=|\mathcal C_a|$ for the size of group $a$ and $r_{\max}=\max_a q_a$ for the size of the largest group, and use $w_{\mathcal C_a}=\sum_{j\in\mathcal C_a}w_j$ and $w_{\mathcal C_a}^*=\sum_{j\in\mathcal C_a}\pi_j^*$ for the total fitted and true weights of group $\mathcal C_a$, respectively. When $J=1$, we impose no restriction on the group diameter. In either case, distinct true means in the same group may be arbitrarily close. We measure this within-group separation by $\Delta_{\mathrm{in}}$, which is defined as the smallest distance between two such means, truncated at one, with $\Delta_{\mathrm{in}}=1$ if every group is a singleton. Note that the partition $\mathcal C_1,\ldots,\mathcal C_J$ is used only in the analysis, and computing the estimator does not require knowledge of it. Under this group structure, the lemma below bounds the group-weight discrepancies, the cell errors, and the Wasserstein distance in terms of the Hellinger error.

\begin{lemma}[Inverse inequalities for mixtures with separated groups]
\label{lem:cluster-global-inverse}
Let $G_*$ be the true mixing measure and $G$ a candidate mixing measure, and suppose that they satisfy their respective assumptions in Section~\ref{sec:model}. When $J\ge2$, assume further that \eqref{eq:cluster-inverse-geometry} holds. There exist constants $\varepsilon_{\rm cl},C,c>0$, depending only on $(k,M,b,c_\pi,D_0)$, such that whenever $h(p_G,p_{G_*})\le\varepsilon_{\rm cl}$, each fitted mean lies near a unique true group and every true group receives positive fitted mass. Under the same condition, we have
\begin{equation}\label{eq:cluster-over-inverse}
\begin{aligned}
\sum_{a=1}^J |w_{\mathcal C_a}-w_{\mathcal C_a}^*|
    &\le C h(p_G,p_{G_*}),\\
D_\pi
    &\le C\Delta_{\mathrm{in}}^{-2r_{\max}}h(p_G,p_{G_*}),\\
D_B
    &\le C\Delta_{\mathrm{in}}^{-(2r_{\max}-1)}h(p_G,p_{G_*}),\\
V_2+W_2^2(G,G_*)
    &\le C\Delta_{\mathrm{in}}^{-(2r_{\max}-2)}h(p_G,p_{G_*}),\\
W_2(G,G_*)
    &\le C h(p_G,p_{G_*})^{1/(2r_{\max})}.
\end{aligned}
\end{equation}
If, in addition, $h(p_G,p_{G_*})\le c\Delta_{\mathrm{in}}^{2r_{\max}}$, then every true cell contains at least one fitted mean. When $J=1$, the constants depend only on $(k,M,b,c_\pi)$.
\end{lemma}

The proof is given in Appendix~\ref{proof:cluster-inverse}. The following remarks explain how the group structure affects the bounds in~\eqref{eq:cluster-over-inverse}.

\begin{itemize}
\item Even if the means within a group nearly coincide, the Hellinger error controls the difference between its fitted and true total weights. To isolate the group, we choose a smooth cutoff that equals one on that group and zero on the others. Its derivatives remain bounded because the transition takes place over gaps of order $D_0$. Given a test polynomial $P$, we interpolate its product with the cutoff at the fitted and true locations. The derivative bounds give bounded coefficients for the interpolating polynomial at fixed $P$, which in turn allows us to control the difference between the fitted and true moments of $P$ in the selected group by the Hellinger error of the full mixture. In particular, the choice $P\equiv1$ gives the bound on total group weights.

\item Once the moment comparison is available separately for each group, the largest group size $r_{\max}$ governs the exponents in the bounds for the full mixture. We normalize the fitted and true weights in group $\mathcal C_a$ by their respective totals and apply the inverse bound to the resulting probability measures. At this step, only the $q_a$ true means in that group enter the exponents. For instance, the bound for its contribution to $V_2$ carries an inverse separation exponent of $2q_a-2$. Because $q_a\le r_{\max}$, $0<\Delta_{\mathrm{in}}\le1$, and $\Delta_{\mathrm{in}}$ is a lower bound on separation in every nonsingleton group, we can take $\Delta_{\mathrm{in}}^{-(2r_{\max}-2)}$ outside the sum over groups.

\item For the original mixing measures $G$ and $G_*$, the Wasserstein bounds retain the exponents of the within-group bounds because the Hellinger error controls the cost of moving mass between groups. Indeed, within each group we match mass up to the smaller of its fitted and true total weights. After this matching, the amount left to move from groups with excess mass to groups with deficits is half the sum of the absolute differences in group weights. The first inequality in~\eqref{eq:cluster-over-inverse} bounds this amount by a constant times $h(p_G,p_{G_*})$. Since the squared transport distance per unit mass is bounded, the cost of moving the remaining mass is of the same order. When we add this cost to the within-group costs, it is absorbed into either bound for $W_2^2(G,G_*)$, since $\Delta_{\mathrm{in}}\le1$ and $h(p_G,p_{G_*})\le1$. Thus, the uniform squared-cost bound is of order $h(p_G,p_{G_*})^{1/r_{\max}}$, whose square root gives the exponent $1/(2r_{\max})$ in the last line of~\eqref{eq:cluster-over-inverse}. 

\item With one close pair and all remaining groups singletons, both Wasserstein bounds improve over Proposition~\ref{prop:separation-inverse} when $k_*>2$. Here $r_{\max}=2$, which reduces the inverse separation exponent in the bound on $V_2+W_2^2(G,G_*)$ from $2k_*-2$ to $2$. The corresponding uniform bound on $W_2(G,G_*)$ decays as $h(p_G,p_{G_*})^{1/4}$ in place of $h(p_G,p_{G_*})^{1/(2k_*)}$.
\end{itemize}

\subsection{Convergence Rates with Explicit Separation Dependence}
We now use Proposition~\ref{prop:separation-inverse} and Lemma~\ref{lem:cluster-global-inverse} to quantify how separation affects the density and mixing-measure estimation rates of $\widehat G_n$. To state the two cases in a common form, we use $(q,t)=(k_*,\Delta_{\mathrm{sep}})$ for the comparison on the full true support and $(q,t)=(r_{\max},\Delta_{\mathrm{in}})$ when the true means form separated groups. For $q\ge1$ and $0<t\le1$, define
\begin{equation}\label{eq:separation-risk}
R_n(q,t)=\tau_n^2+\frac{\lambda_n}{n}
+\lambda_n^2 S_*t^{-(4q-2)}.
\end{equation}
The last term in~\eqref{eq:separation-risk} comes from the barycenter error in the penalty comparison. In either separation regime, the inverse bound for $D_B$ gives
\begin{align*}
\frac34\mathrm{KL}(p_{\vphantom{\widehat G_n}G_*},p_{\widehat G_n})
&\le C\left(\tau_n^2+\frac{\lambda_n}{n}\right)
 + \underbrace{C\lambda_n\sqrt{S_*}\,t^{-(2q-1)}
 h(p_{\widehat G_n},p_{\vphantom{\widehat G_n}G_*})}_{\text{contribution of the barycenter error}}\\
&\le C\left(\tau_n^2+\frac{\lambda_n}{n}\right)
 + \underbrace{\frac14\mathrm{KL}(p_{\vphantom{\widehat G_n}G_*},p_{\widehat G_n})}_{\text{moved to the left}}
 + \underbrace{C^2\lambda_n^2 S_*t^{-(4q-2)}}_{\text{separation-dependent term in }R_n(q,t)}.
\end{align*}
The first inequality follows from~\eqref{eq:supported-basic} after dropping the nonnegative penalty term on the left. The second uses $h^2(p_{\widehat G_n},p_{\vphantom{\widehat G_n}G_*})\le\mathrm{KL}(p_{\vphantom{\widehat G_n}G_*},p_{\widehat G_n})$ and Young's inequality, which squares the separation factor $t^{-(2q-1)}$. Subtracting the quarter-KL term from both sides leaves half of the KL divergence on the left. For this argument to hold, every true cell must contain at least one fitted mean, as required by~\eqref{eq:supported-basic}. To ensure that each cell is represented, we use the preliminary density bound $B_n$ from Corollary~\ref{cor:likelihood-preliminary}. The next theorem specifies how small $B_n$ must be relative to the separation and gives the resulting estimation rates.

\begin{theorem}[Separation-dependent recovery]
\label{thm:separation-rates}
Under Assumption~\ref{ass:truth}, the weight constraint~\eqref{eq:weight-floor}, and the tuning conditions in~\eqref{eq:likelihood-tuning}, consider either of the following settings:
\begin{enumerate}[label=(\roman*),itemsep=2pt]
\item For the full-support bounds of Proposition~\ref{prop:separation-inverse}, take $(q,t)=(k_*,\Delta_{\mathrm{sep}})$ and $\varepsilon_0=\varepsilon_{\mathrm{esc}}$, where $\varepsilon_{\mathrm{esc}}$ is the Hellinger threshold in Lemma~\ref{lem:escape}.
\item For the separated-group bounds of Lemma~\ref{lem:cluster-global-inverse}, assume the group geometry in~\eqref{eq:cluster-inverse-geometry} and take $(q,t)=(r_{\max},\Delta_{\mathrm{in}})$ and $\varepsilon_0=\varepsilon_{\mathrm{cl}}$, where $\varepsilon_{\mathrm{cl}}$ is the Hellinger threshold in that lemma.
\end{enumerate}
Let $B_n$ be the preliminary density bound from Corollary~\ref{cor:likelihood-preliminary}. Then there exist constants $c,C>0$ such that, whenever
\begin{equation}\label{eq:separation-entry}
B_n\le\min\{\varepsilon_0^2,ct^{4q}\},
\end{equation}
on the event $\mathcal E_n$ every global minimizer has at least one fitted mean in each true cell and satisfies
\begin{equation}\label{eq:separation-estimation}
\begin{aligned}
h^2(p_{\widehat G_n},p_{\vphantom{\widehat G_n}G_*})
&\le \mathrm{KL}(p_{\vphantom{\widehat G_n}G_*},p_{\widehat G_n})
\le C R_n(q,t),\\
W_2(\widehat G_n,G_*)
&\le C t^{-(q-1)}R_n(q,t)^{1/4}.
\end{aligned}
\end{equation}
Moreover, for every such minimizer, the cell discrepancies and location errors computed from its mixing measure $\widehat G_n$ satisfy
\begin{equation}\label{eq:explicit-cell-rates}
\begin{aligned}
D_\pi
&\le C t^{-2q}R_n(q,t)^{1/2},\\
\sum_j\|\bar\theta_j-\theta_j^*\|_2
&\le C t^{-(2q-1)}R_n(q,t)^{1/2},\\
V_2
&\le C t^{-(2q-2)}R_n(q,t)^{1/2},\\
\max_j\max_{i\in\widehat I_j}
\|\widehat\theta_i-\vphantom{\widehat\theta_i}\theta_j^*\|_2
&\le C t^{-(q-1)}R_n(q,t)^{1/4}.
\end{aligned}
\end{equation}
In a cell with a single fitted mean, that mean coincides with the cell barycenter, so its location error is bounded by the right-hand side of the second line of~\eqref{eq:explicit-cell-rates}. The constants $c$ and $C$ depend only on $(a,M,k,b,c_\pi)$, and may additionally depend on $D_0$ in setting~(ii) when $J\ge2$.
\end{theorem}

The condition in~\eqref{eq:separation-entry} ensures that every true cell contains a fitted mean by making the cell-weight discrepancy too small for any cell to be empty. Indeed, if true cell $j$ is empty, its fitted weight is $w_j=0$, so its contribution to $D_\pi$ is $|w_j-\pi_j^*|=\pi_j^*\ge c_\pi$, where $c_\pi$ is the lower bound on the true component weights. Under $B_n\le\varepsilon_0^2$, the inverse bound gives $D_\pi\le Ct^{-2q}h(p_{\widehat G_n},p_{\vphantom{\widehat G_n}G_*})\le Ct^{-2q}\sqrt{B_n}$. With the additional requirement $B_n\le ct^{4q}$, this upper bound is at most $C\sqrt c$, which is smaller than $c_\pi$ for sufficiently small $c$. Once every true cell contains a fitted mean, \eqref{eq:explicit-cell-rates} controls the errors in cell weights, barycenters, and individual fitted locations. When the preliminary bound cannot guarantee that all cells are nonempty, the next subsection gives a Wasserstein bound that also applies to fitted mixtures with empty true cells.

From the KL and Wasserstein bounds in~\eqref{eq:separation-estimation}, we can quantify the joint effect of separation and sparsity on recovery. In the KL bound, separation and sparsity enter through the term $\lambda_n^2 S_*t^{-(4q-2)}$ in $R_n(q,t)$, which grows as $t$ decreases for fixed $q$, $\lambda_n$, and $S_*$. For the Wasserstein bound, the fourth root of that term combines with the prefactor $t^{-(q-1)}$, giving a contribution proportional to $(\lambda_n^2 S_*)^{1/4}t^{-(4q-3)/2}$. These powers of $t$ explain the gain from grouping when one close pair determines the minimum separation and all remaining true means form singleton groups. At the same separation $t$, the grouped comparison uses $q=2$ in place of $q=k_*$, so for $k_*>2$ the inverse-separation exponents decrease from $4k_*-2$ to $6$ for KL and from $(4k_*-3)/2$ to $5/2$ for Wasserstein distance. In the same example, setting $q=2$ also relaxes the separation-dependent part of the preliminary requirement on $B_n$, from a constant times $t^{4k_*}$ to a constant times $t^8$. Thus the resulting bounds reflect both the sparsity of the true means through $S_*$ and the geometry of their separation through $(q,t)$.

Table~\ref{tab:cell-recovery-rates} compares the rates for cell weights, barycenters, and individual locations across separation regimes. The bounds hold on $\mathcal E_n$, up to multiplicative constants, under the respective localization conditions and the sample-size condition $n\ge C_1(1+a)^2L_n^2$ for sufficiently large $C_1$. Under this sample-size condition, $\tau_n^2+\lambda_n/n\lesssim L_n/n$ and $\lambda_n^2\lesssim L_n/n$. Since $S_*\le k_*s$, $s\ge1$, and $0<t\le1$, we have $R_n(q,t)\lesssim (sL_n/n)t^{-(4q-2)}$, which we substitute into~\eqref{eq:explicit-cell-rates} to obtain the two columns with explicit separation dependence.

\begin{table}[!ht]
\centering
\begin{minipage}{0.94\linewidth}
\centering
\small
\setlength{\tabcolsep}{6pt}
\setlength{\extrarowheight}{2pt}
\setlength{\abovecaptionskip}{11pt}
\renewcommand{\arraystretch}{1.35}
\arrayrulecolor{black}

\begin{tabularx}{\linewidth}{l*{3}{>{\centering\arraybackslash}X}}
\toprule[0.9pt]
& & \multicolumn{2}{c}{\textbf{Explicit separation}} \\
\cmidrule(lr){3-4}
\textbf{Recovery error}
& \textbf{Fixed separation}
& \textbf{Full support}
& \shortstack{\textbf{Well-separated}\\[2pt]\textbf{groups}} \\
\midrule[0.65pt]

\rowcolor{black!6}
\multicolumn{4}{p{\dimexpr\linewidth-2\tabcolsep\relax}}{%
    \textbf{Every true cell contains a fitted mean}} \\
\addlinespace[4pt]

Cell weights $D_\pi$
& $(sL_n/n)^{1/2}$
& $(sL_n/n)^{1/2}\,\Delta_{\mathrm{sep}}^{-(4k_*-1)}$
& $(sL_n/n)^{1/2}\,\Delta_{\mathrm{in}}^{-(4r_{\max}-1)}$ \\
\arrayrulecolor{black!20}\midrule[0.25pt]\arrayrulecolor{black}

Barycenters $D_B$
& $(sL_n/n)^{1/2}$
& $(sL_n/n)^{1/2}\,\Delta_{\mathrm{sep}}^{-(4k_*-2)}$
& $(sL_n/n)^{1/2}\,\Delta_{\mathrm{in}}^{-(4r_{\max}-2)}$ \\
\arrayrulecolor{black!20}\midrule[0.25pt]\arrayrulecolor{black}

\shortstack[l]{Weighted squared\\[2pt]displacement $V_2$}
& $(sL_n/n)^{1/2}$
& $(sL_n/n)^{1/2}\,\Delta_{\mathrm{sep}}^{-(4k_*-3)}$
& $(sL_n/n)^{1/2}\,\Delta_{\mathrm{in}}^{-(4r_{\max}-3)}$ \\
\arrayrulecolor{black!20}\midrule[0.25pt]\arrayrulecolor{black}

\shortstack[l]{Maximum\\[2pt]location error}
& $(sL_n/n)^{1/4}$
& $(sL_n/n)^{1/4}\,\Delta_{\mathrm{sep}}^{-(4k_*-3)/2}$
& $(sL_n/n)^{1/4}\,\Delta_{\mathrm{in}}^{-(4r_{\max}-3)/2}$ \\
\bottomrule[0.9pt]
\end{tabularx}

\caption{Convergence rates for recovery within true cells.}
\label{tab:cell-recovery-rates}
\end{minipage}
\end{table}

In a singleton cell, the fitted mean coincides with the barycenter and inherits its rate.

\noindent \textbf{Proof overview of Theorem~\ref{thm:separation-rates}.} Similar to the proof of Theorem~\ref{thm:density}, we apply the sharper likelihood bound~\eqref{eq:likelihood-cells}, which requires every true cell to contain a fitted mean. To verify this condition under the separation-dependent requirement on $B_n$, we start from the preliminary Hellinger bound. On $\mathcal E_n$, the preliminary bound $h^2(p_{\widehat G_n},p_{\vphantom{\widehat G_n}G_*})\le B_n$ and the assumption $B_n\le\min\{\varepsilon_0^2,ct^{4q}\}$ in~\eqref{eq:separation-entry} together give $h(p_{\widehat G_n},p_{\vphantom{\widehat G_n}G_*})\le\min\{\varepsilon_0,\sqrt c\,t^{2q}\}$. If a true cell is empty, its fitted weight is zero, so that cell alone contributes at least $c_\pi$, the lower bound on the true component weights, to the total cell-weight discrepancy $D_\pi=\sum_j|\widehat w_j-\pi_j^*|$. To rule out an empty cell, we use the bound $h(p_{\widehat G_n},p_{\vphantom{\widehat G_n}G_*})\le\varepsilon_0$, which allows us to apply the inverse inequality $D_\pi\le Ct^{-2q}h(p_{\widehat G_n},p_{\vphantom{\widehat G_n}G_*})$ in either regime. Indeed, using $h(p_{\widehat G_n},p_{\vphantom{\widehat G_n}G_*})\le\sqrt c\,t^{2q}$ in this inverse bound gives $D_\pi\le C\sqrt c<c_\pi$ for sufficiently small $c$, which contradicts the lower bound $D_\pi\ge c_\pi$ that would follow from an empty cell. Consequently, every true cell contains a fitted mean, so the nearest-center assignment is surjective.

With this surjective assignment, we can combine the sharper likelihood fluctuation bound with the penalty comparison in Lemma~\ref{lem:upper-penalty} to control the KL divergence. The resulting inequality bounds $\mathrm{KL}(p_{\vphantom{\widehat G_n}G_*},p_{\widehat G_n})$ by $C(\tau_n^2+\lambda_n/n+\lambda_n\sqrt{S_*}\,D_B)$, where $S_*=\sum_j|T_j|$ counts the nonzero coordinates across the true means and $D_B=\sum_j\widehat w_j\|\bar\theta_j-\theta_j^*\|_2$ is the weighted sum of the barycenter errors. For the term $C\lambda_n\sqrt{S_*}\,D_B$ in this bound, we first apply the barycenter inverse inequality and then use Young's inequality to obtain
\[
\mathrm{KL}(p_{\vphantom{\widehat G_n}G_*},p_{\widehat G_n})
\le C\left(\tau_n^2+\frac{\lambda_n}{n}\right)
+\underbrace{C\lambda_n\sqrt{S_*}\,D_B}_{
\substack{
\le C'\lambda_n\sqrt{S_*}\,t^{-(2q-1)}
     h(p_{\widehat G_n},p_{\vphantom{\widehat G_n}G_*})
     \quad\text{(inverse inequality)}
\\[2pt]
\le \frac12 h^2(p_{\widehat G_n},p_{\vphantom{\widehat G_n}G_*})
    +\frac{(C')^2}{2}\lambda_n^2S_*t^{-(4q-2)}
    \quad\text{(Young's inequality)}
}}.
\]

\noindent Because $h^2(p_{\widehat G_n},p_{\vphantom{\widehat G_n}G_*})\le \mathrm{KL}(p_{\vphantom{\widehat G_n}G_*},p_{\widehat G_n})$, we absorb the $\tfrac12 h^2$ term into the left-hand side and obtain the density bound $CR_n(q,t)$, with $R_n(q,t)$ defined in~\eqref{eq:separation-risk}. In turn, the transportation inequality gives $W_2^2(\widehat G_n,G_*)\le Ct^{-(2q-2)}R_n(q,t)^{1/2}$, and taking square roots yields the Wasserstein rate in~\eqref{eq:separation-estimation}.

For cellwise recovery, we apply the inverse inequalities for $D_\pi$, $D_B$, and $V_2$ to the same Hellinger estimate, where $V_2=\sum_j\sum_{i\in\widehat I_j}\widehat\pi_i\|\widehat\theta_i-\theta_j^*\|_2^2$ is the weighted sum of squared location errors. The fitted weight floor $\widehat\pi_i\ge b$ then lets us bound the sum of the barycenter errors by $b^{-1}D_B$ and the maximum squared location error by $b^{-1}V_2$, which results in~\eqref{eq:explicit-cell-rates}. In a singleton cell, the fitted mean is the barycenter and therefore inherits its faster rate. The full proof is given in Appendix~\ref{proof:separation-rates}.

\subsection{Wasserstein Recovery under Vanishing Separation}
The componentwise guarantees in Theorem~\ref{thm:separation-rates} are established under the condition $B_n\le\min\{\varepsilon_0^2,ct^{4q}\}$, which ensures that every true cell contains at least one fitted mean. Yet, the preliminary density bound $B_n$ can tend to zero even if the true means approach one another so quickly that, eventually, $B_n>ct^{4q}$. In this regime, the inequality $h^2(p_{\widehat G_n},p_{\vphantom{\widehat G_n}G_*})\le B_n$ continues to guarantee convergence of the fitted density, but $B_n$ is not sufficiently small for Theorem~\ref{thm:separation-rates} to guarantee a fitted mean in every true cell, so the Wasserstein bound~\eqref{eq:separation-estimation} no longer applies. Given that $B_n$ still controls the density error, it is natural to ask how accurately the mixing measure can be recovered in this regime. The following theorem answers this question by bounding $W_2(\widehat G_n,G_*)$ directly in terms of $B_n$, even when some true cells contain no fitted means.

\begin{theorem}[Separation-uniform Wasserstein bounds]\label{thm:uniform-rates}
Suppose that Assumption~\ref{ass:truth} and the fitted weight constraint~\eqref{eq:weight-floor} hold, and choose $\lambda_n$ according to the tuning rule~\eqref{eq:likelihood-tuning}. Let $B_n$ be the preliminary density bound in Corollary~\ref{cor:likelihood-preliminary}. On the event $\mathcal E_n$, which has probability at least $1-\delta$, the mixing measure $\widehat G_n=G_{\widehat\vartheta}$ associated with each global minimizer $\widehat\vartheta$ satisfies the following bounds.
\begin{enumerate}[label=(\alph*)]
\item Suppose that $B_n\le\varepsilon_{\rm esc}^2$. Then
\begin{equation}\label{eq:uniform-rates}
h^2(p_{\widehat G_n},p_{\vphantom{\widehat G_n}G_*})
\le \mathrm{KL}(p_{\vphantom{\widehat G_n}G_*},p_{\widehat G_n})
\le B_n,
\qquad
W_2(\widehat G_n,G_*)\le C B_n^{1/(4k_*)},
\end{equation}
where $C$ is independent of the separation between the true means.

\item Suppose that the true means satisfy the group separation condition~\eqref{eq:cluster-inverse-geometry} and that $B_n\le\varepsilon_{\rm cl}^2$. Then
\begin{equation}\label{eq:uniform-cluster-rate}
W_2(\widehat G_n,G_*)\le C B_n^{1/(4r_{\max})},
\end{equation}
where $C$ is independent of the separation between true means within each group.
\end{enumerate}
\end{theorem}

We defer the proof to Appendix~\ref{proof:uniform-rates}. Particularly, the threshold $\varepsilon_{\mathrm{esc}}^2$ for the Wasserstein bound~\eqref{eq:uniform-rates} remains fixed even when two true means nearly coincide. For the choice of $\lambda_n$ in equation~\eqref{eq:likelihood-tuning}, the preliminary density bound satisfies $B_n\le C\sqrt{sL_n/n}$ whenever $n\ge C_1(1+a)^2L_n^2$ for a sufficiently large constant $C_1$. Thus, if $sL_n/n\to0$, $B_n$ falls below the fixed threshold for all sufficiently large $n$, and the right-hand side of the Wasserstein bound tends to zero regardless of how rapidly the minimum separation vanishes. The probability guarantee for this bound can strengthen with sample size. Specifically, let $\delta_n\to0$ be the failure probability at sample size $n$, and evaluate $L_n$ and $\lambda_n$ in~\eqref{eq:likelihood-tuning} at $\delta=\delta_n$. If the resulting $L_n$ satisfies $sL_n/n\to0$ and $n\ge C_1(1+a)^2L_n^2$ for all sufficiently large $n$, then the Wasserstein bound tends to zero on events of probability at least $1-\delta_n$. Consequently, $W_2(\widehat G_n,G_*)$ converges to zero in probability. Thus, even when two true means are too close to guarantee a fitted mean in each of their cells, the estimator consistently recovers not only the mixture density in Hellinger distance but also the mixing measure in Wasserstein distance.

\vspace{3pt}

\begin{table}[!ht]
\centering
\begin{minipage}{0.96\linewidth}
\centering
\small
\renewcommand{\arraystretch}{1.42}
\setlength{\extrarowheight}{2pt}
\arrayrulecolor{black}

\begin{tabular*}{\linewidth}{@{}l@{\hspace{3pt}}c@{\extracolsep{\fill}\hspace{8pt}}c@{}}
\toprule[0.9pt]
\begin{tabular}[c]{@{}l@{}}
\textbf{Separation of true means}
\end{tabular}
& {\footnotesize\begin{tabular}[c]{@{}c@{}}
\textbf{Density estimation rate} \\
Squared Hellinger $h^2$
\end{tabular}}
& {\footnotesize\begin{tabular}[c]{@{}c@{}}
\textbf{Mixing-measure rate} \\
Wasserstein $W_2$
\end{tabular}} \\
\arrayrulecolor{black!70}
\cmidrule[0.5pt](l{0.24\linewidth}r{0.24\linewidth}){1-3}
\arrayrulecolor{black}
\addlinespace[3pt]
\multicolumn{3}{@{}c@{}}{\parbox{\linewidth}{\centering\scriptsize\color{black!88}$B_n := (1+\eta_b)\lambda_n J(\vartheta_*) + 2\eta_b\lambda_n/n$ (Corollary~\ref{cor:likelihood-preliminary})\qquad $L_n := \log(C_0n^6kd/\delta)$ (equation~\eqref{eq:likelihood-tuning})\par}} \\
\midrule[0.65pt]

\rowcolor{black!6}
\multicolumn{3}{@{\hspace{4pt}}p{\dimexpr\linewidth-8pt\relax}@{\hspace{4pt}}}{\raggedright\arraybackslash\textbf{Every true cell is guaranteed to contain a fitted mean}} \\
\addlinespace[5pt]
Fixed separation & $\dfrac{sL_n}{n}$ & $\left(\dfrac{sL_n}{n}\right)^{1/4}$ \\
\arrayrulecolor{black!20}\midrule[0.25pt]\arrayrulecolor{black}
Explicit separation, full support & $\dfrac{sL_n}{n}\,\Delta_{\mathrm{sep}}^{-(4k_*-2)}$ & $\left(\dfrac{sL_n}{n}\right)^{1/4}\Delta_{\mathrm{sep}}^{-(4k_*-3)/2}$ \\
\arrayrulecolor{black!20}\midrule[0.25pt]\arrayrulecolor{black}
Explicit separation, well-separated groups & $\dfrac{sL_n}{n}\,\Delta_{\mathrm{in}}^{-(4r_{\max}-2)}$ & $\left(\dfrac{sL_n}{n}\right)^{1/4}\Delta_{\mathrm{in}}^{-(4r_{\max}-3)/2}$ \\
\midrule[0.65pt]

\rowcolor{black!6}
\multicolumn{3}{@{\hspace{4pt}}p{\dimexpr\linewidth-8pt\relax}@{\hspace{4pt}}}{\raggedright\arraybackslash\textbf{Some true cells may be empty}} \\
\addlinespace[5pt]
Uniform over true separation & $B_n$ & $B_n^{1/(4k_*)}$ \\
\arrayrulecolor{black!20}\midrule[0.25pt]\arrayrulecolor{black}
Uniform over within-group separation & $B_n$ & $B_n^{1/(4r_{\max})}$ \\
\bottomrule[0.9pt]
\end{tabular*}
\caption{Summary of convergence rates for density estimation and mixing-measure recovery across separation regimes.}
\label{tab:rates}
\end{minipage}
\end{table}

\noindent In spite of the small separation within such a pair, the Wasserstein bound~\eqref{eq:uniform-rates} guarantees that the cell of any third true mean $\theta_j^*$ contains a fitted mean whenever $\theta_j^*$ is sufficiently far from every other true mean. Indeed, in any coupling of $G_*$ and $\widehat G_n$, the mass $\pi_j^*$ at $\theta_j^*$ must travel at least the distance to the nearest fitted mean\footnote{For a point $x$ and a nonempty set $A\subseteq\mathbb R^d$, write $\operatorname{dist}(x,A)=\inf_{y\in A}\|x-y\|_2$. Here $A=\operatorname{supp}(\widehat G_n)$ is finite, so the infimum is attained at a nearest fitted mean.}, which gives
\[
\operatorname{dist}\bigl(\theta_j^*,\operatorname{supp}(\widehat G_n)\bigr)
\le \frac{W_2(\widehat G_n,G_*)}{\sqrt{\pi_j^*}}
\le \frac{C B_n^{1/(4k_*)}}{\sqrt{\pi_j^*}}.
\]
\noindent By this inequality, at least one fitted mean lies within distance $r=C B_n^{1/(4k_*)}/\sqrt{\pi_j^*}$ of $\theta_j^*$. If, in addition, every other true mean is more than $2r$ from $\theta_j^*$, then the triangle inequality ensures that this fitted mean is more than $r$ from each of them. It is therefore assigned to cell $j$. Because this criterion depends only on the distances from $\theta_j^*$ to the other true means, the two means in the close pair may approach one another arbitrarily closely without affecting the guarantee for cell $j$. 

In summary, Table~\ref{tab:rates} gives the estimation rates for squared Hellinger loss and Wasserstein distance on $\mathcal E_n$, up to multiplicative constants. For the first three rows, we assume $n\ge C_1(1+a)^2L_n^2$ with $C_1$ sufficiently large. At fixed separation, the rates also require $B_n\le\varepsilon_{\mathrm{id}}^2$. For the full true support, the rates with explicit separation dependence require $B_n\le\min\{\varepsilon_{\mathrm{esc}}^2,c\Delta_{\mathrm{sep}}^{4k_*}\}$, while the rates uniform in $\Delta_{\mathrm{sep}}$ hold under $B_n\le\varepsilon_{\mathrm{esc}}^2$. Likewise, for well-separated groups, the rates with explicit separation dependence require $B_n\le\min\{\varepsilon_{\mathrm{cl}}^2,c\Delta_{\mathrm{in}}^{4r_{\max}}\}$ and the rates uniform in $\Delta_{\mathrm{in}}$ hold under $B_n\le\varepsilon_{\mathrm{cl}}^2$. Importantly, both uniform guarantees apply even when some true cells are empty.

\section{Experiments}
\label{sec:sparse-experiments}
In this section, we study density estimation and mixing-measure recovery with the penalized estimator through simulations and a real-data application to class-conditional density estimation for Reuters articles. Our experiments address four questions concerning (i) how the empirical convergence rates in Hellinger and Wasserstein distances compare with the rates in our fixed-separation bounds, (ii) what effects sparsity and separation have on density and mixing-measure errors and at which separations each true cell contains at least one fitted mean, (iii) how the ratios $D_\pi/h$, $D_B/h$, and $V_2/h$ scale with separation in a moment-matched example, and (iv) whether fitting sparse component means improves held-out log-likelihood on Reuters, where the number of features far exceeds the number of labeled training documents.

\subsection{Numerical Analysis}
\label{sec:sparse-numerical}

We empirically validate the theoretical results through two complementary numerical studies. The first uses simulated data to assess how accurately the penalized estimator recovers the density and mixing measure, while the second compares mixtures with known parameters to probe how separation affects the relation between density error and recovery errors, independently of estimation and optimization error.

\subsubsection{Estimation from Simulated Data}
\label{sec:sparse-simulation}

We begin by drawing independent observations from two-component Gaussian mixtures and fitting each data set using the penalized likelihood criterion in~\eqref{eq:estimator}. The two generating components have equal mixing weights and share covariance $I_d$, which we hold fixed during fitting. We assess density estimation by the Hellinger distance between the fitted and true densities and mixing-measure recovery by the Wasserstein distance $W_2$ between the fitted and true mixing measures.

\begin{figure}[t]
    \centering
    \includegraphics[width=\textwidth]{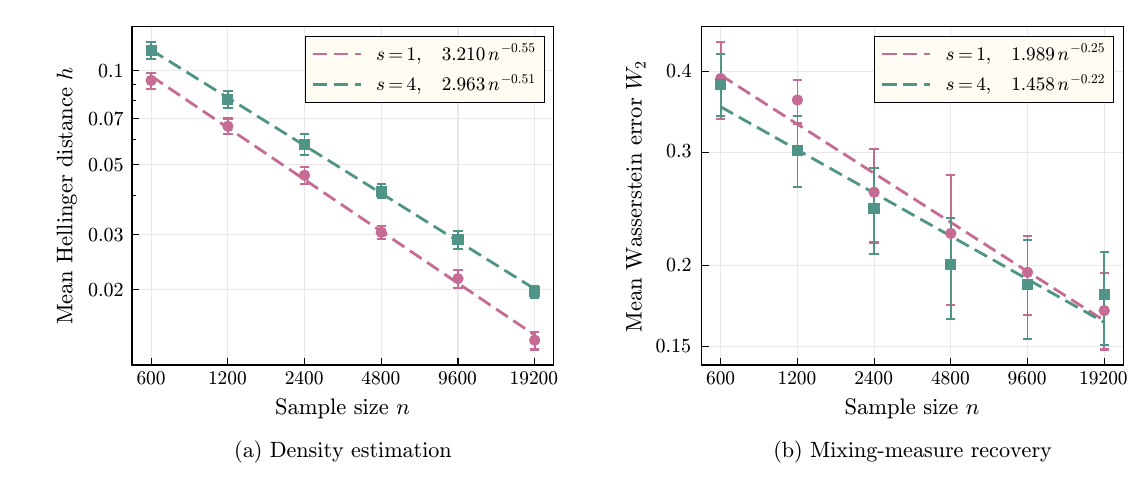}
    \caption{Hellinger and Wasserstein errors versus sample size for $s=1$ and $s=4$, averaged over 16 runs at each sample size. Error bars show pointwise 95\% bootstrap intervals. Dashed lines are fitted power-law curves.}
    \label{fig:empirical-convergence-rates}
\end{figure}

\paragraph{Setup.}
First, we specify the two generating means so that sparsity and separation can be varied independently. Let $v_s\in\mathbb R^d$ have its first $s$ coordinates equal to $1/\sqrt{s}$ and its remaining coordinates equal to zero. Since $\|v_s\|_2=1$, the means $\pm(\delta_{\mathrm{sep}}/2)v_s$ are $\delta_{\mathrm{sep}}$ apart, and each has exactly $s$ nonzero coordinates. Thus, at fixed separation, increasing $s$ spreads each mean across more coordinates without changing its Euclidean norm. Next, for each simulated data set of size $n$, we fit mixtures with one, two, and three components using the componentwise $\ell_1$ penalty with $\lambda_n=0.20\sqrt{\log(nd)/n}$. We estimate all $d$ coordinates of each component mean and retain the fit with the highest penalized log-likelihood across the component counts and initializations considered.
 \begin{figure}[t]
    \centering
    \includegraphics[width=\textwidth]{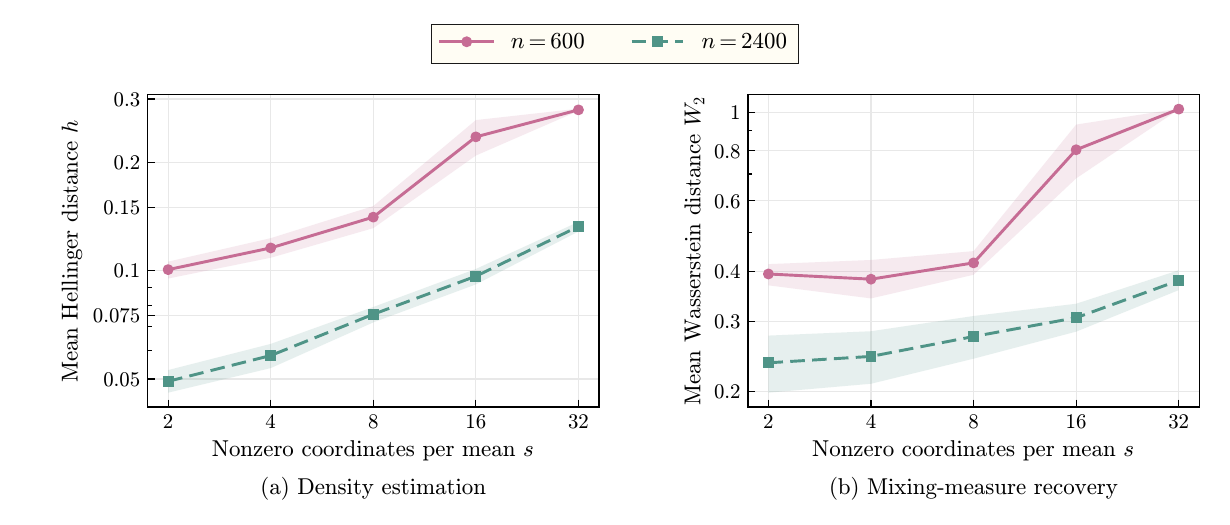}
    \caption{Hellinger and Wasserstein errors versus $s$ at $d=64$ and true separation $2$, averaged over 16 runs per setting. Shaded regions show pointwise 95\% bootstrap intervals for the means.}
    \label{fig:sparsity-effect}
    \end{figure}
\paragraph{Evaluation.}
For each combination of sample size, sparsity, and separation, we perform 16 simulation runs in the convergence-rate and sparsity experiments and 12 in the separation experiment. In each run, we generate a new data set and retain one fitted mixture. We compute $h$ and $W_2$ for each retained fit and report their means across runs. In the separation experiment, we also assign each fitted mean to its closest true mean in Euclidean distance and count the runs in which both true means receive at least one assignment. We report this count alongside the mean $h$ and $W_2$ to compare how often both cells contain a fitted mean with how large the estimation errors are across configurations.

\paragraph{Results.} We present three comparisons that examine how the fitted mixtures change with sample size, sparsity, and separation.
\begin{itemize}
    \item[\textit{(a)}] \textit{Empirical convergence rates.}
    To compare how quickly $h$ and $W_2$ decrease with sample size, we fix $d=64$ and set the distance between the two true means to $2$. For each sparsity level $s\in\{1,4\}$, we use sample sizes $n\in\{600,1200,2400,4800,9600,19200\}$. Figure~\ref{fig:empirical-convergence-rates} shows the mean errors at these sample sizes together with the lines obtained by regressing the log mean error on $\log n$. The fitted rates at $s=1$ and $s=4$ are $n^{-0.55}$ and $n^{-0.51}$ for $h$, and $n^{-0.25}$ and $n^{-0.22}$ for $W_2$, respectively. Thus, $h$ decreases faster than $W_2$ at both sparsity levels. At fixed $d$ and $s$, the fitted exponents are close to $-1/2$ for $h$ and $-1/4$ for $W_2$, the powers of $n$ in~\eqref{eq:standard-rates} up to logarithmic factors.

    \item[\textit{(b)}] \textit{Effect of sparsity.}
    We vary the number of nonzero coordinates in each true mean over $s\in\{2,4,8,16,32\}$, keeping $d=64$ and the distance between the two true means fixed at $2$. Figure~\ref{fig:sparsity-effect} shows that the mean Hellinger error increases with $s$ at both $n=600$ and $n=2400$. The mean Wasserstein error also rises as $s$ increases from $4$ to $32$ at both sample sizes, with little change between $s=2$ and $s=4$. As a result, the effect of sparsity is clearest in the Hellinger error, whose increase agrees with the dependence on $s$ in the density bound in~\eqref{eq:standard-rates}.

    \item[\textit{(c)}] \textit{Effect of separation.}
    We fix $d=16$ and $s=4$ and vary $\Delta_{\mathrm{sep}}\in\{0.2,0.4,0.6,0.8,1.0\}$ at $n=3000$ and $n=12000$. Figure~\ref{fig:separation-effect} shows how the two mean errors vary with separation, and Table~\ref{tab:effect-separation} also reports the selected component counts and the number of runs with a fitted mean in each true cell. From $\Delta_{\mathrm{sep}}=0.2$ to $0.8$, both errors increase at both sample sizes, and all selected mixtures have a single component. At $n=12000$, increasing $\Delta_{\mathrm{sep}}$ from $0.8$ to $1.0$ changes the selected number of components from one to two in all 12 runs, and the number of runs with a fitted mean in each true cell rises from $0/12$ to $12/12$. Over the same change, the mean Hellinger error decreases from $0.054$ to $0.027$ and the mean Wasserstein error from $0.401$ to $0.156$. At $n=3000$, all fits still select a single component at $\Delta_{\mathrm{sep}}=1.0$, and both mean errors continue to increase. At this fixed separation, increasing $n$ reduces the preliminary density bound $B_n$ and leaves the threshold in~\eqref{eq:separation-entry} unchanged, making the sufficient condition for cell occupancy in Theorem~\ref{thm:separation-rates} easier to satisfy.
    
    \begin{figure}[t]
        \centering
        \includegraphics[width=\textwidth]{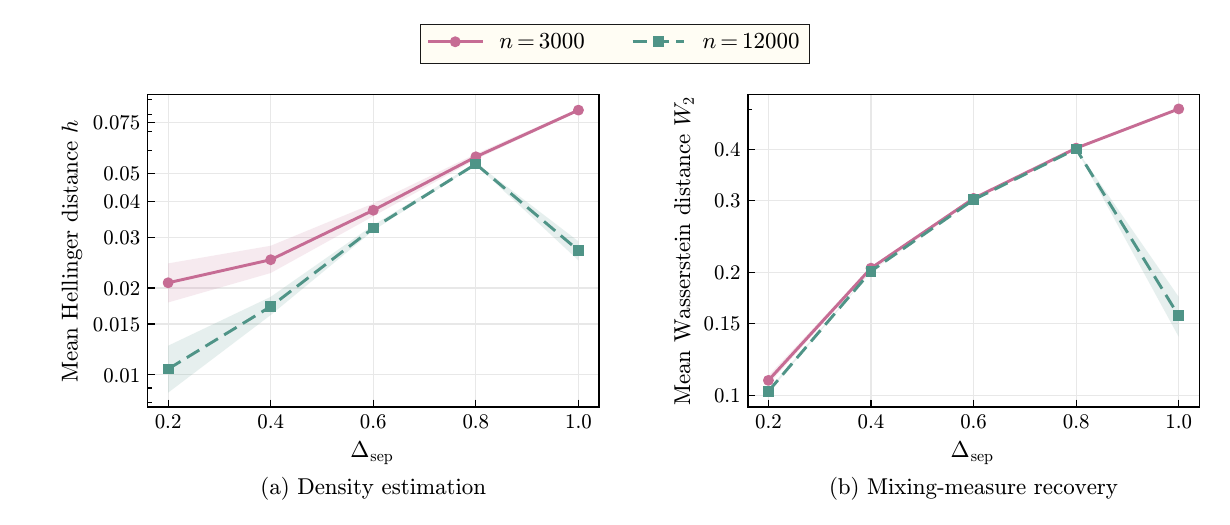}
        \caption{Hellinger and Wasserstein errors as $\Delta_{\mathrm{sep}}$ varies at fixed $s=4$, averaged over 12 runs per setting. Shading shows pointwise 95\% bootstrap intervals for the means.}
        \label{fig:separation-effect}
    \end{figure}

\begin{table}[t]
    \centering\small
    \begin{tabular}{@{}ccrrcc@{}}
        \toprule
        $n$ & $\Delta_{\mathrm{sep}}$ & Mean $h$ & Mean $W_2$
            & \shortstack{Fitted component\\count}
            & \shortstack{Both true cells occupied\\(out of 12)} \\
        \midrule
        \multirow{5}{*}{$3000$}
            & 0.2 & 0.021 & 0.109 & \multirow{5}{*}{1} & \multirow{5}{*}{0/12} \\
            & 0.4 & 0.025 & 0.205 & & \\
            & 0.6 & 0.037 & 0.303 & & \\
            & 0.8 & 0.057 & 0.402 & & \\
            & 1.0 & 0.083 & 0.502 & & \\
        \midrule
        \multirow{5}{*}{$12000$}
            & 0.2 & 0.010 & 0.102 & \multirow{4}{*}{1} & \multirow{4}{*}{0/12} \\
            & 0.4 & 0.017 & 0.201 & & \\
            & 0.6 & 0.032 & 0.301 & & \\
            & 0.8 & 0.054 & 0.401 & & \\
        \cmidrule(l){2-6}
            & 1.0 & 0.027 & 0.156 & \textbf{2} & \textbf{12/12} \\
        \bottomrule
    \end{tabular}
    \caption{Separation experiment at $s=4$ and $d=16$. Errors are averaged over 12 replicates per setting. All replicates at a given setting select the same number of components. A true cell is occupied if it contains at least one fitted mean.}
    \label{tab:effect-separation}
\end{table}
\end{itemize}

We provide the computational details for these experiments in Appendix~\ref{trang_100}.

\subsubsection{Separation Exponents in the Inverse Bounds}
\label{sec:sharpness-separation}
In our second numerical study, we examine which separation powers in the inverse inequalities~\eqref{eq:over-separation-inverse} can be attained within the class of mixtures covered by these bounds. For this purpose, we construct a family of true and candidate mixtures indexed by the separation between the true means. At each separation, we compute $D_\pi/h$, $D_B/h$, and $V_2/h$ and compare their fitted log--log slopes with those predicted by the inverse bounds.

\paragraph{Setup.}
We work with one-dimensional Gaussian mixtures with unit component variance. For a given separation $\Delta\in(0,1]$, the true mixing measure $G_*$ places equal mass at $-\Delta/2$ and $\Delta/2$. At unit separation, we place two candidate means at distance $1/10$ on either side of the left true mean, giving $u_1=-3/5$ and $u_2=-2/5$. We choose the third location $u_3=25/49$ so that $G$ can match the first three moments of $G_*$. At separation $\Delta$, the corresponding means are $\Delta u_1$, $\Delta u_2$, and $\Delta u_3$. Under this common scaling, the first two atoms remain in the left true cell and the third in the right. To match the first two moments of $G_*$, we choose weights $\pi_1,\pi_2,\pi_3$ that sum to one and satisfy $\sum_{j=1}^3\pi_j u_j=0$ and $\sum_{j=1}^3\pi_j u_j^2=1/4$. The resulting weights are approximately $(0.2068,0.3083,0.4849)$ and are independent of $\Delta$. These weights also satisfy $\sum_{j=1}^3\pi_j u_j^3=0$, so $G$ matches the third moment of $G_*$ as well. We give the details of this construction in Appendix~\ref{app:moment-matched}.

\paragraph{Evaluation.}
We evaluate the pair $(G,G_*)$ at $\Delta\in\{0.10,0.15,0.20,0.30,0.40,0.60,0.80,1.00\}$. At each separation, we compute the Hellinger distance $h=h(p_G,p_{G_*})$ by Gauss--Hermite quadrature~\citep{golub1969calculation} and calculate $D_\pi$, $D_B$, and $V_2$ using the nearest-center assignment in~\eqref{eq:nearest-cells}. To estimate the separation powers, we regress the logarithm of each ratio on $\log\Delta$ using the four smallest separations.

\begin{figure}[t]
\centering
\includegraphics[width=\textwidth]{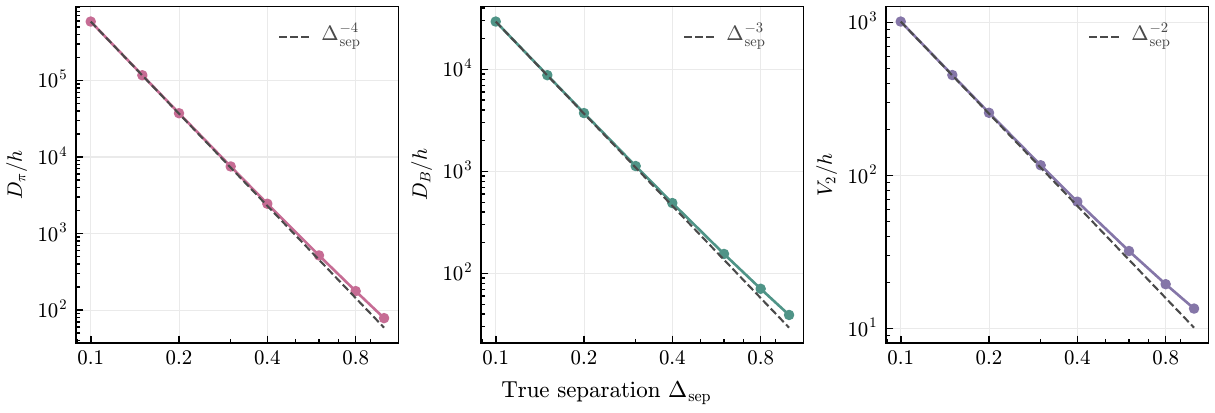}
\caption{Recovery discrepancies divided by the Hellinger distance in the moment-matched example. Dashed lines give the inverse separation powers in~\eqref{eq:over-separation-inverse} for $k_*=2$, normalized at $\Delta=0.10$.}
\label{fig:recovery-separation-exponents}
\end{figure}

\paragraph{Results.}
On the four smallest separations, the fitted log--log slopes are $-3.97$ for $D_\pi/h$, $-2.97$ for $D_B/h$, and $-1.97$ for $V_2/h$. These slopes are close to $-4$, $-3$, and $-2$, respectively, the exponents in~\eqref{eq:over-separation-inverse} for $k_*=2$. Figure~\ref{fig:recovery-separation-exponents} shows the computed ratios together with reference lines at these theoretical slopes. Additionally, we show in Appendix~\ref{app:moment-matched} that, as $\Delta\downarrow 0$, the ratios $D_\pi/h$, $D_B/h$, and $V_2/h$ are asymptotic to positive constants times $\Delta^{-4}$, $\Delta^{-3}$, and $\Delta^{-2}$, respectively. Since reducing any of these exponents would make the corresponding bound fail within this family, all three separation exponents in~\eqref{eq:over-separation-inverse} are sharp for $k_*=2$.
\subsection{Class-Conditional Density Estimation for Reuters Articles}
\label{sec:sparse-real}

Class-conditional density estimation aims to characterize how document features are distributed within each topic class. For Reuters articles, we model these distributions by fitting one Gaussian location mixture to articles about corporate acquisitions and another to articles on other topics. Because the number of features far exceeds the number of labeled articles in each class, our objective is to assess whether the componentwise $\ell_1$ penalty on the means improves density estimation. To this end, we compare the estimator in~\eqref{eq:estimator} with unpenalized and ridge-regularized alternatives using mean held-out log-likelihood, with each article evaluated under the fitted density for its observed class.

\paragraph{Data.}
We use DEXTER~\citep{guyon2004dexter}, which represents each Reuters article by 9,947 word-stem features and 10,053 artificial distractor features. The benchmark provides 300 labeled training articles and 300 labeled validation articles, with 150 articles per class in each set. We use the official training set for fitting and tuning and reserve the official validation set for held-out evaluation. Within the training set, we form five splits. In each split, we reserve 40 articles per class for tuning and fit the models with either 40 or 80 articles per class. We transform the features by $x\mapsto\log(1+x)$ and remove features that are constant in the fitting set. Across the five splits, this leaves 3,358--3,552 features with 40 fitting articles per class and 5,293--5,454 features with 80 per class. To give zero the same interpretation in both classes, we subtract the mean of each retained feature across the fitting articles from both classes, then compare a common scale for all features with a separate scale for each feature. In both cases, the centering and scaling constants are computed from the fitting set and applied to the tuning and held-out articles.

\paragraph{Model fitting and evaluation.}
For each scaling scheme, we fit a separate Gaussian location mixture to the transformed features in each class, allowing up to three components and fixing the covariance at $I_d$. We use the componentwise $\ell_1$ penalty in~\eqref{eq:estimator} to fit sparse component means and compare the resulting densities with those obtained using the unpenalized and ridge estimators. Within each class, the three methods use the same starting values whenever they fit mixtures with the same number of components. We select the penalty strengths by log-likelihood on the tuning articles. We also compare the $\ell_1$-penalized estimator with an unpenalized estimator that uses the same number of components in each class. The pruned ridge comparison uses those same component counts. For each candidate ridge penalty, we fit the mixtures and set the smallest mean coefficients in absolute value to zero until the total number of nonzero mean coefficients matches that of the $\ell_1$-penalized estimator. We select the ridge penalty for this comparison by scoring the pruned mixtures on the tuning articles. Once the models are selected, we evaluate each held-out article under the fitted density for its observed class. The reported log-likelihood is the average of these log-density scores over the held-out articles and then over the five splits. The details of the scaling, fitting, and tuning procedures are deferred to Appendix~\ref{app:sparse-real}.

\paragraph{Results.}
At the same fitting sample size, the componentwise $\ell_1$-penalized estimator achieves a higher mean held-out log-likelihood than the unpenalized estimator in all four settings in Table~\ref{tab:dexter-density}, even after matching the number of components in each class. With common scaling and 40 fitting articles per class, it sets $94.5\%$ of the mean coefficients to zero and gives a log-likelihood of $-4301.59$, compared with $-4333.01$ for the matched unpenalized estimator. The improvement also holds against pruned ridge in all four settings. Because the fits are matched in both component counts and the total number of nonzero mean coefficients, this comparison favors fitting sparse means directly over pruning a ridge fit to the same sparsity. For coordinatewise scaling at $n=40$, the $\ell_1$ and unpruned ridge fits achieve mean held-out log-likelihoods of $-4185.34$ and $-4185.36$ nats per article, respectively. Across both fitting sample sizes, the gains over the matched unpenalized estimators illustrate the benefit of regularizing the component means in the high-dimensional setting addressed by our sparsity-dependent density bounds, where the number of features far exceeds the number of fitting observations.

\section{Conclusion}
\label{sec:conclusion}
In this paper, we establish sparsity-dependent rates for latent recovery in overspecified, high-dimensional Gaussian location mixtures. Under fixed separation, the componentwise $\ell_1$-penalized estimator attains rates of $(s/n)^{1/4}$ for Wasserstein error and $s/n$ for squared Hellinger error, up to logarithmic factors, where $s$ is the maximum number of nonzero coordinates in a true component mean. Although every mean is fitted over all coordinates without knowing the active support, the ambient dimension enters the rates only logarithmically, which is especially beneficial when many coordinates are observed but only a few are active. When true component means nearly coincide, the bounds retain this dependence on sparsity while capturing how the geometric arrangement of the means governs recovery. In particular, for well-separated groups, the largest group size determines the separation exponents, so mixtures with the same sparsity and minimum separation can admit different recovery rates. Even when the separation becomes too small to guarantee a fitted mean in every true cell, Hellinger convergence of the fitted density still entails Wasserstein consistency for the mixing measure. Empirically, synthetic experiments support our theoretical findings across a range of sample sizes, sparsity levels, and separations, and the results on Reuters demonstrate the practical gains of componentwise $\ell_1$ penalization in held-out log-likelihood at both fitting sample sizes. By characterizing these guarantees, our work provides a theoretical foundation for latent recovery via $\ell_1$ penalization without prior knowledge of the true number of components.

\begin{table}[t]
\centering
\small
\setlength{\tabcolsep}{4.5pt}
\begin{tabular}{@{}lrrrrrrr@{}}
\toprule
 & & & \multicolumn{5}{c}{Mean held-out log-likelihood} \\
\cmidrule(l){4-8}
 & & & & \multicolumn{2}{c}{Unpenalized} & & \\
\cmidrule(lr){5-6}
Scale & $n$ & \shortstack{$\ell_1$ zeros\\(\%)} & $\ell_1$
  & \shortstack{Selected\\separately}
  & \shortstack{Matched\\to $\ell_1$}
  & Ridge & Pruned ridge \\
\midrule
Common         & 40 & 94.5 & {\boldmath$-4301.59$} & $-4333.01$ & $-4333.01$ & $-4310.23$ & $-4308.76$ \\
               & 80 & 96.6 & {\boldmath$-6933.01$} & $-6963.54$ & $-6963.54$ & $-6942.90$ & $-6938.83$ \\
\midrule
Coordinatewise & 40 & 88.7 & {\boldmath$-4185.34$} & $-4203.98$ & $-4203.74$ & $-4185.36$ & $-4187.19$ \\
               & 80 & 85.7 & {\boldmath$-6755.04$} & $-6769.37$ & $-6769.33$ & $-6756.08$ & $-6756.63$ \\
\bottomrule
\end{tabular}
\caption{Held-out log-likelihood on DEXTER in nats per article, averaged over five splits. The fitting sample size $n$ is per class.}
\label{tab:dexter-density}
\end{table}

\clearpage

\appendix
\startcontents[appendices]
\begin{center}
  {\Large\bfseries
  Supplement to\\[0.3em]
  ``Latent Recovery in High-Dimensional Gaussian Mixtures: \\Sparsity and Separation''\par}
\end{center}
\vspace{.5em}
\begingroup
\hypersetup{linkcolor=blue!35!black}
\contentsmargin{2.5em}
\titlecontents{section}[1.6em]{\addvspace{0.8em}\bfseries}{\contentslabel{1.6em}}{}{\hfill\contentspage}
\titlecontents{subsection}[4em]{\addvspace{0.15em}}{\contentslabel{2.4em}}{}{\titlerule*[0.75em]{.}\contentspage}
\titlecontents{subsubsection}[7.2em]{\addvspace{0.1em}\small}{\contentslabel{3.2em}}{}{\titlerule*[0.75em]{.}\contentspage}
\noindent{\large\bfseries Table of Contents\par}
\vspace{0.3em}\hrule height 0.4pt\vspace{0.6em}
\printcontents[appendices]{}{1}{\setcounter{tocdepth}{3}}
\vspace{0.6em}\hrule height 0.4pt
\endgroup
\clearpage

\section{Proofs of the Likelihood and Preliminary Density Bounds}\label{app:likelihood}
In this appendix, we prove the uniform likelihood bounds in Proposition~\ref{prop:likelihood} and derive the preliminary density bound in Corollary~\ref{cor:likelihood-preliminary}. First, we show that a global minimizer of~\eqref{eq:estimator} can be chosen measurably in Appendix~\ref{app:measurable-minimizer}. Next, we establish the likelihood bounds in Appendix~\ref{proof:likelihood} and apply them in Appendix~\ref{proof:preliminary} to control the density error of every global minimizer, even when some true cells are empty. This preliminary bound is used in Section~\ref{sec:localization} to establish cell recovery and in Theorem~\ref{thm:uniform-rates} to derive Wasserstein bounds under vanishing separation.

\subsection{Existence and a Measurable Choice of the Estimator}
\label{app:measurable-minimizer}
In this subsection, we establish existence and measurability for the
penalized likelihood estimator defined in~\eqref{eq:estimator}.
The following lemma makes these claims precise.

\begin{lemma}\label{lem:measurable-minimizer}
There exists a Borel measurable map $\widehat\vartheta\colon(\mathbb R^d)^n\to\Theta_{\le k}(a,b)$ such that, for every sample $x=(x_1,\ldots,x_n)$, $\widehat\vartheta(x)$ is a global minimizer of the penalized objective in~\eqref{eq:estimator} based on $x$.
\end{lemma}

\begin{proof}
The proof proceeds in three steps. We first represent the parameter spaces for all fitted counts in a common Euclidean space so that a single cube contains the entire fitted class. We then show that, for a fixed subcube, the set of samples for which it contains a global minimizer is Borel measurable. We use this measurability to select nested subcubes that retain a global minimizer at every subdivision, and show that the unique point in their intersection is a measurable function of the sample.

\medskip
\noindent\emph{Step 1. Representing the fitted parameters in a common cube.}\par
\noindent To enclose the entire fitted class in a single cube, we need a fixed-dimensional representation of $(m,\pi,\theta)$. The weight vector and the list of means both have length $m$, so we pad each to length $k$ and keep $m$ as the first coordinate to identify the original parameter. For each $m\in\{1,\ldots,k\}$, we map $(\pi,\theta)\in\Theta_m(a,b)$ to
\[
\bigl(m,\pi_1,\ldots,\pi_m,\underbrace{0,\ldots,0}_{k-m},\theta_1,\ldots,\theta_m,\underbrace{0_d,\ldots,0_d}_{k-m}\bigr)\in\mathbb R^D,
\]
where $0_d$ is the zero vector in $\mathbb R^d$ and $D=1+k+kd$. Let $\mathcal K_m$ denote the image of $\Theta_m(a,b)$ under this map. Each $\mathcal K_m$ is compact because the map is continuous and $\Theta_m(a,b)$ is compact. The finite union $\mathcal K=\bigcup_{m=1}^k\mathcal K_m$ is therefore compact, so we can choose a fixed closed cube $C_0$ containing $\mathcal K$.

For a sample $x=(x_1,\ldots,x_n)$, write the objective in~\eqref{eq:estimator} as $F(x,\vartheta)=-n^{-1}\sum_{\ell=1}^n\log p_\vartheta(x_\ell)+\lambda_nJ(\vartheta)$, where each point of $\mathcal K$ is identified with its original parameter. On each $\mathcal K_m$, the mixture density is positive and continuous in the observation and the parameter, and $J$ is continuous in the parameter. Hence $F$ is continuous on $(\mathbb R^d)^n\times\mathcal K_m$. Since distinct $\mathcal K_m$ are separated by their integer count coordinates, $F$ is continuous on $(\mathbb R^d)^n\times\mathcal K$. For every sample $x$, compactness of $\mathcal K$ then ensures that $v(x):=\min_{\vartheta\in\mathcal K}F(x,\vartheta)$ is attained and that the set of minimizers is compact.

\medskip
\noindent\emph{Step 2. Measurability of the event that a box contains a global minimizer.}\par
\noindent A fixed closed box $C$ contains a global minimizer precisely when minimizing over $\mathcal K\cap C$ gives the global minimum $v(x)$. To show that this condition is measurable in the sample, let $A\subseteq\mathcal K$ be a fixed nonempty compact set and choose a countable dense subset $\{q_{A,\ell}:\ell\ge1\}$ of $A$. By continuity of $F(x,\cdot)$,
\[
v_A(x):=\min_{\vartheta\in A}F(x,\vartheta)=\inf_{\ell\ge1}F(x,q_{A,\ell}).
\]
Each function $F(\cdot,q_{A,\ell})$ is continuous, so the countable infimum $v_A$ is Borel measurable. Set $v_\varnothing(x)=+\infty$. If $\mathcal K\cap C$ contains a global minimizer, evaluating $F(x,\cdot)$ at that point gives $v_{\mathcal K\cap C}(x)=v(x)$. Conversely, if the two minima agree, then $\mathcal K\cap C$ is nonempty because $v(x)$ is finite. Compactness of $\mathcal K\cap C$ ensures that its minimum is attained at a global minimizer. Thus the set of samples for which $C$ contains a global minimizer is
\begin{equation}
\label{eq:box-minimizer-criterion}
\bigl\{x:v_{\mathcal K\cap C}(x)=v(x)\bigr\}.
\end{equation}
Since $v=v_{\mathcal K}$, both functions in the equality are Borel measurable, and hence the set in~\eqref{eq:box-minimizer-criterion} is Borel.

\medskip
\noindent\emph{Step 3. Construction of a measurable global minimizer.}\par
\noindent To select a single minimizer, we successively shrink the cube while retaining at least one global minimizer at each subdivision. Starting from $C_0$, divide the current cube into its $2^D$ closed dyadic subcubes, ordered in advance, and select the first subcube that contains a global minimizer. Such a subcube exists because the subcubes cover the current cube, which contains a global minimizer. Denote the cube selected at level $r$ by $C_r(x)$.

To verify that the selection is measurable, fix a level-$r$ subcube $C$. The event $\{x:C_r(x)=C\}$ occurs exactly when its parent is selected at level $r-1$, $C$ contains a global minimizer, and every subcube of the same parent that precedes $C$ in the fixed order contains no global minimizer. The first event is Borel by induction on $r$, with $C_0$ fixed. The event that $C$ contains a global minimizer and the events that its earlier siblings contain no global minimizer are Borel by~\eqref{eq:box-minimizer-criterion}. Thus $C_r(x)$ is a measurable finite-valued function of $x$.

For each $x$, the sets of global minimizers in $C_r(x)$ are nonempty, compact, and nested. Since the diameters of $C_r(x)$ tend to zero, their intersection consists of a single global minimizer $\widehat\vartheta(x)$. To verify measurability of $\widehat\vartheta$, fix a point $z_C\in\mathcal K\cap C$ for each dyadic subcube $C$ with $\mathcal K\cap C\ne\varnothing$. At each level $r$, the map $x\mapsto z_{C_r(x)}$ is measurable because $C_r(x)$ is measurable and takes finitely many values. Both $z_{C_r(x)}$ and $\widehat\vartheta(x)$ lie in $C_r(x)$, so $\|z_{C_r(x)}-\widehat\vartheta(x)\|_2\le\operatorname{diam}(C_r(x))\to0$. Therefore, $\widehat\vartheta$ is Borel measurable as the pointwise limit of the maps $x\mapsto z_{C_r(x)}$.
\end{proof}

\subsection{Proof of Proposition~\ref{prop:likelihood}}\label{proof:likelihood}
The proof of Proposition~\ref{prop:likelihood} is divided into four parts. To measure how the likelihood changes when the means move, we replace each fitted mean $\theta_i$ with a fixed point $u_i$ while keeping its weight $\pi_i$ unchanged. We call $u_1,\ldots,u_m$ the reference locations. In Appendix~\ref{proof:likelihood-fixed}, we bound the fluctuation of the log-likelihood ratio between these two mixtures over fitted means whose total $\ell_1$ displacement from the reference locations is at most a fixed radius. Appendix~\ref{proof:likelihood-uniform} extends the mean displacement bound uniformly over the fitted counts, weights, reference tuples, and radii. For the likelihood bound in~\eqref{eq:likelihood-truth}, we use the standard Gaussian density as a common reference for the fitted and true mixtures. To obtain the cellwise likelihood bound in~\eqref{eq:likelihood-cells}, we move each fitted mean to its assigned true mean. The intermediate mixture then has the true means and the aggregate fitted weights, so the remaining likelihood increment involves only a change in weights. Appendix~\ref{proof:likelihood-weights} controls the weight increment in terms of the Hellinger distance between the intermediate and true densities. Appendix~\ref{proof:likelihood-combine} combines the mean and weight bounds and establishes both inequalities~\eqref{eq:likelihood-truth} and~\eqref{eq:likelihood-cells} on the same event.

Throughout the proof of Proposition~\ref{prop:likelihood}, $P$ denotes expectation under the true density $p_{G_*}$. For $1\le m\le k$, let $\Pi_m(b)=\{\pi\in[b,1]^m:\sum_{i=1}^m\pi_i=1\}$. We take $C_0\ge32$ in the definition of $L_n$ in~\eqref{eq:likelihood-tuning}, which ensures $L_n\ge1$. For the penalty parameter $\lambda_n$ in~\eqref{eq:likelihood-tuning}, we write
\[
\beta_n=\sqrt{L_n/n}+\frac{(1+a+\sqrt{L_n})L_n}{n},
\qquad
\lambda_n=A_{a,M,k,b}\beta_n.
\]

\subsubsection{Likelihood Fluctuations under Mean Displacements}\label{proof:likelihood-fixed}

Fix $m\in\{1,\ldots,k\}$, $\pi\in\Pi_m(b)$, and a reference tuple $u=(u_1,\ldots,u_m)\in([-a,a]^d)^m$. Write $p_{\pi,\theta}=p_{(m,\pi,\theta)}$ and define
\[
q_{\pi,u}(x)=\sum_{i=1}^m\pi_i\phi_d(x-u_i),\qquad
f_{\pi,\theta,u}(x)=\log\frac{p_{\pi,\theta}(x)}{q_{\pi,u}(x)},\qquad
D_u(\theta)=\sum_{i=1}^m\|\theta_i-u_i\|_1.
\]
For $r>0$, let $\mathcal A_r(u)=\{\theta\in([-a,a]^d)^m:D_u(\theta)\le r\}$. The following lemma bounds likelihood fluctuations as the component means vary with the mixing weights held fixed.

\begin{lemma}\label{lem:likelihood-mean-ball}
Fix $m\in\{1,\ldots,k\}$, $\pi\in\Pi_m(b)$, $u\in([-a,a]^d)^m$, and $r>0$. Let $\mathcal C_T$ clip each coordinate to $[-T,T]$, where $T=a+\sqrt{2L_n}$, and set $f^T_{\pi,\theta,u}=f_{\pi,\theta,u}\circ\mathcal C_T$. There exist constants $E_a>0$ and $B_{a,M}>0$ such that, for every $v>0$, with probability at least $1-e^{-v}$,
\begin{equation}\label{eq:likelihood-mean-ball}
\sup_{\theta\in\mathcal A_r(u)}\bigl|(P_n-P)f^T_{\pi,\theta,u}\bigr|
\le r\left\{2E_a\sqrt{\frac{\log(2kd)}{n}}+B_{a,M}\sqrt{\frac{2v}{n}}+\frac{8}{3}(T+a)\frac{v}{n}\right\}.
\end{equation}
\end{lemma}

\begin{proof}
To obtain the probability bound in~\eqref{eq:likelihood-mean-ball}, we use Bousquet's inequality, which requires a bound on the expected supremum. We use symmetrization to replace the centered empirical averages by sums with independent random signs. The mixture log-likelihood ratio is a Lipschitz function of the component log-density ratios, so vector contraction allows us to bound the signed mixture sums in terms of signed sums of the component ratios. The component ratios are affine in the observations, and the $\ell_1$ displacement constraint controls both their linear coefficients and their constant terms. We can therefore bound the expected supremum using maxima of coordinatewise Rademacher sums. Bousquet's inequality turns the expectation bound into a high-probability bound once we control the absolute values and variances of the log-likelihood ratios uniformly over $\mathcal A_r(u)$. We clip each observation coordinate to $[-T,T]$ to obtain the uniform bound on the absolute values. We use the bound on the true mean norms to control the variances independently of $T$, so the term proportional to $\sqrt{v/n}$ is independent of the clipping threshold.

\medskip
\noindent\emph{Part I. Bounding the expected supremum.}\par

\medskip
\noindent\emph{Step 1. Lipschitz representation of the mixture log-likelihood ratio.}\par
\noindent We will show that, for each fixed $x$, the mixture log-likelihood ratio can be written as $F_x(z(x))$, where $z_i(x)$ is the log-density ratio of the Gaussian with mean $\theta_i$ to the Gaussian with mean $u_i$, evaluated at $x$. To obtain the representation, let $e_i=\theta_i-u_i$ and $\gamma_i=-\frac12(\|\theta_i\|_2^2-\|u_i\|_2^2)$ for $i=1,\ldots,m$. We have
\[
\begin{aligned}
z_i(x)
&:=\log\frac{\phi_d(x-\theta_i)}{\phi_d(x-u_i)}\\
&=\log\frac{(2\pi)^{-d/2}\exp\{-\tfrac12\|x-\theta_i\|_2^2\}}{(2\pi)^{-d/2}\exp\{-\tfrac12\|x-u_i\|_2^2\}}\\
&=-\frac12\|x-\theta_i\|_2^2+\frac12\|x-u_i\|_2^2\\
&=-\frac12\bigl(\|x\|_2^2-2\theta_i^\top x+\|\theta_i\|_2^2\bigr)
+\frac12\bigl(\|x\|_2^2-2u_i^\top x+\|u_i\|_2^2\bigr)\\
&=(\theta_i-u_i)^\top x-\frac12\bigl(\|\theta_i\|_2^2-\|u_i\|_2^2\bigr)=e_i^\top x+\gamma_i.
\end{aligned}
\]
Let $\omega_i(x)=\pi_i\phi_d(x-u_i)/q_{\pi,u}(x)$ be the fraction of the reference density at $x$ contributed by component $i$. For $z=(z_1,\ldots,z_m)\in\mathbb R^m$, set $F_x(z)=\log\{\sum_{i=1}^m\omega_i(x)e^{z_i}\}$. With $z(x)=(z_1(x),\ldots,z_m(x))$, we obtain
\begin{align}
f_{\pi,\theta,u}(x)
&=\log\left\{\sum_{i=1}^m\frac{\pi_i\phi_d(x-\theta_i)}{q_{\pi,u}(x)}\right\}\notag\\
&=\log\left\{\sum_{i=1}^m\omega_i(x)e^{z_i(x)}\right\}
\qquad\text{(by the definitions of $\omega_i(x)$ and $z_i(x)$)}\notag\\
&=F_x(z(x)).
\label{eq:proof-logsumexp}
\end{align}

It remains to bound $|F_x(z)-F_x(z')|$. Since this difference is controlled by the gradient along the segment joining $z'$ and $z$, we compute $\partial_i F_x(z)=\frac{\omega_i(x)e^{z_i}}{\sum_{j=1}^m\omega_j(x)e^{z_j}}$. This partial derivatives are nonnegative and sum to one, so $\|\nabla F_x(z)\|_2\le\|\nabla F_x(z)\|_1=1$ for all $z\in\mathbb R^m$. Put $z_t=z'+t(z-z')$ for $t\in[0,1]$. Then
\begin{alignat}{2}
|F_x(z)-F_x(z')|
&=\left|\int_0^1\nabla F_x(z_t)^\top(z-z')\,dt\right|
&\qquad&\text{(by the fundamental theorem of calculus)}\notag\\*
&\le\|z-z'\|_2\int_0^1\|\nabla F_x(z_t)\|_2\,dt
&&\text{(by Cauchy--Schwarz)}\notag\\*
&\le\|z-z'\|_2
&&\text{(by the gradient bound)}.
\label{eq:proof-logsumexp-lipschitz}
\end{alignat}
Inequality~\eqref{eq:proof-logsumexp-lipschitz} shows that $F_x$ is $1$-Lipschitz with respect to the Euclidean norm.

\medskip
\noindent\emph{Step 2. Integrability and measurability of the supremum.}\par
\noindent To establish measurability of the supremum of $|(P_n-P)f_{\pi,\theta,u}|$ over $\mathcal A_r(u)$, we show that it equals the supremum over a countable dense subset. For this reduction, it suffices to show that both $P_nf_{\pi,\theta,u}$ and $Pf_{\pi,\theta,u}$ are continuous in $\theta$. The empirical average is continuous because $p_{\pi,\theta}(x)$ is positive and continuous in $\theta$ at each $x$. For continuity of the expectation, we seek an integrable bound on $|f_{\pi,\theta,u}(x)|$ that holds for all $\theta\in\mathcal A_r(u)$.

The weights $\omega_i(x)$ are nonnegative and sum to one, so $F_x(0)=0$ and $\sum_i\omega_i(x)e^{z_i}$ lies between $e^{\min_i z_i}$ and $e^{\max_i z_i}$. Taking logarithms gives $\min_i z_i\le F_x(z)\le\max_i z_i$. The representation in~\eqref{eq:proof-logsumexp} then gives $|f_{\pi,\theta,u}(x)|\le\max_i|z_i(x)|$. Recall that $z_i(x)=e_i^\top x+\gamma_i$. For the constant term, we have
\begin{alignat}{2}
|\gamma_i|
&=\frac12\bigl|(\theta_i+u_i)^\top e_i\bigr|\notag\\
&\le\frac12\|\theta_i+u_i\|_\infty\|e_i\|_1
&\qquad&\text{(by H\"older's inequality)}\notag\\
&\le a\|e_i\|_1
&&\text{(because $\theta_i,u_i\in[-a,a]^d$)}.
\label{eq:likelihood-quadratic-coefficient}
\end{alignat}
The coefficient bound in~\eqref{eq:likelihood-quadratic-coefficient} and the inequality $|e_i^\top x|\le\|e_i\|_1\|x\|_\infty$ give
\begin{equation}
|f_{\pi,\theta,u}(x)|
\le \max_{1\le i\le m}|e_i^\top x+\gamma_i|
\le D_u(\theta)(\|x\|_\infty+a).
\label{eq:likelihood-mean-envelope}
\end{equation}
On $\mathcal A_r(u)$, we have $D_u(\theta)\le r$, so the bound in~\eqref{eq:likelihood-mean-envelope} gives a common envelope $r(\|x\|_\infty+a)$, which is integrable under $P$. Dominated convergence gives continuity of $\theta\mapsto Pf_{\pi,\theta,u}$ on $\mathcal A_r(u)$. Together with continuity of the empirical average, this proves that $\theta\mapsto (P_n-P)f_{\pi,\theta,u}$ is continuous for every sample. For the clipped functions, the envelope is bounded by $r(T+a)$, so $\theta\mapsto (P_n-P)f^T_{\pi,\theta,u}$ is continuous by the same argument.

Let $\mathcal S$ be a countable dense subset of $\mathcal A_r(u)$ containing $u$. For each sample, continuity gives
\begin{align*}
\sup_{\theta\in\mathcal A_r(u)} |(P_n-P)f^T_{\pi,\theta,u}|
&=\sup_{\theta\in\mathcal S}|(P_n-P)f^T_{\pi,\theta,u}|.
\end{align*}
The right-hand side is a supremum of countably many measurable functions of the sample. Thus the supremum in the probability bound in~\eqref{eq:likelihood-mean-ball} is measurable. The same reasoning applies to the unclipped process and to the signed sums, whose suprema can also be taken over $\mathcal S$.

\medskip
\noindent\emph{Step 3. Symmetrization.}\par
\noindent We seek a bound on the expected supremum of the centered averages of the mixture log-likelihood ratios. The $\ell_1$ displacement constraint controls the coefficients of the component log-density ratios $z_i(x)=e_i^\top x+\gamma_i$. The Lipschitz bound in~\eqref{eq:proof-logsumexp-lipschitz} allows us to use vector contraction to pass from signed sums of mixture ratios to signed sums of component ratios. We therefore first use symmetrization to obtain a bound in terms of signed sums of the mixture ratios.

Let $W$ denote either $X$ or $\mathcal C_T(X)$, and let $W_1,\ldots,W_n$ be independent copies of $W$. Write $P_Wf=\mathbb E[f(W)]$ and $f_\theta=f_{\pi,\theta,u}$. With $\mathcal S$ as in Step~2, we claim that
\begin{equation}\label{eq:likelihood-symmetrization-detailed}
\mathbb E\sup_{\theta\in\mathcal S}
\left|\frac1n\sum_{\ell=1}^n\{f_\theta(W_\ell)-P_Wf_\theta\}\right|
\le
2\mathbb E\sup_{\theta\in\mathcal S}
\left|\frac1n\sum_{\ell=1}^n\epsilon_\ell f_\theta(W_\ell)\right|,
\end{equation}
where $\epsilon_1,\ldots,\epsilon_n$ are independent Rademacher signs, independent of the observations.

To prove the bound in~\eqref{eq:likelihood-symmetrization-detailed}, let $W'_1,\ldots,W'_n$ be an independent copy of the sample, also independent of the signs. Fix $W_1,\ldots,W_n$ and $\theta\in\mathcal S$, and write $\mathbb E_{W'}$ for expectation over the independent sample. Because $\mathbb E_{W'}f_\theta(W'_\ell)=P_Wf_\theta$, we have
\begin{align*}
\left|\frac1n\sum_{\ell=1}^n
\{f_\theta(W_\ell)-P_Wf_\theta\}\right|
&=\left|\mathbb E_{W'}\left[
\frac1n\sum_{\ell=1}^n\{f_\theta(W_\ell)-f_\theta(W'_\ell)\}
\right]\right|\\
&\le \mathbb E_{W'}\left|
\frac1n\sum_{\ell=1}^n\{f_\theta(W_\ell)-f_\theta(W'_\ell)\}
\right|
\qquad\text{(by Jensen's inequality)}.
\end{align*}
For each realization of the independent sample, the absolute value on the right is bounded by its supremum over $\mathcal S$. This bound holds for every $\theta$, so taking the supremum on the left and averaging over $W_1,\ldots,W_n$ gives
\[
\mathbb E\sup_{\theta\in\mathcal S}
\left|\frac1n\sum_{\ell=1}^n\{f_\theta(W_\ell)-P_Wf_\theta\}\right|
\le
\mathbb E\sup_{\theta\in\mathcal S}
\left|\frac1n\sum_{\ell=1}^n\{f_\theta(W_\ell)-f_\theta(W'_\ell)\}\right|.
\]
We can now introduce the signs. For each $\ell$, swapping $W_\ell$ and $W'_\ell$ reverses the sign of $f_\theta(W_\ell)-f_\theta(W'_\ell)$ for every $\theta$. The sample pairs are independent, and each pair has the same distribution after the swap. Thus swapping precisely those pairs for which $\epsilon_\ell=-1$ leaves the expected supremum unchanged. We obtain
\begin{align*}
\mathbb E\sup_{\theta\in\mathcal S}
\left|\frac1n\sum_{\ell=1}^n\{f_\theta(W_\ell)-f_\theta(W'_\ell)\}\right| &=
\mathbb E\sup_{\theta\in\mathcal S}
\left|\frac1n\sum_{\ell=1}^n\epsilon_\ell
\{f_\theta(W_\ell)-f_\theta(W'_\ell)\}\right|\\
&\qquad\le
\mathbb E\sup_{\theta\in\mathcal S}
\left|\frac1n\sum_{\ell=1}^n\epsilon_\ell f_\theta(W_\ell)\right|
+
\mathbb E\sup_{\theta\in\mathcal S}
\left|\frac1n\sum_{\ell=1}^n\epsilon_\ell f_\theta(W'_\ell)\right|.
\end{align*}
The last inequality follows from the triangular inequality. Note that the two expectations on the last line are equal because the samples have the same distribution and are independent of the signs, which gives the factor of two in~\eqref{eq:likelihood-symmetrization-detailed}.

\medskip
\noindent\emph{Step 4. Reduction to maxima of Rademacher sums.}\par
\noindent We bound the expected supremum on the right-hand side of~\eqref{eq:likelihood-symmetrization-detailed} by the expected maxima of two sets of Rademacher sums. The two sets arise from the linear terms $e_i^\top W_\ell$ and the constant terms $\gamma_i$ in the component log-density ratios. To use the $\ell_1$ bounds on their coefficients, we first apply vector contraction to reduce the signed sum of mixture log-likelihood ratios to a signed sum of component log-density ratios.

Fix $W_1,\ldots,W_n$, and let $\mathbb E_\epsilon$ denote expectation over the signs conditional on the observations. Write $z_\theta(W_\ell)=(z_{\theta,1}(W_\ell),\ldots,z_{\theta,m}(W_\ell))$, where $z_{\theta,i}(W_\ell)=e_i^\top W_\ell+\gamma_i$. For $\theta,\theta'\in\mathcal S$, we have
\begin{align*}
|f_\theta(W_\ell)-f_{\theta'}(W_\ell)|
&=|F_{W_\ell}(z_\theta(W_\ell))-F_{W_\ell}(z_{\theta'}(W_\ell))|
\qquad\text{}\\
&\le\|z_\theta(W_\ell)-z_{\theta'}(W_\ell)\|_2
\qquad\text{(by the Lipschitz bound in~\eqref{eq:proof-logsumexp-lipschitz})}.
\end{align*}
The same inequality holds with $f_\theta$ and $f_{\theta'}$ replaced by their negatives. We apply vector contraction to both signs to handle the absolute value in the supremum. Because $u\in\mathcal S$ and $f_u(W_\ell)=0$, the supremum of the signed sum and the supremum of its negative are both nonnegative. Their sum bounds the supremum of the absolute value. Let $\{\epsilon_{\ell i}:1\le\ell\le n,\ 1\le i\le m\}$ be independent Rademacher signs, independent of the observations. The vector contraction inequality \citep[Theorem~3 and Corollary~4]{maurer2016} then gives

\begin{equation}\label{eq:proof-vector-contraction}
\mathbb E_\epsilon\sup_{\theta\in\mathcal S}\Bigl|\frac1n\sum_{\ell=1}^n\epsilon_\ell f_\theta(W_\ell)\Bigr|
\le 2\sqrt{2}\,\mathbb E_\epsilon\sup_{\theta\in\mathcal S}\Bigl|\frac1n\sum_{\ell=1}^n\sum_{i=1}^m\epsilon_{\ell i}z_{\theta,i}(W_\ell)\Bigr|.
\end{equation}

To bound the component sum in~\eqref{eq:proof-vector-contraction}, we expand $z_{\theta,i}(W_\ell)$ and collect the terms multiplying each coordinate $e_{iq}$ and each constant $\gamma_i$. For every $\theta\in\mathcal A_r(u)$, we have $\sum_i\|e_i\|_1\le r$ by the displacement constraint and $\sum_i|\gamma_i|\le ar$ by the coefficient bound in~\eqref{eq:likelihood-quadratic-coefficient}. Hence
\begin{align}
\left|\frac1n\sum_{\ell=1}^n\sum_{i=1}^m
\epsilon_{\ell i}z_{\theta,i}(W_\ell)\right|
&=
\left|\sum_{i=1}^m\sum_{q=1}^d e_{iq}
\left(\frac1n\sum_{\ell=1}^n\epsilon_{\ell i}W_{\ell q}\right)
+\sum_{i=1}^m\gamma_i
\left(\frac1n\sum_{\ell=1}^n\epsilon_{\ell i}\right)\right|
\notag\\*
&\qquad\overset{\text{\tiny H\"older's inequality}}{\le}
\left(\sum_{i=1}^m\|e_i\|_1\right)
\max_{i,q}\left|\frac1n\sum_{\ell=1}^n
\epsilon_{\ell i}W_{\ell q}\right|
+\left(\sum_{i=1}^m|\gamma_i|\right)
\max_i\left|\frac1n\sum_{\ell=1}^n\epsilon_{\ell i}\right|
\notag\\*
&\qquad\le
r\max_{i,q}\left|\frac1n\sum_{\ell=1}^n
\epsilon_{\ell i}W_{\ell q}\right|
+ar\max_i\left|\frac1n\sum_{\ell=1}^n
\epsilon_{\ell i}\right|.
\label{eq:likelihood-coordinate-maxima}
\end{align}
The right-hand side of~\eqref{eq:likelihood-coordinate-maxima} is independent of $\theta$, so it also bounds the supremum over $\mathcal S$ in~\eqref{eq:proof-vector-contraction}. Averaging the resulting inequality over the observations gives
\begin{equation}\label{eq:likelihood-rademacher-maxima}
\mathbb E\sup_{\theta\in\mathcal S}\Bigl|\frac1n\sum_{\ell=1}^n\epsilon_\ell f_\theta(W_\ell)\Bigr|
\le 2\sqrt{2}\,r\Bigl\{\mathbb E\max_{i,q}\Bigl|\frac1n\sum_{\ell=1}^n\epsilon_{\ell i}W_{\ell q}\Bigr|+a\,\mathbb E\max_i\Bigl|\frac1n\sum_{\ell=1}^n\epsilon_{\ell i}\Bigr|\Bigr\}.
\end{equation}
By the symmetrization bound in~\eqref{eq:likelihood-symmetrization-detailed}, the expected supremum of the centered averages is therefore controlled by the two expected maxima in~\eqref{eq:likelihood-rademacher-maxima}.

\medskip
\noindent\emph{Step 5. Bounds on the expected maxima.}\par
\noindent To bound the expected maxima, our final task here is to bound the right hand side of~\eqref{eq:likelihood-rademacher-maxima}. To this end, we first bound the moment-generating function of each Rademacher sum and then use these bounds to control the maxima. Write $Z_{iq}(W)=n^{-1}\sum_{\ell=1}^n\epsilon_{\ell i}W_{\ell q}$ and $U_i=n^{-1}\sum_{\ell=1}^n\epsilon_{\ell i}$.

Specifically, let $J$ denote the true component label of $X$, so that $X_q$ given $J=j$ has distribution $\mathcal{N}(\theta_{jq}^*,1)$. For a Rademacher sign $\epsilon$ independent of $X$, we have
\begin{align}
\mathbb E e^{t\epsilon X_q}
&=e^{t^2/2}\sum_j\pi_j^*\cosh(t\theta_{jq}^*)
\qquad\text{(by conditioning on $J$ and $\epsilon$)}\notag\\
&\le e^{(1+a^2)t^2/2}
\qquad\text{(because $\cosh(s)\le e^{s^2/2}$ and $|\theta_{jq}^*|\le a$)}.
\label{eq:proof-coordinate-mgf}
\end{align}
For $W=\mathcal C_T(X)$, we have $|W_q|\le |X_q|$. Since $\cosh$ is even and increasing on $[0,\infty)$, $\mathbb E e^{t\epsilon W_q}=\mathbb E\cosh(tW_q)\le\mathbb E\cosh(tX_q)=\mathbb E e^{t\epsilon X_q}$. Thus the bound in~\eqref{eq:proof-coordinate-mgf} holds for both choices of $W$. Independence across $\ell$ gives
\begin{align*}
\mathbb E e^{tZ_{iq}(W)}
&=\prod_{\ell=1}^n\mathbb E e^{(t/n)\epsilon_{\ell i}W_{\ell q}}\le\exp\left(\frac{(1+a^2)t^2}{2n}\right)
\qquad\text{(by the bound in~\eqref{eq:proof-coordinate-mgf})}.
\end{align*}

We now use the bounds for individual coordinates to control the maximum. For $t>0$, Jensen's inequality gives
\begin{align*}
\exp\left(t\,\mathbb E\max_{i,q}|Z_{iq}(W)|\right)
&\le\mathbb E\exp\left(t\max_{i,q}|Z_{iq}(W)|\right) \le\sum_{i,q}\mathbb E\left[e^{tZ_{iq}(W)}+e^{-tZ_{iq}(W)}\right] \le 2md\exp\left(\frac{(1+a^2)t^2}{2n}\right).
\end{align*}
Taking logarithms and dividing by $t$, we obtain
\begin{align}
\mathbb E\max_{i,q}|Z_{iq}(W)|
&\le\frac{\log(2md)}{t}+\frac{(1+a^2)t}{2n}=\sqrt{\frac{2(1+a^2)\log(2md)}{n}}
\quad\text{at $t=\sqrt{2n\log(2md)/(1+a^2)}$}.
\label{eq:proof-rademacher-max}
\end{align}
For the second maximum term $\mathbb E\max_i|U_i|$ on the right-hand side of~\eqref{eq:likelihood-rademacher-maxima}, the bound $\cosh(t/n)\le e^{t^2/(2n^2)}$ gives $\mathbb E e^{tU_i}=\{\cosh(t/n)\}^n\le e^{t^2/(2n)}$. Applying the same maximum argument to $U_1,\ldots,U_m$ gives $\mathbb E\max_i|U_i|\le\sqrt{2\log(2m)/n}$.

The symmetrization bound in~\eqref{eq:likelihood-symmetrization-detailed} contributes a factor of two to the bound in~\eqref{eq:likelihood-rademacher-maxima}. Substituting the two maximum bounds gives, for either choice of $W$,
\begin{equation}\label{eq:likelihood-mean-expectation}
\begin{aligned}
\mathbb E\sup_{\theta\in\mathcal A_r(u)}
\left|\frac1n\sum_{\ell=1}^n\{f_\theta(W_\ell)-P_Wf_\theta\}\right|
&\le 4\sqrt{2}\,r\left\{\sqrt{\frac{2(1+a^2)\log(2md)}{n}}+a\sqrt{\frac{2\log(2m)}{n}}\right\}\\
&\overset{\mathrm{(i)}}{\le} 8\bigl(\sqrt{1+a^2}+a\bigr)r\sqrt{\frac{\log(2kd)}{n}}=E_a\,r\sqrt{\frac{\log(2kd)}{n}}.
\end{aligned}
\end{equation}
Inequality (i) uses $\log(2md)\le\log(2kd)$ and $\log(2m)\le\log(2kd)$, since $m\le k$ and $d\ge1$. Here $E_a=8(\sqrt{1+a^2}+a)$ depends only on $a$.

\medskip
\noindent\emph{Part II. A high-probability bound for the supremum.}\par

\medskip
\noindent\emph{Step 6. Uniform magnitude and variance bounds.}\par
Write $Z_r^T=\sup_{\theta\in\mathcal A_r(u)}|(P_n-P)f^T_{\pi,\theta,u}|$ for the supremum in~\eqref{eq:likelihood-mean-ball}. Bousquet's inequality gives a high-probability bound on how far $Z_r^T$ exceeds its expectation. In addition to the expectation bound in~\eqref{eq:likelihood-mean-expectation}, the inequality requires two estimates that we establish in this step: (i) a uniform bound on the absolute values of the centered clipped log-likelihood ratios and (ii) a uniform bound on their variances. In this step, we establish both bounds over $\mathcal A_r(u)$.

\medskip
\noindent\emph{(i) Uniform bound on the absolute values.}
The envelope in~\eqref{eq:likelihood-mean-envelope} gives $|f^T_{\pi,\theta,u}(X)|\le r(T+a)$ because $\|\mathcal C_T(X)\|_\infty\le T$ and $D_u(\theta)\le r$. Hence $|f^T_{\pi,\theta,u}(X)-Pf^T_{\pi,\theta,u}|\le 2r(T+a)$.

\medskip
\noindent\emph{(ii) Uniform variance bound.}
We bound the second moment of $f^T_{\pi,\theta,u}(X)$ to obtain a variance bound independent of $T$. By the representation in~\eqref{eq:proof-logsumexp}, we have
\begin{align}
|f^T_{\pi,\theta,u}(X)|^2
&=\bigl|F_{\mathcal C_T(X)}(z(\mathcal C_T(X)))
       -F_{\mathcal C_T(X)}(0)\bigr|^2
\qquad\text{(because $F_x(0)=0$)}\notag\\
&\le \|z(\mathcal C_T(X))\|_2^2
\qquad\text{(by the Lipschitz bound in~\eqref{eq:proof-logsumexp-lipschitz})}\notag\\
&=\sum_{i=1}^m\bigl(e_i^\top\mathcal C_T(X)+\gamma_i\bigr)^2.
\notag
\end{align}
We bound each second moment on the right-hand side using
\[
\mathbb E[(e_i^\top\mathcal C_T(X)+\gamma_i)^2]
\le 2\mathbb E[(e_i^\top\mathcal C_T(X))^2]+2\gamma_i^2.
\]
The coefficient bound in~\eqref{eq:likelihood-quadratic-coefficient} controls $\gamma_i^2$. For the second moment of $e_i^\top\mathcal C_T(X)$, we condition on the true component label $J$ and bound the conditional variance and conditional mean separately.

Given $J=j$, the coordinates of $X$ are independent, with $X_q\sim\mathcal{N}(\theta_{jq}^*,1)$. Coordinatewise clipping preserves this conditional independence. Let $X_q'$ be an independent copy of $X_q$ under component $j$. Then
\begin{align*}
\operatorname{Var}\bigl([\mathcal C_T(X)]_q\mid J=j\bigr)
&=\frac12\mathbb E\!\left[
\bigl|\operatorname{clip}(X_q,-T,T)
-\operatorname{clip}(X_q',-T,T)\bigr|^2\mid J=j
\right]\\
&\le\frac12\mathbb E[(X_q-X_q')^2\mid J=j]
\qquad\text{(because clipping is $1$-Lipschitz)}\\
&=\operatorname{Var}(X_q\mid J=j)=1.
\end{align*}

For the conditional mean, write $X_q=\theta_{jq}^*+\xi$ under component $j$, where $\xi\sim\mathcal{N}(0,1)$. The symmetry of $\xi$ and the oddness of clipping give $\mathbb E[\operatorname{clip}(\xi,-T,T)]=0$. Hence
\begin{align*}
\left|\mathbb E\bigl[[\mathcal C_T(X)]_q\mid J=j\bigr]\right|
&=\left|\mathbb E\bigl[\operatorname{clip}(\theta_{jq}^*+\xi,-T,T)
-\operatorname{clip}(\xi,-T,T)\bigr]\right|\\
&\le\mathbb E\left|
\operatorname{clip}(\theta_{jq}^*+\xi,-T,T)
-\operatorname{clip}(\xi,-T,T)\right|\\
&\le|\theta_{jq}^*|
\qquad\text{(because clipping is $1$-Lipschitz)}.
\end{align*}
Summing the squared coordinate bounds gives $\|\mathbb E[\mathcal C_T(X)\mid J=j]\|_2\le\|\theta_j^*\|_2\le M$. Combining the conditional variance and mean bounds, we obtain
\begin{align*}
\mathbb E[(e_i^\top\mathcal C_T(X))^2\mid J=j]
&=\operatorname{Var}(e_i^\top\mathcal C_T(X)\mid J=j)
+\bigl(e_i^\top\mathbb E[\mathcal C_T(X)\mid J=j]\bigr)^2\\
&=\sum_{q=1}^d e_{iq}^2\operatorname{Var}\bigl([\mathcal C_T(X)]_q\mid J=j\bigr)
+\bigl(e_i^\top\mathbb E[\mathcal C_T(X)\mid J=j]\bigr)^2\\
&\hspace{2em}\text{(by conditional independence of the coordinates)}\\
&\le\|e_i\|_2^2+M^2\|e_i\|_2^2
\qquad\text{(by the coordinate variance bound and Cauchy--Schwarz)}.
\end{align*}
Averaging over $J$ gives $\mathbb E[(e_i^\top\mathcal C_T(X))^2]\le(1+M^2)\|e_i\|_2^2$. We substitute this bound into the second-moment estimate above. Since $\sum_i\|e_i\|_1=D_u(\theta)\le r$, we have $\sum_i\|e_i\|_2^2\le r^2$ and, by the coefficient bound in~\eqref{eq:likelihood-quadratic-coefficient}, $\sum_i\gamma_i^2\le a^2r^2$. Therefore
\begin{align}
\operatorname{Var}(f^T_{\pi,\theta,u}(X))
&\le \mathbb E[|f^T_{\pi,\theta,u}(X)|^2]\notag\\
&\le \sum_{i=1}^m
\mathbb E\bigl[(e_i^\top\mathcal C_T(X)+\gamma_i)^2\bigr]\notag\\
&\le 2\sum_{i=1}^m\mathbb E[(e_i^\top\mathcal C_T(X))^2]
   +2\sum_{i=1}^m\gamma_i^2
\notag\\
&\le 2(1+M^2)\sum_{i=1}^m\|e_i\|_2^2+2\sum_{i=1}^m\gamma_i^2\notag\\
&\le 2(1+M^2+a^2)r^2.
\label{eq:proof-clipped-variance}
\end{align}
As a result, bound holds uniformly over $\mathcal A_r(u)$ with $B_{a,M}=\sqrt{2(1+M^2+a^2)}$ independent of $T$.

\medskip
\noindent\emph{Step 7. Proof of the probability bound.}\par
\noindent We apply Bousquet's inequality to obtain the bound in~\eqref{eq:likelihood-mean-ball}. The bound in Step~6(i) allows us to normalize the centered functions so that their absolute values are at most one. For $\theta\in\mathcal S$ and $\sigma\in\{-1,1\}$, set
\[
g_{\theta,\sigma}
=\frac{\sigma(f^T_{\pi,\theta,u}-Pf^T_{\pi,\theta,u})}{2r(T+a)}.
\]
Each $g_{\theta,\sigma}$ satisfies $Pg_{\theta,\sigma}=0$ and $|g_{\theta,\sigma}|\le1$. The variance bound in~\eqref{eq:proof-clipped-variance} gives $Pg_{\theta,\sigma}^2\le B_{a,M}^2/\{4(T+a)^2\}$. By the reduction to $\mathcal S$ in Step~2, the supremum of $\sum_{\ell=1}^n g_{\theta,\sigma}(X_\ell)$ over $\theta$ and $\sigma$ is $nZ_r^T/\{2r(T+a)\}$. The two signs ensure that this supremum includes the absolute value in $Z_r^T$.

By Step~6(i), each $g_{\theta,\sigma}$ satisfies $Pg_{\theta,\sigma}=0$ and $|g_{\theta,\sigma}|\le1$. The variance bound in~\eqref{eq:proof-clipped-variance} gives $P(g_{\theta,\sigma}^2)\le B_{a,M}^2/\{4(T+a)^2\}$. The class $\{g_{\theta,\sigma}:\theta\in\mathcal S,\ \sigma\in\{-1,1\}\}$ is countable because $\mathcal S$ is countable. Maximizing over the two signs and using the reduction to $\mathcal S$ in Step~2 gives
\begin{align*}
\sup_{\theta\in\mathcal S,\,\sigma\in\{-1,1\}}
\sum_{\ell=1}^n g_{\theta,\sigma}(X_\ell)
&=\frac{n}{2r(T+a)}
\sup_{\theta\in\mathcal S}|(P_n-P)f^T_{\pi,\theta,u}|=\frac{n}{2r(T+a)}Z_r^T.
\end{align*}
We apply Bousquet's inequality \citep[Theorem~2.3]{bousquet2002} to the supremum on the left. Multiplying the resulting bound by $2r(T+a)/n$ gives, with probability at least $1-e^{-v}$,
\begin{align}
Z_r^T
&\le \mathbb E Z_r^T
+\sqrt{\frac{2v}{n}\left(B_{a,M}^2r^2+4r(T+a)\mathbb E Z_r^T\right)}
+\frac{2r(T+a)v}{3n}
\label{eq:likelihood-bousquet-scaled}\\*
&\le \mathbb E Z_r^T+B_{a,M}r\sqrt{\frac{2v}{n}}
+\sqrt{\frac{8r(T+a)v}{n}\,\mathbb E Z_r^T}
+\frac{2r(T+a)v}{3n}
\qquad\text{(because $\sqrt{s+t}\le\sqrt{s}+\sqrt{t}$)}\notag\\*
&\le 2\mathbb E Z_r^T+B_{a,M}r\sqrt{\frac{2v}{n}}
+\frac{8r(T+a)v}{3n}
\qquad\text{(by the AM--GM inequality)}\notag\\*
&\le r\left\{
2E_a\sqrt{\frac{\log(2kd)}{n}}
+B_{a,M}\sqrt{\frac{2v}{n}}
+\frac{8(T+a)v}{3n}
\right\}.\notag
\end{align}
The last inequality follows from the expectation bound in~\eqref{eq:likelihood-mean-expectation} with $W=\mathcal C_T(X)$. This proves Lemma~\ref{lem:likelihood-mean-ball}.
\end{proof}
\subsubsection{Uniform Bounds on Likelihood Fluctuations}
\label{proof:likelihood-uniform}
Lemma~\ref{lem:likelihood-mean-ball} bounds the fluctuations of the clipped log-likelihood ratios for a fixed weight vector, reference tuple, and radius. We extend this bound to a uniform bound for the original observations in four steps. First, we construct finite grids for the weights and radii for each reference tuple. On these grids, we apply the lemma and use a union bound to obtain a common event on which all the bounds hold. We then remove clipping by showing that it leaves the sample averages unchanged with high probability and by bounding its effect on the population averages using a Gaussian tail bound. In the last step, we extend the estimate to an arbitrary admissible weight vector by bounding how much the log-likelihood fluctuations change when that vector is replaced by a nearby grid point.

\medskip
\noindent\emph{Step 1. Construction of a finite collection.}\par
\noindent In order to prove Proposition~\ref{prop:likelihood}, we need a single event of high probability on which the likelihood estimate holds for all admissible weights and fitted means and for each reference tuple used below. Lemma~\ref{lem:likelihood-mean-ball} gives a failure probability of at most $e^{-v}$ for each fixed choice of weights, reference tuple, and radius. If we apply the lemma at $N$ choices with the same $v$, the union bound gives a total failure probability of at most $Ne^{-v}$. Therefore, we construct a finite collection of choices sufficient for the uniform estimate and bound its cardinality to choose $v$ so that the common event has the required probability. For a candidate mixture with $m$ components, the comparison with the standard Gaussian density uses the zero tuple of length $m$, while the comparison with a mixture at the true means assigns each fitted component to a true component, with every true component represented. This gives the reference set
\begin{align*}
\mathcal U_m
&=\{(0,\ldots,0)\}{}\cup\{(\theta_{c(1)}^*,\ldots,\theta_{c(m)}^*):
c\colon\{1,\ldots,m\}\to\{1,\ldots,k_*\}\text{ is surjective}\}.
\end{align*}
There are at most $k_*^m$ assignments, so $|\mathcal U_m|\le 1+k^k$. For each reference, we use a finite set of weights that approximates every $\pi\in\Pi_m(b)$ to within $\varepsilon_n=n^{-2}$ in $\ell_1$ distance. Divide each coordinate interval $[0,1]$ into $\lceil m/\varepsilon_n\rceil$ intervals of length at most $\varepsilon_n/m$ and choose one representative from the intersection of each box with $\Pi_m(b)$ whenever the intersection is nonempty. The resulting set $\mathcal N_m$ contains a representative in the same box as every admissible $\pi$, and the number of boxes gives
\begin{align}
|\mathcal N_m|
&\le \lceil m/\varepsilon_n\rceil^m
\le (1+2kn^2)^k=:N_\pi.
\label{eq:proof-weight-net-cardinality}
\end{align}

For each pair $(\pi',u)\in\mathcal N_m\times\mathcal U_m$, the lemma covers every fitted mean tuple with $D_u(\theta)\le r$, and its bound is proportional to $r$. Consequently, we use the smallest available radius that covers $D_u(\theta)$. As $D_u(\theta)\le 2kad$, we set
\begin{align}
r_q&=\frac{2^q}{n},\qquad q=0,\ldots,Q,\qquad
Q=\left\lceil\log_2\max\{1,2kadn\}\right\rceil.
\label{eq:likelihood-radius-grid}
\end{align}
This choice gives $r_Q\ge 2kad$. Otherwise, the smallest covering radius satisfies $r_{q-1}<D_u(\theta)$ and hence $r_q<2D_u(\theta)$. With $Q+1$ radii for each pair, the total number of choices satisfies
\begin{align*}
(Q+1)\sum_{m=1}^k|\mathcal N_m|\,|\mathcal U_m|
&\le (Q+1)N_\pi\,k(1+k^k).
\end{align*}
This cardinality bound determines the choice of $v$ in the union bound in Step~2.

\medskip
\noindent\emph{Step 2. Simultaneous bounds on the weight grid.}\par
\noindent We apply Lemma~\ref{lem:likelihood-mean-ball} to every triple $(\pi',u,r_q)$ constructed in Step~1, with $\pi'\in\mathcal N_m$, $u\in\mathcal U_m$, and $0\le q\le Q$, for each $1\le m\le k$. We use the same concentration parameter $v$ for all these triples. Each estimate fails with probability at most $e^{-v}$, so the union bound gives a probability of at most $(Q+1)N_\pi k(1+k^k)e^{-v}$ that any estimate fails. Proposition~\ref{prop:likelihood} requires a common event of probability at least $1-\delta$. We allow a failure probability of $\delta/4$ for each of the three events used in the proof, so their total failure probability is at most $3\delta/4\le\delta$. For the mean fluctuation bounds, we set
\begin{align*}
v_{\rm mean}
&=\log\left\{\frac{4(Q+1)N_\pi k(1+k^k)}{\delta}\right\}.
\end{align*}
With this choice, the event $\mathcal E_{\rm mean}^T$ on which all the estimates hold has probability at least $1-\delta/4$.

On $\mathcal E_{\rm mean}^T$, the bound in~\eqref{eq:likelihood-mean-ball} holds on each ball with $v=v_{\rm mean}$. To evaluate its right-hand side, we first bound $v_{\rm mean}$ in terms of $L_n$. The definition of $N_\pi$ in~\eqref{eq:proof-weight-net-cardinality} gives $N_\pi=(1+2kn^2)^k\le(3kn^2)^k$. The definition of $Q$ in~\eqref{eq:likelihood-radius-grid} gives $Q+1\le 2+\log_2(1+2kadn)\le(2+3ak)nd$, where the last inequality follows from $\log(1+x)\le x$ and $nd\ge1$. Substituting these bounds into the definition of $v_{\rm mean}$, we obtain
\begin{align*}
v_{\rm mean}
&\le \log\{4k(1+k^k)(3k)^k(2+3ak)\}
 +(2k+1)\log n+\log d+\log(1/\delta)\le D_{a,k}L_n.
\end{align*}
The last inequality uses $L_n\ge1$ and the fact that $L_n$ bounds $\log n$, $\log d$, and $\log(1/\delta)$. The definition of $L_n$ in~\eqref{eq:likelihood-tuning} also gives $\log(2kd)\le L_n$, and the clipping threshold in Lemma~\ref{lem:likelihood-mean-ball} satisfies $T+a=2a+\sqrt{2L_n}\le2(1+a+\sqrt{L_n})$. Substituting these estimates into~\eqref{eq:likelihood-mean-ball} with $r=r_q$ and $v=v_{\rm mean}$ gives, on $\mathcal E_{\rm mean}^T$,
\begin{align*}
\sup_{\theta\in\mathcal A_{r_q}(u)}
\bigl|(P_n-P)f^T_{\pi',\theta,u}\bigr|
&\le r_q\left\{
\left(2E_a+B_{a,M}\sqrt{2D_{a,k}}\right)\sqrt{\frac{L_n}{n}}
+\frac{16D_{a,k}}{3}\frac{(1+a+\sqrt{L_n})L_n}{n}
\right\}\\
&\le C_{\rm ball}\beta_n r_q
\end{align*}
for every $(m,\pi',u,r_q)$ constructed in Step~1, where $C_{\rm ball}$ depends only on $(a,M,k)$.

To express the bound in terms of the displacement of a given $\theta$, we use the smallest grid radius $r_q$ satisfying $D_u(\theta)\le r_q$. By Step~1, this radius equals $n^{-1}$ when $D_u(\theta)\le n^{-1}$ and is less than $2D_u(\theta)$ otherwise. In either case, $r_q\le\max\{2D_u(\theta),n^{-1}\}\le 2\{D_u(\theta)+n^{-1}\}$. Hence, on $\mathcal E_{\rm mean}^T$,
\begin{align}
\bigl|(P_n-P)f^T_{\pi',\theta,u}\bigr|
&\le C_{\rm ball}\beta_n r_q
\le 2C_{\rm ball}\beta_n\{D_u(\theta)+n^{-1}\}
\label{eq:likelihood-peeled-clipped}
\end{align}
for all $1\le m\le k$, $\pi'\in\mathcal N_m$, $u\in\mathcal U_m$, and admissible $\theta$.

\medskip
\noindent\emph{Step 3. Likelihood fluctuation bounds for the original observations.}\par
\noindent We show that the bound in~\eqref{eq:likelihood-peeled-clipped} holds, up to a constant, for the original log-likelihood ratios at the grid weights. For this purpose, we write the difference between the two fluctuations as
\begin{align*}
&(P_n-P)f_{\pi,\theta,u}-(P_n-P)f^T_{\pi,\theta,u}=P_n(f_{\pi,\theta,u}-f^T_{\pi,\theta,u})
       -P(f_{\pi,\theta,u}-f^T_{\pi,\theta,u}).
\end{align*}
For the first term, let $\mathcal E_T=\{\max_{1\le\ell\le n}\|X_\ell\|_\infty\le T\}$. On this event, $f_{\pi,\theta,u}(X_\ell)=f^T_{\pi,\theta,u}(X_\ell)$ for every $\ell$, and the sample term is zero. Conditional on the true component, $X_q$ is Gaussian with unit variance and its mean has absolute value at most $a$. Thus $\mathbb P(|X_q|>t)\le 2e^{-(t-a)^2/2}$ for $t>a$. The event $\mathcal E_T^c$ occurs if at least one observed coordinate exceeds $T$ in absolute value. The union bound therefore yields
\begin{align*}
\mathbb P(\mathcal E_T^c)
&=\mathbb P\left(\bigcup_{\ell=1}^n\bigcup_{q=1}^d
  \{|X_{\ell q}|>T\}\right) \le \sum_{\ell=1}^n\sum_{q=1}^d
  \mathbb P(|X_{\ell q}|>T)\le 2nd\,e^{-(T-a)^2/2}
 =2nd\,e^{-L_n}=\frac{2\delta}{C_0n^5k}
 \le \frac{\delta}{4}.
\end{align*}
Here $T=a+\sqrt{2L_n}$ and $L_n=\log(C_0n^6kd/\delta)$ by~\eqref{eq:likelihood-tuning}. For the last inequality, recall that $C_0\ge32$ and $n,k\ge1$. The above bound shows that with probability at least $1-\delta/4$, clipping leaves the entire sample unchanged. On this event, $f_{\pi,\theta,u}^T(X_\ell)=f_{\pi,\theta,u}(X_\ell)$ for every $\ell$ and every $(\pi,\theta,u)$, so $P_n(f_{\pi,\theta,u}-f_{\pi,\theta,u}^T) = 0$.

For the high-probability bound, we work on $\mathcal E_T$, which has probability at least $1-\delta/4$. Because the empirical term vanishes on this event, we focus on bounding $\lvert P(f_{\pi,\theta,u}-f_{\pi,\theta,u}^T)\rvert$. This expectation is taken under the true distribution and hence includes observations outside the clipping region. The integrand vanishes when $\|X\|_\infty\le T$. When $\|X\|_\infty>T$, the inequality $\|\mathcal C_T(X)\|_\infty\le\|X\|_\infty$ and the envelope in~\eqref{eq:likelihood-mean-envelope} give
\begin{align*}
\bigl|f_{\pi,\theta,u}(X)-f^T_{\pi,\theta,u}(X)\bigr|
&\le 2D_u(\theta)(\|X\|_\infty+a)\mathbf 1_{\{\|X\|_\infty>T\}}.
\end{align*}
The preceding bound reduces the population comparison to estimating $\mathbb E[(\|X\|_\infty+a)\mathbf 1_{\{\|X\|_\infty>T\}}]$. To evaluate this expectation, write
\begin{align*}
(\|X\|_\infty+a)\mathbf 1_{\{\|X\|_\infty>T\}}
&=(T+a)\mathbf 1_{\{\|X\|_\infty>T\}}
  +(\|X\|_\infty-T)_+,
\end{align*}
where $(\|X\|_\infty-T)_+=\max\{(\|X\|_\infty-T),0\}$.
The first term contributes $(T+a)\mathbb P(\|X\|_\infty>T)$ to the expectation. For the second term, $(\|X\|_\infty-T)_+=\int_T^\infty\mathbf 1_{\{\|X\|_\infty>t\}}\,dt$, because the indicator equals one precisely for $T\le t<\|X\|_\infty$. Taking expectations and applying Tonelli's theorem gives
\begin{align*}
\mathbb E\bigl[(\|X\|_\infty+a)\mathbf 1_{\{\|X\|_\infty>T\}}\bigr]
&=(T+a)\mathbb P(\|X\|_\infty>T)
  +\int_T^\infty \mathbb P(\|X\|_\infty>t)\,dt.
\end{align*}
The event $\{\|X\|_\infty>t\}$ occurs whenever at least one coordinate satisfies $|X_q|>t$. Applying the union bound to the coordinate tail bound above gives $\mathbb P(\|X\|_\infty>t)\le 2d e^{-(t-a)^2/2}$ for $t>a$. At $t=T$, this bounds the first term by $2d(T+a)e^{-L_n}$. For the integral, the substitution $s=t-a$ gives
\begin{align*}
\int_T^\infty \mathbb P(\|X\|_\infty>t)\,dt
&\le 2d\int_{T-a}^\infty e^{-s^2/2}\,ds\\
&\le \frac{2d}{T-a}\int_{T-a}^\infty s e^{-s^2/2}\,ds
\qquad\text{(because $s\ge T-a>0$)}\\
&=\frac{2d}{T-a}e^{-L_n},
\end{align*}
where the equality uses $(T-a)^2/2=L_n$. Substituting the bounds for $(T+a)\mathbb P(\|X\|_\infty>T)$ and the tail integral into the expectation gives
\begin{align*}
\mathbb E\bigl[(\|X\|_\infty+a)\mathbf 1_{\{\|X\|_\infty>T\}}\bigr]
&\le 2d\left(T+a+\frac{1}{T-a}\right)e^{-L_n}.
\end{align*}
By $T=a+\sqrt{2L_n}$ and $L_n\ge1$, the expression in parentheses is at most $(2a+3)\sqrt{L_n}$. We obtain
\begin{align}
\bigl|P(f_{\pi,\theta,u}-f^T_{\pi,\theta,u})\bigr|
&\le 4(2a+3)D_u(\theta)\sqrt{L_n}\,d e^{-L_n}\le C_{\rm clip}\beta_n D_u(\theta),
\label{eq:likelihood-clipping-bias}
\end{align}
where $C_{\rm clip}=4(2a+3)$ and the second inequality follows from $d e^{-L_n}\le n^{-1/2}$ and $\sqrt{L_n/n}\le\beta_n$. On $\mathcal E_{\rm mean}^T\cap\mathcal E_T$, the clipped fluctuation satisfies~\eqref{eq:likelihood-peeled-clipped} and the empirical clipping difference is zero. The population bound in~\eqref{eq:likelihood-clipping-bias} also holds on this intersection because it is independent of the sample. The triangle inequality then gives
\begin{align*}
\bigl|(P_n-P)f_{\pi',\theta,u}\bigr|
&\le \bigl|(P_n-P)f^T_{\pi',\theta,u}\bigr|
    +\bigl|P(f_{\pi',\theta,u}-f^T_{\pi',\theta,u})\bigr|\\
&\le 2C_{\rm ball}\beta_n\{D_u(\theta)+n^{-1}\}
    +C_{\rm clip}\beta_n D_u(\theta)
    \qquad\text{(by~\eqref{eq:likelihood-peeled-clipped} and~\eqref{eq:likelihood-clipping-bias})}\\
&\le (2C_{\rm ball}+C_{\rm clip})\beta_n\{D_u(\theta)+n^{-1}\}
\end{align*}
for every $1\le m\le k$, $\pi'\in\mathcal N_m$, $u\in\mathcal U_m$, and admissible $\theta$.

\medskip
\noindent\emph{Step 4. Extension to all admissible weights.}\par
\noindent In this step, we extend the bound in Step~3 from the grid weights in $\mathcal N_m$ to all admissible weight vectors in $\Pi_m(b)$. Fix $\pi\in\Pi_m(b)$ and choose $\pi'\in\mathcal N_m$ with $\|\pi-\pi'\|_1\le n^{-2}$. By the triangle inequality,
\begin{align*}
\bigl|(P_n-P)f_{\pi,\theta,u}\bigr|
&\le \bigl|(P_n-P)f_{\pi',\theta,u}\bigr|
+\bigl|(P_n-P)(f_{\pi,\theta,u}-f_{\pi',\theta,u})\bigr|.
\end{align*}
The first term is bounded in Step~3. To preserve the order of the bound in Step~3, we show that the second term is at most a constant times $\beta_n D_u(\theta)$. We begin by bounding $|f_{\pi,\theta,u}(x)-f_{\pi',\theta,u}(x)|$ for each fixed $x$, and then apply this bound to the sample and population averages.

For a mean tuple $v$, let $r_i(\pi,v;x)=\pi_i\phi_d(x-v_i)/\sum_{j=1}^m\pi_j\phi_d(x-v_j)$. Differentiating the log-likelihood ratio with respect to the weights on the positive orthant gives
\begin{align*}
\partial_{\pi_i}f_{\pi,\theta,u}(x)
&=\frac{r_i(\pi,\theta;x)-r_i(\pi,u;x)}{\pi_i}.
\end{align*}
To bound the numerator, note that the two vectors of component fractions are softmax transforms of $\bigl(\log\{\pi_j\phi_d(x-\theta_j)\}\bigr)_{j=1}^m$ and $\bigl(\log\{\pi_j\phi_d(x-u_j)\}\bigr)_{j=1}^m$. The difference of these inputs is $z(x)$, with $z_i(x)=\log\{\phi_d(x-\theta_i)/\phi_d(x-u_i)\}$. For $y\in\mathbb R^m$, define the softmax map by $S_i(y)=e^{y_i}/\sum_{j=1}^m e^{y_j}$ for $i=1,\ldots,m$. Its Jacobian $DS(y)$ satisfies
\begin{align*}
\|DS(y)z\|_1
&=\sum_{i=1}^m S_i(y)\left|z_i-\sum_{j=1}^m S_j(y)z_j\right|
\le 2\|z\|_\infty.
\end{align*}
Integration along the segment between the two inputs gives $\|r(\pi,\theta;x)-r(\pi,u;x)\|_1\le2\|z(x)\|_\infty$. Since each weight on the segment joining $\pi'$ and $\pi$ is at least $b$, integration of the weight derivatives along that segment yields
\begin{align}
\bigl|f_{\pi,\theta,u}(x)-f_{\pi',\theta,u}(x)\bigr|
&\le \frac{2}{b}\|\pi-\pi'\|_1\|z(x)\|_\infty\le \frac{2}{b}\|\pi-\pi'\|_1D_u(\theta)(\|x\|_\infty+a),
\label{eq:likelihood-weight-net}
\end{align}
where the last inequality uses the bound on $\max_i|z_i(x)|$ in~\eqref{eq:likelihood-mean-envelope}.

Applying~\eqref{eq:likelihood-weight-net} to the sample and population averages gives
\begin{align*}
\bigl|(P_n-P)(f_{\pi,\theta,u}-f_{\pi',\theta,u})\bigr|
&\le \frac{2n^{-2}}{b}D_u(\theta)
\bigl\{P_n\|\cdot\|_\infty+P\|\cdot\|_\infty+2a\bigr\}.
\end{align*}
On $\mathcal E_T$, we have $P_n\|\cdot\|_\infty\le T$. For the population average, write $X=\theta_Z^*+\xi$, where $\mathbb P(Z=j)=\pi_j^*$ for $j=1,\ldots,k_*$ and $\xi\sim\mathcal{N}(0,I_d)$ is independent of $Z$. The Gaussian bound $\mathbb E e^{t\|\xi\|_\infty}\le 2d e^{t^2/2}$ and Jensen's inequality give $\mathbb E\|\xi\|_\infty\le t^{-1}\log(2d)+t/2$ for $t>0$. Taking $t=\sqrt{2\log(2d)}$ yields $P\|\cdot\|_\infty\le a+\sqrt{2\log(2d)}\le a+\sqrt{2L_n}$. Substituting these estimates gives, on $\mathcal E_T$,
\begin{align}
\bigl|(P_n-P)(f_{\pi,\theta,u}-f_{\pi',\theta,u})\bigr|
&\le \frac{2n^{-2}}{b}D_u(\theta)(4a+2\sqrt{2L_n}) \le C_{\rm net}\beta_nD_u(\theta),
\label{eq:proof-weight-net-error}
\end{align}
where $C_{\rm net}=(8a+6)/b$. The last inequality follows from $L_n\ge1$ and $n^{-2}\sqrt{L_n}\le\sqrt{L_n/n}\le\beta_n$.

The bound from Step~3 and~\eqref{eq:proof-weight-net-error} establish
\begin{align}
\bigl|(P_n-P)f_{\pi,\theta,u}\bigr|
&\le C_{\rm mean}\beta_n\{D_u(\theta)+n^{-1}\},
\label{eq:proof-mean-net-extension}
\end{align}
where $C_{\rm mean}=2C_{\rm ball}+C_{\rm clip}+C_{\rm net}$. This bound holds for every $1\le m\le k$, $\pi\in\Pi_m(b)$, $u\in\mathcal U_m$, and admissible $\theta$ on $\mathcal E_{\rm mean}^T\cap\mathcal E_T$, which has probability at least $1-\delta/2$. Taking $A_{a,M,k,b}\ge 2C_{\rm mean}/\eta_b$ in $\lambda_n=A_{a,M,k,b}\beta_n$ gives
\begin{align}
\bigl|(P_n-P)f_{\pi,\theta,u}\bigr|
&\le \frac{\eta_b\lambda_n}{2}\{D_u(\theta)+n^{-1}\}.
\label{eq:likelihood-mean-uniform}
\end{align}
For the zero reference, $q_{\pi,u}=\phi_d$ and $D_u(\theta)=J(\vartheta)$. In particular,
\begin{align}
\left|(P_n-P)\log\frac{p_\vartheta}{\phi_d}\right|
&\le \eta_b\lambda_n\{J(\vartheta)+n^{-1}\}.
\label{eq:likelihood-zero}
\end{align}
\subsubsection{Likelihood Fluctuations for Aggregate Weights}\label{proof:likelihood-weights}

The preceding subsection bounds the fluctuation due to moving the fitted means to their assigned true means while keeping the fitted weights fixed. We now bound the remaining fluctuation, which arises from the difference between the aggregate weights and the true weights at the same centers. For this purpose, we fix a surjection $c:\{1,\ldots,m\}\to\{1,\ldots,k_*\}$, where $c(i)$ is the index of the true component assigned to fitted component $i$, and define
\begin{align*}
u_i&=\theta_{c(i)}^*,\qquad w_j=\sum_{i:c(i)=j}\pi_i,\qquad q_w=\sum_{j=1}^{k_*}w_j\phi_d(\,\cdot-\theta_j^*).
\end{align*}
Since $u\in\mathcal U_m$ and grouping the components of $q_{\pi,u}$ with the same center gives $q_{\pi,u}=q_w$, we have
\begin{align*}
(P_n-P)\log\frac{p_\vartheta}{p_{G_*}}
&=(P_n-P)\underbrace{\log\frac{p_\vartheta}{q_w}}_{f_{\pi,\theta,u}}+(P_n-P)\underbrace{\log\frac{q_w}{p_{G_*}}}_{\ell_w}.
\end{align*}
The first term is controlled by~\eqref{eq:likelihood-mean-uniform} in step 3. For the second term, we show that, with probability at least $1-\delta/4$,
\begin{align*}
\bigl|(P_n-P)\ell_w\bigr|
&\le B_b\bigl\{\tau_n h(q_w,p_{G_*})+\tau_n^2\bigr\}\qquad\text{for all }w\in\mathcal W,
\end{align*}
where $B_b$ depends only on $b$ and $\mathcal W=\{w\in[b,1]^{k_*}:\sum_{j=1}^{k_*}w_j=1\}$. Every aggregate weight vector belongs to $\mathcal W$ because the fitted weights sum to one and surjectivity ensures that each $w_j$ contains at least one fitted weight of size at least $b$.

The proof proceeds in three steps. First, we bound the magnitude and variance of $\ell_w(X)$ under the true mixture, with the variance bound proportional to $h^2(q_w,p_{G_*})$. With these two bounds in hand, we apply Bernstein's inequality in Step~2 to the centered sample average $(P_n-P)\ell_w$ for a fixed $w$. The square root of the variance bound then gives the factor $h(q_w,p_{G_*})$ in the deviation bound. In Step~3, we extend the bound for a fixed $w$ to a bound that holds simultaneously for all $w\in\mathcal W$. To this end, we use a union bound to obtain a common event on which the bound holds for every weight vector $w'$ in a finite net of $\mathcal W$. On this event, we bound the error of approximating each $w\in\mathcal W$ by a nearby net point $w'$.

\medskip
\noindent \emph{Step 1. Bounds on the magnitude and variance of the log-likelihood ratio.}\par
\noindent \noindent We employ Bernstein's inequality to control the fluctuation $(P_n-P)\ell_w$ for a fixed aggregate weight vector $w$. In this step, we establish the two bounds required by Bernstein's inequality, namely (i) a bound on the magnitude of the centered log-likelihood ratio and (ii) a bound on its variance under $P$.
\begin{itemize}
\item \emph{Bound on the magnitude of the centered log-likelihood ratio.} Our goal is to bound the distance between $\ell_w(x)$ and its mean $P\ell_w$. If $\ell_w(x)\in[-K,K]$ for every $x$, then its mean also lies in $[-K,K]$, giving $|\ell_w(x)-P\ell_w|\le 2K$. Therefore, it suffices to bound the log-likelihood ratio uniformly in $x$. Recalling that $\ell_w(x)=\log\{q_w(x)/p_{G_*}(x)\}$, we seek an upper and a lower bound on the density ratio. With this aim, write $f_j(x)=\phi_d(x-\theta_j^*)$. The two densities are sums of the same component densities,
\begin{align*}
q_w(x)=\sum_{j=1}^{k_*}w_jf_j(x),\qquad p_{G_*}(x)=\sum_{j=1}^{k_*}\pi_j^*f_j(x).
\end{align*}
Since both $w_j$ and $\pi_j^*$ lie in $[b,1]$, each term in either sum lies between $bf_j(x)$ and $f_j(x)$. Hence both densities lie between $bF(x)$ and $F(x)$, where $F(x)=\sum_{j=1}^{k_*}f_j(x)$. For the upper bound, we use $q_w(x)\le F(x)$ and $p_{G_*}(x)\ge bF(x)$. Similarly, we use $q_w(x)\ge bF(x)$ and $p_{G_*}(x)\le F(x)$ for the lower bound on the ratio. Thus, 
\begin{align}
b=\frac{bF(x)}{F(x)}\le\frac{q_w(x)}{p_{G_*}(x)}\le\frac{F(x)}{bF(x)}=\frac1b.
\label{eq:proof-weight-envelope}
\end{align}
Taking logarithms yields $|\ell_w(x)|\le K_b:=\log(1/b)$ for every $x$. Consequently, $|P\ell_w|\le P|\ell_w|\le K_b$, and the triangle inequality gives $|\ell_w(x)-P\ell_w|\le 2K_b$.

\item \emph{Bound on the variance of the log-likelihood ratio.} We next bound $\operatorname{Var}_P(\ell_w)$ in terms of $h^2(q_w,p_{G_*})$. Since $\operatorname{Var}_P(\ell_w)=P\ell_w^2-(P\ell_w)^2\le P\ell_w^2$, it suffices to bound the second moment of $\ell_w(X)$ under the true density $p_{G_*}$. To this end, recall that $P\ell_w^2$ is the integral of $p_{G_*}(x)\ell_w^2(x)$, whereas $h^2(q_w,p_{G_*})$ is the integral of $\bigl(\sqrt{q_w(x)}-\sqrt{p_{G_*}(x)}\bigr)^2$. We therefore compare these two integrands for each $x$.

For this comparison, write $\ell_w(x)=2\log\sqrt{q_w(x)/p_{G_*}(x)}$. Since $\log 1=0$, it suffices to bound the change in the logarithm between $1$ and $\sqrt{q_w(x)/p_{G_*}(x)}$. By~\eqref{eq:proof-weight-envelope}, the latter point is at least $\sqrt b$, and $1\ge\sqrt b$ because $b\le1$. Thus every $y$ between these two points satisfies $y\ge\sqrt b$, giving $(\log y)'=1/y\le1/\sqrt b$. Applying the mean value theorem, we obtain:
\begin{align*}
|\ell_w(x)|
&=2\left|\log\sqrt{\frac{q_w(x)}{p_{G_*}(x)}}-\log 1\right|
\le \frac{2}{\sqrt b}\left|\sqrt{\frac{q_w(x)}{p_{G_*}(x)}}-1\right|.
\end{align*}
Multiplying both sides by $\sqrt{p_{G_*}(x)}$ yields $\sqrt{p_{G_*}(x)}\,|\ell_w(x)|\le (2/\sqrt b)\bigl|\sqrt{q_w(x)}-\sqrt{p_{G_*}(x)}\bigr|$. Squaring and integrating over $x$, we obtain

\begin{align}
\operatorname{Var}_P(\ell_w) &=\underbrace{\int_{\mathbb R^d}p_{G_*}(x)\ell_w^2(x)\,dx}_{P\ell_w^2}
-\underbrace{(P\ell_w)^2}_{\ge 0}\\
&\le \int_{\mathbb R^d}p_{G_*}(x)\ell_w^2(x)\,dx \notag\\
&\le \frac{4}{b}\int_{\mathbb R^d}\bigl(\sqrt{q_w(x)}-\sqrt{p_{G_*}(x)}\bigr)^2\,dx \notag\\
&=V_b h^2(q_w,p_{G_*}),\qquad V_b:=\frac{4}{b}.
\label{eq:likelihood-weight-variance}
\end{align}
\end{itemize}

\medskip
\noindent\emph{Step 2. Concentration for a fixed aggregate weight vector.}\par
\noindent Fix $w\in\mathcal W$. We show that, for every $v>0$, with probability at least $1-2e^{-v}$,
\begin{align*}
\bigl|(P_n-P)\ell_w\bigr|
&\le \sqrt{\frac{2V_bv}{n}}\,h(q_w,p_{G_*})+\frac{2K_bv}{3n}.
\end{align*}
To obtain this bound, write $Y_i=\ell_w(X_i)-P\ell_w$ for $1\le i\le n$. Then $(P_n-P)\ell_w=n^{-1}\sum_{i=1}^nY_i$ is an average of independent, mean-zero random variables. By part~(i) of Step~1, each $Y_i$ satisfies $|Y_i|\le 2K_b$. Moreover, subtracting the constant $P\ell_w$ leaves the variance unchanged, and part~(ii) gives
\begin{align*}
\mathbb E Y_i^2
&=\operatorname{Var}_P(\ell_w)\le V_b h^2(q_w,p_{G_*}).
\end{align*}
It therefore suffices to establish the following scalar Bernstein inequality. If $Y_1,\ldots,Y_n$ are independent and centered, with $|Y_i|\le B$ and $\mathbb E Y_i^2\le\sigma^2$ for each $i$, then
\begin{align}
\mathbb P\left\{\left|\frac1n\sum_{i=1}^nY_i\right|>\sqrt{\frac{2\sigma^2v}{n}}+\frac{Bv}{3n}\right\}
&\le 2e^{-v},\qquad v>0.
\label{eq:likelihood-scalar-bernstein}
\end{align}
Indeed, taking $B=2K_b$ and $\sigma^2=V_b h^2(q_w,p_{G_*})$ in~\eqref{eq:likelihood-scalar-bernstein} gives the claimed bound for $w$.

To prove~\eqref{eq:likelihood-scalar-bernstein}, we first control the exponential moment of the sum. If $B=0$ or $\sigma^2=0$, each $Y_i$ vanishes almost surely and the claim follows. Otherwise, for every integer $r\ge2$, boundedness gives $\mathbb E|Y_i|^r\le B^{r-2}\mathbb E Y_i^2\le B^{r-2}\sigma^2$. Since $\mathbb E Y_i=0$, the linear term in the exponential series vanishes. Using $\log u\le u-1$ and $r!\ge 2\cdot 3^{r-2}$, we obtain, for $0<t<3/B$,
\begin{align*}
\log\mathbb E e^{tY_i}
&\le \mathbb E e^{tY_i}-1
\le \sum_{r=2}^{\infty}\frac{t^r\mathbb E|Y_i|^r}{r!}\\
&\le \frac{\sigma^2t^2}{2}\sum_{r=2}^{\infty}\left(\frac{Bt}{3}\right)^{r-2}
=\frac{\sigma^2t^2}{2(1-Bt/3)}.
\end{align*}
By independence, the exponential moment of $S=\sum_{i=1}^nY_i$ is the product of the exponential moments of the $Y_i$. Taking logarithms and using the preceding bound gives
\begin{align*}
\log\mathbb E e^{tS}
&=\sum_{i=1}^n\log\mathbb E e^{tY_i}
\le \frac{n\sigma^2t^2}{2(1-Bt/3)},\qquad 0<t<3/B.
\end{align*}
To obtain an upper-tail probability of at most $e^{-v}$, we apply Markov's inequality to $e^{tS}$. For any $a>0$, this gives
\begin{align*}
\mathbb P(S>a)
&\le \exp\left\{-ta+\frac{n\sigma^2t^2}{2(1-Bt/3)}\right\}.
\end{align*}
The exponent is at most $-v$ whenever $a\ge v/t+n\sigma^2t/\{2(1-Bt/3)\}$. To minimize this threshold over $t$, write $z=t/(1-Bt/3)$. Then $1/t=1/z+B/3$, and the threshold becomes
\begin{align*}
\frac vt+\frac{n\sigma^2t}{2(1-Bt/3)}
&=\frac vz+\frac{n\sigma^2z}{2}+\frac{Bv}{3}.
\end{align*}
The terms $v/z$ and $n\sigma^2z/2$ have constant product $n\sigma^2v/2$. By the arithmetic--geometric mean inequality, their sum is minimized when $v/z=n\sigma^2z/2$, which gives $z=\sqrt{2v/(n\sigma^2)}$. At this choice the threshold is $\sqrt{2n\sigma^2v}+Bv/3$, and the corresponding upper-tail probability is at most $e^{-v}$. For the lower tail, the same argument applied to $-S$ gives $\mathbb P(-S>\sqrt{2n\sigma^2v}+Bv/3)\le e^{-v}$. Since $|S|$ exceeds this threshold exactly when $S$ or $-S$ does, the two tail bounds give
\begin{align*}
\mathbb P\left\{\left|\frac{S}{n}\right|>\sqrt{\frac{2\sigma^2v}{n}}+\frac{Bv}{3n}\right\}
&=\mathbb P\left\{|S|>\sqrt{2n\sigma^2v}+\frac{Bv}{3}\right\}\le e^{-v}+e^{-v}=2e^{-v}.
\end{align*}
This proves~\eqref{eq:likelihood-scalar-bernstein}.
\medskip

\noindent\emph{Step 3. Concentration uniformly over aggregate weight vectors.}\par
\noindent We show that there is an event $\mathcal E_{\rm wt}$ of probability at least $1-\delta/4$ on which
\begin{align*}
\bigl|(P_n-P)\ell_w\bigr|
&\le B_b\bigl\{\tau_n h(q_w,p_{G_*})+\tau_n^2\bigr\}
\qquad \text{for all }w\in\mathcal W,
\end{align*}
where $B_b$ depends only on $b$. We first obtain a common event for a finite net of $\mathcal W$. We then extend the bound from the net to the whole simplex.

\noindent\emph{(i) A common event for the net.} Let $\mathcal N_w\subset\mathcal W$ be an $\ell_1$ net of radius $\varepsilon_n=n^{-2}$, constructed as in Appendix~\ref{proof:likelihood-uniform}, with $|\mathcal N_w|\le(1+2kn^2)^k$. For each $w'\in\mathcal N_w$, the probability that the bound in Step~2 fails is at most $2e^{-v}$. Hence the union bound over $\mathcal N_w$ gives a failure probability of at most $2|\mathcal N_w|e^{-v}$. We choose $v=v_{\rm wt}:=\log(8|\mathcal N_w|/\delta)$, for which this upper bound equals $\delta/4$, and let $\mathcal E_{\rm wt}$ be the event on which the bounds hold at every $w'\in\mathcal N_w$. To express these bounds in terms of $\tau_n$, note that $1+2kn^2\le(C_0kn)^2$ and $C_0\ge8$, giving
\begin{align*}
v_{\rm wt}
&\le 2k\log(C_0kn)+\log(C_0/\delta)
\le 2n\tau_n^2.
\end{align*}
Consequently, on $\mathcal E_{\rm wt}$, the bound in Step~2 gives
\begin{align}
\bigl|(P_n-P)\ell_{w'}\bigr|
&\le \frac{4}{\sqrt b}\tau_n h(q_{w'},p_{G_*})+\frac{4K_b}{3}\tau_n^2
\qquad \text{for all }w'\in\mathcal N_w.
\label{eq:likelihood-aggregate-weight-net}
\end{align}

\noindent\emph{(ii) Extension to all aggregate weights.} Fix $w\in\mathcal W$ and choose $w'\in\mathcal N_w$ with $\|w-w'\|_1\le\varepsilon_n$. To use the bound at $w'$, we control the change in $(P_n-P)\ell_w$ and the change in its Hellinger bound. For the first, recall that $q_w,q_{w'}\ge bF$ and $|q_w-q_{w'}|\le F\|w-w'\|_1$, where $F=\sum_j f_j$. The mean value theorem for the logarithm gives
\begin{align*}
|\ell_w(x)-\ell_{w'}(x)|
&=|\log q_w(x)-\log q_{w'}(x)|
\le \frac{|q_w(x)-q_{w'}(x)|}{bF(x)}
\le \frac{\varepsilon_n}{b}.
\end{align*}
The same bound holds after taking either the sample average or the population average of the absolute difference. Hence
\begin{align}
\bigl|(P_n-P)(\ell_w-\ell_{w'})\bigr|
&\le \frac{2\varepsilon_n}{b}.
\label{eq:likelihood-weight-log-approx}
\end{align}

For the second bound, note that $q_w(x),q_{w'}(x)\ge bF(x)$, and thus $(\sqrt{q_w(x)}+\sqrt{q_{w'}(x)})^2\ge 4bF(x)$. For the numerator, the Cauchy--Schwarz inequality gives
\begin{align*}
\left(\sum_j(w_j-w_j')f_j(x)\right)^2
&\le \left(\sum_j(w_j-w_j')^2f_j(x)\right)\left(\sum_j f_j(x)\right)=F(x)\sum_j(w_j-w_j')^2f_j(x).
\end{align*}
The factor $F(x)$ cancels when we divide the upper bound on the numerator by the lower bound on the denominator. Since $\int_{\mathbb R^d}f_j(x)\,dx=1$ for every $j$, we obtain
\begin{align*}
h^2(q_w,q_{w'})
&=\int_{\mathbb R^d}\frac{(q_w(x)-q_{w'}(x))^2}{(\sqrt{q_w(x)}+\sqrt{q_{w'}(x)})^2}\,dx\\
&\le \frac{1}{4b}\int_{\mathbb R^d}\sum_j(w_j-w_j')^2f_j(x)\,dx\\
&=\frac{1}{4b}\|w-w'\|_2^2
\le \frac{1}{4b}\|w-w'\|_1^2
\le \frac{\varepsilon_n^2}{4b}.
\end{align*}
To replace $h(q_{w'},p_{G_*})$ in the bound at $w'$, we use the triangle inequality for the Hellinger distance with $q_w$ as the intermediate density,
\begin{align}
h(q_{w'},p_{G_*})
&\le h(q_{w'},q_w)+h(q_w,p_{G_*}) \le \frac{\varepsilon_n}{2\sqrt b}+h(q_w,p_{G_*}).
\label{eq:likelihood-weight-hellinger-approx}
\end{align}
The second inequality follows from the preceding bound on $h^2(q_w,q_{w'})$. On $\mathcal E_{\rm wt}$, the triangle inequality for absolute values gives
\begin{align*}
\bigl|(P_n-P)\ell_w\bigr|
&\le \bigl|(P_n-P)\ell_{w'}\bigr|
     +\bigl|(P_n-P)(\ell_w-\ell_{w'})\bigr|\\
&\le \underbrace{\frac{4}{\sqrt b}\tau_n h(q_{w'},p_{G_*})
     +\frac{4K_b}{3}\tau_n^2}_{\text{by }\eqref{eq:likelihood-aggregate-weight-net}}
     +\underbrace{\frac{2}{b}\varepsilon_n}_{\text{by }\eqref{eq:likelihood-weight-log-approx}}.
\end{align*}
The Hellinger bound in~\eqref{eq:likelihood-weight-hellinger-approx} now gives
\begin{equation}
\begin{aligned}
\bigl|(P_n-P)\ell_w\bigr|
&\le \frac{4}{\sqrt b}\tau_n
     \underbrace{\left\{h(q_w,p_{G_*})+\frac{\varepsilon_n}{2\sqrt b}\right\}}_{\text{bound on }h(q_{w'},p_{G_*})\text{ in }\eqref{eq:likelihood-weight-hellinger-approx}}
     +\frac{4K_b}{3}\tau_n^2+\frac{2}{b}\varepsilon_n\\
&= \frac{4}{\sqrt b}\tau_n h(q_w,p_{G_*})
     +\frac{4K_b}{3}\tau_n^2+\frac{2}{b}\tau_n\varepsilon_n
     +\frac{2}{b}\varepsilon_n.
\end{aligned}
\label{eq_app:weight_fluctuation}
\end{equation}
To put~\eqref{eq_app:weight_fluctuation} in the stated form, we absorb the two terms involving $\varepsilon_n$ into the $\tau_n^2$ term. The definition of $\tau_n$ gives $n\tau_n^2=k\log(C_0kn)+\log(C_0/\delta)\ge1$. Since $\varepsilon_n=n^{-2}\le n^{-1}\le\tau_n^2$ and $\varepsilon_n\le n^{-1/2}\le\tau_n$, we have $\frac{2}{b}\tau_n\varepsilon_n+\frac{2}{b}\varepsilon_n\le\frac{4}{b}\tau_n^2$.
On $\mathcal E_{\rm wt}$, we obtain
\begin{align}
\bigl|(P_n-P)\ell_w\bigr|
&\le \frac{4}{\sqrt b}\tau_n h(q_w,p_{G_*})
+\left(\frac{4K_b}{3}+\frac{4}{b}\right)\tau_n^2 \le B_b\bigl\{\tau_n h(q_w,p_{G_*})+\tau_n^2\bigr\},
\qquad w\in\mathcal W,
\label{eq:likelihood-weight-uniform}
\end{align}
where $B_b=4/\sqrt b+4K_b/3+4/b$ bounds both coefficients in the first line. Since $\mathcal E_{\rm wt}$ was fixed before choosing $w$, the bound holds simultaneously for all $w\in\mathcal W$.

\subsubsection{Likelihood Fluctuations Relative to the True Mixture}\label{proof:likelihood-combine}
To establish the likelihood bounds in Proposition~\ref{prop:likelihood} on a common event, we decompose the log-likelihood ratio as
\begin{align*}
\log\frac{p_\vartheta}{p_{G_*}}
&=\underbrace{\log\frac{p_\vartheta}{q_w}}_{\substack{\text{mean fluctuation term}\\ \text{controlled by }\eqref{eq:likelihood-mean-uniform}}}
+\underbrace{\log\frac{q_w}{p_{G_*}}}_{\substack{\text{weight fluctuation term}\\ \text{controlled in~\eqref{eq:likelihood-weight-uniform}}}}.
\end{align*}
The mean fluctuation bound already involves the displacement $D_u(\theta)$. The weight fluctuation bound in equation~\eqref{eq:likelihood-weight-uniform} contains $B_b\tau_n h(q_w,p_{G_*})$, which we express in terms of the fitted density $p_\vartheta$ using the triangle inequality for the Hellinger distance as
\begin{equation}
\begin{aligned}
h(q_w,p_{G_*})
&\le \underbrace{h(p_\vartheta,p_{G_*})}_{\text{handled in Step~2}}
+\underbrace{h(p_\vartheta,q_w)}_{\text{bounded in Step~1}}.
\end{aligned}
\label{eq_app:weight_fluctuation_decomp}
\end{equation}
The proof of the two likelihood bounds in Proposition~\ref{prop:likelihood} proceeds in three steps. First, for the second likelihood bound, our task is to express both contributions from the mean displacements in terms of $D_u(\theta)=\sum_{i=1}^m\|\theta_i-\theta_{c(i)}^*\|_1$. We show that $h(p_\vartheta,q_w)\le D_u(\theta)/2$, which bounds the displacement contribution from the weight fluctuation by $(B_b\tau_n/2)D_u(\theta)$. In Step~2, we combine this contribution with the displacement term in~\eqref{eq:likelihood-mean-uniform} and bound $B_b\tau_n h(p_\vartheta,p_{G_*})$ by $\tfrac14 h^2(p_\vartheta,p_{G_*})+B_b^2\tau_n^2$. This gives the second likelihood bound on the common event. For the first likelihood bound, we use $\log(p_\vartheta/p_{G_*})=\log(p_\vartheta/\phi_d)-\log(p_{G_*}/\phi_d)$ and apply~\eqref{eq:likelihood-zero} to each term on the same event. Finally, we derive the simplified order of $\lambda_n$ under the stated sample size condition.

\medskip
\noindent\emph{Step 1. Hellinger distance between the fitted and reference mixtures.}\par
\noindent Our goal is to show that $h(p_\vartheta,q_w)\le D_u(\theta)/2$. This bound controls the additional term $h(p_\vartheta,q_w)$ that appears when we replace $h(q_w,p_{G_*})$ by the Hellinger distance from the fitted density to the true density (as shown in\eqref{eq_app:weight_fluctuation_decomp}). To obtain it, recall that $q_w=q_{\pi,u}$ with $u_i=\theta_{c(i)}^*$. In this representation, the fitted and reference mixtures have the same weights,
\begin{align*}
p_\vartheta(x)
&=\sum_{i=1}^m\pi_i\phi_d(x-\theta_i),
\qquad
q_w(x)=\sum_{i=1}^m\pi_i\phi_d(x-u_i).
\end{align*}
The two mixtures have the same weights $\pi_i$, and their $i^{\mathrm{th}}$ components have means $\theta_i$ and $u_i$, respectively. We use this pairing to bound the squared Hellinger distance between the mixtures by the weighted sum of the squared Hellinger distances between the corresponding components. Write $f_i(x)=\phi_d(x-\theta_i)$ and $g_i(x)=\phi_d(x-u_i)$. To obtain an upper bound on $h^2(p_\vartheta,q_w)$, we need a lower bound on $\int_{\mathbb R^d}\sqrt{p_\vartheta(x)q_w(x)}\,dx$, since $h^2(p,q)=2-2\int_{\mathbb R^d}\sqrt{p(x)q(x)}\,dx$. The common weights allow us to bound the integrand from below by the weighted sum of $\sqrt{f_i(x)g_i(x)}$. For each $x$, the Cauchy--Schwarz inequality gives
\begin{align*}
\sum_{i=1}^m\pi_i\sqrt{f_i(x)g_i(x)}
&=\sum_{i=1}^m\sqrt{\pi_i f_i(x)}\sqrt{\pi_i g_i(x)}
\le \sqrt{p_\vartheta(x)q_w(x)}.
\end{align*}
Thus, we obtain:
\begin{align}
h^2(p_\vartheta,q_w)
&\le \sum_{i=1}^m\pi_i
\left\{2-2\int_{\mathbb R^d}\sqrt{f_i(x)g_i(x)}\,dx\right\}
=\sum_{i=1}^m\pi_i h^2(f_i,g_i).
\label{eq:likelihood-hellinger-component-bound}
\end{align}

The right-hand side of~\eqref{eq:likelihood-hellinger-component-bound} involves the squared Hellinger distance $h^2(f_i,g_i)$ for each pair of components. To bound this distance, we compute the integral of $\sqrt{f_i g_i}$ that appears in its definition. Recall that $f_i(x)=\phi_d(x-\theta_i)$ and $g_i(x)=\phi_d(x-u_i)$. The Gaussian density formula gives
\begin{align*}
\sqrt{f_i(x)g_i(x)}
&=(2\pi)^{-d/2}
\exp\left(-\frac{\|x-\theta_i\|_2^2+\|x-u_i\|_2^2}{4}\right).
\end{align*}
To integrate this expression, we complete the square in $x$,
\begin{align*}
\frac{\|x-\theta_i\|_2^2+\|x-u_i\|_2^2}{4}
&=\frac12\left\|x-\frac{\theta_i+u_i}{2}\right\|_2^2
+\frac18\|\theta_i-u_i\|_2^2.
\end{align*}
The first term gives a Gaussian density centered at $(\theta_i+u_i)/2$, and the second gives a factor that depends only on the difference between the two means. It follows that
\begin{align*}
\int_{\mathbb R^d}\sqrt{f_i(x)g_i(x)}\,dx
&=\exp\left(-\frac{\|\theta_i-u_i\|_2^2}{8}\right)
\underbrace{\int_{\mathbb R^d}
\phi_d\left(x-\frac{\theta_i+u_i}{2}\right)\,dx}_{=\,1}.
\end{align*}
We substitute this integral into the formula for $h^2(f_i,g_i)$ and use $1-e^{-t}\le t$ for $t\ge0$ to obtain
\begin{align*}
h^2(f_i,g_i)
&=2\left\{1-\exp\left(-\frac{\|\theta_i-u_i\|_2^2}{8}\right)\right\}
\le \frac14\|\theta_i-u_i\|_2^2.
\end{align*}

We use this bound for each component pair in~\eqref{eq:likelihood-hellinger-component-bound}. The inequalities $\pi_i\le1$ and $\|\theta_i-u_i\|_2\le\|\theta_i-u_i\|_1$ then give a bound in terms of $D_u(\theta)$,
\begin{align*}
h^2(p_\vartheta,q_w)
&\le \frac14\sum_{i=1}^m\pi_i\|\theta_i-u_i\|_2^2
\le \frac14\sum_{i=1}^m\|\theta_i-u_i\|_1^2\le \frac14\left(\sum_{i=1}^m\|\theta_i-u_i\|_1\right)^2
= \frac14 D_u(\theta)^2,
\end{align*}
where the last equality follows from the definition of $D_u(\theta)$. Hence $h(p_\vartheta,q_w)\le D_u(\theta)/2$. To return to the distance $h(q_w,p_{G_*})$ in the weight fluctuation bound, we apply the triangle inequality with $p_\vartheta$ as the intermediate density,
\begin{align}
h(q_w,p_{G_*})
&\le h(p_\vartheta,p_{G_*})+h(p_\vartheta,q_w)
\le h(p_\vartheta,p_{G_*})+\frac12D_u(\theta).
\label{eq:likelihood-weight-distance-to-truth}
\end{align}

\medskip
\noindent\emph{Step 2. The two likelihood bounds on a common event.}\par
\noindent We prove~\eqref{eq:likelihood-cells} for every surjective assignment and~\eqref{eq:likelihood-truth} for every candidate mixture. The mean fluctuation bound holds on $\mathcal E_{\rm mean}^T\cap\mathcal E_T$, and the weight fluctuation bound holds on $\mathcal E_{\rm wt}$. We use their intersection,
\begin{equation}
\mathcal E_n
=\mathcal E_{\rm mean}^T\cap\mathcal E_T\cap\mathcal E_{\rm wt}.
\label{eq:likelihood-event}
\end{equation}
The first intersection has probability at least $1-\delta/2$, and $\mathcal E_{\rm wt}$ has probability at least $1-\delta/4$. The union bound gives $\mathbb P(\mathcal E_n)\ge1-3\delta/4\ge1-\delta$.

\noindent\emph{(i) Bound for a surjective assignment.}
Fix $k_*\le m\le k$, $(\pi,\theta)\in\Theta_m(a,b)$, and a surjection $c:\{1,\ldots,m\}\to\{1,\ldots,k_*\}$. Set $\vartheta=(m,\pi,\theta)$. On $\mathcal E_n$, we decompose the log-likelihood ratio through $q_w$ and apply the mean and weight bounds to the corresponding fluctuations. This gives
\begin{align}
\left|(P_n-P)\log\frac{p_\vartheta}{p_{G_*}}\right|
&\le \left|(P_n-P)\log\frac{p_\vartheta}{q_w}\right|
   + \left|(P_n-P)\log\frac{q_w}{p_{G_*}}\right| \notag\\
&\le
\underbrace{\frac{\eta_b\lambda_n}{2}\{D_u(\theta)+n^{-1}\}}
_{\text{mean bound in }\eqref{eq:likelihood-mean-uniform}}
+
\underbrace{B_b\{\tau_n h(q_w,p_{G_*})+\tau_n^2\}}
_{\text{weight bound in }\eqref{eq:likelihood-weight-uniform}}.
\label{eq:likelihood-assignment-decomposition}
\end{align}
By~\eqref{eq:likelihood-weight-distance-to-truth}, the Hellinger term in the weight bound satisfies
\begin{align}
B_b\tau_n h(q_w,p_{G_*})
&\le \frac{B_b\tau_n}{2}D_u(\theta)
   +B_b\tau_n h(p_\vartheta,p_{G_*}).
\label{eq:likelihood-weight-hellinger-displacement}
\end{align}
The first term involves the same displacement $D_u(\theta)$ as the mean bound. To combine their coefficients, we choose the tuning constant such that $B_b\tau_n\le\eta_b\lambda_n$. From~\eqref{eq:likelihood-tuning}, we have $\tau_n\le\sqrt{k+1}\sqrt{L_n/n}$ and $\lambda_n\ge A_{a,M,k,b}\sqrt{L_n/n}$. Thus a single choice that gives both the mean bound in~\eqref{eq:likelihood-mean-uniform} and the required bound on $B_b\tau_n$ is
\begin{align*}
A_{a,M,k,b}
&\ge \max\left\{\frac{2C_{\rm mean}}{\eta_b},
                 \frac{B_b\sqrt{k+1}}{\eta_b}\right\}.
\end{align*}
For the second term, the inequality $xy\le x^2/4+y^2$ with $x=h(p_\vartheta,p_{G_*})$ and $y=B_b\tau_n$ gives
\begin{align}
B_b\tau_n h(p_\vartheta,p_{G_*})
&\le \frac14h^2(p_\vartheta,p_{G_*})+B_b^2\tau_n^2.
\label{eq:likelihood-weight-hellinger-quadratic}
\end{align}
The bounds in~\eqref{eq:likelihood-weight-hellinger-displacement} and~\eqref{eq:likelihood-weight-hellinger-quadratic}, substituted into~\eqref{eq:likelihood-assignment-decomposition}, give
\begin{align*}
\left|(P_n-P)\log\frac{p_\vartheta}{p_{G_*}}\right|
&\le \eta_b\lambda_n\{D_u(\theta)+n^{-1}\}
+\frac14 h^2(p_\vartheta,p_{G_*})
+\underbrace{(B_b+B_b^2)}_{=:C_{k,b}}\tau_n^2,
\end{align*}
where we used $B_b\tau_n\le\eta_b\lambda_n$. Since $u_i=\theta_{c(i)}^*$, the displacement is $D_u(\theta)=\sum_{i=1}^m\|\theta_i-\theta_{c(i)}^*\|_1$. This proves~\eqref{eq:likelihood-cells}.

\noindent\emph{(ii) Bound for every candidate mixture.}
For~\eqref{eq:likelihood-truth}, we compare the candidate and true densities with the same reference density $\phi_d$. This is the density obtained when all component means are set to zero. The identity
\begin{align*}
\log\frac{p_\vartheta}{p_{G_*}}
&=\log\frac{p_\vartheta}{\phi_d}-\log\frac{p_{G_*}}{\phi_d}
\end{align*}
allows us to apply~\eqref{eq:likelihood-zero} twice on $\mathcal E_n$. The bound applies to every $\vartheta\in\Theta_{\le k}(a,b)$, including the true parameter $\vartheta_*\in\Theta_{\le k}(a,b)$, for which $p_{\vartheta_*}=p_{G_*}$. Hence
\begin{align*}
\left|(P_n-P)\log\frac{p_\vartheta}{p_{G_*}}\right|
&\le \left|(P_n-P)\log\frac{p_\vartheta}{\phi_d}\right|
    +\left|(P_n-P)\log\frac{p_{G_*}}{\phi_d}\right|\\
&\le \eta_b\lambda_n\{J(\vartheta)+n^{-1}\}
    +\eta_b\lambda_n\{J(\vartheta_*)+n^{-1}\}\\
&=\eta_b\lambda_n\{J(\vartheta)+J(\vartheta_*)+2/n\}.
\end{align*}
This proves~\eqref{eq:likelihood-truth} on the same event as~\eqref{eq:likelihood-cells}.

\medskip
\noindent\emph{Step 3. Choice of the tuning parameter.}\par
\noindent Under the sample size condition $n\ge C_1(1+a)^2L_n^2$, we show that $\lambda_n$ has order $\sqrt{L_n/n}$. In~\eqref{eq:likelihood-tuning}, the first term inside the braces is already $\sqrt{L_n/n}$. It suffices to bound the ratio of the second term to the first. This ratio is
\begin{align*}
\frac{(1+a+\sqrt{L_n})L_n/n}{\sqrt{L_n/n}}
&=(1+a)\sqrt{\frac{L_n}{n}}+\frac{L_n}{\sqrt n}.
\end{align*}
The sample size condition gives $\sqrt n\ge\sqrt{C_1}(1+a)L_n$. Since $L_n\ge1$ and $a\ge0$, the two terms satisfy
\begin{align*}
(1+a)\sqrt{\frac{L_n}{n}}
&\le \frac{1}{\sqrt{C_1L_n}}\le\frac{1}{\sqrt{C_1}},
\qquad
\frac{L_n}{\sqrt n}
\le \frac{1}{\sqrt{C_1}(1+a)}\le\frac{1}{\sqrt{C_1}}.
\end{align*}
It follows from~\eqref{eq:likelihood-tuning} that
\begin{align*}
A_{a,M,k,b}\sqrt{\frac{L_n}{n}}
\le \lambda_n
\le A_{a,M,k,b}\left(1+\frac{2}{\sqrt{C_1}}\right)
\sqrt{\frac{L_n}{n}}.
\end{align*}
Thus $\lambda_n\asymp_{a,M,k,b}\sqrt{L_n/n}$ under the stated sample size condition. The two likelihood inequalities~\eqref{eq:likelihood-truth} and~\eqref{eq:likelihood-cells} hold simultaneously on $\mathcal E_n$ with probability at least $1-\delta$, as asserted in Proposition~\ref{prop:likelihood}.

\subsection{Proof of Corollary~\ref{cor:likelihood-preliminary}}\label{proof:preliminary}
To prove the right-hand inequality in~\eqref{eq:likelihood-preliminary}, we need to bound $\mathrm{KL}(p_{G_*},p_{\widehat G_n})+(1-\eta_b)\lambda_n J(\widehat\vartheta)$ by $(1+\eta_b)\lambda_n J(\vartheta_*)+2\eta_b\lambda_n/n$. For the left-hand inequality, it suffices to show that $h^2(p_{\widehat G_n},p_{G_*})\le\mathrm{KL}(p_{G_*},p_{\widehat G_n})$, since $(1-\eta_b)\lambda_n J(\widehat\vartheta)\ge0$.

The proof proceeds in three steps. By definition, $\mathrm{KL}(p_{G_*},p_{\widehat G_n})$ is the expectation of $\log(p_{G_*}/p_{\widehat G_n})$ under the true density $p_{G_*}$. In Step~1, we verify that this expectation is finite. In Step~2, we bound the expectation by comparing it with the sample average of the same log-likelihood ratio. The optimality of $\widehat\vartheta$ gives an upper bound on the sample average, and the uniform likelihood bound in~\eqref{eq:likelihood-truth} controls the difference between the sample average and its expectation. We combine these bounds to obtain the right-hand inequality in~\eqref{eq:likelihood-preliminary}. In Step~3, we establish the left-hand inequality by showing that the KL divergence bounds the squared Hellinger distance from above.
\begin{proof}
Fix a realization in the event $\mathcal E_n$ of Proposition~\ref{prop:likelihood}, and let $\widehat\vartheta$ be any global minimizer over $\Theta_{\le k}(a,b)$. Recall that $g_\vartheta=\log(p_\vartheta/p_{G_*})$.

\medskip
\noindent\emph{Step 1. Integrability of the log-likelihood ratio.}\par
\noindent The expectation defining $\mathrm{KL}(p_{\vphantom{\widehat G_n}G_*},p_{\widehat G_n})$ is finite if $P|g_{\widehat\vartheta}|<\infty$. To verify this for every global minimizer, we derive an integrable bound on $|g_\vartheta|$ that holds throughout $\Theta_{\le k}(a,b)$. For each candidate $\vartheta$, the zero-reference case of the envelope bound in~\eqref{eq:likelihood-mean-envelope} gives
\begin{align*}
\left|\log\frac{p_\vartheta(x)}{\phi_d(x)}\right|
&\le J(\vartheta)(\|x\|_\infty+a).
\end{align*}
The true parameter also belongs to $\Theta_{\le k}(a,b)$ because $k_*<k$, $\pi_j^*\ge c_\pi\ge b$, and $\theta_j^*\in[-a,a]^d$. We then apply the same bound to the true density. With $\phi_d$ as the common reference, we obtain
\begin{align*}
|g_\vartheta(x)|
&=\left|\log\frac{p_\vartheta(x)}{\phi_d(x)}
       -\log\frac{p_{G_*}(x)}{\phi_d(x)}\right|\le \{J(\vartheta)+J(\vartheta_*)\}(\|x\|_\infty+a)
\le 2kad(\|x\|_\infty+a).
\end{align*}
The last inequality follows since each parameter has at most $k$ means and each mean has $\ell_1$ norm at most $ad$. Since $2kad$ and $a$ are constants, the preceding bound has finite expectation under the true mixture if $P\|X\|_\infty<\infty$. To check this condition, we use $\|X\|_\infty\le\|X\|_2$ and compute the second moment of $\|X\|_2$.

Conditional on component $j$ of the true mixture, $X$ has the same distribution as $\theta_j^*+Z$, where $Z\sim\mathcal{N}(0,I_d)$. The cross term in the squared norm has expectation zero because $\mathbb E Z=0$. Each coordinate of $Z$ has second moment one, giving $\mathbb E\|Z\|_2^2=d$. The second moment within component $j$ is thus
\begin{align*}
\mathbb E\|\theta_j^*+Z\|_2^2
&=\|\theta_j^*\|_2^2
  +2(\theta_j^*)^\top\mathbb E Z
  +\mathbb E\|Z\|_2^2=\|\theta_j^*\|_2^2+d.
\end{align*}
The true mixture selects component $j$ with probability $\pi_j^*$. We average the component second moments with these weights to obtain
\begin{align*}
P\|X\|_2^2
&=\sum_{j=1}^{k_*}\pi_j^*
  \bigl(\|\theta_j^*\|_2^2+d\bigr)
\le d+M^2,
\end{align*}
where the inequality uses $\|\theta_j^*\|_2\le M$ for each $j$ and $\sum_{j=1}^{k_*}\pi_j^*=1$.

We return to the first moment of $\|X\|_\infty$ that appears in the bound on $|g_\vartheta|$. The comparison of norms and the Cauchy--Schwarz inequality give
\begin{align*}
P\|X\|_\infty
&\le P\|X\|_2
\le \bigl(P\|X\|_2^2\bigr)^{1/2}
\le \sqrt{d+M^2}.
\end{align*}
We can then take expectations in the bound on $|g_\vartheta(x)|$ to obtain
\begin{align*}
P|g_\vartheta|
&\le 2kad\bigl(P\|X\|_\infty+a\bigr)
\le 2kad\bigl(\sqrt{d+M^2}+a\bigr)<\infty.
\end{align*}
Because $\widehat\vartheta\in\Theta_{\le k}(a,b)$, the preceding bound gives $P|g_{\widehat\vartheta}|<\infty$. The KL divergence from the true density to the fitted density is thus finite and can be written as
\begin{align*}
\mathrm{KL}(p_{\vphantom{\widehat G_n}G_*},p_{\widehat G_n})
&=P\log\frac{p_{\vphantom{\widehat G_n}G_*}}{p_{\widehat G_n}}
=-Pg_{\widehat\vartheta}.
\end{align*}

\medskip
\noindent\emph{Step 2. From empirical optimality to the penalized KL bound.}\par
\noindent The optimality of $\widehat\vartheta$ gives a bound on the sample average $-P_ng_{\widehat\vartheta}$. To use this bound for the expectation obtained in Step~1, we write
\begin{align*}
\mathrm{KL}(p_{\vphantom{\widehat G_n}G_*},p_{\widehat G_n})
&=\underbrace{-P_ng_{\widehat\vartheta}}_{\text{empirical loss}}
 +\underbrace{(P_n-P)g_{\widehat\vartheta}}_{\text{likelihood fluctuation}}.
\end{align*}
For the first term, we compare the penalized objective at $\widehat\vartheta$ with its value at the feasible true parameter $\vartheta_*$. Global minimality gives
\begin{align*}
-P_n\log p_{\widehat G_n}+\lambda_nJ(\widehat\vartheta)
&\le -P_n\log p_{\vphantom{\widehat G_n}G_*}+\lambda_nJ(\vartheta_*).
\end{align*}
Since $g_{\widehat\vartheta}=\log(p_{\widehat G_n}/p_{\vphantom{\widehat G_n}G_*})$, this inequality is equivalent to
\begin{align}
-P_ng_{\widehat\vartheta}
&\le \lambda_n\{J(\vartheta_*)-J(\widehat\vartheta)\}.
\label{eq:likelihood-preliminary-empirical}
\end{align}
For the second term, the uniform likelihood bound in~\eqref{eq:likelihood-truth} holds on $\mathcal E_n$ for every candidate mixture. Its application at $\widehat\vartheta$ gives
\begin{align}
\bigl|(P_n-P)g_{\widehat\vartheta}\bigr|
&\le \eta_b\lambda_n
\{J(\widehat\vartheta)+J(\vartheta_*)+2n^{-1}\}.
\label{eq:likelihood-preliminary-fluctuation}
\end{align}
The empirical bound in~\eqref{eq:likelihood-preliminary-empirical} and the fluctuation bound in~\eqref{eq:likelihood-preliminary-fluctuation} yield
\begin{align*}
\mathrm{KL}(p_{\vphantom{\widehat G_n}G_*},p_{\widehat G_n})
&\le \lambda_n\{J(\vartheta_*)-J(\widehat\vartheta)\}
 +\eta_b\lambda_n\{J(\widehat\vartheta)+J(\vartheta_*)+2n^{-1}\}\\
&=(1+\eta_b)\lambda_nJ(\vartheta_*)
 -(1-\eta_b)\lambda_nJ(\widehat\vartheta)
 +\frac{2\eta_b\lambda_n}{n}.
\end{align*}
We move the fitted penalty to the left to obtain the right-hand inequality in~\eqref{eq:likelihood-preliminary},
\begin{align}
\mathrm{KL}(p_{\vphantom{\widehat G_n}G_*},p_{\widehat G_n})
 +(1-\eta_b)\lambda_nJ(\widehat\vartheta)
&\le (1+\eta_b)\lambda_nJ(\vartheta_*)
 +\frac{2\eta_b\lambda_n}{n}.
\label{eq:proof-preliminary-kl}
\end{align}

\medskip
\noindent\emph{Step 3. From KL divergence to squared Hellinger distance.}\par
\noindent For the left-hand inequality in~\eqref{eq:likelihood-preliminary}, it suffices to bound $h^2(p_{\widehat G_n},p_{\vphantom{\widehat G_n}G_*})$ by $\mathrm{KL}(p_{\vphantom{\widehat G_n}G_*},p_{\widehat G_n})$, since $(1-\eta_b)\lambda_nJ(\widehat\vartheta)\ge0$. Under our normalization, $h^2(p,q)=2-2\int_{\mathbb R^d}\sqrt{p(x)q(x)}\,dx$. To recover this expression from the KL divergence, we use $\log\sqrt t\le\sqrt t-1$, which gives $-\log t\ge2(1-\sqrt t)$ for $t>0$. We apply this identity with $t=q(x)/p(x)$ and integration against $p(x)$ to obtain:
\begin{align}
\mathrm{KL}(p,q)
&=\int_{\mathbb R^d}p(x)\left\{-\log\frac{q(x)}{p(x)}\right\}\,dx \ge 2\int_{\mathbb R^d}p(x)\,dx
    -2\int_{\mathbb R^d}\sqrt{p(x)q(x)}\,dx
=h^2(p,q).
\label{eq:hellinger-kl-comparison}
\end{align}
We apply the comparison in~\eqref{eq:hellinger-kl-comparison} with $p=p_{\vphantom{\widehat G_n}G_*}$ and $q=p_{\widehat G_n}$. By symmetry of the Hellinger distance,
\begin{align*}
h^2(p_{\widehat G_n},p_{\vphantom{\widehat G_n}G_*})
&\le \mathrm{KL}(p_{\vphantom{\widehat G_n}G_*},p_{\widehat G_n})\le \mathrm{KL}(p_{\vphantom{\widehat G_n}G_*},p_{\widehat G_n})
 +(1-\eta_b)\lambda_nJ(\widehat\vartheta).
\end{align*}
This gives the left-hand inequality in~\eqref{eq:likelihood-preliminary}.

Under the sparsity assumption~\ref{ass:truth} , each true mean has at most $s$ nonzero coordinates. Cauchy--Schwarz on its support gives the following bound on the true penalty in~\eqref{eq:proof-preliminary-kl},
\begin{align*}
J(\vartheta_*)
=\sum_{j=1}^{k_*}\|\theta_j^*\|_1
&\le \sqrt{s}\sum_{j=1}^{k_*}\|\theta_j^*\|_2
\le k_*M\sqrt{s}.
\end{align*}
The first inequality follows from Cauchy--Schwarz on the support of each $\theta_j^*$, since this support contains at most $s$ coordinates and hence $\|\theta_j^*\|_1\le\sqrt{s}\|\theta_j^*\|_2$. The second inequality follows from $\|\theta_j^*\|_2\le M$ for every $j=1,\ldots,k_*$. Because $\widehat\vartheta$ was arbitrary on $\mathcal E_n$, both inequalities in~\eqref{eq:likelihood-preliminary} hold on this event for every global minimizer. This completes the proof of Corollary~\ref{cor:likelihood-preliminary}.
\end{proof}
\section{Penalty Comparisons and Statistical Recovery}\label{app:estimation}
In this appendix, we prove the density and mixing-measure bounds using the preliminary density bound established in Appendix~\ref{app:likelihood}. On $\mathcal E_n$, this bound gives $h^2(p_{\widehat G_n},p_{\vphantom{\widehat G_n}G_*})\le B_n$. If $B_n\le\varepsilon_{\rm id}^2$, Corollary~\ref{lem:local-inverse} ensures that every true cell contains a fitted mean, which allows us to apply the cell likelihood inequality in~\eqref{eq:likelihood-cells}. In the optimality inequality, we bound the displacement term from this likelihood inequality together with the difference between the true and fitted penalties. The resulting density bound then gives the cell-based recovery bounds through the local inverse inequalities. For the Wasserstein bound uniform over component separation, we use the preliminary density bound to apply Lemma~\ref{lem:escape} and place the fitted and true supports in a common ball. On that ball, the uniform inverse inequality in Proposition~\ref{prop:separation-inverse} converts the same preliminary Hellinger bound into a Wasserstein bound.

\subsection{Proof of Lemma~\ref{lem:upper-penalty}}\label{proof:upper-penalty}
We prove the inequality in~\eqref{eq:upper-penalty} by separating the contributions from coordinates inside and outside the support $T_j$ of each true mean. Outside $T_j$, the true coordinate is zero, and the penalty difference and the displacement term combine to give the negative penalty term on the right-hand side. On $T_j$, we bound the contribution of each coordinate by the corresponding barycenter error. The proof of this coordinate bound uses the triangle inequality in a singleton cell and the lower bound on the fitted weights in a cell with several fitted means. By summing the coordinate bounds over the true supports and applying Cauchy--Schwarz, we obtain the remaining term in the inequality in~\eqref{eq:upper-penalty}.

Fix $\vartheta$, a surjective assignment $c$, and $0\le\eta\le\eta_b$ as in Lemma~\ref{lem:upper-penalty}. Each fitted component belongs to exactly one cell $I_j$. Grouping the fitted components by cell and expanding the $\ell_1$ norms over coordinates gives
\begin{align}
J(\vartheta_*)-J(\vartheta)
+\eta\sum_{j=1}^{k_*}\sum_{i\in I_j}\|\theta_i-\theta_j^*\|_1
&=\sum_{j=1}^{k_*}\sum_{\ell=1}^d L_{j\ell},
\label{eq:penalty-coordinate-decomposition}
\end{align}
where $L_{j\ell}
=|\theta_{j\ell}^*|-\sum_{i\in I_j}|\theta_{i\ell}|
+\eta\sum_{i\in I_j}|\theta_{i\ell}-\theta_{j\ell}^*|.$

\medskip
\noindent\emph{Step 1. Compute the contribution outside the true supports.}\par
\noindent For $\ell\notin T_j$, the true coordinate $\theta_{j\ell}^*$ is zero. The fitted penalty and the displacement term then involve the same sum $\sum_{i\in I_j}|\theta_{i\ell}|$, with coefficients $-1$ and $\eta$, respectively. Summing their combined contribution gives
\begin{align}
\sum_{j=1}^{k_*}\sum_{\ell\notin T_j}L_{j\ell}
&=-(1-\eta)\sum_{j=1}^{k_*}\sum_{\ell\notin T_j}
\sum_{i\in I_j}|\theta_{i\ell}| =-(1-\eta)\sum_{j=1}^{k_*}\sum_{i\in I_j}
\|(\theta_i)_{T_j^c}\|_1.
\label{eq:proof-inactive-penalty}
\end{align}
This is the negative penalty term in the inequality in~\eqref{eq:upper-penalty}. It remains to bound the sum of $L_{j\ell}$ over $\ell\in T_j$.

\medskip
\noindent\emph{Step 2. Bound the contribution of a single active coordinate.}\par
\noindent Fix a cell $I_j$ and a coordinate $\ell\in T_j$. Recall that $w_j=\sum_{i\in I_j}\pi_i$ and $\bar\theta_{j\ell}=w_j^{-1}\sum_{i\in I_j}\pi_i\theta_{i\ell}$. Since $(B_j)_\ell=w_j(\bar\theta_{j\ell}-\theta_{j\ell}^*)$, we seek a bound on $L_{j\ell}$ in terms of the barycenter error. We show that
\begin{align}
L_{j\ell}
&\le (1+\eta k)|\theta_{j\ell}^*-\bar\theta_{j\ell}|.
\label{eq:barycenter-scalar-bound}
\end{align}

If $I_j=\{i\}$, the fitted coordinate $\theta_{i\ell}$ equals $\bar\theta_{j\ell}$. Writing $\theta_{j\ell}^*=(\theta_{j\ell}^*-\theta_{i\ell})+\theta_{i\ell}$ gives $|\theta_{j\ell}^*|\le|\theta_{j\ell}^*-\theta_{i\ell}|+|\theta_{i\ell}|$ by the triangle inequality. Substituting this bound into the penalty difference gives
\begin{align*}
L_{j\ell}
&=\underbrace{|\theta_{j\ell}^*|-|\theta_{i\ell}|}_{\le\,|\theta_{j\ell}^*-\theta_{i\ell}|}
+\eta|\theta_{j\ell}^*-\theta_{i\ell}| \le (1+\eta)|\theta_{j\ell}^*-\bar\theta_{j\ell}|.
\end{align*}
This proves the bound in~\eqref{eq:barycenter-scalar-bound} for a singleton cell, since $k\ge1$.

Suppose $|I_j|\ge2$. To combine the displacement term with the fitted penalty, we use $|\theta_{i\ell}-\theta_{j\ell}^*|\le|\theta_{i\ell}|+|\theta_{j\ell}^*|$ for each $i\in I_j$. Substituting this inequality into the displacement term gives
\begin{align*}
L_{j\ell}
&= |\theta_{j\ell}^*|-\sum_{i\in I_j}|\theta_{i\ell}|
   +\eta\sum_{i\in I_j}|\theta_{i\ell}-\theta_{j\ell}^*|\\
&\le |\theta_{j\ell}^*|-\sum_{i\in I_j}|\theta_{i\ell}|
   +\eta\sum_{i\in I_j}|\theta_{i\ell}|
   +\eta\underbrace{\sum_{i\in I_j}|\theta_{j\ell}^*|}_{=\,|I_j|\,|\theta_{j\ell}^*|}\\
&= (1+\eta|I_j|)|\theta_{j\ell}^*|
   -(1-\eta)\sum_{i\in I_j}|\theta_{i\ell}|.
\end{align*}
The bound in~\eqref{eq:barycenter-scalar-bound} involves the difference between the true coordinate and the cell barycenter. To bound $L_{jl}$ through this difference, we write $\theta_{j\ell}^*=(\theta_{j\ell}^*-\bar\theta_{j\ell})+\bar\theta_{j\ell}$ and apply the triangle inequality in the preceding bound. This gives
\begin{align*}
L_{j\ell}
&\le (1+\eta|I_j|)|\theta_{j\ell}^*-\bar\theta_{j\ell}|
+\underbrace{\left\{(1+\eta|I_j|)|\bar\theta_{j\ell}|
-(1-\eta)\sum_{i\in I_j}|\theta_{i\ell}|\right\}}_{\text{remainder}}.
\end{align*}
Since $|I_j|\le k$, the first term is already bounded by the right-hand side of~\eqref{eq:barycenter-scalar-bound}. It remains to show that the remainder is nonpositive, or equivalently, that

\begin{equation}
    (1+\eta|I_j|)|\bar\theta_{j\ell}|
\le (1-\eta)\sum_{i\in I_j}|\theta_{i\ell}|.
\label{app:remainder_bound}
\end{equation}

\noindent To prove this inequality, we first show that the coefficient of each term $|\theta_{i\ell}|$ that contributes to the left-hand side is at most $1-\eta$. Fix $i\in I_j$. Since $|I_j|\ge2$, the cell contains at least one fitted component other than $i$. Every fitted component has weight at least $b$, which gives
\begin{align*}
w_j-\pi_i
&=\sum_{i'\in I_j\setminus\{i\}}\pi_{i'}\ge b.
\end{align*}
Dividing by $w_j$ and using $w_j\le1$, we obtain $\pi_i/w_j\le 1-b/w_j\le 1-b$. With $|I_j|\le k$, the coefficient of each $|\theta_{i\ell}|$ consequently satisfies
\begin{align*}
(1+\eta|I_j|)\frac{\pi_i}{w_j}
&\le (1+\eta k)(1-b)\le 1-b+\eta k
\le 1-\eta,
\end{align*}
where the last inequality uses $\eta(k+1)\le b/4$. Applying the triangle inequality to the weighted mean $|\bar\theta_{j\ell}|$ and using this coefficient bound yields
\begin{align*}
(1+\eta|I_j|)|\bar\theta_{j\ell}|
&=(1+\eta|I_j|)\left|\sum_{i\in I_j}\frac{\pi_i}{w_j}\theta_{i\ell}\right|\le \sum_{i\in I_j}\underbrace{(1+\eta|I_j|)\frac{\pi_i}{w_j}}_{\le\,1-\eta}|\theta_{i\ell}|
\le (1-\eta)\sum_{i\in I_j}|\theta_{i\ell}|.
\end{align*}
This proves~\eqref{app:remainder_bound}, which shows that the remainder in the upper bound on $L_{j\ell}$ is nonpositive. Since $|I_j|\le k$, we obtain
\begin{align*}
L_{j\ell}
&\le (1+\eta|I_j|)|\theta_{j\ell}^*-\bar\theta_{j\ell}|\le (1+\eta k)|\theta_{j\ell}^*-\bar\theta_{j\ell}|.
\end{align*}
As a result, the coordinate bound holds in both cases for every $\ell\in T_j$.

\medskip
\noindent\emph{Step 3. Sum over coordinates and cells.}\par
\noindent To complete the proof of the penalty inequality in~\eqref{eq:upper-penalty}, it remains to bound the total contribution from the true supports. Step~2 bounds each $L_{j\ell}$ on $T_j$ by a multiple of $|\bar\theta_{j\ell}-\theta_{j\ell}^*|$. We first sum these coordinate errors within cell $j$ and then combine the resulting bounds over all cells.

Recall that $B_j$ is the sum of the fitted displacements in cell $j$, weighted by their mixing proportions. From the definitions of $w_j$ and $\bar\theta_j$, $B_j=\sum_{i\in I_j}\pi_i(\theta_i-\theta_j^*)
=w_j(\bar\theta_j-\theta_j^*).$ Each coordinate error in the bound from Step~2 thus equals $|(B_j)_\ell|/w_j$. Summing the coordinate bound in~\eqref{eq:barycenter-scalar-bound} over $\ell\in T_j$, we obtain:
\begin{equation}
\begin{aligned}
\sum_{\ell\in T_j}L_{j\ell}
&\le (1+\eta k)\sum_{\ell\in T_j}|\bar\theta_{j\ell}-\theta_{j\ell}^*|
=\frac{1+\eta k}{w_j}\sum_{\ell\in T_j}|(B_j)_\ell|
\overset{\text{\tiny Cauchy--Schwarz}}{\le}
\frac{1+\eta k}{w_j}\sqrt{|T_j|}\,\|B_j\|_2.
\end{aligned}
\label{trang1}
\end{equation}
Because $I_j$ contains at least one fitted component of weight at least $b$, its total weight satisfies $w_j\ge b$. Substituting this condition into~\eqref{trang1} and summing over $j$ yields
\begin{align*}
\sum_{j=1}^{k_*}\sum_{\ell\in T_j}L_{j\ell}
&\le \frac{1+\eta k}{b}\sum_{j=1}^{k_*}\sqrt{|T_j|}\,\|B_j\|_2\overset{\text{\tiny Cauchy--Schwarz}}{\le}
\frac{1+\eta k}{b}
\underbrace{\left(\sum_{j=1}^{k_*}|T_j|\right)^{1/2}}_{=\sqrt{S_*}}
\left(\sum_{j=1}^{k_*}\|B_j\|_2^2\right)^{1/2}.
\end{align*}

The decomposition in~\eqref{eq:penalty-coordinate-decomposition} includes both the coordinates in $T_j$ and those outside $T_j$. Adding the contribution outside the true supports from the equation~\eqref{eq:proof-inactive-penalty} to the bound just derived gives
\begin{align*}
&J(\vartheta_*)-J(\vartheta)+\eta\sum_{j=1}^{k_*}\sum_{i\in I_j}\|\theta_i-\theta_j^*\|_1\le \frac{1+\eta k}{b}\sqrt{S_*}
\left(\sum_{j=1}^{k_*}\|B_j\|_2^2\right)^{1/2}
-(1-\eta)\sum_{j=1}^{k_*}\sum_{i\in I_j}\|(\theta_i)_{T_j^c}\|_1.
\end{align*}
This proves the penalty inequality in~\eqref{eq:upper-penalty}.

\subsection{Kullback--Leibler Divergence of the Fitted Density}\label{proof:transfer}

In the following lemma, we use the penalty comparison in Lemma~\ref{lem:upper-penalty} and the cell likelihood bound in~\eqref{eq:likelihood-cells} to bound the Kullback--Leibler divergence between the true and fitted densities.

\begin{lemma}[Kullback--Leibler divergence bound]
\label{lem:deterministic-transfer}
On the event $\mathcal E_n$, let $\widehat\vartheta$ be any global minimizer for which $\widehat I_j\ne\varnothing$ for every $j=1,\ldots,k_*$. Suppose that, for some $C_B>0$,
\begin{equation}\label{eq:inverse-input}
D_B\le C_B h(p_{\widehat G_n},p_{\vphantom{\widehat G_n}G_*}).
\end{equation}
Let $\kappa_b=(1+\eta_b k)/b$, and let $C_{\rm wt}$ be the coefficient of $\tau_n^2$ in the cell likelihood bound in~\eqref{eq:likelihood-cells}. Then
\begin{equation}\label{eq:transfer-explicit}
\frac12\mathrm{KL}(p_{\vphantom{\widehat G_n}G_*},p_{\widehat G_n})
+(1-\eta_b)\lambda_n
\sum_{j=1}^{k_*}\sum_{i\in\widehat I_j}\|(\widehat\theta_i)_{T_j^c}\|_1
\le \kappa_b^2\lambda_n^2 C_B^2 S_*
+C_{\rm wt}\tau_n^2+\frac{\eta_b\lambda_n}{n}.
\end{equation}
Consequently, there is a constant $C>0$ depending only on $b$ and $C_{\rm wt}$ such that
\begin{equation}\label{eq:common-estimation-bound}
\mathrm{KL}(p_{\vphantom{\widehat G_n}G_*},p_{\widehat G_n})
\le C\left(\tau_n^2+\frac{\lambda_n}{n}+\lambda_n^2 C_B^2 S_*\right).
\end{equation}
\end{lemma}

\begin{proof}
Recall that $g_{\widehat\vartheta}=\log(p_{\widehat G_n}/p_{\vphantom{\widehat G_n}G_*})$. Since the Kullback--Leibler divergence equals $-Pg_{\widehat\vartheta}$, we write
\[
\mathrm{KL}(p_{\vphantom{\widehat G_n}G_*},p_{\widehat G_n})
=
\underbrace{-P_n g_{\widehat\vartheta}}_{\text{empirical loss}}
+
\underbrace{(P_n-P)g_{\widehat\vartheta}}_{\text{likelihood fluctuation}}.
\]
In Step~1, we use the optimality of $\widehat\vartheta$ to bound the empirical loss in terms of the penalty difference $J(\vartheta_*)-J(\widehat\vartheta)$. In Step~2, we bound the fluctuation by the cell likelihood inequality in~\eqref{eq:likelihood-cells}. Adding the two bounds allows us to apply Lemma~\ref{lem:upper-penalty} to the penalty difference and the sum of fitted mean displacements. We then use the barycenter bound in~\eqref{eq:inverse-input} to derive the divergence bound.

\medskip
\noindent\emph{Step 1. Bound the empirical loss.}\par
\noindent To bound $-P_n g_{\widehat\vartheta}$, we compare the penalized objective at $\widehat\vartheta$ with its value at the true parameter $\vartheta_*$. Since $\widehat\vartheta$ is a global minimizer and $\vartheta_*$ is feasible, the optimality inequality in~\eqref{eq:likelihood-preliminary-empirical} gives
\[
-P_n g_{\widehat\vartheta}
\le \lambda_n\{J(\vartheta_*)-J(\widehat\vartheta)\}.
\]

\medskip
\noindent\emph{Step 2. Derive the KL divergence bound.}\par
\noindent Since every true cell contains a fitted mean, the nearest-center assignment is surjective. On $\mathcal E_n$, we can therefore apply the cell likelihood bound in~\eqref{eq:likelihood-cells} to the fluctuation $(P_n-P)g_{\widehat\vartheta}$. Adding this bound to the empirical loss bound from Step~1 gives
\[
\begin{aligned}
&\mathrm{KL}(p_{\vphantom{\widehat G_n}G_*},p_{\widehat G_n})\\
&\quad\le \lambda_n\left\{
J(\vartheta_*)-J(\widehat\vartheta)
+\eta_b\sum_{j=1}^{k_*}\sum_{i\in\widehat I_j}
\|\widehat\theta_i-\theta_j^*\|_1
\right\}\\
&\qquad+\frac14 h^2(p_{\widehat G_n},p_{\vphantom{\widehat G_n}G_*})
+C_{\rm wt}\tau_n^2+\frac{\eta_b\lambda_n}{n}
\qquad \text{(by Step~1 and the bound in~\eqref{eq:likelihood-cells})}\\
&\quad\le \kappa_b\lambda_n C_B\sqrt{S_*}\,
h(p_{\widehat G_n},p_{\vphantom{\widehat G_n}G_*})
-(1-\eta_b)\lambda_n\sum_{j=1}^{k_*}\sum_{i\in\widehat I_j}
\|(\widehat\theta_i)_{T_j^c}\|_1\\
&\qquad+\frac14 h^2(p_{\widehat G_n},p_{\vphantom{\widehat G_n}G_*})
+C_{\rm wt}\tau_n^2+\frac{\eta_b\lambda_n}{n}.
\qquad \text{(by Lemma~\ref{lem:upper-penalty} and the bound in~\eqref{eq:inverse-input})}
\end{aligned}
\]
By the Hellinger comparison in~\eqref{eq:hellinger-kl-comparison}, $\tfrac14 h^2(p_{\widehat G_n},p_{\vphantom{\widehat G_n}G_*})
\le \tfrac14\mathrm{KL}(p_{\vphantom{\widehat G_n}G_*},p_{\widehat G_n})
$. Therefore:
\begin{equation}\label{eq:supported-basic}
\begin{aligned}
&\frac34\mathrm{KL}(p_{\vphantom{\widehat G_n}G_*},p_{\widehat G_n})
+(1-\eta_b)\lambda_n
\sum_{j=1}^{k_*}\sum_{i\in\widehat I_j}
\|(\widehat\theta_i)_{T_j^c}\|_1 \le
\kappa_b\lambda_n C_B\sqrt{S_*}\,
h(p_{\widehat G_n},p_{\vphantom{\widehat G_n}G_*})
+C_{\rm wt}\tau_n^2+\frac{\eta_b\lambda_n}{n}.
\end{aligned}
\end{equation}
For the remaining Hellinger term, we have
\[
\begin{aligned}
&\kappa_b\lambda_n C_B\sqrt{S_*}\,
h(p_{\widehat G_n},p_{\vphantom{\widehat G_n}G_*})\\
&\quad\le \kappa_b^2\lambda_n^2 C_B^2 S_*
+\frac14 h^2(p_{\widehat G_n},p_{\vphantom{\widehat G_n}G_*})
\qquad \text{(by Young's inequality $xy\le x^2+y^2/4$)}\\
&\quad\le \kappa_b^2\lambda_n^2 C_B^2 S_*
+\frac14\mathrm{KL}(p_{\vphantom{\widehat G_n}G_*},p_{\widehat G_n})
\qquad \text{(by the Hellinger comparison in~\eqref{eq:hellinger-kl-comparison})}.
\end{aligned}
\]
Substituting this bound into~\eqref{eq:supported-basic} and subtracting one quarter of the divergence from both sides gives the penalized bound in~\eqref{eq:transfer-explicit}. The penalty on the fitted coordinates outside the true supports is nonnegative. Dropping it from~\eqref{eq:transfer-explicit} and multiplying by two gives
\[
\mathrm{KL}(p_{\vphantom{\widehat G_n}G_*},p_{\widehat G_n})
\le 2\kappa_b^2\lambda_n^2 C_B^2 S_*
+2C_{\rm wt}\tau_n^2+\frac{2\eta_b\lambda_n}{n}.
\]
Since $\eta_b=b/\{4(k+1)\}\le1$ and $\kappa_b=(1+\eta_b k)/b\le b^{-1}+1/4$, each of the three coefficients is bounded by $C=2\max\{(b^{-1}+1/4)^2,C_{\rm wt},1\}$. This gives the KL divergence bound in~\eqref{eq:common-estimation-bound}.
\end{proof}
\subsection{Proof of Theorem~\ref{thm:density}}\label{proof:density}
\begin{proof}
Fix a sample in $\mathcal E_n$ and let $\widehat\vartheta$ be any global minimizer. To apply Lemma~\ref{lem:deterministic-transfer}, we need to show that every true cell contains a fitted mean and that $D_B\le C_B h(p_{\widehat G_n},p_{\vphantom{\widehat G_n}G_*})$ for some $C_B>0$. In Step~1, we obtain both properties from the preliminary density bound and Corollary~\ref{lem:local-inverse}. In Step~2, we apply the lemma to bound the density error and use this bound to control the Wasserstein distance. Step~3 establishes the rates under the additional sample-size condition.

\medskip
\noindent\emph{Step 1. Verify the cell conditions for the fitted mixture.}\par
\noindent Corollary~\ref{lem:local-inverse} gives nonempty cells and the required bound on $D_B$ once the fitted density satisfies the Hellinger condition in~\eqref{eq:explicit-cell-entry}. To check this condition, we use the preliminary bound $h^2(p_{\widehat G_n},p_{\vphantom{\widehat G_n}G_*})\le B_n$ from Corollary~\ref{cor:likelihood-preliminary}, which holds on $\mathcal E_n$. The hypothesis $B_n\le\varepsilon_{\rm id}^2$ then gives
\[
h(p_{\widehat G_n},p_{\vphantom{\widehat G_n}G_*})\le\sqrt{B_n}\le\varepsilon_{\rm id}.
\]
With $\rho=1/8$, Corollary~\ref{lem:local-inverse} therefore gives $\widehat I_j\ne\varnothing$ for every $j=1,\ldots,k_*$ and
\[
D_B\le C_B h(p_{\widehat G_n},p_{\vphantom{\widehat G_n}G_*}),
\]
where $C_B$ depends only on $(k,M,b,c_\pi,\Delta_{\rm sep})$. The hypotheses of Lemma~\ref{lem:deterministic-transfer} are thus satisfied, so we can apply the lemma in the next step.

\medskip
\noindent\emph{Step 2. Bound the density error and the Wasserstein distance.}\par
\noindent We first bound the Kullback--Leibler divergence between the true and fitted densities. This also bounds their squared Hellinger distance, which we use below to control $W_2(\widehat G_n,G_*)$. Applying Lemma~\ref{lem:deterministic-transfer} and using the definition of $R_n$ in~\eqref{eq:fixed-risk}, we obtain
\[
\mathrm{KL}(p_{\vphantom{\widehat G_n}G_*},p_{\widehat G_n})\le C\left(\tau_n^2+\frac{\lambda_n}{n}+\lambda_n^2 C_B^2 S_*\right)\le C'R_n,
\]
where the first inequality is~\eqref{eq:common-estimation-bound} and $C'=C\max\{1,C_B^2\}$. For fixed $(k,M,b,c_\pi,\Delta_{\rm sep})$, this constant is independent of $(n,d,s)$. The Hellinger comparison in~\eqref{eq:hellinger-kl-comparison} now gives
$
h^2(p_{\widehat G_n},p_{\vphantom{\widehat G_n}G_*})\le\mathrm{KL}(p_{\vphantom{\widehat G_n}G_*},p_{\widehat G_n})\le C'R_n,
$
which proves~\eqref{eq:main-density}. 

To bound the Wasserstein distance between the mixing measures, we use the inverse inequality in~\eqref{eq:inverse}, which applies under the Hellinger condition verified in Step~1. Substituting $h(p_{\widehat G_n},p_{\vphantom{\widehat G_n}G_*})\le(C'R_n)^{1/2}$ gives
$
W_2^2(\widehat G_n,G_*)\le C_W h(p_{\widehat G_n},p_{\vphantom{\widehat G_n}G_*})\le C_W(C'R_n)^{1/2}.
$
Taking square roots yields $W_2(\widehat G_n,G_*)\le C_W^{1/2}(C')^{1/4}R_n^{1/4}$, as claimed in~\eqref{eq:main-wasserstein}. Both conclusions hold for every global minimizer on $\mathcal E_n$.

\medskip
\noindent\emph{Step 3. Derive the rates under the sample-size condition.}\par
\noindent The squared Hellinger and Wasserstein distance bounds in Step~2 depend on $R_n$ and $R_n^{1/4}$, respectively. Therefore, in order to prove~\eqref{eq:standard-rates}, it suffices to show that $R_n\le CsL_n/n$. Recall from~\eqref{eq:fixed-risk} that $R_n=\tau_n^2+\frac{\lambda_n}{n}+\lambda_n^2S_*$. To bound the second and third terms that involve $\lambda_n$ in this expression of $R_n$, recall that the choice of tuning parameter $\lambda_n$ in~\eqref{eq:likelihood-tuning} is proportional to 
\[
\sqrt{\frac{L_n}{n}}+(1+a+\sqrt{L_n})\frac{L_n}{n}.
\]
We show that the sample-size condition makes the second summand at most a constant multiple of $\sqrt{L_n/n}$. Indeed, dividing by $\sqrt{L_n/n}$ and using $n\ge C_1(1+a)^2L_n^2$ gives
\[
\frac{(1+a+\sqrt{L_n})L_n/n}{\sqrt{L_n/n}}=(1+a)\sqrt{\frac{L_n}{n}}+\frac{L_n}{\sqrt n}\le\frac{1}{\sqrt{C_1L_n}}+\frac{1}{\sqrt{C_1}(1+a)}\le\frac{2}{\sqrt{C_1}},
\]
where the last inequality uses $L_n\ge1$ and $a\ge0$. Substituting this estimate into~\eqref{eq:likelihood-tuning} yields $\lambda_n\le C\sqrt{L_n/n}$. This also gives $\lambda_n/n\le CL_n/n$, since $nL_n\ge1$. It remains to bound $\tau_n^2$. Recall from~\eqref{eq:likelihood-tuning} that $L_n=\log(C_0n^6kd/\delta)$. Since $n,k,d\ge1$ and $0<\delta<1$, both $C_0kn$ and $C_0/\delta$ are at most $C_0n^6kd/\delta$. Hence
\[
\tau_n^2=\frac{k\log(C_0kn)+\log(C_0/\delta)}{n}\le\frac{(k+1)L_n}{n}.
\]

Applying the bounds on $\tau_n^2$, $\lambda_n/n$, and $\lambda_n^2$ to the three terms in~\eqref{eq:fixed-risk}, we obtain
\[
R_n=\tau_n^2+\frac{\lambda_n}{n}+\lambda_n^2S_*\le (k+1)\frac{L_n}{n}+C\frac{L_n}{n}+C^2S_*\frac{L_n}{n}\le C'(1+S_*)\frac{L_n}{n}.
\]
The last inequality follows by taking $C'=\max\{k+1+C,C^2\}$, which bounds both the constant coefficient $k+1+C$ and the coefficient $C^2$ of $S_*$. Because $S_*=\sum_{j=1}^{k_*}|T_j|\le k_*s\le ks$ and $s\ge1$, it follows that $R_n\le C'(k+1)sL_n/n$. We combine this result with the bounds in~\eqref{eq:main-density} and~\eqref{eq:main-wasserstein} to obtain
\[
h^2(p_{\widehat G_n},p_{\vphantom{\widehat G_n}G_*})\le\mathrm{KL}(p_{\vphantom{\widehat G_n}G_*},p_{\widehat G_n})\le C\frac{sL_n}{n},\qquad W_2(\widehat G_n,G_*)\le C\left(\frac{sL_n}{n}\right)^{1/4}.
\]
Thus~\eqref{eq:standard-rates} holds for every global minimizer on $\mathcal E_n$, which has probability at least $1-\delta$ by Proposition~\ref{prop:likelihood}.
\end{proof}
\subsection{Proof of Corollary~\ref{cor:cell-recovery}}\label{proof:cell-recovery}

\begin{proof}
Theorem~\ref{thm:density} bounds the Hellinger distance between the fitted and true densities. In this proof, we derive bounds on the weights and means within each cell. We first treat the fitted components in a cell as a group, comparing their total weight and barycenter with the weight and mean of the corresponding true component. Because deviations in opposite directions can cancel in the barycenter, we next bound the distance from each fitted mean to the corresponding true mean.

\medskip
\noindent\emph{Step 1. Bound the aggregate weight and barycenter errors.}\par
\noindent Fix a sample in $\mathcal E_n$ and let $\widehat\vartheta$ be any global minimizer. The contribution of cell $j$ to~\eqref{eq:aggregate-recovery} is $|\widehat w_j-\pi_j^*|+\|\bar\theta_j-\theta_j^*\|_2$. Since $B_j=\widehat w_j(\bar\theta_j-\theta_j^*)$, the barycenter error in cell $j$ is $\|B_j\|_2/\widehat w_j$. To bound this ratio, we need a lower bound on the total fitted weight $\widehat w_j$. Every true cell contains a fitted component by the localization argument in the proof of Theorem~\ref{thm:density}. Because each fitted component has weight at least $b$, its cell has total weight $\widehat w_j\ge b$. Thus
\[
|\widehat w_j-\pi_j^*|+\|\bar\theta_j-\theta_j^*\|_2
=|\widehat w_j-\pi_j^*|+\frac{\|B_j\|_2}{\widehat w_j}
\le \frac{1}{b}\bigl(b|\widehat w_j-\pi_j^*|+\|B_j\|_2\bigr) \le \frac{1}{b}\bigl(|\widehat w_j-\pi_j^*|+\|B_j\|_2\bigr),
\]
where the last inequality holds because $b\le 1$. Summing over $j$ gives $D_\pi$ from the weight errors and $D_B$ from the norms of the weighted displacements, by~\eqref{eq:cell-quantities}. We may therefore apply the local inverse inequality and then the Hellinger bound of Theorem~\ref{thm:density} to obtain
\[
\sum_{j=1}^{k_*}|\widehat w_j-\pi_j^*|
+\sum_{j=1}^{k_*}\|\bar\theta_j-\theta_j^*\|_2
\overset{\text{(i)}}{\le} \frac{1}{b}(D_\pi+D_B)
\overset{\text{(ii)}}{\le} \frac{C_{\rm id}}{b}\,h(p_{\widehat G_n},p_{\vphantom{\widehat G_n}G_*})
\overset{\text{(iii)}}{\le} C R_n^{1/2}.
\]
In (i), we use $\widehat w_j\ge b$ in every true cell to bound the unweighted sum of barycenter errors by $D_B/b$, and $b\le 1$ to bound $D_\pi$ by $D_\pi/b$. Inequality (ii) follows from~\eqref{eq:inverse} and $V_2\ge0$. Finally, (iii) follows from the squared Hellinger bound in~\eqref{eq:main-density}. This proves~\eqref{eq:aggregate-recovery}.

\medskip
\noindent\emph{Step 2. Bound the individual location errors.}\par
\noindent Fix a cell $\widehat I_j$ and a fitted component $i\in\widehat I_j$. To bound the distance from $\widehat\theta_i$ to $\theta_j^*$, recall from~\eqref{eq:cell-quantities} that $V_2$ sums the squared distances from the fitted means to their assigned true means, each weighted by its fitted mixing proportion. Thus $\widehat\pi_i\|\widehat\theta_i-\theta_j^*\|_2^2$ is one nonnegative term in $V_2$. Since $\widehat\pi_i\ge b$, we obtain
\[
b\|\widehat\theta_i-\theta_j^*\|_2^2
\le \widehat\pi_i\|\widehat\theta_i-\theta_j^*\|_2^2
\le V_2
\overset{\text{(i)}}{\le} C_{\rm id}\,h(p_{\widehat G_n},p_{\vphantom{\widehat G_n}G_*})
\overset{\text{(ii)}}{\le} C R_n^{1/2},
\]
where inequality (i) follows from~\eqref{eq:inverse}, and (ii) follows from the squared Hellinger bound in~\eqref{eq:main-density}.
Dividing by $b$ and taking square roots gives $\|\widehat\theta_i-\theta_j^*\|_2\le (C/b)^{1/2}R_n^{1/4}$. The same bound holds for every $j$ and every $i\in\widehat I_j$, so taking the maximum proves~\eqref{eq:individual-recovery}.

If $\widehat I_j=\{i\}$, then $\widehat\theta_i=\bar\theta_j$, so the location error of this component is exactly the barycenter error bounded in Step~1. It follows from~\eqref{eq:aggregate-recovery} that
\[
\|\widehat\theta_i-\theta_j^*\|_2=\|\bar\theta_j-\theta_j^*\|_2\le\sum_{r=1}^{k_*}\|\bar\theta_r-\theta_r^*\|_2\le C R_n^{1/2},
\]
which gives the claimed rate for singleton cells.
\end{proof}
\subsection{Proof of Proposition~\ref{prop:coordinate-refinement}}\label{proof:coordinate-refinement}

\begin{proof}
In Theorem~\ref{thm:density}, each nonzero coordinate of a true mean contributes the same amount to the term $\lambda_n^2 S_*$. To account for the sizes of these coordinates, we fix a set $U_j$ for each true mean $\theta_j^*$. We first bound the penalty contribution on $U_j$ through the cell barycenter error and the contribution outside $U_j$ by the sum of the absolute values of the corresponding true coordinates. Subsequently, we insert these bounds into the likelihood comparison to obtain~\eqref{eq:coordinate-refinement}.

\medskip
\noindent\emph{Step 1. Bound the penalty contributions on and outside $U_j$.}\par
\noindent On $\mathcal E_n$, let $\widehat\vartheta$ be any global minimizer. As shown in the proof of Theorem~\ref{thm:density}, every true cell contains a fitted component. The nearest-center assignment is therefore surjective, so we apply the decomposition in~\eqref{eq:penalty-coordinate-decomposition} to $\widehat\vartheta$ with $\eta=\eta_b$. Let $\widehat I_j$ denote the set of indices of the fitted means assigned to $\theta_j^*$. The contribution of coordinate $\ell$ in this cell is
\[
L_{j\ell}=|\theta_{j\ell}^*|-\sum_{i\in\widehat I_j}|\widehat\theta_{i\ell}|+\eta_b\sum_{i\in\widehat I_j}|\widehat\theta_{i\ell}-\theta_{j\ell}^*|.
\]
We bound $L_{j\ell}$ in terms of the barycenter error on $U_j$ and the magnitude of the true coordinate on its complement.
\begin{itemize}
\item For each $\ell\in U_j$, we bound $L_{j\ell}$ in terms of the corresponding coordinate of $B_j$. When $\ell\in T_j$, the scalar bound in~\eqref{eq:barycenter-scalar-bound} gives $L_{j\ell}\le(1+\eta_b k)|\bar\theta_{j\ell}-\theta_{j\ell}^*|$. This inequality also holds for $\ell\in U_j\setminus T_j$, since $\theta_{j\ell}^*=0$ and hence $L_{j\ell}=-(1-\eta_b)\sum_{i\in\widehat I_j}|\widehat\theta_{i\ell}|\le0$. Using $B_j=\widehat w_j(\bar\theta_j-\theta_j^*)$, we obtain:
\begin{equation}\label{eq:retained-coordinate-bound}
L_{j\ell}\le (1+\eta_b k)\frac{|(B_j)_\ell|}{\widehat w_j},\qquad \ell\in U_j.
\end{equation}

\item For $\ell\notin U_j$, the term $\|(\theta_j^*)_{U_j^c}\|_1$ in~\eqref{eq:coordinate-refinement} is the sum of the magnitudes $|\theta_{j\ell}^*|$ over these coordinates. Therefore, we bound $L_{j\ell}$ directly in terms of $|\theta_{j\ell}^*|$ in this case. Applying $|\widehat\theta_{i\ell}-\theta_{j\ell}^*|\le|\widehat\theta_{i\ell}|+|\theta_{j\ell}^*|$ to each displacement gives
\begin{equation}\label{eq:scalar-coordinate-inequality}
\begin{aligned}
L_{j\ell}
&\le (1+\eta_b|\widehat I_j|)|\theta_{j\ell}^*|-(1-\eta_b)\sum_{i\in\widehat I_j}|\widehat\theta_{i\ell}|\le (1+\eta_b k)|\theta_{j\ell}^*|,
\end{aligned}
\end{equation}
where the last inequality holds because $|\widehat I_j|\le k$ and $1-\eta_b\ge0$.

\end{itemize}

For each cell $j$, we sum~\eqref{eq:retained-coordinate-bound} over the coordinates in $U_j$ and~\eqref{eq:scalar-coordinate-inequality} over its complement. The two sums satisfy
\[
\begin{cases}
\displaystyle \sum_{\ell\in U_j}L_{j\ell}
\le \frac{1+\eta_b k}{\widehat w_j}\sum_{\ell\in U_j}|(B_j)_\ell|
= \frac{1+\eta_b k}{\widehat w_j}\|(B_j)_{U_j}\|_1,\\[6pt]
\displaystyle \sum_{\ell\notin U_j}L_{j\ell}
\le (1+\eta_b k)\sum_{\ell\notin U_j}|\theta_{j\ell}^*|
= (1+\eta_b k)\|(\theta_j^*)_{U_j^c}\|_1.
\end{cases}
\]
Adding the two sums accounts for all $d$ coordinates in cell $j$. By~\eqref{eq:penalty-coordinate-decomposition}, the resulting sum with the penalty difference and the mean displacement term. More concretely,
\begin{equation}\label{eq:coordinate-penalty-bound}
\begin{aligned}
J(\vartheta_*)-J(\widehat\vartheta)+\eta_b\sum_{j=1}^{k_*}\sum_{i\in\widehat I_j}\|\widehat\theta_i-\theta_j^*\|_1&\quad=\sum_{j=1}^{k_*}\left(\sum_{\ell\in U_j}L_{j\ell}+\sum_{\ell\notin U_j}L_{j\ell}\right)\\
&\quad\le (1+\eta_b k)\left\{\sum_{j=1}^{k_*}\frac{\|(B_j)_{U_j}\|_1}{\widehat w_j}+\sum_{j=1}^{k_*}\|(\theta_j^*)_{U_j^c}\|_1\right\}.
\end{aligned}
\end{equation}
In the likelihood comparison, the penalty and displacement terms are multiplied by $\lambda_n$. The contribution from the coordinates outside $U_j$ therefore has the form $\lambda_n\sum_j\|(\theta_j^*)_{U_j^c}\|_1$ required in~\eqref{eq:coordinate-refinement}. It remains to bound the sum involving $(B_j)_{U_j}$ in the next step.

\medskip
\noindent\emph{Step 2. Bound the contribution from the selected coordinates and derive the divergence bound.}\par
\noindent We now bound $\sum_{j=1}^{k_*}\|(B_j)_{U_j}\|_1/\widehat w_j$ in~\eqref{eq:coordinate-penalty-bound}. For each cell $j$, the norm $\|(B_j)_{U_j}\|_1$ is a sum over $|U_j|$ coordinates. Hence Cauchy--Schwarz gives $\|(B_j)_{U_j}\|_1\le\sqrt{|U_j|}\,\|B_j\|_2$. Moreover, $\widehat w_j\ge b$ because the cell contains at least one fitted component of weight at least $b$. Summing over the cells and applying Cauchy--Schwarz once more, we obtain
\[
\begin{aligned}
\sum_{j=1}^{k_*}\frac{\|(B_j)_{U_j}\|_1}{\widehat w_j}
&\le \frac{1}{b}\sum_{j=1}^{k_*}\sqrt{|U_j|}\,\|B_j\|_2\le \frac{1}{b}\left(\sum_{j=1}^{k_*}|U_j|\right)^{1/2}\left(\sum_{j=1}^{k_*}\|B_j\|_2^2\right)^{1/2}\le \frac{D_B}{b}\left(\sum_{j=1}^{k_*}|U_j|\right)^{1/2},
\end{aligned}
\]
where the last inequality uses $D_B=\sum_{j=1}^{k_*}\|B_j\|_2$. Substituting $D_B\le C_{\rm id}h(p_{\widehat G_n},p_{\vphantom{\widehat G_n}G_*})$ from~\eqref{eq:inverse} into the preceding inequality gives
\[
\sum_{j=1}^{k_*}\frac{\|(B_j)_{U_j}\|_1}{\widehat w_j}\le\frac{C_{\rm id}}{b}\left(\sum_{j=1}^{k_*}|U_j|\right)^{1/2}h(p_{\widehat G_n},p_{\vphantom{\widehat G_n}G_*}).
\]
To bound the KL divergence, we apply~\eqref{eq:likelihood-preliminary-empirical} to the empirical loss $-P_ng_{\widehat\vartheta}$ and~\eqref{eq:likelihood-cells} to the fluctuation $(P_n-P)g_{\widehat\vartheta}$. Adding the two bounds gives the penalty and displacement terms on the left-hand side of~\eqref{eq:coordinate-penalty-bound}. Thus,
\[
\begin{aligned}
&\mathrm{KL}(p_{\vphantom{\widehat G_n}G_*},p_{\widehat G_n})
= -P_ng_{\widehat\vartheta}+(P_n-P)g_{\widehat\vartheta}\\
&\quad\le \lambda_n\left\{J(\vartheta_*)-J(\widehat\vartheta)
+\eta_b\sum_{j=1}^{k_*}\sum_{i\in\widehat I_j}\|\widehat\theta_i-\theta_j^*\|_1\right\}\\
&\qquad+\frac14 h^2(p_{\widehat G_n},p_{\vphantom{\widehat G_n}G_*})
+C_{\rm wt}\tau_n^2+\frac{\eta_b\lambda_n}{n}
\qquad\text{(by~\eqref{eq:likelihood-preliminary-empirical} and~\eqref{eq:likelihood-cells})}\\
&\quad\le (1+\eta_b k)\lambda_n\left\{
\sum_{j=1}^{k_*}\frac{\|(B_j)_{U_j}\|_1}{\widehat w_j}
+\sum_{j=1}^{k_*}\|(\theta_j^*)_{U_j^c}\|_1\right\}\\
&\qquad+\frac14 h^2(p_{\widehat G_n},p_{\vphantom{\widehat G_n}G_*})
+C_{\rm wt}\tau_n^2+\frac{\eta_b\lambda_n}{n}.
\qquad\text{(by~\eqref{eq:coordinate-penalty-bound})}
\end{aligned}
\]

Next, we substitute the bound on $\sum_{j=1}^{k_*}\|(B_j)_{U_j}\|_1/\widehat w_j$ obtained above. Since $h^2(p_{\widehat G_n},p_{\vphantom{\widehat G_n}G_*})\le\mathrm{KL}(p_{\vphantom{\widehat G_n}G_*},p_{\widehat G_n})$ by~\eqref{eq:hellinger-kl-comparison}, we can subtract one quarter of the divergence from both sides to obtain
\begin{equation}\label{eq:proof-coordinate-likelihood}
\begin{aligned}
\frac34\mathrm{KL}(p_{\vphantom{\widehat G_n}G_*},p_{\widehat G_n})
&\le C_1\lambda_n\left(\sum_{j=1}^{k_*}|U_j|\right)^{1/2}
h(p_{\widehat G_n},p_{\vphantom{\widehat G_n}G_*})+(1+\eta_b k)\lambda_n\sum_{j=1}^{k_*}\|(\theta_j^*)_{U_j^c}\|_1
+C_{\rm wt}\tau_n^2+\frac{\eta_b\lambda_n}{n},
\end{aligned}
\end{equation}
where $C_1=(1+\eta_b k)C_{\rm id}/b$. It remains to bound the product of $\lambda_n(\sum_{j=1}^{k_*}|U_j|)^{1/2}$ and the Hellinger distance in~\eqref{eq:proof-coordinate-likelihood}. Applying Young's inequality to this product gives
\begin{equation}\label{eq:proof-coordinate-young}
\begin{aligned}
&C_1\lambda_n\left(\sum_{j=1}^{k_*}|U_j|\right)^{1/2}
h(p_{\widehat G_n},p_{\vphantom{\widehat G_n}G_*})\\
&\quad\le C_1^2\lambda_n^2\sum_{j=1}^{k_*}|U_j|
+\frac14 h^2(p_{\widehat G_n},p_{\vphantom{\widehat G_n}G_*})
\qquad\text{(by Young's inequality)}\\
&\quad\le C_1^2\lambda_n^2\sum_{j=1}^{k_*}|U_j|
+\frac14\mathrm{KL}(p_{\vphantom{\widehat G_n}G_*},p_{\widehat G_n}).
\qquad\text{(by~\eqref{eq:hellinger-kl-comparison})}
\end{aligned}
\end{equation}

Substituting~\eqref{eq:proof-coordinate-young} into~\eqref{eq:proof-coordinate-likelihood} and subtracting one quarter of the divergence from both sides, we obtain: 
\[
\begin{aligned}
\frac12\mathrm{KL}(p_{\vphantom{\widehat G_n}G_*},p_{\widehat G_n})
&\le C_1^2\lambda_n^2\sum_{j=1}^{k_*}|U_j|
+(1+\eta_b k)\lambda_n\sum_{j=1}^{k_*}\|(\theta_j^*)_{U_j^c}\|_1+C_{\rm wt}\tau_n^2+\frac{\eta_b\lambda_n}{n}.
\end{aligned}
\]
Multiplying by two gives the upper bound in~\eqref{eq:coordinate-refinement} with $C=2\max\{C_1^2,1+\eta_b k,C_{\rm wt},\eta_b\}$. The lower bound follows from~\eqref{eq:hellinger-kl-comparison}. Since the argument applies to every choice of $U_1,\ldots,U_{k_*}$ on the same event $\mathcal E_n$, the bounds hold simultaneously for all such choices.
\end{proof}

\subsection{Proof of Theorem~\ref{thm:separation-rates}}\label{proof:separation-rates}
The bounds in Theorem~\ref{thm:density} absorb the dependence on component separation into the constants. To make this dependence explicit, we take $(q,t)=(k_*,\Delta_{\mathrm{sep}})$ for the full true support and $(q,t)=(r_{\max},\Delta_{\mathrm{in}})$ for separated groups. We first show that~\eqref{eq:separation-entry} guarantees a fitted mean in every true cell. In setting~(i), Proposition~\ref{prop:separation-inverse} gives $D_B\le Ct^{-(2q-1)}h(p_{\widehat G_n},p_{G_*})$, and in setting~(ii), the same bound follows from Lemma~\ref{lem:cluster-global-inverse}. We can therefore take $C_B=Ct^{-(2q-1)}$ in Lemma~\ref{lem:deterministic-transfer} to obtain the KL bound in terms of $R_n(q,t)$. Finally, we use the resulting Hellinger bound to control the Wasserstein distance and the errors in the cell weights, barycenters, and individual fitted means.

\begin{proof}

\medskip
\noindent\emph{Step 1. Show that every true cell contains a fitted mean.}\par
\noindent Fix a sample in $\mathcal E_n$ and let $\widehat\vartheta$ be any global minimizer. To apply Lemma~\ref{lem:deterministic-transfer}, we need to verify that $\widehat I_j\ne\varnothing$ for every $j=1,\ldots,k_*$. If cell $j$ were empty, its fitted weight would be $\widehat w_j=0$, and this cell alone would contribute $|\widehat w_j-\pi_j^*|=\pi_j^*\ge c_\pi$ to $D_\pi$. It therefore suffices to show that $D_\pi<c_\pi$.

Recall that the hypothesis $B_n\le\min\{\varepsilon_0^2,ct^{4q}\}$ in~\eqref{eq:separation-entry} gives both $B_n\le\varepsilon_0^2$ and $B_n\le ct^{4q}$. We first use $B_n\le\varepsilon_0^2$ to verify the Hellinger condition for the inverse bound on $D_\pi$. By Corollary~\ref{cor:likelihood-preliminary}, $h^2(p_{\widehat G_n},p_{\vphantom{\widehat G_n}G_*})\le B_n$ on $\mathcal E_n$, so $h(p_{\widehat G_n},p_{\vphantom{\widehat G_n}G_*})\le\sqrt{B_n}\le\varepsilon_0$. We now use $h(p_{\widehat G_n},p_{\vphantom{\widehat G_n}G_*})\le\varepsilon_0$ to apply the bound on $D_\pi$ in~\eqref{eq:over-separation-inverse} for setting~(i) and in~\eqref{eq:cluster-over-inverse} for setting~(ii).

\begin{itemize}
\item In setting~(i), the bound in~\eqref{eq:over-separation-inverse} requires the fitted and true means to lie in a common ball. By Assumption~\ref{ass:truth}, every true mean has norm at most $M$. For the fitted means, we have $h(p_{\widehat G_n},p_{\vphantom{\widehat G_n}G_*})\le\varepsilon_0=\varepsilon_{\rm esc}$, so Lemma~\ref{lem:escape} bounds their norms by $R_0(M,b)$. We apply Proposition~\ref{prop:separation-inverse} with $R=\max\{M,R_0(M,b)\}$ to obtain $D_\pi\le C\Delta_{\rm sep}^{-2k_*}h(p_{\widehat G_n},p_{\vphantom{\widehat G_n}G_*})$.

\item In setting~(ii), Theorem~\ref{thm:separation-rates} assumes the group separation condition~\eqref{eq:cluster-inverse-geometry} and takes $\varepsilon_0=\varepsilon_{\rm cl}$. By Corollary~\ref{cor:likelihood-preliminary} and~\eqref{eq:separation-entry}, we have $h(p_{\widehat G_n},p_{\vphantom{\widehat G_n}G_*})\le\sqrt{B_n}\le\varepsilon_{\rm cl}$, which allows us to apply the bound for $D_\pi$ in~\eqref{eq:cluster-over-inverse} of Lemma~\ref{lem:cluster-global-inverse} to obtain $D_\pi\le C\Delta_{\rm in}^{-2r_{\max}}h(p_{\widehat G_n},p_{\vphantom{\widehat G_n}G_*})$.
\end{itemize}

\noindent With $(q,t)=(k_*,\Delta_{\rm sep})$ in setting~(i) and $(q,t)=(r_{\max},\Delta_{\rm in})$ in setting~(ii), both inequalities give $D_\pi\le Ct^{-2q}h(p_{\widehat G_n},p_{\vphantom{\widehat G_n}G_*})$, where $C$ is independent of $t$. We now use $B_n\le ct^{4q}$ from~\eqref{eq:separation-entry}. Taking square roots gives $\sqrt{B_n}\le\sqrt c\,t^{2q}$, and hence
\[
D_\pi\le Ct^{-2q}h(p_{\widehat G_n},p_{\vphantom{\widehat G_n}G_*})\le Ct^{-2q}\sqrt{B_n}\le Ct^{-2q}\sqrt c\,t^{2q}=C\sqrt c.
\]
Choosing $c$ in~\eqref{eq:separation-entry} small enough that $C\sqrt c<c_\pi$ gives $D_\pi<c_\pi$. Therefore, every true cell contains a fitted mean.

\medskip
\noindent\emph{Step 2. Bound the KL divergence and the Wasserstein distance.}\par
\noindent By Step~1, every true cell contains a fitted mean. To apply Lemma~\ref{lem:deterministic-transfer}, we need to verify the bound on $D_B$ in~\eqref{eq:inverse-input}. The bound for $D_B$ in~\eqref{eq:over-separation-inverse} for setting~(i) and its counterpart in~\eqref{eq:cluster-over-inverse} for setting~(ii) take the common form
\[
D_B\le C_1t^{-(2q-1)}h(p_{\widehat G_n},p_{\vphantom{\widehat G_n}G_*}),
\]
where $C_1$ is independent of $t$. This verifies~\eqref{eq:inverse-input} with $C_B=C_1t^{-(2q-1)}$. Substituting this value of $C_B$ into~\eqref{eq:common-estimation-bound}, we obtain:
\[
\begin{alignedat}{2}
\mathrm{KL}(p_{\vphantom{\widehat G_n}G_*},p_{\widehat G_n})
&\le C\left(\tau_n^2+\frac{\lambda_n}{n}+\lambda_n^2 C_B^2 S_*\right)
&&\qquad\text{(by Lemma~\ref{lem:deterministic-transfer})}\\
&\le C'\left(\tau_n^2+\frac{\lambda_n}{n}+\lambda_n^2 S_*t^{-(4q-2)}\right)
&&\qquad\text{(because $C_B^2=C_1^2t^{-(4q-2)}$)}\\
&=C'R_n(q,t).
&&\qquad\text{(by~\eqref{eq:separation-risk})}
\end{alignedat}
\]
Since $h^2(p_{\widehat G_n},p_{\vphantom{\widehat G_n}G_*})\le\mathrm{KL}(p_{\vphantom{\widehat G_n}G_*},p_{\widehat G_n})$ by~\eqref{eq:hellinger-kl-comparison}, this proves the first inequality of~\eqref{eq:separation-estimation}.

\noindent For the Wasserstein distance, we substitute $h(p_{\widehat G_n},p_{\vphantom{\widehat G_n}G_*})\le (C'R_n(q,t))^{1/2}$ into the bound for $V_2+W_2^2(\widehat G_n,G_*)$ in~\eqref{eq:over-separation-inverse} for setting~(i) and in~\eqref{eq:cluster-over-inverse} for setting~(ii). In either setting, we obtain
\[
\begin{alignedat}{2}
W_2^2(\widehat G_n,G_*)
&\le V_2+W_2^2(\widehat G_n,G_*)
&&\qquad\text{(since $V_2\ge0$)}\\
&\le Ct^{-(2q-2)}h(p_{\widehat G_n},p_{\vphantom{\widehat G_n}G_*})
&&\qquad\text{(by~\eqref{eq:over-separation-inverse} or~\eqref{eq:cluster-over-inverse})}\\
&\le Ct^{-(2q-2)}(C'R_n(q,t))^{1/2}.
&&\qquad\text{(by the first inequality of~\eqref{eq:separation-estimation})}
\end{alignedat}
\]
Taking square roots yields $W_2(\widehat G_n,G_*)\le C''t^{-(q-1)}R_n(q,t)^{1/4}$, which proves the second inequality of~\eqref{eq:separation-estimation}.

\medskip
\noindent\emph{Step 3. Bound the errors within each true cell.}\par
\noindent The first inequality in~\eqref{eq:separation-estimation} gives $h(p_{\widehat G_n},p_{\vphantom{\widehat G_n}G_*})\le (C'R_n(q,t))^{1/2}$. We use this estimate in~\eqref{eq:over-separation-inverse} for setting~(i) and in~\eqref{eq:cluster-over-inverse} for setting~(ii). In either setting, the bounds for $D_\pi$, $D_B$, and $V_2$ become
\[
D_\pi \le Ct^{-2q}R_n(q,t)^{1/2}, \qquad
D_B \le Ct^{-(2q-1)}R_n(q,t)^{1/2}, \qquad
V_2 \le Ct^{-(2q-2)}R_n(q,t)^{1/2}.
\]
The bounds for $D_\pi$ and $V_2$ give the weight and weighted squared displacement bounds in~\eqref{eq:explicit-cell-rates}. By~\eqref{eq:cell-quantities}, the barycenter error in cell $j$ is $\|\bar\theta_j-\theta_j^*\|_2=\|B_j\|_2/\widehat w_j$. Since $D_B=\sum_{j=1}^{k_*}\|B_j\|_2$, a lower bound on the cell weights $\widehat w_j$ lets us use the bound on $D_B$ to control the sum of the barycenter errors. Indeed, step~1 ensures that every cell contains at least one fitted component, and each fitted weight is at least $b$. Thus $\widehat w_j\ge b$ for every $j$, and
\[
\sum_{j=1}^{k_*}\|\bar\theta_j-\theta_j^*\|_2
=\sum_{j=1}^{k_*}\frac{\|B_j\|_2}{\widehat w_j}
\le b^{-1}D_B
\le Ct^{-(2q-1)}R_n(q,t)^{1/2}.
\]

For each $i\in\widehat I_j$, the quantity $\widehat\pi_i\|\widehat\theta_i-\theta_j^*\|_2^2$ is a nonnegative summand of $V_2$. Since $\widehat\pi_i\ge b$, we have
\[
b\|\widehat\theta_i-\theta_j^*\|_2^2
\le \widehat\pi_i\|\widehat\theta_i-\theta_j^*\|_2^2
\le V_2
\le Ct^{-(2q-2)}R_n(q,t)^{1/2}.
\]
The same bound holds for every $j$ and every $i\in\widehat I_j$. After division by $b$ and taking square roots, we obtain
\[
\max_{1\le j\le k_*}\max_{i\in\widehat I_j}
\|\widehat\theta_i-\theta_j^*\|_2
\le Ct^{-(q-1)}R_n(q,t)^{1/4},
\]
which completes~\eqref{eq:explicit-cell-rates}. If $\widehat I_j=\{i\}$, then $\widehat\theta_i=\bar\theta_j$, so the barycenter bound gives $\|\widehat\theta_i-\theta_j^*\|_2\le Ct^{-(2q-1)}R_n(q,t)^{1/2}$ for that fitted mean. All bounds hold for every global minimizer on $\mathcal E_n$.
\end{proof}

\subsection{Proof of Theorem~\ref{thm:uniform-rates}}\label{proof:uniform-rates}
Theorem~\ref{thm:separation-rates} gives a Wasserstein bound under a condition that ensures every true cell contains a fitted mean. Here we bound $W_2(\widehat G_n,G_*)$ when some true cells may be empty. The preliminary Hellinger bound from Corollary~\ref{cor:likelihood-preliminary} still applies in this setting. We use it first with the separation-uniform inequality of Proposition~\ref{prop:separation-inverse} and then with the grouped inequality of Lemma~\ref{lem:cluster-global-inverse}. The resulting bounds also give consistency when $\sqrt{s}\lambda_n\to0$.
\begin{proof}
We use the preliminary Hellinger bound to prove parts~(a) and~(b) separately. In part~(a), we place the fitted and true supports in a common ball and apply Proposition~\ref{prop:separation-inverse}. In part~(b), we use the group separation condition to apply Lemma~\ref{lem:cluster-global-inverse}. We then show that the bound in part~(a) gives consistency as $B_n\to0$.

\medskip
\noindent\emph{Proof of part~(a). Wasserstein bound for the full support.}\par
\noindent Fix a sample in $\mathcal E_n$ and let $\widehat G_n$ be any global minimizer. Corollary~\ref{cor:likelihood-preliminary} gives
\[
h^2(p_{\widehat G_n},p_{\vphantom{\widehat G_n}G_*})
\le \mathrm{KL}(p_{\vphantom{\widehat G_n}G_*},p_{\widehat G_n})
\le B_n.
\]
To apply the Wasserstein inequality in Proposition~\ref{prop:separation-inverse}, we need the fitted and true means to lie in a common ball. Under the assumption $B_n\le\varepsilon_{\rm esc}^2$ in part~(a), the preliminary bound gives $h(p_{\widehat G_n},p_{\vphantom{\widehat G_n}G_*})\le\varepsilon_{\rm esc}$. Lemma~\ref{lem:escape} therefore bounds the fitted means by $R_0(M,b)$. The true means have norms at most $M$ by Assumption~\ref{ass:truth}, so both supports lie in the ball of radius $R=\max\{M,R_0(M,b)\}$. Since both supports lie in this ball, we apply~\eqref{eq:over-separation-inverse} with $G=\widehat G_n$. The preliminary bound $h(p_{\widehat G_n},p_{\vphantom{\widehat G_n}G_*})\le B_n^{1/2}$ then gives
\[
W_2(\widehat G_n,G_*)
\le C_{k,R}h(p_{\widehat G_n},p_{\vphantom{\widehat G_n}G_*})^{1/(2k_*)}
\le C_{k,R}(B_n^{1/2})^{1/(2k_*)}
= C_{k,R}B_n^{1/(4k_*)}.
\]
Since $R$ depends only on $M$ and $b$, the constant is independent of the separation between the true means. This proves~\eqref{eq:uniform-rates}.

\medskip
\noindent\emph{Proof of part~(b). Wasserstein bound for separated groups.}\par
\noindent In part~(b), the true means satisfy the group separation condition~\eqref{eq:cluster-inverse-geometry}. This structure enables us to use the Wasserstein inequality of Lemma~\ref{lem:cluster-global-inverse}, whose exponent depends on the largest group size $r_{\max}$. The preliminary bound and the assumption $B_n\le\varepsilon_{\rm cl}^2$ give $h(p_{\widehat G_n},p_{\vphantom{\widehat G_n}G_*})\le\sqrt{B_n}\le\varepsilon_{\rm cl}$, as required by the lemma. The Wasserstein inequality in~\eqref{eq:cluster-over-inverse} then gives
\[
W_2(\widehat G_n,G_*)
\le C h(p_{\widehat G_n},p_{\vphantom{\widehat G_n}G_*})^{1/(2r_{\max})}
\le CB_n^{1/(4r_{\max})}.
\]
Here $C$ is independent of the separation between true means within each group. This proves~\eqref{eq:uniform-cluster-rate}.

\medskip
\noindent\emph{Consistency as a consequence of part~(a).}\par
\noindent Fix $\epsilon>0$ and let $\widehat G_n$ be any measurable global minimizer, whose existence follows from Lemma~\ref{lem:measurable-minimizer}. Write $\mathbb P_{G_*}$ for the joint law of $X_1,\ldots,X_n$ under the true mixture. To prove consistency of the mixing measure, we show that
\[
\lim_{n\to\infty}\mathbb P_{G_*}\!\left(W_2(\widehat G_n,G_*)>\epsilon\right)=0.
\]
Let $\delta_n\to0$ and evaluate $L_n$ and $\lambda_n$ at confidence level $1-\delta_n$. Proposition~\ref{prop:likelihood} gives $\mathbb P_{G_*}(\mathcal E_n^c)\le\delta_n$. It therefore suffices to prove that $\{W_2(\widehat G_n,G_*)>\epsilon\}\subseteq\mathcal E_n^c$ for all sufficiently large $n$.

To prove this inclusion, we use~\eqref{eq:uniform-rates} to bound the Wasserstein error on $\mathcal E_n$. This requires $B_n\le\varepsilon_{\rm esc}^2$ to apply part~(a) and $C_{k,R}B_n^{1/(4k_*)}\le\epsilon$ to obtain the desired error bound. We verify both inequalities by showing that $B_n\to0$. Suppose that $sL_n/n\to0$ and that $n\ge C_1(1+a)^2L_n^2$ for all sufficiently large $n$, as in the consistency claim following Theorem~\ref{thm:uniform-rates}. Here $L_n$ and $\lambda_n$ are evaluated at $\delta=\delta_n$. We allow the true mixture to vary with $n$ under Assumption~\ref{ass:truth}, with $k,a,M,b,c_\pi$ fixed. The sample-size condition and the tuning rule~\eqref{eq:likelihood-tuning} give $\lambda_n\le C\sqrt{L_n/n}$. By~\eqref{eq:reference-penalty}, $J(\vartheta_*)\le kM\sqrt{s}$. Since $1/n\le\sqrt{s}$ for $n,s\ge1$, the definition of $B_n$ following~\eqref{eq:likelihood-preliminary} gives
\[
0\le B_n=(1+\eta_b)\lambda_n J(\vartheta_*)+\frac{2\eta_b\lambda_n}{n}\le\bigl((1+\eta_b)kM+2\eta_b\bigr)\sqrt{s}\lambda_n\le C'\sqrt{\frac{sL_n}{n}}\longrightarrow0.
\]

We have now shown that $B_n\to0$ under the stated conditions. Since $\varepsilon_{\rm esc}>0$ is fixed, it follows that $B_n\le\varepsilon_{\rm esc}^2$ for all sufficiently large $n$, so part~(a) applies. Moreover, $B_n\le1$ eventually and $k_*\le k$, which gives $C_{k,R}B_n^{1/(4k_*)}\le C_{k,R}B_n^{1/(4k)}\to0$. Hence, for all sufficiently large $n$, \eqref{eq:uniform-rates} gives $W_2(\widehat G_n,G_*)\le C_{k,R}B_n^{1/(4k_*)}\le\epsilon$ on $\mathcal E_n$. Therefore, the Wasserstein error can exceed $\epsilon$ only on $\mathcal E_n^c$. This proves the required inclusion $\{W_2(\widehat G_n,G_*)>\epsilon\}\subseteq\mathcal E_n^c$, which leads to 
\[
0\le\mathbb P_{G_*}\!\left(W_2(\widehat G_n,G_*)>\epsilon\right)\le\mathbb P_{G_*}(\mathcal E_n^c)\le\delta_n\to0.
\]
Because $\epsilon>0$ was arbitrary, this proves that $W_2(\widehat G_n,G_*)\to0$ in probability when $\delta_n\to0$, $sL_n/n\to0$, and the stated sample-size condition holds for all sufficiently large $n$. Under the same conditions, the KL divergence and the squared Hellinger distance also converge to zero in probability, since~\eqref{eq:uniform-rates} bounds both by $B_n$ on $\mathcal E_n$.
\end{proof}

\section{Gaussian Polynomial Comparisons and Interpolation}
\label{app:inverse}
The inverse bounds in Section~\ref{sec:separation} show how closeness of the fitted density $p_G$ to the true density $p_{G_*}$ constrains the weights and locations of the candidate mixing measure $G$ relative to those of the true mixing measure $G_*$. We first prove Lemma~\ref{lem:escape}, which shows that when the fitted weights are bounded below and the Hellinger distance $h(p_G,p_{G_*})$ is sufficiently small, all fitted means lie in a fixed ball containing the true means. To see how we compare the mixing measures within this ball, consider the mass they assign to a group of means. If a polynomial $P$ equals one at the means in the group and zero at all remaining means, then its weighted sums $\int P\,dG$ and $\int P\,dG_*$ are precisely the fitted and true masses of the group. Lemma~\ref{lem:polynomial-gaussian} bounds the difference between such weighted sums in terms of the coefficients of $P$ and the Hellinger distance $h(p_G,p_{G_*})$. To construct the required polynomials, we first project the means onto a line so that we can work with polynomials of one variable. Lemma~\ref{lem:finite-support-projection} gives a direction for which any two means originally at distance $r$ remain at least $c_k r$ apart after projection, where $c_k>0$ depends only on the component bound $k$. At the projected points, Lemma~\ref{lem:bounded-hermite-interpolation} gives a polynomial that matches the values and, when needed, the derivatives of a smooth function, with its coefficients bounded in terms of the derivatives of that function. Finally, suppose we wish to separate the projected means to the left of a cut from those to its right. We construct a smooth function that equals zero up to the last projected mean on the left and one from the first projected mean on the right onward, so that a polynomial matching the function at the projected means takes the desired value on each side.

\subsection{Proof of Lemma~\ref{lem:escape}}\label{proof:escape}
\begin{proof} Our goal is to bound the norm of each fitted mean $\theta_i$ when the Hellinger distance $h(p_G,p_{G_*})$ is small. We first cut through the fitted mean $\theta_i$ by a hyperplane perpendicular to the direction from the origin to $\theta_i$. By symmetry, half of the probability of this Gaussian component lies on the side away from the origin, so the fitted mixture assigns probability at least $\pi_i/2\ge b/2$ to that half-space. Along the direction from the origin to the fitted mean $\theta_i$, every true mean has projected coordinate at most $M$, while the half-space begins at $\|\theta_i\|_2$. Thus, to reach the half-space, an observation from a true component must exceed its projected mean by at least $\|\theta_i\|_2-M$. We use the Gaussian tail bound to choose a radius $R_0$ such that the true mixture assigns probability at most $b/4$ to the half-space whenever $\|\theta_i\|_2>R_0$. The fitted and true mixture probabilities on the half-space then differ by at least $b/4$. We conclude by showing that the Hellinger distance $h(p_G,p_{G_*})$ bounds this difference from above, so $h(p_G,p_{G_*})<b/4$ forces every fitted mean to lie within radius $R_0$ of the origin.

\medskip\noindent\emph{Step 1. Lower bound the difference between the fitted and true probabilities on a half-space.}\par\noindent
Fix a fitted mean $\theta_i$ with $\|\theta_i\|_2>M$. To identify the half-space described above, let $u=\theta_i/\|\theta_i\|_2$ be the unit vector pointing from the origin to $\theta_i$. Along this direction, a point $x$ has coordinate $u^\top x$, while the fitted mean $\theta_i$ has coordinate $u^\top\theta_i=\|\theta_i\|_2$. Thus the hyperplane through $\theta_i$ perpendicular to $u$ consists of the points satisfying $u^\top x=\|\theta_i\|_2$. Let $E_i=\{x\in\mathbb R^d\mid u^\top x\ge\|\theta_i\|_2\}$ denote the half-space on the side of this hyperplane away from the origin. We write $P_G(E_i)$ and $P_{G_*}(E_i)$ for the probabilities that an observation falls in $E_i$ under the fitted and true mixtures, respectively.

To bound the fitted mixture probability $P_G(E_i)$ from below, consider the contribution of the component centered at $\theta_i$. Under this component, the projected observation $u^\top X$ is Gaussian with mean $u^\top\theta_i=\|\theta_i\|_2$ and variance one. Thus $X$ falls in $E_i$ exactly when $u^\top X$ is at least its mean, an event of probability $1/2$ by symmetry. Multiplying by the fitted weight $\pi_i$ gives the contribution of this component to $P_G(E_i)$, and hence
\begin{equation}\label{eq:proof-remote-component-mass}
P_G(E_i)\ge \frac{\pi_i}{2}\ge \frac{b}{2}.
\end{equation}

In view of \eqref{eq:proof-remote-component-mass}, a bound of $b/4$ on the true mixture probability $P_{G_*}(E_i)$ would give a difference of at least $b/4$ between the two probabilities. Indeed, consider a true component with mean $\theta_j^*$. By Assumption~\ref{ass:truth}, its projected mean satisfies $u^\top\theta_j^*\le\|\theta_j^*\|_2\le M$. For an observation from this component to fall in $E_i$, its projection must therefore exceed its mean by at least $\|\theta_i\|_2-M$. Under the true component with mean $\theta_j^*$, the projected observation has the form $u^\top X=u^\top\theta_j^*+Z$, where $Z\sim\mathcal{N}(0,1)$. Since $X\in E_i$ exactly when $u^\top X\ge\|\theta_i\|_2$, the deviation $Z$ must be at least $\|\theta_i\|_2-u^\top\theta_j^*$ for the observation to reach $E_i$. To make the probability of reaching $E_i$ at most $b/4$, choose $L>0$ such that $\Pr(Z\ge L)=1-\Phi(L)\le b/4$, where $\Phi$ is the standard normal distribution function. The standard normal upper tail tends to zero, so $L$ can be chosen in terms of $b$ alone.

It remains to ensure that the boundary of $E_i$ lies at least $L$ beyond every projected true mean. Since $u^\top\theta_j^*\le M$ for every $j$, set $R_0=M+L$. Whenever $\|\theta_i\|_2>R_0$, the distance from each projected true mean to the boundary satisfies
\[
\underbrace{\|\theta_i\|_2}_{\text{threshold for }E_i}
-
\underbrace{u^\top\theta_j^*}_{\text{projected true mean}}
\;\ge\; \|\theta_i\|_2-M
\;>\; L.
\]
Thus, under every true component, reaching $E_i$ requires a deviation of more than $L$. Taking the weighted sum of the component probabilities gives
\begin{equation}\label{eq:proof-true-halfspace-mass}
\begin{aligned}
P_{G_*}(E_i)
&= \sum_{j=1}^{k_*}\pi_j^*
   \bigl[1-\Phi\bigl(\|\theta_i\|_2-u^\top\theta_j^*\bigr)\bigr]
&& \text{(by conditioning on the true component)}\\
&\le \sum_{j=1}^{k_*}\pi_j^*\bigl[1-\Phi(L)\bigr]
&& \text{(since } \|\theta_i\|_2-u^\top\theta_j^*>L)\\
&= 1-\Phi(L)
&& \text{(since } \textstyle\sum_{j=1}^{k_*}\pi_j^*=1)\\
&\le \frac{b}{4}
&& \text{(by the choice of }L).
\end{aligned}
\end{equation}
Combining the fitted probability bound \eqref{eq:proof-remote-component-mass} with the true probability bound \eqref{eq:proof-true-halfspace-mass}, we conclude that whenever $\|\theta_i\|_2>R_0$, the half-space $E_i$ satisfies
\begin{equation}\label{eq:escape-halfspace-difference}
P_G(E_i)-P_{G_*}(E_i)\ge \frac{b}{4}.
\end{equation}
\medskip\noindent\emph{Step 2. Deduce the fitted mean bound from the Hellinger distance.}\par\noindent
By \eqref{eq:escape-halfspace-difference}, a fitted mean $\theta_i$ with $\|\theta_i\|_2>R_0$ gives a half-space $E_i$ on which the fitted and true probabilities differ by at least $b/4$. To compare this lower bound with the Hellinger distance in the hypothesis of Lemma~\ref{lem:escape}, we show that the difference in probability on any measurable set is at most the Hellinger distance between the two densities.

Let $p$ and $q$ be probability densities, and write $P$ and $Q$ for their respective probability measures. For any measurable set $E$, the identity $P(E)-Q(E)=Q(E^c)-P(E^c)$ shows that the absolute probability differences on $E$ and its complement $E^c$ are equal. Applying the triangle inequality on each set and adding gives
\[
2|P(E)-Q(E)|
\le \int_E |p-q|+\int_{E^c}|p-q|
=\int |p-q|.
\]
To express the last integral in terms of the Hellinger distance $h(p,q)$, we factor $p-q=(\sqrt p-\sqrt q)(\sqrt p+\sqrt q)$. It follows that
\begin{equation}\label{eq:escape-event-hellinger}
\begin{aligned}
|P(E)-Q(E)|
&\le \frac12\int |\sqrt p-\sqrt q|(\sqrt p+\sqrt q)\\
&\le \frac12
     \underbrace{\|\sqrt p-\sqrt q\|_2}_{h(p,q)}
     \|\sqrt p+\sqrt q\|_2
&& \text{(by Cauchy--Schwarz)}\\
&\le h(p,q)
&& \text{(since $\|\sqrt p\|_2=\|\sqrt q\|_2=1$).}
\end{aligned}
\end{equation}

Set $\varepsilon_{\mathrm{esc}}=b/8$ and suppose that $h(p_G,p_{G_*})\le\varepsilon_{\mathrm{esc}}$. If some fitted mean $\theta_i$ satisfied $\|\theta_i\|_2>R_0$, then applying \eqref{eq:escape-event-hellinger} to the half-space $E_i$ from \eqref{eq:escape-halfspace-difference} would give
\[
\frac b4
\le P_G(E_i)-P_{G_*}(E_i)
\le h(p_G,p_{G_*})
\le \frac b8,
\]
a contradiction. Hence $\max_{1\le i\le m}\|\theta_i\|_2\le R_0$. The threshold $\varepsilon_{\mathrm{esc}}=b/8$ depends only on $b$, and the radius $R_0=M+L$ depends only on $M$ and $b$, as claimed.
\end{proof}

\subsection{Bounding Differences of Polynomial Averages}\label{proof:polynomial-gaussian}

For any polynomial $U$ of degree at most $N$, we bound the difference between its averages under the fitted mixing measure $G$ and the true mixing measure $G_*$ in terms of the Hellinger distance $h(p_G,p_{G_*})$ between their mixture densities. In Appendices~\ref{app:scalar-transport}--\ref{app:grouped-inverse}, we apply this bound with different choices of $U$ to control transportation costs and errors in the component weights and locations.

Fix orthonormal coordinates on the linear span of the fitted and true means, and let $D$ denote its dimension. For a multi-index $\alpha=(\alpha_1,\ldots,\alpha_D)\in\{0,1,2,\ldots\}^D$, we write $|\alpha|=\sum_{\ell=1}^D\alpha_\ell$, $\alpha!=\prod_{\ell=1}^D\alpha_\ell!$, and $\partial^\alpha=\partial_{x_1}^{\alpha_1}\cdots\partial_{x_D}^{\alpha_D}$. Let $u_\alpha$ denote the coefficient of the monomial $x^\alpha=\prod_{\ell=1}^D x_\ell^{\alpha_\ell}$ in $U$. Then $U(x)=\sum_\alpha u_\alpha x^\alpha$, and we define its coefficient norm by $\|U\|_{\rm coef}=\sum_\alpha |u_\alpha|$. The following lemma gives the bound when all fitted and true means lie in a common ball.

\begin{lemma}\label{lem:polynomial-gaussian}
Suppose that all fitted and true means lie in the ball $B_R=\{\theta\in\mathbb R^d\mid\|\theta\|_2\le R\}$. For each integer $N\ge0$, there exists a constant $C_{k,R,N}$ depending only on $k$, $R$, and $N$ such that every polynomial $U$ of degree at most $N$ satisfies
\begin{equation}\label{eq:polynomial-gaussian}
\left|\int U(\theta)\,dG(\theta)-\int U(\theta)\,dG_*(\theta)\right|
\le C_{k,R,N}\|U\|_{\rm coef}\,h(p_G,p_{G_*}).
\end{equation}
\end{lemma}

\begin{proof}
The proof proceeds in three steps. First, note that the constant $C_{k,R,N}$ on the right-hand side is independent of the ambient dimension $d$. Therefore, we reduce the comparison to the linear span of the component means, which has dimension at most $2k$ to prove this lemma. All means lie in this span, and the two densities have the same Gaussian factor in the orthogonal directions, so this reduction preserves both the polynomial averages and the Hellinger distance. Second, to compare the averages of $U$ at the component means using the observation densities $p_G$ and $p_{G_*}$, we construct a polynomial $H_U$ that satisfies $\mathbb E_Z[H_U(\theta+Z)]=U(\theta)$ for each component mean $\theta$, where $Z$ is the Gaussian noise. Third, we average the identity $\mathbb E_Z[H_U(\theta+Z)]=U(\theta)$ under $G$ and $G_*$ to write the difference on the left-hand side of~\eqref{eq:polynomial-gaussian} as $\int H_U(x)\{p_G(x)-p_{G_*}(x)\}\,dx$. By factoring the density difference and applying the Cauchy--Schwarz inequality, we obtain the Hellinger distance on the right-hand side as one factor. We bound the other factor using the second moments of $H_U$ under $p_G$ and $p_{G_*}$.

\medskip\noindent\emph{Step 1. Reduce the comparison to the span of the component means.}\par\noindent
To obtain a constant independent of $d$ in~\eqref{eq:polynomial-gaussian}, it suffices to carry out the comparison in a space of dimension at most $2k$. Indeed, let $\mathcal V=\operatorname{span}\{\theta_1,\ldots,\theta_m,\theta_1^*,\ldots,\theta_{k_*}^*\}$ be the linear span of the component means. Its dimension satisfies $D\le m+k_*\le 2k$. If $D=0$, then $G=G_*=\delta_0$, so both sides of~\eqref{eq:polynomial-gaussian} are zero and the inequality holds. If $D=d$, then $d=D\le 2k$, so the desired dimension bound already holds. We now consider $0<D<d$ and examine the effect of projection onto $\mathcal V$ on each side of~\eqref{eq:polynomial-gaussian}.

\begin{itemize}
\item \emph{Left-hand side.} Every fitted mean $\theta_i$ and every true mean $\theta_j^*$ belongs to $\mathcal V$, so projection onto $\mathcal V$ fixes each mean and preserves its weight. Hence the fitted average $\sum_{i=1}^m\pi_i U(\theta_i)$ and the true average $\sum_{j=1}^{k_*}\pi_j^*U(\theta_j^*)$ each have the same value before and after projection. Therefore, projection onto $\mathcal V$ preserves the left-hand side of~\eqref{eq:polynomial-gaussian} exactly.

\item \emph{Right-hand side.} The coefficient norm $\|U\|_{\rm coef}=\sum_\alpha|u_\alpha|$ in~\eqref{eq:polynomial-gaussian} is defined in the fixed coordinates on $\mathcal V$ and is therefore unaffected by projection onto $\mathcal V$. To compare the Hellinger distances before and after projection onto $\mathcal V$, extend the chosen orthonormal basis $e_1,\ldots,e_D$ of $\mathcal V$ to an orthonormal basis of $\mathbb R^d$. In this basis, an observation $x$ has coordinates
\[
\underbrace{y=(\langle x,e_\ell\rangle)_{\ell=1}^{D}}_{\text{coordinates along }\mathcal V},
\qquad
\underbrace{z=(\langle x,e_\ell\rangle)_{\ell=D+1}^{d}}_{\text{coordinates along }\mathcal V^\perp}.
\]
Consider an observation $X=\theta+\varepsilon$ from a component with mean $\theta$ and noise $\varepsilon\sim\mathcal{N}(0,I_d)$. For every $\ell>D$, the direction $e_\ell$ is orthogonal to $\theta\in \mathcal V$, so $\langle X,e_\ell\rangle=\langle\varepsilon,e_\ell\rangle$. Thus the coordinates along $\mathcal V^\perp$ consist entirely of Gaussian noise and have the same standard Gaussian density $\phi_{d-D}(z)$ in every component. Within each component, the two coordinate blocks are independent because their joint distribution is Gaussian with identity covariance. The density of the observation at $(y,z)$ is therefore the product of its density along $\mathcal V$ and $\phi_{d-D}(z)$. Taking the weighted sum over components and factoring out $\phi_{d-D}(z)$ gives
\[
p_G(y,z)=f(y)\phi_{d-D}(z),\qquad p_{G_*}(y,z)=g(y)\phi_{d-D}(z),
\]
where $f$ and $g$ are the fitted and true densities on $\mathcal V$, respectively. Integrating over $z$ in the squared Hellinger distance, we obtain:
\begin{equation}\label{eq:hellinger-on-mean-span}
\begin{aligned}
h^2(p_G,p_{G_*})
&=\int_{\mathbb R^D}\int_{\mathbb R^{d-D}}
  \bigl(\sqrt{f(y)\phi_{d-D}(z)}-\sqrt{g(y)\phi_{d-D}(z)}\bigr)^2\,dz\,dy\\
&=\int_{\mathbb R^D}\bigl(\sqrt{f(y)}-\sqrt{g(y)}\bigr)^2\,dy
  \underbrace{\int_{\mathbb R^{d-D}}\phi_{d-D}(z)\,dz}_{=\,1}\\
&=h^2(f,g).
\end{aligned}
\end{equation}
Thus projection onto $\mathcal V$ preserves the Hellinger distance and hence the right-hand side of~\eqref{eq:polynomial-gaussian} exactly.
\end{itemize}

As a result, we prove~\eqref{eq:polynomial-gaussian} in dimension $D\le 2k$ with the same constant $C_{k,R,N}$. In these coordinates, we write $p_G$ and $p_{G_*}$ for the projected densities $f$ and $g$, respectively.

\medskip\noindent\emph{Step 2. Construct a polynomial of the observations.}\par\noindent
To use the Hellinger distance on the right-hand side of~\eqref{eq:polynomial-gaussian}, we seek a polynomial $H_U$ such that
\[
\int U(\theta)\,dG(\theta)=\int H_U(x)p_G(x)\,dx,
\qquad
\int U(\theta)\,dG_*(\theta)=\int H_U(x)p_{G_*}(x)\,dx.
\]
Subtracting these identities will express the difference on the left-hand side of~\eqref{eq:polynomial-gaussian} as an integral against $p_G-p_{G_*}$. To see what $H_U$ must satisfy, consider the $i^{\mathrm{th}}$ fitted component. It contributes $\pi_i U(\theta_i)$ to $\int U\,dG$. Since $p_G(x)=\sum_i\pi_i\phi_D(x-\theta_i)$, where $\phi_D$ is the standard Gaussian density on $\mathbb R^D$, the same component contributes
\[
\pi_i\int H_U(x)\phi_D(x-\theta_i)\,dx
=\pi_i\int H_U(\theta_i+z)\phi_D(z)\,dz
=\pi_i\mathbb E_Z[H_U(\theta_i+Z)],
\]
where the first equality uses $z=x-\theta_i$ and $Z\sim\mathcal{N}(0,I_D)$. For the $j^{\mathrm{th}}$ true component, the same change of variables gives the contribution $\pi_j^*\mathbb E_Z[H_U(\theta_j^*+Z)]$ to $\int H_U(x)p_{G_*}(x)\,dx$. The corresponding term in $\int U(\theta)\,dG_*(\theta)$ is $\pi_j^*U(\theta_j^*)$. To obtain both integral identities, it therefore suffices to choose $H_U$ whose expectation under a Gaussian component with mean $\theta$ equals $U(\theta)$, that is,
\begin{equation}\label{eq:proof-gaussian-correction-identity}
\mathbb E_Z[H_U(\theta+Z)]=U(\theta)
\qquad\text{for all }\theta\in\mathbb R^D.
\end{equation}

We already have the polynomial $U$, whose value at $\theta$ is the right-hand side of~\eqref{eq:proof-gaussian-correction-identity}. Therefore, we begin by evaluating $U$ at the observation $\theta+Z$ and calculating $\mathbb E_Z[U(\theta+Z)]-U(\theta)$ to identify the terms that a correction to $U$ must cancel. In the Taylor expansion about $\theta$, the constant term is $U(\theta)$, and terms with an odd power of any coordinate of $Z$ vanish in expectation. For a multi-index $\gamma$, independence and the Gaussian moments give $\mathbb E[Z^{2\gamma}]=(2\gamma)!/(2^{|\gamma|}\gamma!)$. Let $J=\lfloor N/2\rfloor$ and let $\mathcal L=\sum_{j=1}^D\partial_{x_j}^2$ be the Laplacian. Grouping the even terms by their total order gives
\begin{equation}\label{eq:proof-gaussian-polynomial-expectation}
\begin{aligned}
\mathbb E_Z[U(\theta+Z)]-U(\theta)
&=\sum_{s=1}^{J}\frac{1}{2^s}
  \sum_{|\gamma|=s}\frac{\partial^{2\gamma}U(\theta)}{\gamma!}\\
&=\sum_{s=1}^{J}\frac{\mathcal L^sU(\theta)}{2^s s!}
\qquad\text{(by the multinomial formula).}
\end{aligned}
\end{equation}

If $J=0$, the sum is empty and we take $H_U=U$. Otherwise, the first term to cancel is $\tfrac12\mathcal L U(\theta)$. To do so, subtract $\tfrac12\mathcal L U$ from $U$. Specifically, applying~\eqref{eq:proof-gaussian-polynomial-expectation} to $\mathcal L U$ gives
\[
\mathbb E_Z[(\mathcal L U)(\theta+Z)]
=\mathcal L U(\theta)
+\sum_{s=1}^{J-1}\frac{\mathcal L^{s+1}U(\theta)}{2^s s!}.
\]
Thus the correction cancels the term in $\mathcal L U(\theta)$ and contributes only to terms in $\mathcal L^2U(\theta),\ldots,\mathcal L^JU(\theta)$. More generally, adding a multiple of $\mathcal L^rU$ allows us to cancel the term in $\mathcal L^rU(\theta)$ without affecting any of the lower-order terms already canceled. Since each application of $\mathcal L$ lowers the degree by at least two, $\mathcal L^{J+1}U=0$. It therefore suffices to set $H_U=U+\sum_{r=1}^{J}a_r\mathcal L^rU$ and choose $a_1,\ldots,a_J$ in order.

To determine these coefficients, apply~\eqref{eq:proof-gaussian-polynomial-expectation} to each $\mathcal L^rU$, with $a_0=1$ and $\mathcal L^0U=U$. Collecting the terms in $\mathcal L^\ell U(\theta)$, we obtain
\[
\mathbb E_Z[H_U(\theta+Z)]-U(\theta)
=\sum_{\ell=1}^{J}
\left(
a_\ell+\sum_{r=0}^{\ell-1}\frac{a_r}{2^{\ell-r}(\ell-r)!}
\right)\mathcal L^\ell U(\theta).
\]
Setting each coefficient to zero determines $a_\ell$ from $a_0,\ldots,a_{\ell-1}$. For instance, $a_1=-1/2$, and if $J\ge 2$, then $a_2=-1/8-a_1/2=1/8$. In general, the recursion is solved by $a_r=(-1)^r/(2^r r!)$. Indeed, for each $1\le\ell\le J$, the coefficient in parentheses becomes
\[
\sum_{r=0}^{\ell}\frac{(-1)^r}{2^\ell r!(\ell-r)!}
=\frac{1}{2^\ell\ell!}\sum_{r=0}^{\ell}\binom{\ell}{r}(-1)^r
=0
\qquad\text{(by the binomial theorem).}
\]
Consequently, the polynomial
\begin{equation}\label{eq:proof-gaussian-correction-polynomial}
H_U(x)=\sum_{r=0}^{J}\frac{(-1)^r}{2^r r!}(\mathcal L^rU)(x)
\end{equation}
satisfies~\eqref{eq:proof-gaussian-correction-identity} for every fitted and true component mean.

\medskip\noindent\emph{Step 3. Bound the difference of polynomial averages.}\par\noindent
We first use~\eqref{eq:proof-gaussian-correction-identity} to express the difference of polynomial averages in terms of $p_G$ and $p_{G_*}$. Applying the identity at each fitted mean $\theta_i$ and summing with weights $\pi_i$ gives $\int U\,dG=\int H_U(x)p_G(x)\,dx$. Applying it at each true mean $\theta_j^*$ and summing with weights $\pi_j^*$ gives $\int U\,dG_*=\int H_U(x)p_{G_*}(x)\,dx$. Hence
\[
\int U\,dG-\int U\,dG_*=\int H_U(x)\{p_G(x)-p_{G_*}(x)\}\,dx.
\]
To obtain the Hellinger factor in~\eqref{eq:polynomial-gaussian}, we write $p_G-p_{G_*}=(\sqrt{p_G}-\sqrt{p_{G_*}})(\sqrt{p_G}+\sqrt{p_{G_*}})$. By Cauchy--Schwarz,
\begin{equation} \label{eq:proof-polynomial-hellinger-bound}
\begin{aligned}
\left|\int U\,dG-\int U\,dG_*\right|
&=\left|\int H_U(\sqrt{p_G}-\sqrt{p_{G_*}})
                   (\sqrt{p_G}+\sqrt{p_{G_*}})\,dx\right|\\
&\le \|\sqrt{p_G}-\sqrt{p_{G_*}}\|_2\,
      \|H_U(\sqrt{p_G}+\sqrt{p_{G_*}})\|_2
      &&\quad\text{(by Cauchy--Schwarz)}\\
&=h(p_G,p_{G_*})
   \left[\int H_U^2(\sqrt{p_G}+\sqrt{p_{G_*}})^2\,dx\right]^{1/2}
      &&\quad\text{(by definition of $h$)}\\
&\le h(p_G,p_{G_*})
   \left[2\int H_U^2(p_G+p_{G_*})\,dx\right]^{1/2}.
\end{aligned}
\end{equation}
The remaining factor is a square root, so it suffices to bound the second moment of $H_U$ under each density by a constant times $\|U\|_{\mathrm{coef}}^2$. To bound these second moments, write $H_U(x)=\sum_{|\alpha|\le N}c_\alpha x^\alpha$. Since $|x_j|\le\|x\|$ for every $j$, we have
\[
|x^\alpha|
=\prod_{j=1}^D|x_j|^{\alpha_j}
\le\prod_{j=1}^D(1+\|x\|)^{\alpha_j}
=(1+\|x\|)^{|\alpha|}
\le(1+\|x\|)^N,
\]
where the last inequality uses $|\alpha|\le N$ and $1+\|x\|\ge1$. Applying the triangle inequality to the expansion of $H_U$ gives
\begin{equation}\label{eq:proof-corrected-pointwise}
|H_U(x)|
\le \sum_{|\alpha|\le N}|c_\alpha|\,|x^\alpha|
\le (1+\|x\|)^N\sum_{|\alpha|\le N}|c_\alpha|
= (1+\|x\|)^N\|H_U\|_{\mathrm{coef}}.
\end{equation}
To express this bound in terms of $\|U\|_{\mathrm{coef}}$, we bound the coefficient norm of each $\mathcal L^rU$ in~\eqref{eq:proof-gaussian-correction-polynomial}. For a monomial $x^\alpha$ of degree $n=|\alpha|$, let $e_j$ be the $j^{\mathrm{th}}$ coordinate vector. Differentiating twice with respect to $x_j$ gives $\alpha_j(\alpha_j-1)x^{\alpha-2e_j}$ when $\alpha_j\ge2$ and gives zero otherwise. Thus,
$
\mathcal Lx^\alpha
=\sum_{j:\,\alpha_j\ge2}\alpha_j(\alpha_j-1)x^{\alpha-2e_j}.
$
The monomials $x^{\alpha-2e_j}$ are distinct for different $j$, and their coefficients are nonnegative. Hence
\[
\|\mathcal L x^\alpha\|_{\mathrm{coef}}=\sum_{j=1}^D\alpha_j(\alpha_j-1)\overset{\mathrm{(i)}}{\le}\left(\sum_{j=1}^D\alpha_j\right)^2-\sum_{j=1}^D\alpha_j=n(n-1),
\]
where (i) follows because the cross terms are non-negative. By the triangle inequality, $\|\mathcal LP\|_{\mathrm{coef}}\le n(n-1)\|P\|_{\mathrm{coef}}$ for any polynomial $P$ of degree at most $n$. Each surviving monomial loses exactly two degrees under $\mathcal L$, so $\mathcal L^{s-1}U$ has degree at most $N-2s+2$. Iterating the coefficient bound with $P=\mathcal L^{s-1}U$ and $n=N-2s+2$ for $s=1,\ldots,r$ gives
\[
\|\mathcal L^rU\|_{\mathrm{coef}}
\le \left[\prod_{s=1}^{r}(N-2s+2)(N-2s+1)\right]\|U\|_{\mathrm{coef}}
=\frac{N!}{(N-2r)!}\|U\|_{\mathrm{coef}},
\qquad 0\le r\le J.
\]
Substituting into~\eqref{eq:proof-gaussian-correction-polynomial}, we obtain
\begin{equation} \label{eq:proof-corrected-coefficient-bound}
\|H_U\|_{\mathrm{coef}}
\le
\left(\sum_{r=0}^J\frac{N!}{2^r r!(N-2r)!}\right)
\|U\|_{\mathrm{coef}}
\le C_N\|U\|_{\mathrm{coef}}.
\end{equation}

We now bound the two integrals of $H_U^2$ in~\eqref{eq:proof-polynomial-hellinger-bound}. For a component with mean $\theta$, write its observation as $\theta+Z$, where $Z\sim\mathcal{N}(0,I_D)$. Combining~\eqref{eq:proof-corrected-pointwise} at $x=\theta+Z$ with~\eqref{eq:proof-corrected-coefficient-bound}, and using $\|\theta+Z\|\le R+\|Z\|$, we obtain:
\begin{equation}\label{eq:proof-corrected-second-moment}
\mathbb E_Z[H_U(\theta+Z)^2]
\le C_N^2\|U\|_{\mathrm{coef}}^2
    \mathbb E_Z[(1+R+\|Z\|)^{2N}]
\le C_{k,R,N}\|U\|_{\mathrm{coef}}^2.
\end{equation}
For the last inequality in~\eqref{eq:proof-corrected-second-moment}, recall from Step~1 that $Z$ is the Gaussian noise in the $D$ coordinates of $\mathcal V$, with $D\le 2k$. To bound its moment uniformly over $D$, append $2k-D$ independent standard normal variables $W_1,\ldots,W_{2k-D}$, independent of $Z$, to form $\widetilde Z=(Z,W_1,\ldots,W_{2k-D})\sim\mathcal{N}(0,I_{2k})$. Since $\|\widetilde Z\|^2=\|Z\|^2+\sum_{\ell=1}^{2k-D}W_\ell^2$, we have
\[
\mathbb E_Z[(1+R+\|Z\|)^{2N}]
\le \mathbb E_{\widetilde Z}[(1+R+\|\widetilde Z\|)^{2N}].
\]
The right-hand side is a finite Gaussian moment in dimension $2k$ and depends only on $k$, $R$, and $N$.

Each mixture integral is the weighted sum of its component second moments. Applying~\eqref{eq:proof-corrected-second-moment} to every fitted and true mean and using $\sum_i\pi_i=\sum_j\pi_j^*=1$, we obtain
\[
\begin{aligned}
\int H_U(x)^2p_G(x)\,dx
&=\sum_i\pi_i\mathbb E_Z[H_U(\theta_i+Z)^2]
 \le C_{k,R,N}\|U\|_{\mathrm{coef}}^2,\\
\int H_U(x)^2p_{G_*}(x)\,dx
&=\sum_j\pi_j^*\mathbb E_Z[H_U(\theta_j^*+Z)^2]
 \le C_{k,R,N}\|U\|_{\mathrm{coef}}^2.
\end{aligned}
\]
Substituting these bounds into~\eqref{eq:proof-polynomial-hellinger-bound} gives
\[
\left|\int U\,dG-\int U\,dG_*\right|
\le 2\sqrt{C_{k,R,N}}\,\|U\|_{\mathrm{coef}}\,h(p_G,p_{G_*}),
\]
which proves~\eqref{eq:polynomial-gaussian} after renaming the constant.
\end{proof}

\subsection{Finite-Support Projection}\label{proof:projection}
In the subsequent arguments, we specify a value at each support point and construct a polynomial that takes those values. To apply the Hellinger bound in~\eqref{eq:polynomial-gaussian} to these polynomials, we also need to control their coefficient norms. For this purpose, we use Lemma~\ref{lem:bounded-hermite-interpolation}, which bounds the coefficient norm of the interpolating polynomial in terms of the derivatives of the function being interpolated. Because that lemma concerns interpolation in one variable, we first project the support points onto a line and interpolate at their projected coordinates. For a unit vector $v$, the projected distance between support points $x$ and $y$ is $|v^\top x-v^\top y|$. To turn a Wasserstein bound on the line into a bound in the original space, we need $\|x-y\|$ to be bounded by this distance up to a constant for every pair of support points. The following lemma shows that a single direction $v$ works for all pairs, with a constant depending only on $k$, and that the Hellinger distance between the mixture densities does not increase under projection.

\begin{lemma}[Finite-support projection]\label{lem:finite-support-projection}
Suppose that $\mathcal A\subset\mathbb R^d$ contains at most $2k$ distinct points. Then there exist a constant $c_k\in(0,1]$ depending only on $k$ and a unit vector $v\in\mathbb R^d$ such that
\begin{equation}\label{eq:finite-support-projection}
 |v^\top(x-y)|\ge c_k\|x-y\|_2,
 \qquad x,y\in\mathcal A.
\end{equation}
If $\mathcal A$ contains at least two points, then $v$ can be chosen in the span of the differences $x-y$ with $x,y\in\mathcal A$, and hence in the linear span of $\mathcal A$.

Now let $G$ and $H$ be probability measures supported on $\mathcal A$, and let $G_v$ and $H_v$ denote their respective projections under the map $x\mapsto v^\top x$. Then we have
\begin{equation}\label{eq:projection-transport}
 W_2(G,H)\le c_k^{-1}W_2(G_v,H_v),\qquad
 h(p_{G_v},p_{H_v})\le h(p_G,p_H).
\end{equation}
\end{lemma}

\begin{proof}
The proof proceeds in three steps. First, for a fixed pair of distinct support points, we bound the probability that a random direction makes their projected distance too small relative to their original distance. Second, since $\mathcal A$ contains only finitely many pairs, we use a union bound to choose a single direction $v$ that satisfies~\eqref{eq:finite-support-projection} for every pair. Third, we use the pairwise distance bound to lift a coupling on the line to a coupling in the original space, which gives the Wasserstein bound in~\eqref{eq:projection-transport}. If $X$ has density $p_G$ or $p_H$, then its projected coordinate $v^\top X$ has density $p_{G_v}$ or $p_{H_v}$, respectively. We then use Cauchy--Schwarz to show that the Hellinger distance between these projected densities is at most the original Hellinger distance.

\medskip\noindent\emph{Step 1. Bound the probability of a small projected distance.}\par\noindent
For a fixed pair of distinct points $x,y\in\mathcal A$ and $0<t\le 1/2$, we seek a bound on the probability that their projected distance is less than $t\|x-y\|_2$. We need the same bound for every pair in order to apply a union bound in Step~2. If $\mathcal A$ is empty, there are no pairs to consider. If $\mathcal A$ consists of one point, then $x=y$ is the only choice and both sides of~\eqref{eq:finite-support-projection} are zero. As a result, we focus on the case $|\mathcal A|\ge2$ in this step.

Since the projected distance along a unit vector $v$ depends on $x$ and $y$ through their difference $x-y$, we choose the direction in $E=\operatorname{span}\{x-y:x,y\in\mathcal A\}$. The advantage of this choice is that the dimension of $E$ is bounded in terms of $k$. Indeed, fix $x_0\in\mathcal A$ and write $x-y=(x-x_0)-(y-x_0)$. Thus the $|\mathcal A|-1$ vectors $x-x_0$ with $x\ne x_0$ span $E$, so $D=\dim E\le|\mathcal A|-1\le 2k-1$. If $D=1$, every difference lies on the same line, and projection onto that line preserves every pairwise distance. It remains to consider $D\ge2$.

Let $Z$ be a standard Gaussian vector in $E$ and set $V=Z/\|Z\|_2$. Since the distribution of $Z$ is invariant under rotations of $E$, $V$ is uniform on the unit sphere in $E$. For distinct points $x,y\in\mathcal A$, let $u=(x-y)/\|x-y\|_2$ be the unit vector pointing from $y$ to $x$. The ratio of the projected distance to the original distance is $|V^\top(x-y)|/\|x-y\|_2=|V^\top u|$, so the event of interest is $|V^\top u|<t$.

To compute $V^\top u=(u^\top Z)/\|Z\|_2$, choose an orthonormal basis of $E$ with first vector $u$. In this basis, the numerator $g=u^\top Z$ is the first coordinate of $Z$. The vector $g\,u$ is therefore the projection of $Z$ onto the line spanned by $u$, and $W=Z-g\,u$ is perpendicular to $u$. Hence
\[
Z=\underbrace{g\,u}_{\text{along }u}+\underbrace{W}_{\text{perpendicular to }u},
\qquad
\|Z\|_2^2=g^2+\|W\|_2^2.
\]
The coordinates of $Z$ in this basis are independent standard normals. In particular, $g\sim\mathcal{N}(0,1)$ is independent of $W$, whose coordinates in the remaining $D-1$ directions are also standard normal. Substituting the expressions for $u^\top Z$ and $\|Z\|_2$ gives
\[
|V^\top u|<t
\iff \frac{|g|}{\sqrt{g^2+\|W\|_2^2}}<t
\iff (1-t^2)g^2<t^2\|W\|_2^2
\iff |g|<\frac{t\|W\|_2}{\sqrt{1-t^2}}.
\]

Write $a(W)=t\|W\|_2/\sqrt{1-t^2}$. Conditional on $W$, the endpoints of $(-a(W),a(W))$ are fixed, and $g$ has the standard normal density by independence. Thus
\[
\mathbb P(|V^\top u|<t\mid W)
=\int_{-a(W)}^{a(W)}\frac{e^{-s^2/2}}{\sqrt{2\pi}}\,ds
\le \frac{2a(W)}{\sqrt{2\pi}}
=\frac{2t\|W\|_2}{\sqrt{2\pi(1-t^2)}},
\]
where the inequality uses $e^{-s^2/2}\le1$. To obtain the unconditional probability, we take expectations over $W$ on both sides. With $A_k=\sqrt{2k}$, this yields
\begin{equation}\label{eq:projection-small-ball}
\begin{aligned}
\mathbb P(|V^\top u|<t)
&=\mathbb E_W\!\left[\mathbb P(|V^\top u|<t\mid W)\right]
\le \mathbb E_W\!\left[\frac{2t\|W\|_2}{\sqrt{2\pi(1-t^2)}}\right]\\
&=\frac{2t}{\sqrt{2\pi(1-t^2)}}\,\mathbb E_W\|W\|_2
\le \frac{2t\sqrt{D-1}}{\sqrt{2\pi(1-t^2)}}
\le 2A_k t.
\end{aligned}
\end{equation}
Here Cauchy--Schwarz gives $\mathbb E_W\|W\|_2\le(\mathbb E_W\|W\|_2^2)^{1/2}=\sqrt{D-1}$, since each of the $D-1$ coordinates along the orthogonal directions has second moment one. The last inequality uses $D\le2k-1$ and $1-t^2\ge3/4$. Thus, for every distinct pair $x,y\in\mathcal A$, the probability that $|V^\top(x-y)|<t\|x-y\|_2$ is at most $2A_k t$.

\medskip\noindent\emph{Step 2. Choose a single direction for all pairs.}\par\noindent
When $x=y$, both sides of~\eqref{eq:finite-support-projection} are zero for every direction. Consequently, we now need to choose a direction that satisfies the inequality for all distinct pairs. Fix $0<t\le 1/2$. As in Step~1, draw a standard Gaussian vector $Z$ in $E$ and set $V=Z/\|Z\|_2$, so that $V$ is uniform on the unit sphere in $E$. We use this single direction to project every point in $\mathcal A$. Let $B_t$ be the event that $|V^\top(x-y)|<t\|x-y\|_2$ for at least one distinct pair $x,y\in\mathcal A$. Here the points of $\mathcal A$ are fixed, and the probability is taken over the choice of $V$. For each fixed pair of distinct points $x,y\in\mathcal A$, \eqref{eq:projection-small-ball} gives $\mathbb P(|V^\top(x-y)|<t\|x-y\|_2)\le 2A_kt$. Because $B_t$ is the union of these events over at most $N_k=\binom{2k}{2}$ unordered pairs, the union bound gives $\mathbb P(B_t)\le 2A_kN_kt$.

On the complement $B_t^c$, the same direction $V$ satisfies $|V^\top(x-y)|\ge t\|x-y\|_2$ for every distinct pair. To prove that such a direction exists, we need $\mathbb P(B_t^c)>0$. By the bound above,
\[
\mathbb P(B_t^c)=1-\mathbb P(B_t)\ge 1-2A_kN_kt.
\]
We choose $t$ so that this lower bound is at least $1/2$, which holds whenever $t\le 1/(4A_kN_k)$. Combined with the restriction $t\le 1/2$ in~\eqref{eq:projection-small-ball}, we set $c_k=\min\!\left\{\frac12,\frac{1}{4A_kN_k}\right\}$. With $t=c_k$, we have $\mathbb P(B_{c_k}^c)\ge 1/2>0$. As a result, we can choose a unit vector $v\in E$ for which \eqref{eq:finite-support-projection} holds simultaneously for all $x,y\in\mathcal A$.

\medskip\noindent\emph{Step 3. Compare the Wasserstein and Hellinger distances under projection.}\par\noindent
Fix the direction $v$ chosen in Step~2. We prove the two inequalities in~\eqref{eq:projection-transport} in turn.
\begin{itemize}
\item \emph{Wasserstein distance.} Consider an optimal coupling of $G_v$ and $H_v$ on the line. We first show how to use this coupling to transport mass from $G$ to $H$. By~\eqref{eq:finite-support-projection}, distinct points $x,y\in\mathcal A$ satisfy $|v^\top x-v^\top y|\ge c_k\|x-y\|_2>0$. Each projected point $v^\top x$ therefore corresponds to exactly one original point $x\in\mathcal A$. Indeed, if another point $y\in\mathcal A$ had the same projection as $x$, then $|v^\top x-v^\top y|$ would be zero, contradicting the strict lower bound above for distinct points.

Let $\gamma_{xy}$ be the mass that the projected coupling sends from $v^\top x$ to $v^\top y$. The total mass sent from $x$ and the total mass received at $y$ are given by the row and column sums, respectively:
\[
\sum_{y\in\mathcal A}\gamma_{xy}=G_v(\{v^\top x\})=G(\{x\}),\qquad \sum_{x\in\mathcal A}\gamma_{xy}=H_v(\{v^\top y\})=H(\{y\}).
\]
In each identity, the first equality follows from the marginals of the projected coupling. The second follows from the uniqueness established above: $x$ is the only point of $\mathcal A$ that projects to $v^\top x$, and likewise for $y$. The matrix $(\gamma_{xy})_{x,y\in\mathcal A}$ therefore has marginals $G$ and $H$ and defines a coupling of these measures in the original space. Accordingly, the optimal cost $W_2^2(G,H)$ is at most the cost of this particular coupling. Applying~\eqref{eq:finite-support-projection} to the distance traveled by each mass $\gamma_{xy}$ gives
\[
\begin{aligned}
W_2^2(G,H)&\le \sum_{x,y\in\mathcal A}\gamma_{xy}\|x-y\|_2^2\le c_k^{-2}\sum_{x,y\in\mathcal A}\gamma_{xy}|v^\top x-v^\top y|^2=c_k^{-2}W_2^2(G_v,H_v).
\end{aligned}
\]
The last equality holds because we chose an optimal coupling on the line. Taking square roots gives the first inequality in~\eqref{eq:projection-transport}.

\item \emph{Hellinger distance.} Write an observation as $x=sv+z$, where $s=v^\top x$ is its projected coordinate and $z\in v^\perp$. Under a Gaussian component with mean $\theta$, the coordinate $s$ has distribution $\mathcal{N}(v^\top\theta,1)$. After averaging over $\theta\sim G$, its density is therefore $p_{G_v}$. We can also compute $p_{G_v}(s)$ directly from $p_G$. For fixed $s$, the points $x$ satisfying $v^\top x=s$ are precisely those of the form $x=sv+z$ with $z\in v^\perp$. The marginal density at $s$ is then obtained by holding $s$ fixed and integrating $p_G(sv+z)$ over $z\in v^\perp$. Applying the same argument to $H$ gives the two marginal densities
\[
p_{G_v}(s)=\int_{v^\perp}p_G(sv+z)\,dz,\qquad p_{H_v}(s)=\int_{v^\perp}p_H(sv+z)\,dz.
\]

To compare the Hellinger distances, recall that $h^2(p,q)=2-2\int\sqrt{pq}$. We then compare the integrals of the square roots before and after projection. For each fixed $s$, Cauchy--Schwarz gives
\[
\begin{aligned}
\int_{v^\perp}\sqrt{p_G(sv+z)p_H(sv+z)}\,dz
&\le \left(\int_{v^\perp}p_G(sv+z)\,dz\right)^{1/2}\left(\int_{v^\perp}p_H(sv+z)\,dz\right)^{1/2}\\
&=\sqrt{p_{G_v}(s)p_{H_v}(s)}.
\end{aligned}
\]
The preceding inequality holds for each $s\in\mathbb R$. We now integrate both sides over $s$. On the left, $x=sv+z$ ranges over $\mathbb R^d$ as $s$ ranges over $\mathbb R$ and $z$ ranges over $v^\perp$. In an orthonormal basis with first vector $v$, the coordinate along $v$ is $s$ and the remaining coordinates describe $z$. This change of basis preserves volume, so $dx=dz\,ds$ and
\[
\begin{aligned}
\int_{\mathbb R^d}\sqrt{p_G(x)p_H(x)}\,dx
&=\int_{\mathbb R}\left[\int_{v^\perp}\sqrt{p_G(sv+z)p_H(sv+z)}\,dz\right]ds\le \int_{\mathbb R}\sqrt{p_{G_v}(s)p_{H_v}(s)}\,ds.
\end{aligned}
\]
Subtracting twice each integral from $2$ reverses the inequality, giving $h^2(p_{G_v},p_{H_v})\le h^2(p_G,p_H)$. Taking square roots proves the second inequality in~\eqref{eq:projection-transport}.
\end{itemize}
\end{proof}

\subsection{Polynomial Interpolation at the Projected Support Points}\label{proof:interpolation}
By Lemma~\ref{lem:finite-support-projection}, we can fix a unit vector $v$ satisfying~\eqref{eq:finite-support-projection}. This inequality ensures that distinct points in the union of the two supports have distinct projected coordinates, which we denote by $\xi_1,\ldots,\xi_s$. Our goal is to bound the difference between the integrals of a smooth function $f$ under the two projected mixing measures. Each integral is a weighted sum of the values $f(\xi_j)$, so replacing $f$ by a polynomial $A$ satisfying $A(\xi_j)=f(\xi_j)$ for every $j$ leaves both integrals unchanged. To apply the polynomial Hellinger bound in~\eqref{eq:polynomial-gaussian} to $A$, we need to control its coefficient norm. As the projected points can be arbitrarily close, we need a bound that is uniform over their locations in $[-R,R]$. The following lemma constructs such a polynomial and bounds its coefficient norm in terms of $R$ and the derivatives of $f$. It also shows that if $A$ and $f$ have the same value and the same derivatives through order $\mu_j-1$ at $\xi_j$, then the error $f(x)-A(x)$ contains the factor $(x-\xi_j)^{\mu_j}$.

\begin{lemma}[Interpolation bounds independent of point spacing]
\label{lem:bounded-hermite-interpolation}
Let $R>0$, and let $\xi_1,\ldots,\xi_s$ be distinct points in $[-R,R]$. For each $j$, let $\mu_j$ be a positive integer and set $N=\sum_{j=1}^s\mu_j$. Suppose that $f\in C^N([-R,R])$, which implies that $f$ has continuous derivatives through order $N$ on $[-R,R]$. Then there exists a unique polynomial $A$ of degree at most $N-1$ such that
\[
A^{(\ell)}(\xi_j)=f^{(\ell)}(\xi_j),
\qquad 0\le\ell<\mu_j,\quad 1\le j\le s.
\]

\noindent For $0\le r\le N$ and points $t_0,\ldots,t_r\in[-R,R]$, let $P_r$ be the polynomial of degree at most $r$ determined by the same conditions on this list, such that if a point $t$ occurs $m$ times, then $P_r^{(\ell)}(t)=f^{(\ell)}(t)$ for $0\le\ell<m$. We denote the coefficient of $x^r$ in $P_r(x)$ by $f[t_0,\ldots,t_r]$ and call it the divided difference of order $r$.

\noindent Form the list $z_1,\ldots,z_N$ by repeating each $\xi_j$ exactly $\mu_j$ times. Then $A$ has the Newton representation and coefficient bound
\begin{equation}\label{eq:bounded-hermite-coefficients}
A(x)=\sum_{r=0}^{N-1}f[z_1,\ldots,z_{r+1}]\prod_{\ell=1}^{r}(x-z_\ell),
\qquad
\|A\|_{\rm coef}\le\sum_{r=0}^{N-1}\frac{(1+R)^r}{r!}\|f^{(r)}\|_\infty.
\end{equation}
Moreover, for every $x\in[-R,R]$, the error satisfies
\begin{equation}\label{eq:bounded-hermite-remainder}
f(x)-A(x)=f[z_1,\ldots,z_N,x]\prod_{j=1}^{s}(x-\xi_j)^{\mu_j},
\qquad
|f[z_1,\ldots,z_N,x]|\le\frac{\|f^{(N)}\|_\infty}{N!}.
\end{equation}
Here all supremum norms are taken over $[-R,R]$. Both bounds hold uniformly over the choice of distinct points $\xi_1,\ldots,\xi_s$ in this interval.
\end{lemma}

\begin{proof}
We divide the proof into three steps. First, we show that the conditions on the values and derivatives at $\xi_1,\ldots,\xi_s$ determine a unique polynomial $A$ of degree at most $N-1$. Next, to impose one condition at a time, we form the list $z_1,\ldots,z_N$ by writing $\xi_j$ once for its function value and once more for each derivative specified at that point. Each entry then corresponds to one condition, and comparing the polynomials before and after imposing it identifies the term added at that step. Summing these terms and bounding their coefficients gives~\eqref{eq:bounded-hermite-coefficients}. Finally, to compute the error $f(x)-A(x)$ at a fixed $x\in[-R,R]$, we extend the list by one entry, $x$, and apply the same construction once more. The resulting polynomial takes the value $f(x)$ at $x$, so its difference from $A$ at that point is exactly the error we seek. The formula and bound for this last term give~\eqref{eq:bounded-hermite-remainder}.

\medskip\noindent\emph{Step 1. Existence and uniqueness of the polynomial.}\par\noindent
At each point $\xi_j$, we prescribe the value of $A$ and its derivatives of orders $1,\ldots,\mu_j-1$. This gives $\mu_j$ conditions at $\xi_j$ and hence $N=\sum_{j=1}^s\mu_j$ conditions in total. Write $A(x)=\sum_{r=0}^{N-1}a_rx^r$. Each condition $A^{(\ell)}(\xi_j)=f^{(\ell)}(\xi_j)$ is linear in the coefficients $a_0,\ldots,a_{N-1}$, so these coefficients solve a square system of $N$ linear equations. If two polynomials $A_1$ and $A_2$ satisfy the prescribed conditions, then their difference $P=A_1-A_2$ satisfies $P^{(\ell)}(\xi_j)=0$ for every $j$ and $0\le\ell<\mu_j$, because both derivatives equal $f^{(\ell)}(\xi_j)$. Thus, our task is to examine which polynomials of degree at most $N-1$ can satisfy all these zero conditions.

Fix $j$ and expand $P$ in powers of $x-\xi_j$. For $0\le\ell<\mu_j$, the coefficient of $(x-\xi_j)^\ell$ is $P^{(\ell)}(\xi_j)/\ell!$, which vanishes by the conditions at $\xi_j$. Factoring $(x-\xi_j)^{\mu_j}$ out of the remaining terms, we obtain
\[
P(x)=\sum_{\ell=\mu_j}^{N-1}\frac{P^{(\ell)}(\xi_j)}{\ell!}(x-\xi_j)^\ell=(x-\xi_j)^{\mu_j}Q_j(x),
\]
where $Q_j$ is a polynomial. To combine the factors from distinct points, consider $\xi_i$ with $i\ne j$. The same calculation in powers of $x-\xi_i$ shows that $P$ contains the factor $(x-\xi_i)^{\mu_i}$. Since $(x-\xi_j)^{\mu_j}$ is nonzero at $\xi_i$, the full factor $(x-\xi_i)^{\mu_i}$ must occur in $Q_j$. Accordingly, we can extract the factors successively to obtain:
\[
P(x)=\left[\prod_{j=1}^{s}(x-\xi_j)^{\mu_j}\right]Q(x)
\]
with $Q$ a polynomial. If $P$ were nonzero, its degree would be at least the degree of the product, namely $\sum_{j=1}^{s}\mu_j=N$. This contradicts $\deg P\le N-1$, so $P$ is the zero polynomial. The unknowns in the homogeneous system are the coefficients of $P=A_1-A_2$. As $P$ is the zero polynomial, these coefficients are all zero. The homogeneous system has only the zero solution, which means that the columns of the coefficient matrix are linearly independent. These $N$ columns form a basis of $\mathbb R^N$, so the matrix is invertible. In particular, the vector of prescribed values and derivatives of $f$ has a unique representation in this basis. Its coordinates $(a_0,\ldots,a_{N-1})$ are the coefficients of the required polynomial $A$. This proves the existence and uniqueness of the polynomial $A$.

\medskip\noindent\emph{Step 2. Newton representation and coefficient bound.}\par\noindent
We derive~\eqref{eq:bounded-hermite-coefficients} by adding the conditions in the order specified by $z_1,\ldots,z_N$. The first occurrence of a point specifies the value of $f$ there, the second specifies its first derivative, and each subsequent occurrence specifies the next derivative. For $0\le r\le N-1$, let $A_r$ be the polynomial of degree at most $r$ satisfying the conditions associated with $z_1,\ldots,z_{r+1}$. Step~1 applied to these $r+1$ conditions gives existence and uniqueness of $A_r$. With only the first condition imposed, $A_0$ is the constant polynomial $A_0(x)=f(z_1)$. At $r=N-1$, all $N$ conditions have been imposed, so uniqueness in Step~1 gives $A_{N-1}=A$.

Fix $1\le r\le N-1$. Before we impose the condition at $z_{r+1}$, the first $r$ conditions determine $A_{r-1}$. After we add this condition, the polynomial is $A_r$ and the term added at this stage is $A_r-A_{r-1}$. If a point $t$ occurs $m$ times among $z_1,\ldots,z_r$, their difference and its derivatives through order $m-1$ vanish at $t$. If $t$ occurs $m$ times among $z_1,\ldots,z_r$, both $A_r^{(\ell)}(t)$ and $A_{r-1}^{(\ell)}(t)$ equal $f^{(\ell)}(t)$ for $0\le\ell<m$. The first $m$ coefficients in the expansion of $A_r-A_{r-1}$ in powers of $x-t$ are thus zero, so $(x-t)^m$ is a common factor of the difference. As in Step~1, we can extract these factors for all distinct points in the list. Their product is $\prod_{\ell=1}^r(x-z_\ell)$, since each occurrence of $t$ contributes one copy of $x-t$. Its degree is $r$, while $A_r-A_{r-1}$ has degree at most $r$, so the remaining factor is a scalar $b_r$:
\[
A_r(x)-A_{r-1}(x)=b_r\prod_{\ell=1}^r(x-z_\ell).
\]
The term $x^r$ arises in $\prod_{\ell=1}^r(x-z_\ell)$ only by taking $x$ from each factor, so the product contributes $b_rx^r$ after multiplication by $b_r$. Since $A_{r-1}$ has degree at most $r-1$, the coefficient of $x^r$ in $A_r$ is $b_r$. In the Newton representation,\footnote{This representation adds the differences $A_r-A_{r-1}$ to $A_0$. For example, $A_1(x)=f(z_1)+b_1(x-z_1)$. If $z_2\ne z_1$, the condition $A_1(z_2)=f(z_2)$ gives $b_1=(f(z_2)-f(z_1))/(z_2-z_1)$, the first divided difference. If $z_2=z_1$, the second condition is $A_1'(z_1)=f'(z_1)$, so $b_1=f'(z_1)$.} the coefficient $b_r$ multiplying $\prod_{\ell=1}^r(x-z_\ell)$ is denoted by $f[z_1,\ldots,z_{r+1}]$ and is called the divided difference of order $r$. Adding the successive differences to $A_0$ yields
\[
A(x)=A_0(x)+\sum_{r=1}^{N-1}\bigl(A_r(x)-A_{r-1}(x)\bigr)=\sum_{r=0}^{N-1}b_r\prod_{\ell=1}^r(x-z_\ell),
\]
where the product for $r=0$ equals one.

It remains to prove the coefficient bound in~\eqref{eq:bounded-hermite-coefficients}. Recall that $\|A\|_{\rm coef}$ is the sum of the absolute values of the coefficients of $A$ in powers of $x$. Applying the triangle inequality to the representation above gives
\[
\|A\|_{\rm coef}
\le \sum_{r=0}^{N-1}|b_r|\left\|\prod_{\ell=1}^{r}(x-z_\ell)\right\|_{\rm coef}.
\]
We bound the two factors in each summand separately.

\begin{itemize}
\item \emph{The coefficient $b_r$.} Fix $1\le r\le N-1$. The coefficient of $x^r$ in $A_r$ is $b_r$, so differentiating $r$ times gives $A_r^{(r)}=r!b_r$. To bound $b_r$ in terms of $f$, it thus suffices to find a point $\eta\in[-R,R]$ at which $f^{(r)}(\eta)=A_r^{(r)}(\eta)$. Set $g=f-A_r$ and let $t_1<\cdots<t_q$ be the distinct points among $z_1,\ldots,z_{r+1}$. If $t_i$ occurs $m_i$ times, then $A_r^{(\ell)}(t_i)=f^{(\ell)}(t_i)$ for $0\le\ell<m_i$. Thus $g=f-A_r$ has a zero of multiplicity at least $m_i$ at each $t_i$. The list $z_1,\ldots,z_{r+1}$ contains $r+1$ entries, and each occurrence of $t_i$ contributes one to $m_i$. It follows that $\sum_{i=1}^q m_i=r+1$, so $g$ has at least $r+1$ zeros counted with multiplicity.

To see how many zeros remain after differentiation, consider first the points $t_i$ themselves. Whenever $m_i\ge2$, the vanishing of $g'(t_i),\ldots,g^{(m_i-1)}(t_i)$ gives a zero of $g'$ of multiplicity at least $m_i-1$. In addition, Rolle's theorem\footnote{If a function is continuous on $[a,b]$, differentiable on $(a,b)$, and takes the same value at $a$ and $b$, then its derivative vanishes at some point of $(a,b)$.} gives a zero of $g'$ strictly between each two consecutive points $t_i$ and $t_{i+1}$. These $q-1$ interior zeros are distinct from the $t_i$, so $g'$ has at least $\sum_{i=1}^q(m_i-1)+(q-1)=r$ zeros counted with multiplicity. Applying the same count to successive derivatives leaves at least one zero $\eta$ of $g^{(r)}$ in $[-R,R]$. At this point $f^{(r)}(\eta)=A_r^{(r)}(\eta)=r!b_r$, which yields
\[
|b_r|=\frac{|f^{(r)}(\eta)|}{r!}\le\frac{\|f^{(r)}\|_\infty}{r!}.
\]
For $r=0$, the same bound follows directly from $b_0=f(z_1)$.

\item \emph{The product $\prod_{\ell=1}^{r}(x-z_\ell)$.} We now need to consider how the coefficient norm changes when we multiply a polynomial $P$ by one factor $x-z_\ell$. For this purpose, write $(x-z_\ell)P=xP-z_\ell P$. Multiplication by $x$ shifts each coefficient to the next power of $x$, so $\|xP\|_{\rm coef}=\|P\|_{\rm coef}$  Multiplication by $z_\ell$ scales the norm by $|z_\ell|$. The triangle inequality now gives
\[
\|(x-z_\ell)P\|_{\rm coef}
\le \|xP\|_{\rm coef}+|z_\ell|\|P\|_{\rm coef}
=(1+|z_\ell|)\|P\|_{\rm coef}.
\]
Starting with the constant polynomial $1$ and applying this inequality to the $r$ factors in turn, we obtain
\[
\left\|\prod_{\ell=1}^{r}(x-z_\ell)\right\|_{\rm coef}
\le \prod_{\ell=1}^{r}(1+|z_\ell|)
\le (1+R)^r,
\]
where the last inequality follows from $|z_\ell|\le R$ for every $\ell$.
\end{itemize}

\noindent Combining the two estimates gives $\|A\|_{\rm coef}\le\sum_{r=0}^{N-1}(1+R)^r\|f^{(r)}\|_\infty/r!$, as claimed in~\eqref{eq:bounded-hermite-coefficients}.

\medskip\noindent\emph{Step 3. The error at a fixed point.}\par\noindent
Fix $x\in[-R,R]$. To express $f(x)-A(x)$ as the difference between two successive polynomials evaluated at $x$, add $x$ as the last entry of the list $z_1,\ldots,z_N$. If $x$ is a new point, the additional condition prescribes the value $f(x)$. If $x=\xi_j$, the first $\mu_j$ occurrences already prescribe the value and the derivatives through order $\mu_j-1$, so the new occurrence prescribes the derivative of order $\mu_j$. This derivative exists because $f\in C^N([-R,R])$ guarantees continuous derivatives of every order up to $N$, and the required order $\mu_j$ is at most $\sum_{i=1}^s\mu_i=N$. The extended list now specifies $N+1$ conditions. Applying the argument of Step~1 with $N+1$ in place of $N$, we obtain a unique polynomial $A_N$ of degree at most $N$ satisfying all of them. In either case, $A_N(x)=f(x)$, so the difference $A_N-A$ takes the value $f(x)-A(x)$ at $x$.

The choice of $x$ determines the last condition on $A_N$. We first write the difference $A_N(y)-A(y)$ at an arbitrary point $y$ and then evaluate it at $y=x$ to recover the error $f(x)-A(x)$. Both $A_N$ and $A$ satisfy the first $N$ conditions. As in Step~2, their difference contains the factor $\prod_{\ell=1}^{N}(y-z_\ell)$. This product has degree $N$, and $A_N-A$ has degree at most $N$, so there is a scalar $b_N$ such that
\begin{equation} \label{eq:one_addition}
    A_N(y)-A(y)=b_N\prod_{\ell=1}^{N}(y-z_\ell).
\end{equation}

By the definition in Step~2, the coefficient $b_N$ multiplying the product in~\eqref{eq:one_addition} for the extended list $z_1,\ldots,z_N,x$ is the divided difference $f[z_1,\ldots,z_N,x]$. Therefore:
\[
f(x)-A(x)=b_N\prod_{\ell=1}^{N}(x-z_\ell)
=f[z_1,\ldots,z_N,x]\prod_{j=1}^{s}(x-\xi_j)^{\mu_j}.
\]
This proves the first identity in~\eqref{eq:bounded-hermite-remainder}.

To prove the remaining inequality in~\eqref{eq:bounded-hermite-remainder}, we aim to control $|b_N|$ in terms of $\|f^{(N)}\|_\infty$. To this end, we first express $b_N$ in terms of the $N^{\mathrm{th}}$ derivative of $A_N$. The product $\prod_{\ell=1}^{N}(y-z_\ell)$ has leading term $y^N$, so multiplying it by $b_N$ gives coefficient $b_N$ on $y^N$. The polynomial $A$ has degree at most $N-1$ and contributes only lower powers of $y$. Thus the coefficient of $y^N$ in $A_N(y)=A(y)+b_N\prod_{\ell=1}^{N}(y-z_\ell)$ is $b_N$. After $N$ differentiations, all lower powers vanish and the term $b_Ny^N$ gives $A_N^{(N)}(y)=N!b_N$. If we can find a point $\eta\in[-R,R]$ at which $A_N^{(N)}(\eta)=f^{(N)}(\eta)$, then $b_N=f^{(N)}(\eta)/N!$, which gives the desired bound $|b_N|\le\|f^{(N)}\|_\infty/N!$.

Set $g=f-A_N$. The $N+1$ conditions on $A_N$ give at least $N+1$ zeros of $g$ counted with multiplicity. By the Rolle argument in Step~2, $g'$ has at least $N$ zeros counted with multiplicity. Repeating the count for each successive derivative gives at least $N+1-k$ zeros of $g^{(k)}$ for $1\le k\le N$, counted with multiplicity. In particular, if we taking $k=N$, $g^{(N)}$ has at least one zero in $[-R,R]$. Let $\eta$ denote a point in $[-R,R]$ at which $g^{(N)}(\eta)=0$. Moreover, because $g=f-A_N$, the equality $g^{(N)}(\eta)=0$ gives $f^{(N)}(\eta)=A_N^{(N)}(\eta)=N!b_N$, which yields the required estimate
\[
\bigl|f[z_1,\ldots,z_N,x]\bigr|=|b_N|=\frac{|f^{(N)}(\eta)|}{N!}\le\frac{\|f^{(N)}\|_\infty}{N!}.
\]
This completes the proof of the second inequality in~\eqref{eq:bounded-hermite-remainder}.
\end{proof}

\paragraph{Choosing the function to interpolate.}
Lemma~\ref{lem:bounded-hermite-interpolation} starts with a smooth function $f$ and bounds the coefficients of the interpolating polynomial in terms of its derivatives. In the subsequent applications, the prescribed values come from an indicator. In Appendix~\ref{proof:gap-polynomial}, the indicator distinguishes support points on opposite sides of a gap, while in Appendix~\ref{proof:group-selector}, it selects one group of support points. In both cases, only the values at the support points are prescribed. This leaves us free to replace the jump of the indicator by a smooth transition inside a gap while preserving all the prescribed values. We construct this transition on $[0,1]$ and then rescale it to the gap of interest.

\noindent For a positive integer $\nu$, let $B_\nu=\int_0^1 t^{2\nu}(1-t)^{2\nu}\,dt$ and define
\begin{equation}\label{eq:fixed-polynomial-cutoff}
\chi_\nu(u)=
\begin{cases}
0, & u\le 0,\\
B_\nu^{-1}\displaystyle\int_0^u t^{2\nu}(1-t)^{2\nu}\,dt, & 0<u<1,\\
1, & u\ge 1.
\end{cases}
\end{equation}
The integrand is positive on $(0,1)$, and the normalization by $B_\nu$ makes the middle expression equal to one at $u=1$. On $(0,1)$, the first derivative is $\chi_\nu'(u)=B_\nu^{-1}u^{2\nu}(1-u)^{2\nu}$. To obtain $\chi_\nu^{(r)}$ for $1\le r\le 2\nu$, we differentiate this product $r-1$ more times. In each term of the product rule, either factor is differentiated at most $r-1\le 2\nu-1$ times, so every term still contains at least one factor of $u$ and one factor of $1-u$. Thus the derivatives of orders $1,\ldots,2\nu$ all tend to zero at both endpoints from within $(0,1)$. Since the derivatives of the constant pieces are also zero, the derivatives through order \(2\nu\) extend continuously across both endpoints, giving \(\chi_\nu\in C^{2\nu}(\mathbb R)\). Each of these derivatives is bounded on \([0,1]\) by continuity and is zero outside \([0,1]\).

To obtain a function that increases from zero to one on an interval \([a,b]\) with \(a<b\), we replace \(u\) in \(\chi_\nu(u)\) by \((x-a)/(b-a)\). This function equals zero for $x\le a$ and one for $x\ge b$. For $1\le r\le 2\nu$, the chain rule gives
\[
\left\|\frac{d^r}{dx^r}\chi_\nu\!\left(\frac{x-a}{b-a}\right)\right\|_\infty
=(b-a)^{-r}\|\chi_\nu^{(r)}\|_\infty.
\]
Thus the derivative bounds needed in Lemma~\ref{lem:bounded-hermite-interpolation} depend on the width of the interval across which the function changes. For fixed \(\nu\) and \(r\), the derivative bound in Lemma~\ref{lem:bounded-hermite-interpolation} depends only on the transition length \(b-a\). The distance between two interpolation points that both lie to the left of \(a\) or both lie to the right of \(b\) can therefore be arbitrarily small without affecting this bound.

\section{Wasserstein Bounds from Polynomial Moments}\label{app:scalar-transport}

Appendix~\ref{app:inverse} bounds differences in polynomial moments of the mixing measures in terms of the Hellinger distance between their mixture densities. We now use these moment bounds to control the Wasserstein distance between the mixing measures. By Lemma~\ref{lem:finite-support-projection}, it suffices to bound the Wasserstein distance after projecting both measures onto a suitable line. Let \(F\) and \(H\) denote the projected fitted and true mixing measures, respectively, and write \(\theta_1^*<\cdots<\theta_{q}^*\) for the ordered support points of \(H\), where \(q=|\operatorname{supp}(H)|\). For each \(j\), let \(C_j\) be the set of points on the line assigned to \(\theta_j^*\) by the nearest-center rule, with ties resolved in favor of the smaller index. Moving the mass of \(F\) in each cell \(C_j\) to \(\theta_j^*\) places mass \(F(C_j)\) at that point, which may differ from the required mass \(H(\{\theta_j^*\})\). To bound the cost of redistributing this mass, we compare, for each \(1\le j<q\), the mass that \(F\) assigns to the first \(j\) cells with the mass that \(H\) assigns to the first \(j\) support points. The absolute difference gives the amount of mass that a monotone coupling transports across the interval between \(\theta_j^*\) and \(\theta_{j+1}^*\). To bound this difference using polynomial moments, we first construct a polynomial that approximates the indicator of the union of the first \(j\) cells. We then use this approximation to bound the redistribution cost and combine it with a bound on the cost of moving the mass in each cell to its center. This yields two bounds for \(W_2^2(F,H)\), one that depends explicitly on the minimum separation between the support points of \(H\) and one that holds uniformly as this separation tends to zero.

\subsection{Polynomial Approximation of the Cell Indicator}\label{proof:gap-polynomial}

Once the fitted mass in each cell $C_\ell$ has been moved to its center $\theta_\ell^*$, the weight at that point is $F(C_\ell)$, which may differ from the true weight $H(\{\theta_\ell^*\})$. Fix $1\le j<q$ and call the interval $(\theta_j^*,\theta_{j+1}^*)$ the $j^{\mathrm{th}}$ gap. To determine how much mass must cross this gap, we compare the total fitted weight collected at the first $j$ centers with the total true weight at those centers. Any excess on the left must pass to the right, while any deficit must be supplied from the right. Under the monotone coupling, the amount of mass that crosses the gap is exactly the absolute difference between these two totals.

Let $m_j=(\theta_j^*+\theta_{j+1}^*)/2$ denote the midpoint of the gap. Under the nearest-center rule, the first $j$ cells form the half-line $(-\infty,m_j]$, with the midpoint assigned to $\theta_j^*$. Thus the fitted and true totals on the left are $F((-\infty,m_j])$ and $H((-\infty,m_j])$, respectively. With $I_j(x)=\mathbf{1}\{x\le m_j\}$, we can write their difference as $\int I_j\,dF-\int I_j\,dH$. To bound this quantity using the polynomial moment estimate from Appendix~\ref{app:inverse}, we seek a polynomial $A_j$ that approximates $I_j$. We require $A_j(\theta_\ell^*)=I_j(\theta_\ell^*)$ at every true support point, which preserves the integral under $H$. It follows that $\int I_j\,dF-\int I_j\,dH=\int A_j\,d(F-H)+\int(I_j-A_j)\,dF$. For the first term, the moment estimate gives a bound in terms of the coefficient norm of $A_j$. For the second, we need to control $|I_j(x)-A_j(x)|$ throughout $[-R,R]$, as the fitted support points may lie anywhere in this interval. We establish both bounds in the following lemma.

\begin{lemma}[Hermite interpolation of the cell indicator]
\label{lem:gap-polynomial}
Let $q\ge 2$ and let $-R\le \theta_1^*<\cdots<\theta_{q}^*\le R$. Fix $1\le j<q$ and write $g=\theta_{j+1}^*-\theta_j^*$ for the width of the $j^{\mathrm{th}}$ gap and $m_j=(\theta_j^*+\theta_{j+1}^*)/2$ for its midpoint. Put $I_j(x)=\mathbf{1}\{x\le m_j\}$ and $\Xi(x)=\prod_{\ell=1}^{q}(x-\theta_\ell^*)^2$.

Then there exists a polynomial $A_j$ of degree at most $2q-1$ such that
\[
 A_j(\theta_\ell^*)=\mathbf{1}\{\ell\le j\},
 \qquad A_j'(\theta_\ell^*)=0,
 \qquad 1\le\ell\le q.
\]
Moreover, its coefficient norm and pointwise approximation error satisfy
\begin{equation}\label{eq:gap-polynomial-bounds}
\begin{aligned}
 \|A_j\|_{\rm coef}
 &\le C_{q,R}\bigl(1+g^{-(2q-1)}\bigr),\\
 |A_j(x)-I_j(x)|
 &\le C_{q} g^{-2q}\Xi(x), \qquad x\in[-R,R].
\end{aligned}
\end{equation}
Here $C_{q,R}$ depends only on $q$ and $R$, and $C_{q}$ depends only on $q$. Both bounds hold uniformly over the spacings between the other support points.
\end{lemma}

\begin{proof}
We seek a polynomial $A_j$ to which we can apply the moment bounds from Appendix~\ref{app:inverse}. Lemma~\ref{lem:bounded-hermite-interpolation} constructs such a polynomial from a function with continuous derivatives through order $2q$. Since $I_j$ jumps at the midpoint $m_j$, we first use~\eqref{eq:fixed-polynomial-cutoff} to construct a smooth function $f_j$ that equals one for $x\le\theta_j^*+g/3$, equals zero for $x\ge\theta_j^*+2g/3$, and decreases smoothly between these two points. This interval contains $m_j$ and lies strictly between the consecutive true support points $\theta_j^*$ and $\theta_{j+1}^*$. At each true support point, $f_j$ consequently takes the value of $I_j$ and has first derivative zero. We then apply the interpolation lemma to $f_j$ and obtain the polynomial $A_j$ of degree at most $2q-1$ that matches these values and first derivatives. The lemma bounds the coefficient norm of $A_j$ and the error $|A_j-f_j|$. Finally, we compare $f_j$ with $I_j$ on the middle third of the gap, the only region where they can differ. Every point in this region is at least $g/3$ from each true support point, which allows us to bound $|f_j-I_j|$ in terms of $\Xi(x)$ and hence obtain the required estimate for $|A_j-I_j|$.

\medskip\noindent\emph{Step 1. Construct the smooth approximation.}\par\noindent
Let $\psi_{q}=1-\chi_{q}$, where $\chi_{q}$ is defined in~\eqref{eq:fixed-polynomial-cutoff}. Then $\psi_{q}\in C^{2q}(\mathbb R)$, with $\psi_{q}(u)=1$ for $u\le 0$ and $\psi_{q}(u)=0$ for $u\ge 1$. Set
\[
 f_j(x)=\psi_{q}\left(\frac{3(x-\theta_j^*)}{g}-1\right).
\]
The argument of $\psi_{q}$ maps $\theta_j^*+g/3$ to $0$ and $\theta_j^*+2g/3$ to $1$. Therefore, $f_j(x)=1$ for $x\le\theta_j^*+g/3$ and $f_j(x)=0$ for $x\ge\theta_j^*+2g/3$. For $\ell\le j$, the point $\theta_\ell^*$ lies strictly in the first constant region, and for $\ell>j$, it lies strictly in the second. Thus $f_j(\theta_\ell^*)=I_j(\theta_\ell^*)$ and $f_j'(\theta_\ell^*)=0$ for all $1\le\ell\le q$.

For $0\le r\le 2q$, the chain rule gives $f_j^{(r)}(x)=(3/g)^r\psi_{q}^{(r)}(3(x-\theta_j^*)/g-1)$. Set $u=3(x-\theta_j^*)/g-1$ and let $J_j$ be the interval traced out by $u$ as $x$ ranges over $[-R,R]$. Then
\[
 \|f_j^{(r)}\|_{\infty,[-R,R]}
 =\left(\frac{3}{g}\right)^r \sup_{u\in J_j}|\psi_{q}^{(r)}(u)|
 \le \left(\frac{3}{g}\right)^r \sup_{u\in\mathbb R}|\psi_{q}^{(r)}(u)|.
\]
The inequality follows from $J_j\subseteq\mathbb R$. The last supremum is finite and depends only on $q$ and $r$.

\medskip\noindent\emph{Step 2. Construct the interpolating polynomial and bound its coefficient norm.}\par\noindent
We apply Lemma~\ref{lem:bounded-hermite-interpolation} to $f_j$ with multiplicity two at each true support point, once for the function value and once for the first derivative. The $2q$ conditions determine a polynomial $A_j$ of degree at most $2q-1$. At each true support point $\theta_\ell^*$, we require $A_j(\theta_\ell^*)=f_j(\theta_\ell^*)$ and $A_j'(\theta_\ell^*)=f_j'(\theta_\ell^*)$. By Step~1, the prescribed value is $I_j(\theta_\ell^*)$ and the prescribed first derivative is zero, which in turn implies that $A_j(\theta_\ell^*)=f_j(\theta_\ell^*)$ and $A_j'(\theta_\ell^*)=0$.

Applying the coefficient bound in~\eqref{eq:bounded-hermite-coefficients} and the derivative bounds from Step~1, we obtain
\[
\begin{aligned}
 \|A_j\|_{\rm coef}
 &\le \sum_{r=0}^{2q-1}
       \frac{(1+R)^r}{r!}\|f_j^{(r)}\|_{\infty,[-R,R]}\le \sum_{r=0}^{2q-1}
       \frac{[3(1+R)]^r}{r!}
       \sup_{u\in\mathbb R}|\psi_{q}^{(r)}(u)|\,g^{-r}.
\end{aligned}
\]
For $0\le r\le 2q-1$, we have $g^{-r}\le g^{-(2q-1)}$ when $0<g\le1$ and $g^{-r}\le1$ when $g\ge1$. Thus every factor $g^{-r}$ in the sum is bounded by $\max\{1,g^{-(2q-1)}\}\le 1+g^{-(2q-1)}$. We factor out this common bound and absorb the sum of the remaining coefficients into $C_{q,R}$. This gives $\|A_j\|_{\rm coef}\le C_{q,R}(1+g^{-(2q-1)})$, as claimed in~\eqref{eq:gap-polynomial-bounds}.

\medskip\noindent\emph{Step 3. Bound the error between $A_j$ and the cell indicator $I_j$.}\par\noindent
In order to prove the second bound in~\eqref{eq:gap-polynomial-bounds}, we need to bound $|A_j(x)-I_j(x)|$ for every $x\in[-R,R]$. To this end, decompose this error as follows:
\[
 |A_j(x)-I_j(x)|
 \le
 \underbrace{|A_j(x)-f_j(x)|}_{\text{interpolation error}}
 +
 \underbrace{|f_j(x)-I_j(x)|}_{\text{error of the smooth approximation}}.
\]
This decomposition allows us to use Lemma~\ref{lem:bounded-hermite-interpolation} for the first term and the construction of $f_j$ in Step~1 for the second.

\begin{itemize}
\item \emph{Interpolation error.}
Because each true support point has multiplicity two, the product in the Hermite remainder formula~\eqref{eq:bounded-hermite-remainder} is $\prod_{\ell=1}^{q}(x-\theta_\ell^*)^2=\Xi(x)$. For every $x\in[-R,R]$, we have
\[
\begin{aligned}
 |A_j(x)-f_j(x)|
 &\overset{\mathrm{(i)}}{\le}
 \frac{\|f_j^{(2q)}\|_{\infty,[-R,R]}}{(2q)!}\,\Xi(x)\overset{\mathrm{(ii)}}{\le}
 \frac{3^{2q}}{(2q)!}
 \sup_{u\in\mathbb R}|\psi_{q}^{(2q)}(u)|\,
 g^{-2q}\Xi(x)
 = C_{q}g^{-2q}\Xi(x).
\end{aligned}
\]
Inequality~(i) follows from the Hermite remainder bound in~\eqref{eq:bounded-hermite-remainder} with $N=2q$. Inequality~(ii) follows from the derivative bound in Step~1 with $r=2q$. The factor multiplying $g^{-2q}\Xi(x)$ depends only on $q$, and we denote it by $C_{q}$.

\item \emph{Error of the smooth approximation.}
Within $[\theta_j^*+g/3,\theta_j^*+2g/3]$, both functions take values in $[0,1]$, so $|f_j(x)-I_j(x)|\le1$. Also, each factor $(x-\theta_\ell^*)^2$ in $\Xi(x)$ is at least $(g/3)^2$. Thus $\Xi(x)\ge(g/3)^{2q}$, which implies $1\le 3^{2q}g^{-2q}\Xi(x) $. Combine these inequalities, we obtain:
\[
 |f_j(x)-I_j(x)|\le 1\le 3^{2q}g^{-2q}\Xi(x).
\]
Outside this interval, $f_j$ and $I_j$ both equal one to its left and zero to its right, so $|f_j(x)-I_j(x)|=0\le 3^{2q}g^{-2q}\Xi(x)$. Thus, the bound holds for every $x\in[-R,R]$.
\end{itemize}
Since both error bounds have the same factor $g^{-2q}\Xi(x)$, their sum changes only the constant. This gives $|A_j(x)-I_j(x)|\le C_{q}g^{-2q}\Xi(x)$ for a sufficiently large constant $C_{q}$ depending only on $q$, which proves the second inequality in~\eqref{eq:gap-polynomial-bounds}.
\end{proof}

\subsection{Wasserstein Bounds from Polynomial Moments}\label{proof:scalar-transport} 
In this subsection, we prove a bound on $W_2^2(F,H)$ in terms of the differences between the polynomial moments of $F$ and $H$. In particular, we construct a transport plan in two stages. First, we send the mass in each fitted cell to its true center. Next, we redistribute the collected mass to obtain the weights of $H$. For this second stage, we use Lemma~\ref{lem:gap-polynomial} to bound the difference between the mass collected at the first $j$ centers and the mass that $H$ assigns to those same centers. This difference determines how much mass crosses the interval between $\theta_j^*$ and $\theta_{j+1}^*$ under the monotone coupling. We use this crossing mass to bound the cost of the second stage and add the cost of the first stage to obtain the two bounds in the following lemma. The first depends on the minimum separation between the true support points, and the second holds uniformly as this separation tends to zero.

\begin{lemma}[Wasserstein bounds from moment discrepancies]
\label{lem:scalar-over-transport}
Let $F$ and $H$ be probability measures on $[-R,R]$, and let $\theta_1^*<\cdots<\theta_{q}^*$ be the $q\ge1$ support points of $H$. Suppose that there exists $E\ge0$ such that every polynomial $Q$ of degree at most $2q$ satisfies
\[
 \left|\int Q\,d(F-H)\right|\le E\|Q\|_{\rm coef}.
\]
When $q\ge2$, let $\Delta_{\rm sep}$ be the minimum distance between consecutive support points of $H$, truncated at one. When $q=1$, set $\Delta_{\rm sep}=1$. Then there exists a constant $C_{q,R}>0$, depending only on $q$ and $R$, such that
\begin{equation}\label{eq:scalar-over-transport}
 W_2^2(F,H)\le C_{q,R}\Delta_{\rm sep}^{-(2q-2)}E,\qquad W_2^2(F,H)\le C_{q,R}E^{1/q}.
\end{equation}
\end{lemma}

\begin{proof}
The proof proceeds in three steps. In Step~1, we bound the cost of moving the mass of $F$ to the nearest support points of $H$. This proves both bounds in~\eqref{eq:scalar-over-transport} when $q=1$, because all mass then reaches its final destination in this step. For $q\ge2$, we bound the cost of redistributing the mass among the support points in Step~2 and combine the two costs in Step~3.

\medskip\noindent\emph{Step 1. Bound the cost of moving mass to the true support.}\par\noindent
\begin{itemize}
\item If $q=1$, then $H=\delta_{\theta_1^*}$ and every coupling sends all the mass of $F$ to $\theta_1^*$. Thus $W_2^2(F,H)=\int (x-\theta_1^*)^2\,dF(x)$. To apply the moment assumption, take $Q(x)=(x-\theta_1^*)^2$. This polynomial has degree $2=2q$ and satisfies $\int Q\,dH=Q(\theta_1^*)=0$. Its coefficients are $1$, $-2\theta_1^*$, and $(\theta_1^*)^2$, so $\|Q\|_{\rm coef}=1+2|\theta_1^*|+(\theta_1^*)^2\le(1+R)^2$. By the moment assumption,
\[
 W_2^2(F,H)=\int Q\,dF=\int Q\,d(F-H)\le E\|Q\|_{\rm coef}\le(1+R)^2E.
\]
Here $\Delta_{\rm sep}=1$ and $E^{1/q}=E$, so this estimate proves both bounds in~\eqref{eq:scalar-over-transport}.

\item Now suppose $q\ge2$. Let $C_j$ be the nearest-center cell of $\theta_j^*$, with ties assigned to the smaller index, and put $w_j=F(C_j)$. We move the mass in each $C_j$ to $\theta_j^*$ and obtain $\bar F=\sum_{j=1}^{q}w_j\delta_{\theta_j^*}$. Let $d_*(x)=\min_{1\le j\le q}|x-\theta_j^*|$ be the distance from $x$ to the nearest support point of $H$. For $x\in C_j$, we send its mass to $\theta_j^*$ at squared cost $|x-\theta_j^*|^2=d_*(x)^2$ per unit mass. Consequently, the total cost of this stage is $\int d_*(x)^2\,dF(x)$.

To control this cost by the moment assumption, we need a polynomial and a bound on its coefficient norm. In particular, we use the polynomial $\Xi(x)=\prod_{\ell=1}^{q}(x-\theta_\ell^*)^2$ from Lemma~\ref{lem:gap-polynomial}. It has degree $2q$ and vanishes on the support of $H$. For two polynomials $U(x)=\sum_i a_i x^i$ and $V(x)=\sum_j b_j x^j$, the coefficient of $x^m$ in $UV$ is $\sum_{i+j=m}a_i b_j$. Its absolute value is at most $\sum_{i+j=m}|a_i||b_j|$ by the triangle inequality. We sum over $m$ to obtain $\|UV\|_{\rm coef}\le\|U\|_{\rm coef}\|V\|_{\rm coef}$. Applying this bound successively to the factors of $\Xi$, we obtain
\[
 \|\Xi\|_{\rm coef}\le\prod_{\ell=1}^{q}(1+|\theta_\ell^*|)^2\le(1+R)^{2q},
\]
where the last inequality follows because $|\theta_\ell^*|\le R$ for every $\ell$. Because $\Xi$ vanishes on the support of $H$, we have $\int\Xi\,dH=0$. The moment assumption applied to $\Xi$ gives
\[
 \int\Xi\,dF=\int\Xi\,d(F-H)\le E\|\Xi\|_{\rm coef}\le (1+R)^{2q}E.
\]
We now relate $d_*(x)^2$ to $\Xi(x)$ to bound the transport cost $\int d_*(x)^2\,dF(x)$. Fix $j\in\{1,\ldots,q\}$ and take $x\in C_j$. By the definition of $C_j$, we have $|x-\theta_j^*|=d_*(x)$. We separate the factor $(x-\theta_j^*)^2$ from the product defining $\Xi(x)$ to obtain
\[
 \Xi(x)=d_*(x)^2\prod_{\ell\ne j}|x-\theta_\ell^*|^2.
\]
To bound the remaining factors, note that for each $\ell\ne j$,
\[
 \Delta_{\rm sep}\le|\theta_j^*-\theta_\ell^*|
 \le |x-\theta_j^*|+|x-\theta_\ell^*|
 \le 2|x-\theta_\ell^*|,
\]
where the last inequality uses $x\in C_j$. Thus each of the $q-1$ remaining squared distances is at least $(\Delta_{\rm sep}/2)^2$, which gives $\Xi(x)\ge d_*(x)^2(\Delta_{\rm sep}/2)^{2q-2}$. To obtain a bound independent of $\Delta_{\rm sep}$, we instead use $|x-\theta_\ell^*|\ge d_*(x)$ for every $\ell$. This gives $\Xi(x)\ge d_*(x)^{2q}$.

The index $j$ was arbitrary and the cells partition $[-R,R]$, so the two inequalities for $\Xi(x)$ hold for every $x\in[-R,R]$. For the bound involving $\Delta_{\rm sep}$, we divide $\Xi(x)\ge d_*(x)^2(\Delta_{\rm sep}/2)^{2q-2}$ by $(\Delta_{\rm sep}/2)^{2q-2}$ and integrate against $F$. 

\begin{subequations}\label{eq:scalar-folding}
For the separation-dependent bound, we integrate $d_*(x)^2\le(2/\Delta_{\rm sep})^{2q-2}\Xi(x)$ against $F$ and use $\int\Xi\,dF\le(1+R)^{2q}E$ to obtain
\begin{equation}
 \int d_*(x)^2\,dF(x)
 \le \left(\frac{2}{\Delta_{\rm sep}}\right)^{2q-2}\int\Xi\,dF
 \le C_{q,R}\Delta_{\rm sep}^{-(2q-2)}E.
\end{equation}

For the bound independent of $\Delta_{\rm sep}$, we have $\int d_*(x)^{2q}\,dF(x)\le\int\Xi\,dF$. To pass from this higher moment to the squared transport cost, we apply Jensen's inequality under $F$ to the concave function $t\mapsto t^{1/q}$ with $t=d_*(x)^{2q}$. This gives
\begin{equation}
 \int d_*(x)^2\,dF(x)
 \le \left(\int d_*(x)^{2q}\,dF(x)\right)^{1/q}
 \le \left(\int\Xi\,dF\right)^{1/q}
 \overset{(i)}{\le} C_{q,R}E^{1/q},
\end{equation}
where (i) follows from $\int\Xi\,dF\le(1+R)^{2q}E$ by taking the $1/q$ power and absorbing $(1+R)^2$ into $C_{q,R}$.
\end{subequations}

\end{itemize}

\medskip\noindent\emph{Step 2. Bound the cost of redistributing mass among the true support points.}\par\noindent
After Step~1, the fitted mass collected at $\theta_\ell^*$ is $w_\ell=F(C_\ell)$, and the true mass at that point is $a_\ell=H(\{\theta_\ell^*\})$. For $1\le j<q$, let $D_j=\sum_{\ell=1}^j(w_\ell-a_\ell)$ be the excess mass at the first $j$ support points, and let $g_j=\theta_{j+1}^*-\theta_j^*$ be the distance from point $j$ to its next support point. In this step, we bound $|D_j|$ first and then show how it enters the cost of transporting $\bar F$ to $H$.

Let $I_j$ and $A_j$ be the cell indicator and its polynomial approximation from Lemma~\ref{lem:gap-polynomial}. By the definition of $w_\ell$, we have $\sum_{\ell=1}^j w_\ell=\int I_j\,dF$. At every support point of $H$, the polynomial $A_j$ takes the value of $I_j$, so $\sum_{\ell=1}^j a_\ell=\int A_j\,dH$. Therefore, we can decompose $D_j$ as follows:
\[
\begin{aligned}
 D_j
 &=\sum_{\ell=1}^j(w_\ell-a_\ell)=\int I_j\,dF-\int A_j\,dH=\underbrace{\int (I_j-A_j)\,dF}_{\text{approximation error under }F}
 +\underbrace{\int A_j\,d(F-H)}_{\text{polynomial moment discrepancy}}.
\end{aligned}
\]
The first integral measures the error of replacing $I_j$ by $A_j$ under $F$. The approximation bound in~\eqref{eq:gap-polynomial-bounds} and the estimate $\int\Xi\,dF\le(1+R)^{2q}E$ from Step~1 give
\[
 \left|\int (I_j-A_j)\,dF\right|
 \le C_{q}g_j^{-2q}\int\Xi\,dF
 \le C_{q,R}Eg_j^{-2q}.
\]
For the second integral, the moment assumption and the coefficient bound in~\eqref{eq:gap-polynomial-bounds} give
\[
 \left|\int A_j\,d(F-H)\right|
 \le E\|A_j\|_{\rm coef}
 \le C_{q,R}E\bigl(1+g_j^{-(2q-1)}\bigr).
\]
We bound the second integral by the same power of $g_j$ as the first. Indeed, $1+g_j^{-(2q-1)}=g_j^{-2q}(g_j^{2q}+g_j)\le g_j^{-2q}\bigl((2R)^{2q}+2R\bigr)$ because $g_j\le2R$. The triangle inequality then gives $|D_j|\le C_{q,R}Eg_j^{-2q}$. Also, $D_j$ is the difference between two masses in $[0,1]$, so $|D_j|\le1$. Together these bounds give
\begin{equation}\label{eq:edge-flux-bound}
 |D_j|\le\min\{1,C_{q,R}Eg_j^{-2q}\},\qquad 1\le j<q.
\end{equation}

We now construct a coupling of $\bar F$ and $H$ to bound the cost of redistributing mass among the true support points. For a portion of the mass sampled from $\bar F$, let $X$ denote its location before redistribution and $Y$ its location afterward. Both $\bar F$ and $H$ are supported on $\{\theta_1^*,\ldots,\theta_{q}^*\}$, so $X$ and $Y$ both take values in this set. For each $1\le j\le q$, the coupling must satisfy $\mathbb P(X=\theta_j^*)=w_j$ and $\mathbb P(Y=\theta_j^*)=a_j$. To construct the coupling, we use the same uniform variable $\mathcal U$ on $(0,1)$ to select $X$ from the cumulative masses of $\bar F$ and $Y$ from those of $H$. For $1\le j\le q$, write $W_j=\sum_{\ell=1}^j w_\ell$ and $A_j^0=\sum_{\ell=1}^j a_\ell$ for the cumulative masses of $\bar F$ and $H$ at the first $j$ support points, with $W_0=A_0^0=0$. Let $i$ and $j$ be the indices for which $W_{i-1}<\mathcal U\le W_i$ and $A_{j-1}^0<\mathcal U\le A_j^0$, respectively, and set $X=\theta_i^*$ and $Y=\theta_j^*$. To verify that the construction gives the required masses, fix any $1\le\ell\le q$. The event $X=\theta_\ell^*$ occurs when $W_{\ell-1}<\mathcal U\le W_\ell$, so its probability is $W_\ell-W_{\ell-1}=w_\ell$. Similarly, $\mathbb P(Y=\theta_\ell^*)=A_\ell^0-A_{\ell-1}^0=a_\ell$. Thus $(X,Y)$ is a coupling of $\bar F$ and $H$.

For $1\le j<q$, the move from $X$ to $Y$ crosses the gap between $\theta_j^*$ and $\theta_{j+1}^*$ exactly when one endpoint lies among the first $j$ support points and the other lies among the remaining points. By construction, $X$ lies among the first $j$ support points exactly when $\mathcal U\le W_j$, and $Y$ lies among those points exactly when $\mathcal U\le A_j^0$. The move crosses the gap precisely when one endpoint is at or to the left of $\theta_j^*$ and the other is at or to the right of $\theta_{j+1}^*$, which requires exactly one of the two conditions on $\mathcal U$ to hold, that is, $\min\{W_j,A_j^0\}<\mathcal U\le\max\{W_j,A_j^0\}$. Because $\mathcal U$ is uniform on $(0,1)$, the probability of crossing this gap is the length of that interval, namely $|W_j-A_j^0|=|D_j|$.

For a given pair $(X,Y)$, the distance $|X-Y|$ is obtained by adding the lengths $g_j=\theta_{j+1}^*-\theta_j^*$ of the gaps between the starting point $X$ and the destination $Y$. Equivalently, $|X-Y|=\sum_{j=1}^{q-1}g_j\,\mathbf{1}\{\min(X,Y)\le\theta_j^*,\ \max(X,Y)\ge\theta_{j+1}^*\}$, where the indicator selects the gaps crossed by the move. Let $j_1,\ldots,j_m$ be the indices of the gaps crossed by the move. By Cauchy--Schwarz and $m\le q-1$, we have
\[
\begin{aligned}
 |X-Y|^2
 &=\left(\sum_{r=1}^m 1\cdot g_{j_r}\right)^2
 \le \underbrace{\left(\sum_{r=1}^m 1^2\right)}_{m}
      \left(\sum_{r=1}^m g_{j_r}^2\right)\\
 &\le(q-1)\sum_{r=1}^m g_{j_r}^2\\
 &=(q-1)\sum_{j=1}^{q-1}g_j^2\,\mathbf{1}\{\min(X,Y)\le\theta_j^*,\ \max(X,Y)\ge\theta_{j+1}^*\}.
\end{aligned}
\]

We take expectations over $\mathcal U$ to obtain the total cost of the coupling, and each crossing indicator contributes its probability $|D_j|$ because it equals one on the crossing event and zero otherwise. The squared Wasserstein distance is at most the cost of this coupling, so
\begin{equation}\label{eq:path-transport-cost}
 W_2^2(\bar F,H)\le\mathbb E|X-Y|^2\le(q-1)\sum_{j=1}^{q-1}g_j^2|D_j|.
\end{equation}

\medskip\noindent\emph{Step 3. Combine the two transport costs.}\par\noindent
We use $\bar F$ as the intermediate measure between $F$ and $H$. The cost of two stages give
\[
 W_2(F,H)\le W_2(F,\bar F)+W_2(\bar F,H)
 \qquad\text{(by the triangle inequality for }W_2).
\]
Both sides are nonnegative, so we can square this inequality to obtain
\[
\begin{aligned}
 W_2^2(F,H)
 &\le \bigl(W_2(F,\bar F)+W_2(\bar F,H)\bigr)^2\\
 &\le 2W_2^2(F,\bar F)+2W_2^2(\bar F,H) \\
 &\le 2\int d_*(x)^2\,dF(x)+2(q-1)\sum_{j=1}^{q-1}g_j^2|D_j|.
\end{aligned}
\]
The last inequality follows because $\int d_*(x)^2\,dF(x)$ is the cost of the transport from $F$ to $\bar F$ constructed in Step~1, while $(q-1)\sum_{j=1}^{q-1}g_j^2|D_j|$ is the upper bound on $W_2^2(\bar F,H)$ from~\eqref{eq:path-transport-cost}. The two bounds in~\eqref{eq:scalar-folding} control the cost of the first stage, so it remains to bound $\sum_{j=1}^{q-1}g_j^2|D_j|$ using the estimate for $|D_j|$ in~\eqref{eq:edge-flux-bound}.

\begin{itemize}
\item For the separation-dependent bound, we multiply $|D_j|\le C_{q,R}Eg_j^{-2q}$ from~\eqref{eq:edge-flux-bound} by $g_j^2$ to obtain $g_j^2|D_j|\le C_{q,R}Eg_j^{-(2q-2)}$. Since $g_j\ge\Delta_{\rm sep}$ for every $j$, it follows that $g_j^2|D_j|\le C_{q,R}E\Delta_{\rm sep}^{-(2q-2)}$. Summing over the $q-1$ gaps and absorbing this factor into $C_{q,R}$, we obtain $\sum_{j=1}^{q-1}g_j^2|D_j|\le C_{q,R}E\Delta_{\rm sep}^{-(2q-2)}$. We combine this bound with the first-stage estimate $\int d_*(x)^2\,dF(x)\le C_{q,R}E\Delta_{\rm sep}^{-(2q-2)}$ from~\eqref{eq:scalar-folding} to obtain
\[
 W_2^2(F,H)\le 2\int d_*(x)^2\,dF(x)+2(q-1)\sum_{j=1}^{q-1}g_j^2|D_j|\le C_{q,R}E\Delta_{\rm sep}^{-(2q-2)}.
\]
This proves the first bound in~\eqref{eq:scalar-over-transport}.

\item  For the bound independent of $\Delta_{\rm sep}$, we use both inequalities in~\eqref{eq:edge-flux-bound}. Since $0\le |D_j|\le 1$, we have $|D_j|\le |D_j|^{1/q}$, and hence
\[
g_j^2|D_j|
\le g_j^2|D_j|^{1/q}
=\bigl(g_j^{2q}|D_j|\bigr)^{1/q}
\le \bigl(C_{q,R}E\bigr)^{1/q},
\qquad 1\le j<q.
\]
The last inequality uses $g_j^{2q}|D_j|\le C_{q,R}E$ from~\eqref{eq:edge-flux-bound}. Summing over the $q-1$ gaps and using the first-stage bound $\int d_*(x)^2\,dF(x)\le C_{q,R}E^{1/q}$ from~\eqref{eq:scalar-folding}, we obtain $W_2^2(F,H)\le C_{q,R}E^{1/q}$ choosing $C_{q,R}$ sufficiently large. This proves the second bound in~\eqref{eq:scalar-over-transport}.
\end{itemize}
\end{proof}

\section{Separation-Dependent Inverse Bounds and Cell Recovery}\label{app:separation-inverse}
In this appendix, we prove Proposition~\ref{prop:separation-inverse} and Corollary~\ref{lem:local-inverse}. We begin by constructing, for each nearest-center cell $C_j$, a scalar polynomial $K_j$ that approximates the cell indicator $\mathbf 1_{C_j}(x)$ and a vector-valued polynomial $Q_j$ that approximates the displacement $(x-\theta_j^*)\mathbf 1_{C_j}(x)$ within that cell. These approximations let us use polynomial moment discrepancies to bound the errors in cell masses and first moments about the true centers. The same moment discrepancies control the total squared displacement to the nearest true centers and, after projection onto a line, yield the Wasserstein bounds from Appendix~\ref{app:scalar-transport}. To prove the proposition, we use the Hellinger distance between the mixture densities to control the moment discrepancies. The resulting cell-mass bounds give the density-error threshold in the corollary under which every true cell contains a fitted mean.

\subsection{Polynomial Approximation of Cell Indicators and Displacements}\label{proof:cardinal}
To use the polynomial moment bounds for cell masses and first displacement moments, we need to control the error introduced by replacing the corresponding cell functions with polynomials. The following lemma constructs these approximations and bounds both errors in terms of the product of squared distances to the true centers.

\begin{lemma}[Polynomial approximation on nearest-center cells]
\label{lem:cell-polynomials}
Let $q\ge2$ be the number of true centers, and denote these distinct centers by $\theta_1^*,\ldots,\theta_{q}^*\in\mathbb R^D$, where $D\ge1$. Suppose that $\|\theta_j^*\|_2\le R$ for every $1\le j\le q$. Let $c(x)$ be the index of the true center nearest to $x$, with ties resolved in favor of the smallest index. Set
\[
\Delta_{\mathrm{sep}}=1\wedge\min_{j\ne\ell}\|\theta_j^*-\theta_\ell^*\|_2,
\qquad
\Xi(x)=\prod_{\ell=1}^{q}\|x-\theta_\ell^*\|_2^2.
\]
Then for each $1\le j\le q$, there exist a scalar polynomial $K_j$ and a vector-valued polynomial $Q_j$, both of degree at most $2q-1$, such that
\[
K_j(\theta_\ell^*)=\mathbf1\{j=\ell\},
\qquad
Q_j(\theta_\ell^*)=0,
\qquad 1\le\ell\le q.
\]
There is a constant $C_{D,q,R}>0$, depending only on $D$, $q$, and $R$, such that
\begin{equation}\label{eq:cardinal-coefficients}
\|\Xi\|_{\rm coef}\le C_{D,q,R},\qquad
\|K_j\|_{\rm coef}\le C_{D,q,R}\Delta_{\mathrm{sep}}^{-(2q-1)},\qquad
\|Q_j\|_{\rm coef}\le C_{D,q,R}\Delta_{\mathrm{sep}}^{-(2q-2)},
\end{equation}
where the coefficient norm of $Q_j$ is the sum of the coefficient norms of its coordinates. Moreover, for every $x\in\mathbb R^D$,
\begin{equation}\label{eq:cardinal-remainders}
\begin{aligned}
|K_j(x)-\mathbf1\{c(x)=j\}|
&\le C_{D,q,R}\Delta_{\mathrm{sep}}^{-2q}\Xi(x),\\
\|Q_j(x)-(x-\theta_j^*)\mathbf1\{c(x)=j\}\|_2
&\le C_{D,q,R}\Delta_{\mathrm{sep}}^{-(2q-1)}\Xi(x).
\end{aligned}
\end{equation}
\end{lemma}

\begin{proof}
We proceed in three steps. Fix a true center $\theta_j^*$ and let $C_j=\{x\in\mathbb R^D:c(x)=j\}$ be its nearest-center cell. In Step~1, we construct a scalar polynomial $K_j$ for the cell indicator and a vector-valued polynomial $Q_j$ for the within-cell displacement. We verify that both polynomials match their target functions at the true centers and bound their coefficient norms. In Step~2, we show that near $\theta_j^*$ both approximation errors are at most quadratic in the distance to $\theta_j^*$, which lets us bound them in terms of $\Xi(x)$. In Step~3, we extend these bounds to the remaining points by considering separately those inside and outside $C_j$.

\medskip\noindent\emph{Step 1. Construct the two polynomials and bound their coefficient norms.}\par\noindent
Fix a true center $\theta_j^*$ and its nearest-center cell $C_j$. We seek a scalar polynomial $K_j$ that approximates the cell indicator $\mathbf 1_{C_j}(x)$ and a vector-valued polynomial $Q_j$ that approximates the displacement $(x-\theta_j^*)\mathbf 1_{C_j}(x)$. Both target functions contain the same indicator, whose value is one at $\theta_j^*$ and zero at every other true center. Therefore, we begin with a polynomial $L_j$ that takes these values and use it to construct both $K_j$ and $Q_j$.

\begin{enumerate}[label=1.\arabic*]
\item \emph{Construct $L_j$.} For each $\ell\ne j$, define the affine factor $\ell_{j\ell}(x)=(x-\theta_\ell^*)^\top(\theta_j^*-\theta_\ell^*)/\|\theta_j^*-\theta_\ell^*\|_2^2$. It equals one at $\theta_j^*$ and zero at $\theta_\ell^*$. We combine these factors in a product so that the polynomial satisfies (i) $L_j(\theta_j^*)=1$ and $L_j(\theta_\ell^*)=0$ for every $\ell\ne j$. We also require (ii) $\nabla L_j(\theta_\ell^*)=0$ for every $\ell\ne j$, since points sufficiently close to $\theta_\ell^*$ belong to $C_\ell$ and the indicator $\mathbf 1_{C_j}$ is zero throughout that neighborhood. The second condition leads us to square each factor before taking the product. Thus we set
\[
L_j(x)=\prod_{\ell\ne j}\ell_{j\ell}(x)^2.
\]
Indeed, at $\theta_j^*$ every factor equals one, whereas at each $\theta_\ell^*$ with $\ell\ne j$ the corresponding factor equals zero, which proves (i). For (ii), fix $\ell\ne j$ and write $L_j(x)=\ell_{j\ell}(x)^2 B(x)$, where $B(x)$ is the product of the remaining squared factors. By the product rule,
\[
\nabla L_j(x)
=2\ell_{j\ell}(x)\nabla\ell_{j\ell}(x)\,B(x)
+\ell_{j\ell}(x)^2\nabla B(x).
\]
At $x=\theta_\ell^*$, the first term vanishes because it contains $\ell_{j\ell}(\theta_\ell^*)=0$, and the second vanishes because it contains the square of that factor. Thus, $\nabla L_j(\theta_\ell^*)=0$.

\item \emph{Construct $K_j$.} We construct $K_j$ to approximate the cell indicator $\mathbf 1_{C_j}$. The polynomial $L_j$ already equals one at $\theta_j^*$ and has both value and gradient zero at every other true center. Near $\theta_j^*$, the indicator is constant and equal to one, so its gradient there is zero. The remaining condition is therefore to make the gradient vanish at $\theta_j^*$ while keeping the value one.

For this purpose, we multiply $L_j$ by an affine factor whose value at $\theta_j^*$ is one and whose gradient is $-\nabla L_j(\theta_j^*)$. We can choose $K_j$ as follows:
\[
K_j(x)
=\Bigl(1-\bigl(\nabla L_j(\theta_j^*)\bigr)^\top(x-\theta_j^*)\Bigr)L_j(x).
\]
Indeed, at $\theta_j^*$, both factors equal one, so $K_j(\theta_j^*)=1$. Moreover, by the product rule,
\[
\nabla K_j(\theta_j^*)
=-\nabla L_j(\theta_j^*)+\nabla L_j(\theta_j^*)=0.
\]
At every other true center $\theta_\ell^*$, the vanishing of $L_j$ and $\nabla L_j$ implies $K_j(\theta_\ell^*)=0$ and, by the product rule, $\nabla K_j(\theta_\ell^*)=0$.

\item \emph{Construct $Q_j$.} We construct $Q_j$ to approximate the within-cell displacement $(x-\theta_j^*)\mathbf 1_{C_j}(x)$. Near $\theta_j^*$, this function equals $x-\theta_j^*$, so its value at the center is zero and its Jacobian is the identity matrix $I_D$. Near every other true center, the function is identically zero, so both its value and its Jacobian vanish there. By the properties of $L_j$ established in part 1.1, we can use it in place of $\mathbf 1_{C_j}$ in the displacement formula and define
\[
Q_j(x)=(x-\theta_j^*)L_j(x).
\]

Indeed, $Q_j(\theta_j^*)=0$, and the product rule gives
\[
\frac{\partial Q_j}{\partial x}(x)
=L_j(x)I_D+(x-\theta_j^*)\bigl(\nabla L_j(x)\bigr)^\top.
\]
At $\theta_j^*$, the first term equals $I_D$ because $L_j(\theta_j^*)=1$, and the second vanishes because $x-\theta_j^*=0$. At each other true center $\theta_\ell^*$, both $L_j$ and $\nabla L_j$ vanish, so $Q_j(\theta_\ell^*)=0$ and $\frac{\partial Q_j}{\partial x}(\theta_\ell^*)=0$.
\end{enumerate}

We now prove the coefficient bounds in~\eqref{eq:cardinal-coefficients}. For scalar polynomials $U$ and $V$, the triangle inequality applied to the coefficients of their product gives
\begin{equation}\label{eq:coefficient-norm-calculus}
\|UV\|_{\rm coef}\le\|U\|_{\rm coef}\|V\|_{\rm coef}.
\end{equation}

\begin{enumerate}[label=(\alph*)]
\item \emph{Bound $\|L_j\|_{\rm coef}$.}
Because $L_j$ is a factor of both $K_j$ and $Q_j$, we first bound its coefficient norm. Since $L_j=\prod_{\ell\ne j}\ell_{j\ell}^2$, repeated application of the product bound gives
\[
\|L_j\|_{\rm coef}
\le \prod_{\ell\ne j}\|\ell_{j\ell}^2\|_{\rm coef}
\le \prod_{\ell\ne j}\|\ell_{j\ell}\|_{\rm coef}^2.
\]

We now bound $\|\ell_{j\ell}\|_{\rm coef}$ for each $\ell\ne j$ by separating the linear and constant parts of $\ell_{j\ell}(x)$
\[
\begin{aligned}
\ell_{j\ell}(x)
=
\frac{(x-\theta_\ell^*)^\top(\theta_j^*-\theta_\ell^*)}
     {\|\theta_j^*-\theta_\ell^*\|_2^2}
&=
\frac{(\theta_j^*-\theta_\ell^*)^\top x}
     {\|\theta_j^*-\theta_\ell^*\|_2^2}
-
\frac{(\theta_j^*-\theta_\ell^*)^\top\theta_\ell^*}
     {\|\theta_j^*-\theta_\ell^*\|_2^2}\\
&=
\underbrace{
\sum_{i=1}^D
\frac{(\theta_j^*-\theta_\ell^*)_i}
     {\|\theta_j^*-\theta_\ell^*\|_2^2}\,x_i
}_{\text{linear part}}
+
\underbrace{
\left(-\frac{(\theta_j^*-\theta_\ell^*)^\top\theta_\ell^*}
           {\|\theta_j^*-\theta_\ell^*\|_2^2}\right)
}_{\text{constant part}}.
\end{aligned}
\]

We now bound $\|\ell_{j\ell}\|_{\rm coef}$ by estimating its two contributions separately, namely the sum of the absolute values of the linear coefficients and the absolute value of the constant coefficient.

\begin{itemize}
\item \emph{Linear part.} We sum the absolute values of the coefficients of $x_1,\ldots,x_D$ to obtain
\[
\begin{aligned}
\sum_{i=1}^D
\left|
\frac{(\theta_j^*-\theta_\ell^*)_i}
     {\|\theta_j^*-\theta_\ell^*\|_2^2}
\right|
&=
\frac{\sum_{i=1}^D 1\cdot |(\theta_j^*-\theta_\ell^*)_i|}
     {\|\theta_j^*-\theta_\ell^*\|_2^2}\\
&\le
\frac{\bigl(\sum_{i=1}^D 1^2\bigr)^{1/2}
      \bigl(\sum_{i=1}^D |(\theta_j^*-\theta_\ell^*)_i|^2\bigr)^{1/2}}
     {\|\theta_j^*-\theta_\ell^*\|_2^2}
\quad\text{(by Cauchy--Schwarz)}\\
&=
\frac{\sqrt D\,\|\theta_j^*-\theta_\ell^*\|_2}
     {\|\theta_j^*-\theta_\ell^*\|_2^2}
=
\frac{\sqrt D}{\|\theta_j^*-\theta_\ell^*\|_2}.
\end{aligned}
\]

\item \emph{Constant part.} We take the absolute value of the constant coefficient and bound it as
\[
\begin{aligned}
\left|
-\frac{(\theta_j^*-\theta_\ell^*)^\top\theta_\ell^*}
      {\|\theta_j^*-\theta_\ell^*\|_2^2}
\right|
&=
\frac{\bigl|(\theta_j^*-\theta_\ell^*)^\top\theta_\ell^*\bigr|}
     {\|\theta_j^*-\theta_\ell^*\|_2^2}\\
&\le
\frac{\|\theta_j^*-\theta_\ell^*\|_2\,\|\theta_\ell^*\|_2}
     {\|\theta_j^*-\theta_\ell^*\|_2^2}
\quad\text{(by Cauchy--Schwarz)}\\
&=
\frac{\|\theta_\ell^*\|_2}{\|\theta_j^*-\theta_\ell^*\|_2}
\le
\frac{R}{\|\theta_j^*-\theta_\ell^*\|_2},
\end{aligned}
\]
where the last inequality follows from $\|\theta_\ell^*\|_2\le R$.
\end{itemize}

We add the bounds for the linear and constant parts to obtain
\begin{equation}\label{eq:affine-factor-coefficient-bound}
\begin{aligned}
\|\ell_{j\ell}\|_{\rm coef}
&=
\left\|
\frac{(\theta_j^*-\theta_\ell^*)^\top x}
     {\|\theta_j^*-\theta_\ell^*\|_2^2}
\right\|_{\rm coef}
+
\left\|
-\frac{(\theta_j^*-\theta_\ell^*)^\top\theta_\ell^*}
      {\|\theta_j^*-\theta_\ell^*\|_2^2}
\right\|_{\rm coef}\\
&=
\underbrace{
\sum_{i=1}^D
\left|
\frac{(\theta_j^*-\theta_\ell^*)_i}
     {\|\theta_j^*-\theta_\ell^*\|_2^2}
\right|
}_{\le \frac{\sqrt D}{\|\theta_j^*-\theta_\ell^*\|_2}}
+
\underbrace{
\left|
-\frac{(\theta_j^*-\theta_\ell^*)^\top\theta_\ell^*}
      {\|\theta_j^*-\theta_\ell^*\|_2^2}
\right|
}_{\le \frac{R}{\|\theta_j^*-\theta_\ell^*\|_2}}\\
&\le
\frac{\sqrt D+R}{\|\theta_j^*-\theta_\ell^*\|_2}.
\end{aligned}
\end{equation}

We substitute~\eqref{eq:affine-factor-coefficient-bound} into the product bound for $\|L_j\|_{\rm coef}$ to obtain
\begin{equation}\label{eq:Lj-coefficient-bound}
\begin{aligned}
\|L_j\|_{\rm coef}
&\le \prod_{\ell\ne j}\|\ell_{j\ell}\|_{\rm coef}^2\le \prod_{\ell\ne j}
\left(\frac{\sqrt D+R}{\|\theta_j^*-\theta_\ell^*\|_2}\right)^2\le \left(\frac{\sqrt D+R}{\Delta_{\mathrm{sep}}}\right)^{2(q-1)}.
\end{aligned}
\end{equation}
The last inequality follows because $\|\theta_j^*-\theta_\ell^*\|_2\ge\Delta_{\mathrm{sep}}$ for every $\ell\ne j$, and the product contains $q-1$ squared factors, one for each true center other than $\theta_j^*$.

\item \emph{Bound $\|K_j\|_{\rm coef}$.}
By the product bound for coefficient norms,
\[
\|K_j\|_{\rm coef}
\le
\left\|
1-\bigl(\nabla L_j(\theta_j^*)\bigr)^\top(x-\theta_j^*)
\right\|_{\rm coef}
\underbrace{\|L_j\|_{\rm coef}}_{\text{bounded by }\eqref{eq:Lj-coefficient-bound}}.
\]
It therefore remains to bound the coefficient norm of the affine factor. We separate its linear and constant parts as
\[
\begin{aligned}
1-\bigl(\nabla L_j(\theta_j^*)\bigr)^\top(x-\theta_j^*)
&=
-\bigl(\nabla L_j(\theta_j^*)\bigr)^\top x
+1+\bigl(\nabla L_j(\theta_j^*)\bigr)^\top\theta_j^*\\
&=
\underbrace{
\sum_{i=1}^D \left(-\bigl(\nabla L_j(\theta_j^*)\bigr)_i\right)x_i
}_{\text{linear part}}
+
\underbrace{
\left(1+\bigl(\nabla L_j(\theta_j^*)\bigr)^\top\theta_j^*\right)
}_{\text{constant part}}.
\end{aligned}
\]

We bound the coefficient norm of the affine factor by estimating the sum of the absolute values of its linear coefficients and the absolute value of its constant coefficient.

\begin{itemize}
\item \emph{Linear part.} We sum the absolute values of the coefficients of $x_1,\ldots,x_D$ to obtain
\[
\begin{aligned}
\sum_{i=1}^D \left|-\bigl(\nabla L_j(\theta_j^*)\bigr)_i\right|
&= \sum_{i=1}^D 1\cdot\left|\bigl(\nabla L_j(\theta_j^*)\bigr)_i\right|\\
&\le
\left(\sum_{i=1}^D 1^2\right)^{1/2}
\left(\sum_{i=1}^D \left|\bigl(\nabla L_j(\theta_j^*)\bigr)_i\right|^2\right)^{1/2}
\quad\text{(by Cauchy--Schwarz)}\\
&= \sqrt D\,\|\nabla L_j(\theta_j^*)\|_2.
\end{aligned}
\]

\item \emph{Constant part.} We take the absolute value of the constant coefficient and bound it as
\[
\begin{aligned}
\left|1+\bigl(\nabla L_j(\theta_j^*)\bigr)^\top\theta_j^*\right|
&\le 1+\left|\bigl(\nabla L_j(\theta_j^*)\bigr)^\top\theta_j^*\right|
\quad\text{(by the triangle inequality)}\\
&\le 1+\|\nabla L_j(\theta_j^*)\|_2\,\|\theta_j^*\|_2
\quad\text{(by Cauchy--Schwarz)}\\
&\le 1+R\|\nabla L_j(\theta_j^*)\|_2,
\end{aligned}
\]
where the last inequality follows from $\|\theta_j^*\|_2\le R$.
\end{itemize}

We add the bounds for the linear and constant parts to obtain
\begin{equation}\label{eq:Kj-affine-coefficient-bound}
\begin{aligned}
\left\|1-\bigl(\nabla L_j(\theta_j^*)\bigr)^\top(x-\theta_j^*)\right\|_{\rm coef}
&=
\left\|-\bigl(\nabla L_j(\theta_j^*)\bigr)^\top x\right\|_{\rm coef}
+
\left\|1+\bigl(\nabla L_j(\theta_j^*)\bigr)^\top\theta_j^*\right\|_{\rm coef}\\
&=
\underbrace{
\sum_{i=1}^D\left|-\bigl(\nabla L_j(\theta_j^*)\bigr)_i\right|
}_{\le \sqrt D\,\|\nabla L_j(\theta_j^*)\|_2}
+
\underbrace{
\left|1+\bigl(\nabla L_j(\theta_j^*)\bigr)^\top\theta_j^*\right|
}_{\le 1+R\|\nabla L_j(\theta_j^*)\|_2}\\
&\le 1+(\sqrt D+R)\|\nabla L_j(\theta_j^*)\|_2.
\end{aligned}
\end{equation}

To use~\eqref{eq:Kj-affine-coefficient-bound}, we compute $\nabla L_j(\theta_j^*)$. Fix $\ell\ne j$ and write $L_j(x)=\ell_{j\ell}(x)^2B(x)$, where $B(x)$ is the product of the remaining squared factors. By the product rule,
\[
\nabla L_j(x)
=2\ell_{j\ell}(x)\nabla\ell_{j\ell}(x)B(x)
+\ell_{j\ell}(x)^2\nabla B(x).
\]
At $x=\theta_j^*$, both $\ell_{j\ell}(\theta_j^*)$ and $B(\theta_j^*)$ equal one, so
\[
\nabla L_j(\theta_j^*)
=2\nabla\ell_{j\ell}(\theta_j^*)+\nabla B(\theta_j^*).
\]
To compute the remaining term $\nabla B(\theta_j^*)$, choose an index $m\notin\{j,\ell\}$ if $B$ has any factors left, and write $B(x)=\ell_{jm}(x)^2 C(x)$, where $C(x)$ is the product of the squared factors still remaining. The same product-rule calculation gives
\[
\nabla B(\theta_j^*)
=2\nabla\ell_{jm}(\theta_j^*)+\nabla C(\theta_j^*).
\]
Thus each application of the product rule adds twice the gradient of one affine factor and leaves the gradient of a product with one fewer factor. We repeat this step until only one squared factor remains. Its gradient at $\theta_j^*$ is twice the gradient of the corresponding affine factor, since that affine factor equals one at $\theta_j^*$. As a result, we have:
\begin{equation}
\nabla L_j(\theta_j^*)
=2\sum_{\ell\ne j}\nabla\ell_{j\ell}(\theta_j^*)
=2\sum_{\ell\ne j}
\frac{\theta_j^*-\theta_\ell^*}{\|\theta_j^*-\theta_\ell^*\|_2^2}.
\label{derivative}
\end{equation}
By the triangle inequality, we obtain
\begin{equation}\label{eq:Lj-gradient-bound}
\|\nabla L_j(\theta_j^*)\|_2
=
2\left\|\sum_{\ell\ne j}
\frac{\theta_j^*-\theta_\ell^*}{\|\theta_j^*-\theta_\ell^*\|_2^2}
\right\|_2
\le
2\sum_{\ell\ne j}
\underbrace{
\left\|\frac{\theta_j^*-\theta_\ell^*}{\|\theta_j^*-\theta_\ell^*\|_2^2}\right\|_2
}_{=\frac{1}{\|\theta_j^*-\theta_\ell^*\|_2}\le\frac{1}{\Delta_{\mathrm{sep}}}}
\le
\frac{2(q-1)}{\Delta_{\mathrm{sep}}}.
\end{equation}
The last inequality uses $\|\theta_j^*-\theta_\ell^*\|_2\ge\Delta_{\mathrm{sep}}$ for every $\ell\ne j$. The sum has $q-1$ terms because it excludes the center $\theta_j^*$. Substituting~\eqref{eq:Lj-gradient-bound} into~\eqref{eq:Kj-affine-coefficient-bound}, we obtain
\[
\begin{aligned}
\left\|1-\bigl(\nabla L_j(\theta_j^*)\bigr)^\top(x-\theta_j^*)\right\|_{\rm coef}
&\le 1+\frac{2(q-1)(\sqrt D+R)}{\Delta_{\mathrm{sep}}}\le \frac{1+2(q-1)(\sqrt D+R)}{\Delta_{\mathrm{sep}}},
\end{aligned}
\]
where the last inequality uses $\Delta_{\mathrm{sep}}\le1$. The product bound and~\eqref{eq:Lj-coefficient-bound} now give
\[
\|K_j\|_{\rm coef}
\le
\frac{1+2(q-1)(\sqrt D+R)}{\Delta_{\mathrm{sep}}}
\left(\frac{\sqrt D+R}{\Delta_{\mathrm{sep}}}\right)^{2(q-1)}
\le C_{D,q,R}\Delta_{\mathrm{sep}}^{-(2q-1)}.
\]

The last inequality follows by combining the powers of $\Delta_{\mathrm{sep}}$, since $1+2(q-1)=2q-1$, and absorbing the remaining factor $\bigl(1+2(q-1)(\sqrt D+R)\bigr)(\sqrt D+R)^{2(q-1)}$ into $C_{D,q,R}$.

\item \emph{Bound $\|Q_j\|_{\rm coef}$.}
Let $e_1,\ldots,e_D$ denote the standard basis of $\mathbb R^D$. We write
\[
Q_j(x)
=(x-\theta_j^*)L_j(x)
=\sum_{i=1}^D
\underbrace{\bigl(x_i-(\theta_j^*)_i\bigr)L_j(x)}_{(Q_j)_i(x)}\,e_i.
\]
By definition, the coefficient norm of $Q_j$ is the sum of the coefficient norms of its coordinates. Applying the product bound to each coordinate gives
\[
\begin{aligned}
\|Q_j\|_{\rm coef}
&=\sum_{i=1}^D
\left\|\bigl(x_i-(\theta_j^*)_i\bigr)L_j(x)\right\|_{\rm coef}\le
\left(\sum_{i=1}^D\|x_i-(\theta_j^*)_i\|_{\rm coef}\right)
\underbrace{\|L_j\|_{\rm coef}}_{\text{bounded by }\eqref{eq:Lj-coefficient-bound}}.
\end{aligned}
\]
We now bound the sum of the coefficient norms of the affine factors. For each $i$, the coefficient of $x_i$ is one and the constant coefficient is $-(\theta_j^*)_i$, so
\[
\|x_i-(\theta_j^*)_i\|_{\rm coef}
=
\underbrace{|1|}_{\text{linear part}}
+
\underbrace{|-(\theta_j^*)_i|}_{\text{constant part}}
=
1+|(\theta_j^*)_i|.
\]
We sum over the coordinates to obtain
\[
\sum_{i=1}^D\|x_i-(\theta_j^*)_i\|_{\rm coef}
=\sum_{i=1}^D\bigl(1+|(\theta_j^*)_i|\bigr)
=D+\|\theta_j^*\|_1
\overset{\mathrm{(i)}}{\le} D+\sqrt D\,\|\theta_j^*\|_2
\overset{\mathrm{(ii)}}{\le} D+\sqrt D\,R,
\]
where inequality~\textup{(i)} follows from Cauchy--Schwarz and inequality~\textup{(ii)} follows from $\|\theta_j^*\|_2\le R$. Combining this estimate with~\eqref{eq:Lj-coefficient-bound} gives
\[
\|Q_j\|_{\rm coef}
\le
\bigl(D+\sqrt D\,R\bigr)
\left(\frac{\sqrt D+R}{\Delta_{\mathrm{sep}}}\right)^{2(q-1)}
\le C_{D,q,R}\Delta_{\mathrm{sep}}^{-(2q-2)}.
\]
The last inequality follows by absorbing
$\bigl(D+\sqrt D\,R\bigr)(\sqrt D+R)^{2(q-1)}$
into $C_{D,q,R}$.
\item \emph{Bound $\|\Xi\|_{\rm coef}$.}
Since $\Xi(x)=\prod_{\ell=1}^{q}\|x-\theta_\ell^*\|_2^2$, we first bound the coefficient norm of each squared-distance factor. For each $\ell$, we expand
\[
\|x-\theta_\ell^*\|_2^2
=
\underbrace{\sum_{i=1}^D x_i^2}_{\text{quadratic part}}
-
\underbrace{2\sum_{i=1}^D(\theta_\ell^*)_i x_i}_{\text{linear part}}
+
\underbrace{\|\theta_\ell^*\|_2^2}_{\text{constant part}}.
\]
We sum the absolute values of the coefficients to obtain
\[
\bigl\|\,\|x-\theta_\ell^*\|_2^2\,\bigr\|_{\rm coef}
= D+2\sum_{i=1}^D|(\theta_\ell^*)_i|+\|\theta_\ell^*\|_2^2
= D+2\underbrace{\|\theta_\ell^*\|_1}_{\le\sqrt D\,\|\theta_\ell^*\|_2}
+\underbrace{\|\theta_\ell^*\|_2^2}_{\le R^2}
\le D+2\sqrt D\,R+R^2.
\]
Finally, we bound the coefficient norm of $\Xi$ by the product of the coefficient norms of its squared-distance factors and use the preceding estimate for each factor to obtain
\[
\|\Xi\|_{\rm coef}
\le \prod_{\ell=1}^{q}
\bigl\|\,\|x-\theta_\ell^*\|_2^2\,\bigr\|_{\rm coef}
\le (D+2\sqrt D\,R+R^2)^{q}.
\]
This completes the coefficient bounds in~\eqref{eq:cardinal-coefficients}.
\end{enumerate}

\noindent\textit{Step 2. Bound the approximation errors near $\theta_j^*$.}

In this step, we bound the error in using $K_j(x)$ to approximate the cell indicator $\mathbf{1}\{x\in C_j\}$ and the error in using $Q_j(x)$ to approximate the within-cell displacement $(x-\theta_j^*)\mathbf{1}\{x\in C_j\}$. For this purpose, we bound both errors by multiples of $\Xi(x)$ so that their integrals under the fitted measure can be controlled by the polynomial moment bound for $\Xi$. Here we consider any fixed point $x$ satisfying $\|x-\theta_j^*\|_2\le \Delta_{\mathrm{sep}}/4$. We treat the remaining points in the next step.

To determine which cell contains $x$, we compare its distance to $\theta_j^*$ with its distance to each other true center. For every $\ell\ne j$, the triangle inequality gives
\begin{equation}\label{eq:cardinal-near-center-distance}
\|x-\theta_\ell^*\|_2
\ge \|\theta_j^*-\theta_\ell^*\|_2-\|x-\theta_j^*\|_2
\ge \frac34\|\theta_j^*-\theta_\ell^*\|_2,
\end{equation}
where the last inequality follows from
$\|x-\theta_j^*\|_2\le\Delta_{\mathrm{sep}}/4
\le\|\theta_j^*-\theta_\ell^*\|_2/4$.
Thus every other true center is at distance at least $3\Delta_{\mathrm{sep}}/4$ from $x$, while $\theta_j^*$ is at distance at most $\Delta_{\mathrm{sep}}/4$.
Therefore $x\in C_j$ and $\mathbf{1}\{x\in C_j\}=1$, so the two approximation errors reduce to
\[
\|Q_j(x)-(x-\theta_j^*)\|_2
\qquad\text{and}\qquad
|K_j(x)-1|.
\]

By the definitions of $Q_j$ and $K_j$ in the previous step, we have
\begin{equation}\label{eq:cardinal-near-center-errors}
\begin{cases}
\|Q_j(x)-(x-\theta_j^*)\|_2
= \|(x-\theta_j^*)(L_j(x)-1)\|_2
= \|x-\theta_j^*\|_2\,|L_j(x)-1|,\\[4pt]
|K_j(x)-1|
= \bigl|(1-(\nabla L_j(\theta_j^*))^\top(x-\theta_j^*))L_j(x)-1\bigr|
= \bigl|L_j(x)-1-(\nabla L_j(\theta_j^*))^\top(x-\theta_j^*)L_j(x)\bigr|.
\end{cases}
\end{equation}

It is worth noting that both error expressions contain $L_j(x)-1$. To bound this difference, we first rewrite the product defining $L_j(x)$ in terms of the deviations $\ell_{j\ell}(x)-1$:
\begin{equation} \label{eq:cardinal-Lj-expansion}
\begin{aligned}
L_j(x)-1
&=\prod_{\ell\ne j}\ell_{j\ell}(x)^2-1\\
&=\prod_{\ell\ne j}\bigl(1+[\ell_{j\ell}(x)-1]\bigr)^2-1\\
&=\prod_{\ell\ne j}
  \Bigl(1+2[\ell_{j\ell}(x)-1]+[\ell_{j\ell}(x)-1]^2\Bigr)-1\\
&=\underbrace{1}_{\text{choose $1$ from every factor}}
  +\underbrace{2\sum_{\ell\ne j}[\ell_{j\ell}(x)-1]}_{\text{linear terms}}
  +\underbrace{r_j(x)}_{\text{terms of degree at least two}}
  -1\\
&=2\sum_{\ell\ne j}[\ell_{j\ell}(x)-1]+r_j(x).
\end{aligned}
\end{equation}
Here $r_j(x)$ collects the terms containing at least two factors of the form $\ell_{j\ell}(x)-1$, counting multiplicity. We first bound $|\ell_{j\ell}(x)-1|$ for each $\ell\ne j$. Since $\ell_{j\ell}(\theta_j^*)=1$, we have
\[
\begin{aligned}
\ell_{j\ell}(x)-1
&=\ell_{j\ell}(x)-\ell_{j\ell}(\theta_j^*)=\frac{\bigl[(x-\theta_\ell^*)-(\theta_j^*-\theta_\ell^*)\bigr]^\top
          (\theta_j^*-\theta_\ell^*)}
        {\|\theta_j^*-\theta_\ell^*\|_2^2}=\frac{(x-\theta_j^*)^\top(\theta_j^*-\theta_\ell^*)}
        {\|\theta_j^*-\theta_\ell^*\|_2^2}.
\end{aligned}
\]

\noindent Applying Cauchy--Schwarz to the numerator yields

\begin{equation}\label{eq:cardinal-factor-deviation}
|\ell_{j\ell}(x)-1|
\le
\frac{\|x-\theta_j^*\|_2\,\|\theta_j^*-\theta_\ell^*\|_2}
     {\|\theta_j^*-\theta_\ell^*\|_2^2}
=
\frac{\|x-\theta_j^*\|_2}{\|\theta_j^*-\theta_\ell^*\|_2}
\le
\frac{\|x-\theta_j^*\|_2}{\Delta_{\mathrm{sep}}},
\end{equation}
where the last inequality follows from
$\|\theta_j^*-\theta_\ell^*\|_2\ge\Delta_{\mathrm{sep}}$. Because the deviations $\ell_{j\ell}(x)-1$ appear in both the linear term and the remainder $r_j(x)$ in~\eqref{eq:cardinal-Lj-expansion}, we use~\eqref{eq:cardinal-factor-deviation} to bound both terms.

\begin{itemize}
\item \emph{Linear term.} By the triangle inequality and~\eqref{eq:cardinal-factor-deviation},
\[
\left|2\sum_{\ell\ne j}[\ell_{j\ell}(x)-1]\right|
\le 2\sum_{\ell\ne j}|\ell_{j\ell}(x)-1|
\le 2(q-1)\frac{\|x-\theta_j^*\|_2}{\Delta_{\mathrm{sep}}}.
\]

\item \emph{Remainder.} Consider a product in $r_j(x)$ with $n\ge 2$ factors of the form $\ell_{j\ell}(x)-1$, counting multiplicity. By~\eqref{eq:cardinal-factor-deviation}, its absolute value is at most
\[
\left(\frac{\|x-\theta_j^*\|_2}{\Delta_{\mathrm{sep}}}\right)^n
=
\frac{\|x-\theta_j^*\|_2^2}{\Delta_{\mathrm{sep}}^2}
\underbrace{
\left(\frac{\|x-\theta_j^*\|_2}{\Delta_{\mathrm{sep}}}\right)^{n-2}
}_{\le (1/4)^{n-2}\le 1},
\]
where the bound under the brace uses $\|x-\theta_j^*\|_2\le\Delta_{\mathrm{sep}}/4$. Summing over the products in $r_j(x)$ gives
\begin{equation}\label{eq:cardinal-Lj-remainder}
|r_j(x)|
\le C_{q}\frac{\|x-\theta_j^*\|_2^2}{\Delta_{\mathrm{sep}}^2},
\end{equation}
where $C_{q}$ is the sum of the absolute values of their coefficients.
\end{itemize}

Combining these bounds of the two corresponding terms in~\eqref{eq:cardinal-Lj-expansion} yields
\begin{equation}\label{eq:cardinal-Lj-deviation}
\begin{aligned}
|L_j(x)-1|
&\le
2(q-1)\frac{\|x-\theta_j^*\|_2}{\Delta_{\mathrm{sep}}}
+C_{q}\frac{\|x-\theta_j^*\|_2^2}{\Delta_{\mathrm{sep}}^2}\le C_{q}\frac{\|x-\theta_j^*\|_2}{\Delta_{\mathrm{sep}}},
\end{aligned}
\end{equation}
where the last inequality follows by using $\|x-\theta_j^*\|_2/\Delta_{\mathrm{sep}}\le 1/4$ and choosing $C_{q}$ sufficiently large. Consequently,

\begin{equation}\label{eq:cardinal-Qj-local-bound}
\|Q_j(x)-(x-\theta_j^*)\|_2
=\|x-\theta_j^*\|_2\,|L_j(x)-1|
\le C_{q}\frac{\|x-\theta_j^*\|_2^2}{\Delta_{\mathrm{sep}}}.
\end{equation}

In order to bound $|K_j(x)-1|$, we use the second identity in~\eqref{eq:cardinal-near-center-errors} and write
\begin{equation}\label{eq:cardinal-Kj-error-expansion}
\begin{aligned}
|K_j(x)-1|
&=
\bigl|[L_j(x)-1]
-\bigl[(\nabla L_j(\theta_j^*))^\top(x-\theta_j^*)\bigr]L_j(x)\bigr|\\
&=
\Bigl|[L_j(x)-1]
-\bigl[(\nabla L_j(\theta_j^*))^\top(x-\theta_j^*)\bigr]
\underbrace{\bigl(1+[L_j(x)-1]\bigr)}_{L_j(x)}\Bigr|\\
&=
\Bigl|
\underbrace{
[L_j(x)-1]-(\nabla L_j(\theta_j^*))^\top(x-\theta_j^*)
}_{=:\,T_j(x)}
-
\underbrace{
\bigl[(\nabla L_j(\theta_j^*))^\top(x-\theta_j^*)\bigr]
[L_j(x)-1]
}_{=:\,S_j(x)}
\Bigr|.
\end{aligned}
\end{equation}

Substituting the expansion~\eqref{eq:cardinal-Lj-expansion} into $T_j(x)$ in~\eqref{eq:cardinal-Kj-error-expansion} gives
\[
T_j(x)
=
\underbrace{2\sum_{\ell\ne j}[\ell_{j\ell}(x)-1]}_{\text{linear term of }L_j(x)-1}
-(\nabla L_j(\theta_j^*))^\top(x-\theta_j^*)
+r_j(x).
\]
The remainder $r_j(x)$ already satisfies the quadratic bound~\eqref{eq:cardinal-Lj-remainder}. The two linear terms have opposite signs, so we check whether they cancel by substituting the formula for $\ell_{j\ell}(x)-1$ into the sum. Indeed,
\begin{equation}\label{eq:cardinal-linear-term-identity}
\begin{aligned}
2\sum_{\ell\ne j}[\ell_{j\ell}(x)-1]
&=
2\sum_{\ell\ne j}
\left[
\frac{(x-\theta_\ell^*)^\top(\theta_j^*-\theta_\ell^*)}
     {\|\theta_j^*-\theta_\ell^*\|_2^2}
-1
\right]\\
&=
2\sum_{\ell\ne j}
\frac{(x-\theta_\ell^*)^\top(\theta_j^*-\theta_\ell^*)
      -(\theta_j^*-\theta_\ell^*)^\top(\theta_j^*-\theta_\ell^*)}
     {\|\theta_j^*-\theta_\ell^*\|_2^2}\\
&=
2\sum_{\ell\ne j}
\frac{\bigl[(x-\theta_\ell^*)-(\theta_j^*-\theta_\ell^*)\bigr]^\top
      (\theta_j^*-\theta_\ell^*)}
     {\|\theta_j^*-\theta_\ell^*\|_2^2}\\
&=
2\sum_{\ell\ne j}
\frac{(\theta_j^*-\theta_\ell^*)^\top(x-\theta_j^*)}
     {\|\theta_j^*-\theta_\ell^*\|_2^2}\\
&=
\left(
2\sum_{\ell\ne j}
\frac{\theta_j^*-\theta_\ell^*}{\|\theta_j^*-\theta_\ell^*\|_2^2}
\right)^\top(x-\theta_j^*)\\
&=
(\nabla L_j(\theta_j^*))^\top(x-\theta_j^*),
\end{aligned}
\end{equation}
where the last equality follows from the formula for $\nabla L_j(\theta_j^*)$ in equation~\eqref{derivative}. Thus the two linear terms cancel and $T_j(x)=r_j(x)$.

To bound $|S_j(x)|$, we use~\eqref{eq:cardinal-linear-term-identity} to express its gradient factor as the linear term in~\eqref{eq:cardinal-Lj-expansion}. The bound on that term gives

\[
\bigl|(\nabla L_j(\theta_j^*))^\top(x-\theta_j^*)\bigr|
=
\left|2\sum_{\ell\ne j}[\ell_{j\ell}(x)-1]\right|
\le 2(q-1)\frac{\|x-\theta_j^*\|_2}{\Delta_{\mathrm{sep}}}.
\]
Multiplying this estimate by the bound on $|L_j(x)-1|$ in~\eqref{eq:cardinal-Lj-deviation} gives
\[
\begin{aligned}
|S_j(x)|
&=
\bigl|(\nabla L_j(\theta_j^*))^\top(x-\theta_j^*)\bigr|
\,|L_j(x)-1|\le
2(q-1)\frac{\|x-\theta_j^*\|_2}{\Delta_{\mathrm{sep}}}
\cdot C_{q}\frac{\|x-\theta_j^*\|_2}{\Delta_{\mathrm{sep}}}\le C_{q}\frac{\|x-\theta_j^*\|_2^2}{\Delta_{\mathrm{sep}}^2},
\end{aligned}
\]
where the last inequality absorbs $2(q-1)$ into $C_{q}$.

By~\eqref{eq:cardinal-Kj-error-expansion} and the triangle inequality, we have
\begin{equation}\label{eq:cardinal-Kj-local-bound}
\begin{aligned}
|K_j(x)-1|
&=|T_j(x)-S_j(x)|\le |T_j(x)|+|S_j(x)|=|r_j(x)|+|S_j(x)|
\overset{\mathrm{(i)}}{\le}
C_{q}\frac{\|x-\theta_j^*\|_2^2}{\Delta_{\mathrm{sep}}^2}.
\end{aligned}
\end{equation}
The inequality (i) follows from~\eqref{eq:cardinal-Lj-remainder} and the bound on $|S_j(x)|$.

We now notice that both error bounds~\eqref{eq:cardinal-Qj-local-bound} and~\eqref{eq:cardinal-Kj-local-bound} contain the factor $\|x-\theta_j^*\|_2^2$. To bound this factor in terms of $\Xi(x)$, we separate it from the product defining $\Xi(x)$ and use~\eqref{eq:cardinal-near-center-distance} to bound the remaining factors from below. More precisely, \[
\begin{aligned}
\Xi(x)
&=\prod_{\ell=1}^{q}\|x-\theta_\ell^*\|_2^2=\|x-\theta_j^*\|_2^2
  \prod_{\ell\ne j}
  \underbrace{\|x-\theta_\ell^*\|_2^2}_{\ge (3\Delta_{\mathrm{sep}}/4)^2}\ge \|x-\theta_j^*\|_2^2
  \left(\frac{3\Delta_{\mathrm{sep}}}{4}\right)^{2(q-1)},
\end{aligned}
\]
where the exponent $2(q-1)$ comes from the $q-1$ squared-distance factors indexed by $\ell\ne j$. Dividing by $\left(3\Delta_{\mathrm{sep}}/4\right)^{2(q-1)}$ yields
\begin{equation}\label{eq:cardinal-local-distance-bound}
\|x-\theta_j^*\|_2^2
\le
\left(\frac43\right)^{2(q-1)}
\Delta_{\mathrm{sep}}^{-2(q-1)}\Xi(x).
\end{equation}

\noindent Finally, we substitute~\eqref{eq:cardinal-local-distance-bound} into the bounds~\eqref{eq:cardinal-Qj-local-bound} and~\eqref{eq:cardinal-Kj-local-bound}, respectively, to obtain:
\[
\begin{aligned}
\|Q_j(x)-(x-\theta_j^*)\|_2
&\le C_{q}\Delta_{\mathrm{sep}}^{-1-2(q-1)}\Xi(x)
= C_{q}\Delta_{\mathrm{sep}}^{-(2q-1)}\Xi(x),\\
|K_j(x)-1|
&\le C_{q}\Delta_{\mathrm{sep}}^{-2-2(q-1)}\Xi(x)
= C_{q}\Delta_{\mathrm{sep}}^{-2q}\Xi(x),
\end{aligned}
\]
where we absorb $(4/3)^{2(q-1)}$ into $C_{q}$. Since $x\in C_j$ throughout this region, these are the two approximation bounds in~\eqref{eq:cardinal-remainders} for $\|x-\theta_j^*\|_2\le\Delta_{\mathrm{sep}}/4$.

\medskip
\noindent\textit{Step 3. Bound the approximation errors at the remaining points.}

Fix $x\in\mathbb R^D$ with $\|x-\theta_j^*\|_2>\Delta_{\mathrm{sep}}/4$. The two errors $|K_j(x)-\mathbf{1}\{x\in C_j\}|$ and $\|Q_j(x)-(x-\theta_j^*)\mathbf{1}\{x\in C_j\}\|_2$ depend on whether $x\in C_j$, since this determines the value of the cell indicator. In either case, we need bounds on $|K_j(x)|$ and $\|Q_j(x)\|_2$. Both polynomials contain $L_j(x)$, as shown in~\eqref{eq:cardinal-near-center-errors}, so we first bound $|L_j(x)|$ in terms of $\Xi(x)$. By the definition of $L_j$, we have
\begin{equation}\label{eq:cardinal-Lj-away-bound}
\begin{aligned}
|L_j(x)|
&=\prod_{\ell\ne j}\ell_{j\ell}(x)^2
=\prod_{\ell\ne j}
\frac{\bigl|(x-\theta_\ell^*)^\top(\theta_j^*-\theta_\ell^*)\bigr|^2}
     {\|\theta_j^*-\theta_\ell^*\|_2^4}\\
&\overset{\mathrm{(i)}}{\le}
\prod_{\ell\ne j}
\frac{\|x-\theta_\ell^*\|_2^2}{\|\theta_j^*-\theta_\ell^*\|_2^2}
\overset{\mathrm{(ii)}}{\le}
\Delta_{\mathrm{sep}}^{-2(q-1)}
\prod_{\ell\ne j}\|x-\theta_\ell^*\|_2^2
=\Delta_{\mathrm{sep}}^{-2(q-1)}
\frac{\Xi(x)}{\|x-\theta_j^*\|_2^2}.
\end{aligned}
\end{equation}
Inequality (i) follows from Cauchy--Schwarz, inequality (ii) uses
$\|\theta_j^*-\theta_\ell^*\|_2\ge\Delta_{\mathrm{sep}}$ for every $\ell\ne j$, and the last equality follows from the definition of $\Xi$.

\noindent Using~\eqref{eq:cardinal-Lj-away-bound} in the definition of $Q_j$, we obtain
\begin{equation}\label{eq:cardinal-Qj-away-bound}
\begin{aligned}
\|Q_j(x)\|_2
&=\|x-\theta_j^*\|_2\,|L_j(x)|\le \Delta_{\mathrm{sep}}^{-2(q-1)}
     \frac{\Xi(x)}{\|x-\theta_j^*\|_2}\le 4\Delta_{\mathrm{sep}}^{-(2q-1)}\Xi(x),
\end{aligned}
\end{equation}
where the last inequality uses $\|x-\theta_j^*\|_2>\Delta_{\mathrm{sep}}/4$.

\noindent For $K_j$, the triangle inequality and Cauchy--Schwarz give
\[
\begin{aligned}
|K_j(x)|
&=\bigl|1-(\nabla L_j(\theta_j^*))^\top(x-\theta_j^*)\bigr|\,|L_j(x)|\\
&\overset{\mathrm{(i)}}{\le}
\bigl(1+\bigl|(\nabla L_j(\theta_j^*))^\top(x-\theta_j^*)\bigr|\bigr)
\,|L_j(x)|\\
&\overset{\mathrm{(ii)}}{\le}
\bigl(1+\|\nabla L_j(\theta_j^*)\|_2\,\|x-\theta_j^*\|_2\bigr)
\,|L_j(x)|\\
&=|L_j(x)|
+\|\nabla L_j(\theta_j^*)\|_2
\underbrace{\|x-\theta_j^*\|_2\,|L_j(x)|}_{=\|Q_j(x)\|_2}\\
&=|L_j(x)|+\|\nabla L_j(\theta_j^*)\|_2\,\|Q_j(x)\|_2.
\end{aligned}
\]
Inequality (i) follows from the triangle inequality and inequality (ii)
follows from Cauchy--Schwarz.
Applying bound~\eqref{eq:cardinal-Lj-away-bound} for term $|L_j(x)|$,
bound~\eqref{eq:cardinal-Qj-away-bound} for term $\|Q_j(x)\|_2$, and
bound~\eqref{eq:Lj-gradient-bound} for term $\|\nabla L_j(\theta_j^*)\|_2$, we obtain
\begin{equation}\label{eq:cardinal-Kj-away-bound}
\begin{aligned}
|K_j(x)|
&\le
\Delta_{\mathrm{sep}}^{-2(q-1)}
\frac{\Xi(x)}{\|x-\theta_j^*\|_2^2}
+\frac{2(q-1)}{\Delta_{\mathrm{sep}}}
  \cdot 4\Delta_{\mathrm{sep}}^{-(2q-1)}\Xi(x)\le \bigl(16+8(q-1)\bigr)\Delta_{\mathrm{sep}}^{-2q}\Xi(x),
\end{aligned}
\end{equation}
where the last inequality uses $\|x-\theta_j^*\|_2>\Delta_{\mathrm{sep}}/4$.

The bounds~\eqref{eq:cardinal-Kj-away-bound} and~\eqref{eq:cardinal-Qj-away-bound} control $|K_j(x)|$ and $\|Q_j(x)\|_2$, respectively. To pass from these bounds to the approximation errors, we consider the two possible values of $\mathbf{1}\{x\in C_j\}$.

\begin{itemize}
\item \emph{If $x\notin C_j$.} Since $\mathbf{1}\{x\in C_j\}=0$, the two errors are
\[
\begin{aligned}
\bigl|K_j(x)-\mathbf{1}\{x\in C_j\}\bigr|
&=|K_j(x)|
\le \bigl(16+8(q-1)\bigr)\Delta_{\mathrm{sep}}^{-2q}\Xi(x),\\
\bigl\|Q_j(x)-(x-\theta_j^*)\mathbf{1}\{x\in C_j\}\bigr\|_2
&=\|Q_j(x)\|_2
\le 4\Delta_{\mathrm{sep}}^{-(2q-1)}\Xi(x).
\end{aligned}
\]

\item \emph{If $x\in C_j$.} Since $\mathbf{1}\{x\in C_j\}=1$, the triangle inequality gives
\[
\begin{aligned}
|K_j(x)-1| &\le |K_j(x)|+1,\\
\|Q_j(x)-(x-\theta_j^*)\|_2 &\le \|Q_j(x)\|_2+\|x-\theta_j^*\|_2.
\end{aligned}
\]
To bound the additional terms, note that $\theta_j^*$ is a nearest true center to $x$. Thus $\|x-\theta_\ell^*\|_2\ge\|x-\theta_j^*\|_2$ for every $\ell$, and
$
\Xi(x)=\prod_{\ell=1}^{q}\|x-\theta_\ell^*\|_2^2
\ge \|x-\theta_j^*\|_2^{2q}.
$
Because $\|x-\theta_j^*\|_2>\Delta_{\mathrm{sep}}/4$, it follows that
\begin{align}
1
&\le \frac{\Xi(x)}{\|x-\theta_j^*\|_2^{2q}}
\le 4^{2q}\Delta_{\mathrm{sep}}^{-2q}\Xi(x),
\label{eq:cardinal-away-unit-bound}\\
\|x-\theta_j^*\|_2
&\overset{\mathrm{(i)}}{\le}
\frac{\Xi(x)}{\|x-\theta_j^*\|_2^{2q-1}}
\overset{\mathrm{(ii)}}{\le}
4^{2q-1}\Delta_{\mathrm{sep}}^{-(2q-1)}\Xi(x).
\notag
\end{align}
Inequality (i) follows by multiplying the first inequality in~\eqref{eq:cardinal-away-unit-bound} by $\|x-\theta_j^*\|_2$, and inequality (ii) uses $\|x-\theta_j^*\|_2>\Delta_{\mathrm{sep}}/4$.

Combining these estimates with~\eqref{eq:cardinal-Kj-away-bound}
and~\eqref{eq:cardinal-Qj-away-bound} gives
\[
\begin{aligned}
|K_j(x)-1|
&\le C_{q}\Delta_{\mathrm{sep}}^{-2q}\Xi(x),\\
\|Q_j(x)-(x-\theta_j^*)\|_2
&\le C_{q}\Delta_{\mathrm{sep}}^{-(2q-1)}\Xi(x),
\end{aligned}
\]
where $C_{q}$ is chosen sufficiently large to absorb the constants in the two bounds. This completes the proof of~\eqref{eq:cardinal-remainders} in the case $x\in C_j$.
\end{itemize}
\end{proof}

\subsection{Geometric Recovery from Polynomial Moments}\label{proof:moment-inverse}
We next derive geometric bounds for a fitted mixing measure $F$ and a true mixing measure $H$ from a bound on their polynomial moment differences. Given a bound on $\left|\int U\,d(F-H)\right|$ for every polynomial $U$ of degree at most $2q$, we seek bounds on the discrepancy in cell masses $D_\pi$, the discrepancy in first displacement moments $D_B$, the weighted squared displacement $V_2$, and the Wasserstein distance $W_2(F,H)$. The following lemma quantifies these bounds in terms of the moment error and the separation between the true centers, and also gives a Wasserstein bound that is uniform in the separation.

\begin{lemma}[Geometric recovery from polynomial moments]
\label{lem:moment-geometric-inverse}
Let $F$ and $H$ be probability measures supported on the Euclidean ball
$\{x\in\mathbb R^D:\|x\|_2\le R\}$, where $1\le D\le 2k$. Suppose that $F$ has at most $k$ atoms and that
\[
H=\sum_{j=1}^{q}\pi_j^*\delta_{\theta_j^*},
\qquad 1\le q\le k,
\]
with distinct $\theta_j^*$ and positive weights $\pi_j^*$. For $q\ge2$, set $\Delta_{\mathrm{sep}}=1\wedge\min_{j\ne\ell}\|\theta_j^*-\theta_\ell^*\|_2$, and set $\Delta_{\mathrm{sep}}=1$ for $q=1$.

\noindent Suppose there exists $E\ge0$ such that every polynomial $U$ of degree at most $2q$ satisfies
\[
\left|\int U\,d(F-H)\right|\le E\|U\|_{\mathrm{coef}}.
\]
Let $C_j$ be the nearest-center cell of $\theta_j^*$, using the tie rule of Lemma~\ref{lem:cell-polynomials}. Define $D_\pi$, $D_B$, and $V_2$ as in~\eqref{eq:cell-quantities}, using $F$ as the fitted measure, $H$ as the true measure, and $C_1,\ldots,C_q$ as the cells. Then there exists a constant $C_{k,R}$, depending only on $k$ and $R$, such that
\begin{equation}\label{eq:moment-geometric-inverse}
\begin{aligned}
D_\pi&\le C_{k,R}\Delta_{\mathrm{sep}}^{-2q}E,
&
D_B&\le C_{k,R}\Delta_{\mathrm{sep}}^{-(2q-1)}E,\\
V_2+W_2^2(F,H)&\le C_{k,R}\Delta_{\mathrm{sep}}^{-(2q-2)}E,
&
W_2(F,H)&\le C_{k,R}E^{1/(2q)}.
\end{aligned}
\end{equation}
For $q=1$, we have $D_\pi=0$. The bounds allow arbitrarily small positive weights $\pi_j^*$ and cells with $F(C_j)=0$. The upper bound on the number of atoms of $F$ is used only for the bounds involving $W_2$.
\end{lemma}

\begin{proof}
Write $F=\sum_{i=1}^m\pi_i\delta_{\theta_i}$, where $m$ is the number of fitted atoms, and let $I_j=\{i:\theta_i\in C_j\}$.
We begin by treating the case $q=1$, for which there is a single cell and the transport cost is the integral of the squared distance to the only true center. Therefore, both the cell quantities and the transport cost can be bounded directly from the moment hypothesis in this case. For $q\ge 2$, the proof proceeds in three steps. First, we bound $V_2$ using the polynomial $\Xi$. Since $\Xi$ vanishes at every true center, the moment hypothesis bounds $\int\Xi\,dF$, and a pointwise lower bound on $\Xi$ converts this integral bound into a bound on $V_2$. Next, we use $K_j$ and $Q_j$ from Lemma~\ref{lem:cell-polynomials} to express the discrepancies in cell masses and first displacement moments as sums of polynomial moment differences and approximation errors. The moment hypothesis controls the moment differences, while the bound on $\int\Xi\,dF$ from the first step controls the integrated approximation errors. Finally, we project the supports onto a line along a direction that preserves their pairwise distances up to a constant depending only on $k$. The projected moment comparison allows us to apply the one-dimensional transportation result, and the pairwise distance bound lets us lift the resulting couplings to bound $W_2(F,H)$.

\medskip
\noindent\textit{(a) The case $q=1$.}
As $\theta_1^*$ is the only true center, $C_1=\mathbb R^D$ and hence $F(C_1)=1$. The total mass of $H=\pi_1^*\delta_{\theta_1^*}$ is $\pi_1^*=1$.

\medskip
\noindent\emph{Bound on $D_\pi$.}
For $q=1$, the definition of $D_\pi$ gives
\[
D_\pi=\sum_{j=1}^{q}|w_j-\pi_j^*|=|F(C_1)-\pi_1^*|=|1-1|=0.
\]

\noindent\emph{Bound on $D_B$.}
All fitted atoms belong to $C_1$, so $I_1=\{1,\ldots,m\}$. By the definitions of $D_B$ and $B_1$,
\begin{align*}
D_B
&=\sum_{j=1}^{q}\|B_j\|_2
=\|B_1\|_2
=\left\|\sum_{i=1}^m\pi_i(\theta_i-\theta_1^*)\right\|_2\\
&=\left\|\sum_{i=1}^m\pi_i
  \underbrace{\int_{\mathbb R^D}(x-\theta_1^*)\,d\delta_{\theta_i}(x)}
             _{=\theta_i-\theta_1^*}\right\|_2
=\left\|\int_{\mathbb R^D}(x-\theta_1^*)\,dF(x)\right\|_2\\
&=\left\|\int_{\mathbb R^D}(x-\theta_1^*)\,dF(x)
-\underbrace{\int_{\mathbb R^D}(x-\theta_1^*)\,dH(x)}
             _{=0\ \text{because }H=\delta_{\theta_1^*}}\right\|_2\\
&=\left\|\int_{\mathbb R^D}(x-\theta_1^*)\,d(F-H)(x)\right\|_2.
\end{align*}

To apply the moment hypothesis to $D_B$, we bound the Euclidean norm of the vector integral by its $\ell_1$ norm, so that each coordinate can be controlled through the coefficient norm of its polynomial. More concretely, for each $r=1,\ldots,D$, the polynomial $x_r-(\theta_1^*)_r$ has degree one and coefficient norm $1+|(\theta_1^*)_r|\le 1+R$. By the moment hypothesis, we have
\[
\begin{aligned}
D_B
=\left\|\int_{\mathbb R^D}(x-\theta_1^*)\,d(F-H)(x)\right\|_2
&\le \sum_{r=1}^D
\left|\int_{\mathbb R^D}\bigl(x_r-(\theta_1^*)_r\bigr)\,d(F-H)(x)\right|\\
&\le \sum_{r=1}^D E\bigl(1+|(\theta_1^*)_r|\bigr)
\le D(1+R)E.
\end{aligned}
\]
The first inequality uses $\|z\|_2\le\|z\|_1$ for the vector
$z=\int_{\mathbb R^D}(x-\theta_1^*)\,d(F-H)(x)$.

\medskip
\noindent\emph{Bounds on $V_2$ and $W_2(F,H)$.}
For $V_2$, the sum over cells reduces to $j=1$, and $I_1=\{1,\ldots,m\}$, so
\[
V_2
=\sum_{j=1}^{q}\sum_{i\in I_j}\pi_i\|\theta_i-\theta_j^*\|_2^2
=\sum_{i=1}^m\pi_i\|\theta_i-\theta_1^*\|_2^2
=\int_{\mathbb R^D}\|x-\theta_1^*\|_2^2\,dF(x).
\]
Since $H=\delta_{\theta_1^*}$, every coupling $\gamma$ of $F$ and $H$ is supported on pairs $(x,\theta_1^*)$, with $x$ distributed according to $F$. Thus
\[
\int_{\mathbb R^D\times\mathbb R^D}\|x-y\|_2^2\,d\gamma(x,y)
=\int_{\mathbb R^D}\|x-\theta_1^*\|_2^2\,dF(x)
=V_2.
\]
Taking the infimum over $\gamma$ yields $W_2^2(F,H)=V_2$. The squared distance $\|x-\theta_1^*\|_2^2$ vanishes at the only atom of $H$, which results in
\[
V_2=W_2^2(F,H)
=\int_{\mathbb R^D}\|x-\theta_1^*\|_2^2\,dF(x)
-\underbrace{\int_{\mathbb R^D}\|x-\theta_1^*\|_2^2\,dH(x)}_{=0}
=\int_{\mathbb R^D}\|x-\theta_1^*\|_2^2\,d(F-H)(x).
\]

To apply the moment hypothesis to this integral, we expand the degree-two polynomial
\[
\begin{aligned}
U(x)
=\|x-\theta_1^*\|_2^2
=\sum_{r=1}^D\bigl(x_r-(\theta_1^*)_r\bigr)^2
&=\sum_{r=1}^D
  \Bigl(x_r^2-2(\theta_1^*)_r x_r+(\theta_1^*)_r^2\Bigr)\\
&=\sum_{r=1}^D x_r^2
  -2\sum_{r=1}^D(\theta_1^*)_r x_r
  +\sum_{r=1}^D(\theta_1^*)_r^2\\
&=\sum_{r=1}^D x_r^2
  -2\sum_{r=1}^D(\theta_1^*)_r x_r
  +\|\theta_1^*\|_2^2.
\end{aligned}
\]
Summing the absolute values of the quadratic, linear, and constant coefficients, we obtain
\[
\|U\|_{\rm coef}
=\sum_{r=1}^D|1|
+\sum_{r=1}^D\bigl|-2(\theta_1^*)_r\bigr|
+\|\theta_1^*\|_2^2
=D+2\|\theta_1^*\|_1+\|\theta_1^*\|_2^2
\le D+2\sqrt D R+R^2,
\]
where the last inequality uses $\|\theta_1^*\|_1\le\sqrt D\|\theta_1^*\|_2$ and $\|\theta_1^*\|_2\le R$. For $q=1$, the moment hypothesis applies to the degree-two polynomial $U$. Hence
\[
V_2=W_2^2(F,H)
=\int U\,d(F-H)
\le \left|\int U\,d(F-H)\right|
\le E\|U\|_{\rm coef}
\le (D+2\sqrt D R+R^2)E.
\]
The identity $V_2=W_2^2(F,H)$ then yields
\[
V_2+W_2^2(F,H)\le 2(D+2\sqrt D R+R^2)E,
\qquad
W_2(F,H)\le (D+2\sqrt D R+R^2)^{1/2}E^{1/2}.
\]
As $D\le 2k$ and $\Delta_{\mathrm{sep}}=1$, these estimates, together with the bounds on $D_\pi$ and $D_B$, establish~\eqref{eq:moment-geometric-inverse} for $q=1$.

\noindent\textit{(b) The case $q\ge 2$.} The proof of this case proceeds in three steps.

\medskip
\noindent\emph{Step 1. Bound the weighted squared displacement $V_2$.}

By definition, $V_2=\sum_{j=1}^{q}\sum_{i\in I_j}\pi_i\|\theta_i-\theta_j^*\|_2^2$. Fix a cell $C_j$. Its contribution to $V_2$ is
$\sum_{i\in I_j}\pi_i\|\theta_i-\theta_j^*\|_2^2$. For each $i\in I_j$, the squared distance $\|\theta_i-\theta_j^*\|_2^2$
is the factor indexed by $j$ in $\Xi(\theta_i)
=\|\theta_i-\theta_j^*\|_2^2
 \prod_{\ell\ne j}\|\theta_i-\theta_\ell^*\|_2^2.$ We will bound the weighted sum of $\Xi(\theta_i)$ by the moment hypothesis. To relate this sum to $V_2$, we first bound the product $\prod_{\ell\ne j}\|\theta_i-\theta_\ell^*\|_2^2$ from below, so that dividing $\Xi(\theta_i)$ by this product gives an upper bound on $\|\theta_i-\theta_j^*\|_2^2$.

\noindent For $i\in I_j$ and $\ell\ne j$, the nearest-center rule gives
$\|\theta_i-\theta_j^*\|_2\le\|\theta_i-\theta_\ell^*\|_2$.
The triangle inequality then yields
\[
\Delta_{\mathrm{sep}}
\le \|\theta_j^*-\theta_\ell^*\|_2
\le \|\theta_j^*-\theta_i\|_2+\|\theta_i-\theta_\ell^*\|_2
\le 2\|\theta_i-\theta_\ell^*\|_2.
\]
Consequently, $\|\theta_i-\theta_\ell^*\|_2^2\ge(\Delta_{\mathrm{sep}}/2)^2$ for every $\ell\ne j$, so the product of these $q-1$ factors is at least $(\Delta_{\mathrm{sep}}/2)^{2(q-1)}$. As a result
\[
\|\theta_i-\theta_j^*\|_2^2
=
\frac{\Xi(\theta_i)}
     {\prod_{\ell\ne j}\|\theta_i-\theta_\ell^*\|_2^2}
\le
\left(\frac{2}{\Delta_{\mathrm{sep}}}\right)^{2(q-1)}
\Xi(\theta_i).
\]
Multiplying by $\pi_i$ and summing over $i\in I_j$, we obtain
\[
\sum_{i\in I_j}\pi_i\|\theta_i-\theta_j^*\|_2^2
\le
\left(\frac{2}{\Delta_{\mathrm{sep}}}\right)^{2(q-1)}
\sum_{i\in I_j}\pi_i\Xi(\theta_i).
\]
To bound $V_2$, we sum this cellwise inequality over $j=1,\ldots,q$. Each fitted atom belongs to exactly one cell, so $\sum_{j=1}^{q}\sum_{i\in I_j}\pi_i\Xi(\theta_i)=\sum_{i=1}^{m}\pi_i\Xi(\theta_i)=\int\Xi\,dF$, where the last equality follows from $F=\sum_{i=1}^{m}\pi_i\delta_{\theta_i}$. Hence, we have:

\[
\begin{aligned}
V_2
=\sum_{j=1}^{q}\sum_{i\in I_j}\pi_i\|\theta_i-\theta_j^*\|_2^2&\le \left(\frac{2}{\Delta_{\mathrm{sep}}}\right)^{2(q-1)}
     \sum_{j=1}^{q}\sum_{i\in I_j}\pi_i\Xi(\theta_i)\\
&=\left(\frac{2}{\Delta_{\mathrm{sep}}}\right)^{2(q-1)}
   \sum_{i=1}^m\pi_i\Xi(\theta_i) \\
 &=\left(\frac{2}{\Delta_{\mathrm{sep}}}\right)^{2(q-1)}
   \int\Xi\,dF.
\end{aligned}
\]

\noindent Then $V_2$ can be bounded through the upper bound on $\int\Xi\,dF$. For each $j=1,\ldots,q$, the factor $\|\theta_j^*-\theta_j^*\|_2^2$ in $\Xi(\theta_j^*)$ is zero, so $\int\Xi\,dH=0$. The polynomial $\Xi$ has degree $2q$, and Lemma~\ref{lem:cell-polynomials} bounds its coefficient norm by $C_{k,R}$. Applying the moment hypothesis to $\Xi$ therefore yields
\begin{equation}\label{eq:moment-inverse-Xi-integral}
0\le \int\Xi\,dF=\int\Xi\,d(F-H)\le E\|\Xi\|_{\mathrm{coef}}\le C_{k,R}E.
\end{equation}
Substituting~\eqref{eq:moment-inverse-Xi-integral} into the bound for $V_2$ and absorbing $2^{2(q-1)}$ into $C_{k,R}$, we obtain
\[
V_2\le C_{k,R}\Delta_{\mathrm{sep}}^{-(2q-2)}E.
\]

\noindent\emph{Step 2. Bound the cell-mass discrepancy $D_\pi$ and the weighted displacement $D_B$.}

We control $D_\pi$ and $D_B$ by bounding the mass discrepancy and the weighted displacement in each cell. Fix a cell $C_j$. Its contribution to $D_\pi$ is $|w_j-\pi_j^*|$, where $w_j=\sum_{i\in I_j}\pi_i$, and its contribution to $D_B$ is $\|B_j\|_2$, where $B_j=\sum_{i\in I_j}\pi_i(\theta_i-\theta_j^*)$.

\begin{itemize}
\item \emph{Cell-mass discrepancy $D_\pi$.} The moment hypothesis bounds integrals of polynomials against $F-H$, so we first use the cell indicator $\mathbf{1}\{x\in C_j\}$ to write the mass difference $w_j-\pi_j^*$ as an integral against $F-H$. For each fitted mean $\theta_i$, the indicator $\mathbf{1}\{\theta_i\in C_j\}$ equals one exactly when $i\in I_j$, so
\[
w_j=\sum_{i\in I_j}\pi_i=\sum_{i=1}^m\pi_i\mathbf{1}\{\theta_i\in C_j\}=\int\mathbf{1}\{x\in C_j\}\,dF(x).
\]
The only atom of $H$ in $C_j$ is $\theta_j^*$, which implies $\int\mathbf{1}\{x\in C_j\}\,dH(x)=\pi_j^*$. It follows that
\[
|w_j-\pi_j^*|=\left|\int\mathbf{1}\{x\in C_j\}\,d(F-H)(x)\right|.
\]

\noindent To obtain a term that the moment hypothesis can bound, we write the indicator as $K_j(x)+(\mathbf{1}\{x\in C_j\}-K_j(x))$, where $K_j$ is the polynomial from Lemma~\ref{lem:cell-polynomials}. This yields
\[
\begin{aligned}
|w_j-\pi_j^*|
&=\left|\int K_j\,d(F-H)+\int\bigl(\mathbf{1}\{x\in C_j\}-K_j(x)\bigr)\,d(F-H)(x)\right|\\
&\overset{\mathrm{(i)}}{=}\left|\int K_j\,d(F-H)+\int\bigl(\mathbf{1}\{x\in C_j\}-K_j(x)\bigr)\,dF(x)\right|\\
&\le \left|\int K_j\,d(F-H)\right|+\int\left|\mathbf{1}\{x\in C_j\}-K_j(x)\right|\,dF(x)\qquad\text{(by the triangle inequality)}\\
&\overset{\mathrm{(ii)}}{\le} E\|K_j\|_{\mathrm{coef}}+C_{q}\Delta_{\mathrm{sep}}^{-2q}\int\Xi\,dF\\
&\overset{\mathrm{(iii)}}{\le} C_{k,R}E\left(\Delta_{\mathrm{sep}}^{-(2q-1)}+\Delta_{\mathrm{sep}}^{-2q}\right)\overset{\mathrm{(iv)}}{\le} C_{k,R}\Delta_{\mathrm{sep}}^{-2q}E.
\end{aligned}
\]
Equality (i) follows because $K_j(\theta_\ell^*)=\mathbf{1}\{\theta_\ell^*\in C_j\}$ for every $\ell$, so the approximation error integrates to zero against $H$. In (ii), the moment hypothesis bounds the first term because $\deg K_j\le 2q-1$, and integrating the pointwise bound in~\eqref{eq:cardinal-remainders} against $F$ bounds the second term. Inequality (iii) uses~\eqref{eq:cardinal-coefficients} for $\|K_j\|_{\mathrm{coef}}$ and~\eqref{eq:moment-inverse-Xi-integral} for $\int\Xi\,dF$. Finally, (iv) uses $\Delta_{\mathrm{sep}}^{-(2q-1)}\le\Delta_{\mathrm{sep}}^{-2q}$ and absorbs the factor of two into $C_{k,R}$.

\noindent Summing the bound on $|w_j-\pi_j^*|$ over $j=1,\ldots,q$ and absorbing $q\le k$ into $C_{k,R}$, we obtain
\[
D_\pi=\sum_{j=1}^{q}|w_j-\pi_j^*|\le C_{k,R}\Delta_{\mathrm{sep}}^{-2q}E.
\]

\item \emph{Weighted displacement $D_B$.} To bound $D_B$, we return to the fixed cell $C_j$ and use its indicator to express the weighted displacement $B_j$ as an integral. More specifically, 

\[
B_j=\sum_{i\in I_j}\pi_i(\theta_i-\theta_j^*)=\sum_{i=1}^m\pi_i(\theta_i-\theta_j^*)\mathbf{1}\{\theta_i\in C_j\}=\int(x-\theta_j^*)\mathbf{1}\{x\in C_j\}\,dF(x).
\]
The only true mean in $C_j$ is $\theta_j^*$, where the displacement $x-\theta_j^*$ vanishes. Thus $\int(x-\theta_j^*)\mathbf{1}\{x\in C_j\}\,dH(x)=0$, and we can write
\[
\|B_j\|_2=\left\|\int(x-\theta_j^*)\mathbf{1}\{x\in C_j\}\,d(F-H)(x)\right\|_2.
\]

To obtain a polynomial term from this integral, which allows us to use the moment hypothesis, we add and subtract $Q_j(x)$ from Lemma~\ref{lem:cell-polynomials}. Both $Q_j$ and $(x-\theta_j^*)\mathbf{1}\{x\in C_j\}$ vanish at every true mean, so their difference integrates to zero against $H$. The decomposition and the triangle inequality give
\[
\begin{aligned}
\|B_j\|_2
&=\left\|\int Q_j\,d(F-H)+\int\bigl((x-\theta_j^*)\mathbf{1}\{x\in C_j\}-Q_j(x)\bigr)\,dF(x)\right\|_2\\
&\le \left\|\int Q_j\,d(F-H)\right\|_2+\left\|\int\bigl((x-\theta_j^*)\mathbf{1}\{x\in C_j\}-Q_j(x)\bigr)\,dF(x)\right\|_2\\
&\overset{\mathrm{(i)}}{\le} \left\|\int Q_j\,d(F-H)\right\|_2+\int\left\|(x-\theta_j^*)\mathbf{1}\{x\in C_j\}-Q_j(x)\right\|_2\,dF(x)\\
&\overset{\mathrm{(ii)}}{\le} E\sum_{r=1}^{D}\|(Q_j)_r\|_{\mathrm{coef}}+C_{q}\Delta_{\mathrm{sep}}^{-(2q-1)}\int\Xi\,dF\\
&\overset{\mathrm{(iii)}}{\le} C_{k,R}E\left(\Delta_{\mathrm{sep}}^{-(2q-2)}+\Delta_{\mathrm{sep}}^{-(2q-1)}\right)\overset{\mathrm{(iv)}}{\le} C_{k,R}\Delta_{\mathrm{sep}}^{-(2q-1)}E.
\end{aligned}
\]
In (i), we use $\|\int g\,dF\|_2=\|\sum_{i=1}^m\pi_i g(\theta_i)\|_2\le\sum_{i=1}^m\pi_i\|g(\theta_i)\|_2=\int\|g\|_2\,dF$ for the vector-valued approximation error $g(x)=(x-\theta_j^*)\mathbf{1}\{x\in C_j\}-Q_j(x)$. In (ii), we bound the Euclidean norm of $\int Q_j\,d(F-H)$ by the sum of the absolute values of its coordinates and apply the moment hypothesis to each coordinate $(Q_j)_r$, which has degree at most $2q-1$. The second term in (ii) follows by integrating the pointwise bound in~\eqref{eq:cardinal-remainders} against $F$. Inequality (iii) uses the coefficient bound for $\|Q_j\|_{\mathrm{coef}}=\sum_{r=1}^D\|(Q_j)_r\|_{\mathrm{coef}}$ in~\eqref{eq:cardinal-coefficients} and the integral bound in~\eqref{eq:moment-inverse-Xi-integral}. The coefficient-bound constant $C_{D,q,R}$ is bounded by $C_{k,R}$ because $D\le 2k$ and $q\le k$. Inequality (iv) uses $\Delta_{\mathrm{sep}}\le1$ and absorbs the factor of two into $C_{k,R}$.

\noindent Summing the bound on $\|B_j\|_2$ over $j=1,\ldots,q$ and absorbing $q\le k$ into $C_{k,R}$, we obtain
\[
D_B=\sum_{j=1}^{q}\|B_j\|_2\le C_{k,R}\Delta_{\mathrm{sep}}^{-(2q-1)}E.
\]
\end{itemize}

\medskip
\noindent\emph{Step 3. Bound the Wasserstein distance $W_2(F,H)$.}

By~\eqref{eq:projection-transport}, we reduce the bound on $W_2(F,H)$ to a bound on the Wasserstein distance between the projections of $F$ and $H$ onto a line. To choose a direction that preserves distances up to a constant factor on both supports, we apply Lemma~\ref{lem:finite-support-projection} to their union $\mathcal A=\operatorname{supp}(F)\cup\operatorname{supp}(H)$, which contains at most $m+q\le 2k$ points. This gives a unit vector $v\in\mathbb R^D$ and a constant $c_k\in(0,1]$ such that $|v^\top(x-y)|\ge c_k\|x-y\|_2$ for all $x,y\in\mathcal A$. Let $F_v$ and $H_v$ be the projections of $F$ and $H$ under $x\mapsto v^\top x$. By~\eqref{eq:projection-transport},
\[
W_2^2(F,H)\le c_k^{-2}W_2^2(F_v,H_v).
\]
To apply~\eqref{eq:scalar-over-transport} to $F_v$ and $H_v$, we derive a moment bound for these measures from the assumed moment bound for $F$ and $H$. Let $U(z)=\sum_{r=0}^{2q}b_rz^r$ be any polynomial of degree at most $2q$. The composition $U(v^\top x)=\sum_{r=0}^{2q}b_r\left(\sum_{s=1}^D v_sx_s\right)^r$ has degree at most $2q$ in $x$, because $(v^\top x)^r$ has degree $r$ in $x$ and the sum only includes powers with $r\le 2q$. By the definition of $F_v,H_v$ and the moment hypothesis for $F,H$,
\[
\left|\int U\,d(F_v-H_v)\right|
=\left|\int U(v^\top x)\,d(F-H)(x)\right|
\le E\|U(v^\top x)\|_{\mathrm{coef}}.
\]
The moment hypothesis of Lemma~\ref{lem:scalar-over-transport} requires a bound proportional to $\|U\|_{\mathrm{coef}}$ with a constant independent of $U$. To bound $\|U(v^\top x)\|_{\mathrm{coef}}$ in terms of $\|U\|_{\mathrm{coef}}$, we first compute the coefficient norm of each $(v^\top x)^r$. By the multinomial theorem, the coefficient of $x_1^{\alpha_1}\cdots x_D^{\alpha_D}$ is $\binom{r}{\alpha_1,\ldots,\alpha_D}v_1^{\alpha_1}\cdots v_D^{\alpha_D}$ for nonnegative integers $\alpha_1,\ldots,\alpha_D$ with $\alpha_1+\cdots+\alpha_D=r$. Summing the absolute values of these coefficients yields
\[
\|(v^\top x)^r\|_{\mathrm{coef}}
=\sum_{\alpha_1+\cdots+\alpha_D=r}\binom{r}{\alpha_1,\ldots,\alpha_D}|v_1|^{\alpha_1}\cdots |v_D|^{\alpha_D}
=(|v_1|+\cdots+|v_D|)^r
=\|v\|_1^r.
\]
The second equality follows by applying the multinomial theorem to $(|v_1|+\cdots+|v_D|)^r$. Because  $\|v\|_1\le\sqrt D\|v\|_2\le\sqrt{2k}$ (by Cauchy-Schwarz) and $r\le 2q\le 2k$, we have $\|v\|_1^r\le(2k)^{r/2}\le(2k)^k$. Using the triangle inequality for the coefficient norm of $\sum_{r=0}^{2q}b_r(v^\top x)^r$ and substituting $\|(v^\top x)^r\|_{\mathrm{coef}}=\|v\|_1^r$, we obtain
\begin{equation}\label{eq:linear-polynomial-pullback}
\begin{aligned}
\|U(v^\top x)\|_{\mathrm{coef}}
&\le\sum_{r=0}^{2q}|b_r|\|(v^\top x)^r\|_{\mathrm{coef}}
=\sum_{r=0}^{2q}|b_r|\|v\|_1^r\le(2k)^k\sum_{r=0}^{2q}|b_r|
=(2k)^k\|U\|_{\mathrm{coef}}.
\end{aligned}
\end{equation}
The same coefficient bound holds for every univariate polynomial of degree at most $2k$, because the bound on $\|v\|_1^r$ uses only $r\le 2k$. Thus $F_v,H_v$ satisfy the moment hypothesis of Lemma~\ref{lem:scalar-over-transport} with $(2k)^kE$ in place of $E$. Both $F_v$ and $H_v$ are supported on $[-R,R]$, because $|v^\top x|\le\|v\|_2\|x\|_2\le R$ for every $x\in\mathcal A$. To determine the support size and separation of $H_v$ in~\eqref{eq:scalar-over-transport}, we use the lower bound on projected distances. For every $j\ne\ell$, $|v^\top\theta_j^*-v^\top\theta_\ell^*|\ge c_k\|\theta_j^*-\theta_\ell^*\|_2\ge c_k\Delta_{\mathrm{sep}}>0$.  Hence $H_v$ has exactly $q$ support points. Its separation $\Delta_{\mathrm{sep},v}:=\min\{1,\min_{j\ne\ell}|v^\top\theta_j^*-v^\top\theta_\ell^*|\}$ satisfies $\Delta_{\mathrm{sep},v}\ge c_k\Delta_{\mathrm{sep}}$, because $c_k\Delta_{\mathrm{sep}}\le1$.

\noindent Applying~\eqref{eq:scalar-over-transport} to $F_v,H_v$ with $(2k)^kE$ in place of $E$, we obtain
\begin{equation}
W_2^2(F_v,H_v)\le C_{k,R}\Delta_{\mathrm{sep},v}^{-(2q-2)}E,
\qquad
W_2^2(F_v,H_v)\le C_{k,R}E^{1/q},
\label{eq:fin}
\end{equation}
where the factors $(2k)^k$ and $(2k)^{k/q}$ are absorbed into $C_{k,R}$. Combining the first bound in~\eqref{eq:fin} with~\eqref{eq:projection-transport} and $\Delta_{\mathrm{sep},v}\ge c_k\Delta_{\mathrm{sep}}$ gives
\[
W_2^2(F,H)\le c_k^{-2}W_2^2(F_v,H_v)
\le C_{k,R}\Delta_{\mathrm{sep}}^{-(2q-2)}E.
\]
By~\eqref{eq:projection-transport}, $W_2(F,H)\le c_k^{-1}W_2(F_v,H_v)$. Bounding $W_2(F_v,H_v)$ by the square root of the second bound in~\eqref{eq:fin}, we obtain
\[
W_2(F,H)\le c_k^{-1}W_2(F_v,H_v)\le C_{k,R}E^{1/(2q)}.
\]
Adding the bound on $W_2^2(F,H)$ to the bound on $V_2$ from Step~1 yields $V_2+W_2^2(F,H)\le C_{k,R}\Delta_{\mathrm{sep}}^{-(2q-2)}E$. In addition to the bounds on $D_\pi$ and $D_B$ from Step~2, this completes the proof of~\eqref{eq:moment-geometric-inverse} for $q\ge2$.

\end{proof}

\subsection{Proof of Proposition~\ref{prop:separation-inverse}}\label{proof:separation-inverse}
Proposition~\ref{prop:separation-inverse} bounds the cell-mass discrepancy $D_\pi$, the weighted displacement $D_B$, the weighted squared displacement $V_2$, and the Wasserstein distance $W_2(G,G_*)$ in terms of the Hellinger distance $h(p_G,p_{G_*})$. Lemma~\ref{lem:moment-geometric-inverse} gives the required geometric bounds in terms of polynomial moment differences, so it remains to control those differences by $h(p_G,p_{G_*})$.
\begin{proof}
In this proof, we apply Lemma~\ref{lem:moment-geometric-inverse} to bound $D_\pi$, $D_B$, $V_2$, and $W_2(G,G_*)$. Nevertheless, it requires us to represent both mixing measures in a space of dimension at most $2k$. To this end, we use orthonormal coordinates on the span of the fitted and true means because this span contains both supports, has dimension at most $2k$, and admits a coordinate representation that preserves distances between the means. In these coordinates, Lemma~\ref{lem:polynomial-gaussian} bounds the polynomial moment differences by the Hellinger distance. We then substitute this moment bound into the geometric inequalities of Lemma~\ref{lem:moment-geometric-inverse} to obtain~\eqref{eq:over-separation-inverse}.

\medskip
\noindent\emph{Step 1. Represent the component means in at most $2k$ coordinates.}

Let $\mathcal V$ be the linear span of the $m$ fitted and $k_*$ true means, and let $D=\dim\mathcal V$. Since $\mathcal V$ is spanned by at most $m+k_*$ vectors, we have $D\le m+k_*\le 2k$. If $D=0$, all fitted and true means are zero, so $G=G_*=\delta_0$. The unique true cell has mass one under both measures, and all displacements vanish. Hence $D_\pi=D_B=V_2=W_2(G,G_*)=0$, and all four inequalities in~\eqref{eq:over-separation-inverse} hold.

For $D\ge1$, use the orthonormal basis $e_1,\ldots,e_D$ of $\mathcal V$ from Step~1 of the proof of Lemma~\ref{lem:polynomial-gaussian}. As shown there, projection onto $\mathcal V$ leaves both mixing measures unchanged because every fitted and true mean already lies in $\mathcal V$. We represent these same weighted support points in $\mathbb R^D$ using the chosen basis. This representation preserves Euclidean distances, so the supports remain in the ball of radius $R$, and $\Delta_{\mathrm{sep}}$, the nearest-center assignments, $D_\pi$, $D_B$, $V_2$, and $W_2(G,G_*)$ retain their original values. By~\eqref{eq:hellinger-on-mean-span}, the Hellinger distance between the mixture densities is also preserved, so we can use the original Hellinger distance in the moment bound below.

\medskip
\noindent\emph{Step 2. Bound the polynomial moment differences by the Hellinger distance.}

Since both supports lie in the ball of radius $R$, apply~\eqref{eq:polynomial-gaussian} with $N=2k$. For every polynomial $U$ of degree at most $2k_*\le 2k$, this gives
\[
\left|\int U\,d(G-G_*)\right|
\le C_0\|U\|_{\mathrm{coef}}\,h(p_G,p_{G_*}),
\qquad C_0=\max\{1,C_{k,R,2k}\}.
\]
Thus the moment hypothesis of Lemma~\ref{lem:moment-geometric-inverse} holds for $(G,G_*)$ with $E=C_0h(p_G,p_{G_*})$.

\medskip
\noindent\emph{Step 3. Substitute the moment bound into the geometric inequalities.}

In the coordinates of Step~1, both supports lie in the ball of radius $R$ in dimension $1\le D\le 2k$. The fitted measure $G$ has at most $m\le k$ atoms, and $G_*$ has $k_*$ distinct atoms. Apply Lemma~\ref{lem:moment-geometric-inverse} with $F=G$, $H=G_*$, $q=k_*$, and the value of $E$ from Step~2. The first three inequalities in~\eqref{eq:moment-geometric-inverse} give the corresponding bounds in~\eqref{eq:over-separation-inverse} after absorbing $C_0$ into $C_{k,R}$. For the fourth inequality, the lemma gives
\[
W_2(G,G_*)\le C_{k,R}C_0^{1/(2k_*)}h(p_G,p_{G_*})^{1/(2k_*)}.
\]
Since $C_0\ge1$ and $k_*\ge1$, the factor $C_0^{1/(2k_*)}$ is at most $C_0^{1/2}$ and can also be absorbed into $C_{k,R}$. The lemma gives $D_\pi=0$ when $k_*=1$.
\end{proof}
\subsection{Proof of Corollary~\ref{lem:local-inverse}}\label{proof:local-inverse}
Under the separation-dependent threshold in~\eqref{eq:explicit-cell-entry}, we need to show that every true cell contains a fitted mean and that every fitted mean lies within $\rho\Delta_{\mathrm{sep}}$ of its assigned true center. These two conclusions give surjectivity and uniqueness of the nearest-center assignment, respectively. We also need to establish the local inverse inequalities in~\eqref{eq:inverse} under the same threshold. The remaining claim is the Hausdorff bound in~\eqref{eq:global-mean-matching}, which uses only the Hellinger threshold in the boundedness lemma for fitted means.

\begin{proof}
We first apply Lemma~\ref{lem:escape} to place both supports in a common ball, so we can use Proposition~\ref{prop:separation-inverse} to control the cell-mass discrepancy $D_\pi$. This bound gives a condition on $c$ in~\eqref{eq:explicit-cell-entry} that guarantees positive fitted mass in every true cell. Next, we use the bound on $V_2$ and the lower bound on fitted weights to control the distance from each fitted mean to its assigned true center. We choose $c$ to guarantee both positive cell masses and the displacement bound $\rho\Delta_{\mathrm{sep}}$. The displacement bound shows that the assigned center is closer than any other true center, and the positive cell masses ensure that every true center receives a fitted label. We then use the discrepancy and transport bounds from the proposition to obtain the local inverse inequalities in~\eqref{eq:inverse}. Finally, under the Hellinger threshold of Lemma~\ref{lem:escape}, we use the lower bounds on the mixing weights to control the Hausdorff distance by $W_2(G,G_*)$ and apply the proposition's transport bound to obtain~\eqref{eq:global-mean-matching}.

\medskip
\noindent\emph{Step 1. Show that every true cell contains a fitted mean.}

Under the Hellinger threshold in Lemma~\ref{lem:escape}, all fitted means have norm at most $R_0(M,b)$. Since all true means have norm at most $M$, both supports lie in the ball of radius $R=\max\{R_0(M,b),M\}$. Proposition~\ref{prop:separation-inverse} therefore gives, for some $C_0=C_0(k,M,b)\ge1$,
\begin{equation}\label{eq:proof-entry-inverse-bounds}
\begin{aligned}
D_\pi&\le C_0\Delta_{\mathrm{sep}}^{-2k_*}h(p_G,p_{G_*}),\\
D_B&\le C_0\Delta_{\mathrm{sep}}^{-(2k_*-1)}h(p_G,p_{G_*}),\\
V_2+W_2^2(G,G_*)&\le C_0\Delta_{\mathrm{sep}}^{-(2k_*-2)}h(p_G,p_{G_*}).
\end{aligned}
\end{equation}
\noindent To show that every true cell contains a fitted mean, it suffices to prove that its total fitted weight $w_j$ is positive. Indeed, if cell $j$ contains no fitted mean, then $I_j=\varnothing$ and $w_j=\sum_{i\in I_j}\pi_i=0$. For each true cell $j$, the first inequality in~\eqref{eq:proof-entry-inverse-bounds} gives
\begin{align*}
|w_j-\pi_j^*| &\le D_\pi \le C_0\Delta_{\mathrm{sep}}^{-2k_*}\underbrace{h(p_G,p_{G_*})}_{\le c\Delta_{\mathrm{sep}}^{2k_*}\text{ by }\eqref{eq:explicit-cell-entry}} \le C_0c,\\
\Longrightarrow\qquad w_j &\ge \underbrace{\pi_j^*}_{\ge c_\pi}-|w_j-\pi_j^*| \ge c_\pi-C_0c.
\end{align*}
For any $0<c<c_\pi/C_0$, the lower bound $c_\pi-C_0c$ is positive. Thus every true cell contains a fitted mean under~\eqref{eq:explicit-cell-entry}, namely $h(p_G,p_{G_*})\le\min\{\varepsilon_{\mathrm{esc}},c\Delta_{\mathrm{sep}}^{2k_*}\}$. The first threshold gives the common support bound used in~\eqref{eq:proof-entry-inverse-bounds}, and the second ensures positive fitted mass in every true cell.

\medskip
\noindent\emph{Step 2. Prove that the nearest-center assignment is unique and surjective, and derive the local inverse bounds.}

Step~1 shows that every true cell contains a fitted mean. We now bound the distance from each fitted mean to its assigned true center. The bound on $V_2$ in~\eqref{eq:proof-entry-inverse-bounds} controls each such distance because $V_2$ includes its square multiplied by a fitted weight of at least $b$. More precisely, for each fitted mean $\theta_i$, the term $\pi_i\|\theta_i-\theta_{c(i)}^*\|_2^2$ is at most $V_2$ because all the other terms in the sum are nonnegative. Because $\pi_i\ge b$, we have
\[
b\|\theta_i-\theta_{c(i)}^*\|_2^2\le\pi_i\|\theta_i-\theta_{c(i)}^*\|_2^2\le V_2.
\]
The third inequality in~\eqref{eq:proof-entry-inverse-bounds} now yields
\begin{align*}
b\|\theta_i-\theta_{c(i)}^*\|_2^2 &\le V_2 \le C_0\Delta_{\mathrm{sep}}^{-(2k_*-2)}\underbrace{h(p_G,p_{G_*})}_{\le c\Delta_{\mathrm{sep}}^{2k_*}\text{ by }\eqref{eq:explicit-cell-entry}} \le C_0c\Delta_{\mathrm{sep}}^2,\\
\Longrightarrow\qquad \|\theta_i-\theta_{c(i)}^*\|_2 &\le \sqrt{C_0c/b}\,\Delta_{\mathrm{sep}}.
\end{align*}
The distance bound is at most $\rho\Delta_{\mathrm{sep}}$ whenever $c\le b\rho^2/C_0$. To meet this condition and the strict bound $c<c_\pi/C_0$ from Step~1, choose $c=\min\{c_\pi/(2C_0),b\rho^2/C_0\}$. With this choice, $\|\theta_i-\theta_{c(i)}^*\|_2\le\rho\Delta_{\mathrm{sep}}$ for every fitted mean.

\noindent The displacement bound also ensures that each fitted mean has a \emph{unique} nearest true center. If $k_*=1$, the sole true center is automatically the unique nearest center. If $k_*\ge2$, fix a fitted mean $\theta_i$ and compare its distance to the assigned center with its distance to any other true center $\theta_\ell^*$, where $\ell\ne c(i)$. We have
\[
\|\theta_i-\theta_\ell^*\|_2
\overset{\mathrm{(i)}}{\ge}
\underbrace{\|\theta_\ell^*-\theta_{c(i)}^*\|_2}_{\ge\Delta_{\mathrm{sep}}}
-\underbrace{\|\theta_i-\theta_{c(i)}^*\|_2}_{\le\rho\Delta_{\mathrm{sep}}}
\overset{\mathrm{(ii)}}{\ge}
(1-\rho)\Delta_{\mathrm{sep}}
>\rho\Delta_{\mathrm{sep}}
\ge\|\theta_i-\theta_{c(i)}^*\|_2.
\]
Here \textup{(i)} follows by the triangle inequality, and \textup{(ii)} uses the true separation and the displacement bound above. The strict inequality follows from $\rho<1/4$, so the assigned center is uniquely nearest. For every $k_*\ge1$, Step~1 shows that each true center receives at least one fitted label. Hence the nearest-center assignment is surjective and $m\ge k_*$.

\noindent Under the same Hellinger condition, the bounds in~\eqref{eq:proof-entry-inverse-bounds} give
\begin{align*}
D_\pi+D_B+V_2
&\le C_0\bigl(\Delta_{\mathrm{sep}}^{-2k_*}+\Delta_{\mathrm{sep}}^{-(2k_*-1)}+\Delta_{\mathrm{sep}}^{-(2k_*-2)}\bigr)h(p_G,p_{G_*})
\overset{\mathrm{(i)}}{\le} 3C_0\Delta_{\mathrm{sep}}^{-2k}h(p_G,p_{G_*}),\\
W_2^2(G,G_*)
&\le V_2+W_2^2(G,G_*)\le C_0\Delta_{\mathrm{sep}}^{-(2k_*-2)}h(p_G,p_{G_*})
\overset{\mathrm{(ii)}}{\le} C_0\Delta_{\mathrm{sep}}^{-(2k-2)}h(p_G,p_{G_*}).
\end{align*}
Both \textup{(i)} and \textup{(ii)} follow from $0<\Delta_{\mathrm{sep}}\le1$ and $k_*\le k$. These are the two local inverse inequalities in~\eqref{eq:inverse}.

\medskip
\noindent\emph{Step 3. Prove the Hausdorff bound.}

For the Hausdorff bound in~\eqref{eq:global-mean-matching}, assume $h(p_G,p_{G_*})\le\varepsilon_{\mathrm{esc}}$. By Lemma~\ref{lem:escape}, the fitted means then have norm at most $R_0(M,b)$, so both supports lie in the common ball used to obtain~\eqref{eq:proof-entry-inverse-bounds}. We use its transport bound to prove~\eqref{eq:global-mean-matching} by first relating the Hausdorff distance to $W_2(G,G_*)$. Fix $x\in\operatorname{supp}G$ and let $r_x=\min_{v\in\operatorname{supp}G_*}\|x-v\|_2$ be its distance to the nearest true mean. Every coupling $\gamma$ of $G$ and $G_*$ transports the mass $G(\{x\})$ from $x$ to points in $\operatorname{supp}G_*$, each at distance at least $r_x$. Hence
\begin{align*}
\int \|u-v\|_2^2\,d\gamma(u,v)
&\ge \int_{\{x\}\times\operatorname{supp}G_*}\|x-v\|_2^2\,d\gamma(x,v)\ge r_x^2\,\gamma(\{x\}\times\operatorname{supp}G_*)
= r_x^2\underbrace{G(\{x\})}_{\ge b}
\ge b r_x^2.
\end{align*}
The equality holds because the total mass sent from $x$ to all true support points is exactly the fitted mass $G(\{x\})$ at $x$. This bound holds for every coupling, so taking the infimum gives $W_2^2(G,G_*)\ge b r_x^2$.

\noindent For the other direction, fix $y\in\operatorname{supp}G_*$ and let $s_y=\min_{u\in\operatorname{supp}G}\|u-y\|_2$ be its distance to the nearest fitted mean. Every coupling must deliver the mass $G_*(\{y\})$ to $y$ from fitted points at distance at least $s_y$. The same argument, now using the second marginal, gives $W_2^2(G,G_*)\ge G_*(\{y\})s_y^2\ge c_\pi s_y^2$. The two bounds give $r_x\le b^{-1/2}W_2(G,G_*)$ for every fitted support point $x$ and $s_y\le c_\pi^{-1/2}W_2(G,G_*)$ for every true support point $y$. Since $b\wedge c_\pi=\min\{b,c_\pi\}$, both distances are bounded above by $(b\wedge c_\pi)^{-1/2}W_2(G,G_*)$. Taking the maximum over both supports, we obtain:
\begin{equation}
\begin{aligned}
d_{\mathrm H}(\operatorname{supp}G,\operatorname{supp}G_*)
&=\max\left\{\max_{x\in\operatorname{supp}G}r_x,\max_{y\in\operatorname{supp}G_*}s_y\right\}\\
&\le (b\wedge c_\pi)^{-1/2}W_2(G,G_*)\\
&\overset{(i)}{\le} C_{k,M,b,c_\pi}\Delta_{\mathrm{sep}}^{-(k_*-1)}h(p_G,p_{G_*})^{1/2},
\end{aligned}
\label{trang_final}
\end{equation}
where \textup{(i)} follows by taking the square root of the bound on $W_2^2(G,G_*)$ in the third inequality of~\eqref{eq:proof-entry-inverse-bounds} and absorbing $(b\wedge c_\pi)^{-1/2}\sqrt{C_0}$ into $C_{k,M,b,c_\pi}$. This proves~\eqref{eq:global-mean-matching}.

\end{proof}
\section{Inverse Bounds for Separated Groups}\label{app:grouped-inverse}
In this appendix, we prove Lemma~\ref{lem:cluster-global-inverse}. We first construct a polynomial that equals one at the support points of a selected group and zero at those of the other groups. In the proof of the lemma, we localize the fitted means to the true groups and choose a projection that keeps the groups separated. The selecting polynomials then allow us to bound the moment differences within each group by the Hellinger distance between the full mixture densities. Within each group, we divide the fitted and true mixing measures for that group by their respective total masses and apply Lemma~\ref{lem:moment-geometric-inverse} to the resulting probability measures. We then combine the within-group bounds to control the full cell discrepancies $D_\pi$, $D_B$, and $V_2$, as well as the Wasserstein distance $W_2(G,G_*)$ between the full mixing measures. In doing so, we account for the difference between the fitted mass of each group and the true mass of that same group. The resulting bound on $D_\pi$ gives the additional Hellinger condition under which every true cell contains a fitted mean.

\subsection{Polynomial Selection of Separated Finite Groups}\label{proof:group-selector}

To compare the fitted and true polynomial moments within a group, we need to isolate that group's contribution to averages over the full supports. For this purpose, we seek a polynomial that equals one at the support points in the selected group and zero at all other support points. The moment bound depends on the size of the polynomial coefficients. In general, these coefficients can grow without bound as the distance between interpolation points tends to zero. As a result, we construct a polynomial that selects the group exactly at the support points and whose coefficient norm remains bounded as points within a group approach one another. The following lemma shows that such a polynomial exists when the intervals containing the groups are separated.

\begin{lemma}[Polynomial selection of separated groups]
\label{lem:group-polynomial-selector}
Let $z_1,\ldots,z_N$ be distinct points in $[-R,R]$, with $1\le N\le 2k$, and let $\mathcal Z_1,\ldots,\mathcal Z_J$ be a partition of these points into nonempty groups. Let $\mathcal J_a=[\min\mathcal Z_a,\max\mathcal Z_a]$ be the smallest interval containing $\mathcal Z_a$. The distance between two nonempty intervals $A,B\subseteq\mathbb R$ is $\operatorname{dist}(A,B)=\inf_{x\in A,\,y\in B}|x-y|$. Suppose that $\operatorname{dist}(\mathcal J_a,\mathcal J_{a'})\ge g$ for all $a\ne a'$ and some $g>0$. Then, for each $a$, there exists a polynomial $T_a$ of degree at most $N-1$ such that
\[
T_a(z_i)=\mathbf 1\{z_i\in\mathcal Z_a\}\quad\text{for }i=1,\ldots,N,
\qquad
\|T_a\|_{\mathrm{coef}}\le C_{k,R,g},
\]
where $C_{k,R,g}$ depends only on $k$, $R$, and $g$.
\end{lemma}

\begin{proof}
We aim to construct a polynomial $T_a$ that takes the prescribed values at $z_1,\ldots,z_N$ and has bounded coefficient norm. Lemma~\ref{lem:bounded-hermite-interpolation} offers a way to construct such a polynomial by interpolating a smooth function that takes those values. The lemma bounds the coefficient norm of the interpolating polynomial in terms of the derivatives of that function. We first construct a smooth function $f_a$ that equals one on $\mathcal J_a$ and zero on every other group interval. We then use the gap $g$ between the intervals to bound the derivatives of $f_a$. Finally, we apply the interpolation lemma to obtain $T_a$ and the required coefficient bound.

\medskip
\noindent\emph{Step 1. Construct a smooth function that selects group $a$.}

We want $f_a$ to equal one throughout $\mathcal J_a$ and zero on every other group interval. The gap $g$ gives us room to change the value of $f_a$ smoothly on either side of $\mathcal J_a$ before reaching another group interval. Specifically, we let $f_a$ decrease smoothly from one at each endpoint of $\mathcal J_a$ to zero at a distance $g/4$ outward from that endpoint. We use the cutoff function $\chi_k$ from~\eqref{eq:fixed-polynomial-cutoff}, which equals zero for $t\le0$, increases smoothly from zero to one on $[0,1]$, and equals one for $t\ge1$. For the left transition, substitute $t=(z-\min\mathcal Z_a+g/4)/(g/4)$ into $\chi_k(t)$. As $z$ moves from $\min\mathcal Z_a-g/4$ to $\min\mathcal Z_a$, the input $t$ increases from zero to one, so the cutoff rises from zero to one over this interval. For the right transition, substitute $t=(\max\mathcal Z_a+g/4-z)/(g/4)$ into $\chi_k(t)$. As $z$ moves from $\max\mathcal Z_a$ to $\max\mathcal Z_a+g/4$, the input $t$ decreases from one to zero, so the cutoff falls from one to zero over this interval. For $z\in\mathcal J_a$, both $z-\min\mathcal Z_a$ and $\max\mathcal Z_a-z$ are nonnegative, so the two inputs to $\chi_k$ are at least one. Since $\chi_k(t)=1$ for $t\ge1$, both cutoffs equal one throughout $\mathcal J_a$. When $\min\mathcal Z_a-g/4\le z\le\min\mathcal Z_a$, the second cutoff equals one, so the product increases from zero to one with the first cutoff. When $\max\mathcal Z_a\le z\le\max\mathcal Z_a+g/4$, the first cutoff equals one, so the product decreases from one to zero with the second cutoff. Thus, the desired function can be defined as the product of the two values obtained by evaluating $\chi_k$ at the inputs above,
\[
f_a(z)=\chi_k\!\left(\frac{z-\min\mathcal Z_a+g/4}{g/4}\right)\chi_k\!\left(\frac{\max\mathcal Z_a+g/4-z}{g/4}\right).
\]

The first cutoff equals zero for $z\le\min\mathcal Z_a-g/4$, and the second equals zero for $z\ge\max\mathcal Z_a+g/4$. Every other group interval lies at least $g$ away from $\mathcal J_a$, so it lies entirely in one of these two regions. Hence $f_a$ equals zero on every other group interval. Because $f_a=1$ on $\mathcal J_a$, we have $f_a(z_i)=\mathbf 1\{z_i\in\mathcal Z_a\}$ for every $i=1,\ldots,N$.

\medskip
\noindent\emph{Step 2. Bound the derivatives of $f_a$.}

Lemma~\ref{lem:bounded-hermite-interpolation} controls the coefficient norm of $T_a$ through the derivatives of $f_a$. The two inputs to $\chi_k$ in the definition of $f_a$ are linear in $z$ up to a constant, with slopes $4/g$ and $-4/g$, respectively. To compute the derivative of $f_a$, we write $L(z)=(z-\min\mathcal Z_a+g/4)/(g/4)$ and $R(z)=(\max\mathcal Z_a+g/4-z)/(g/4)$ for the left and right inputs to $\chi_k$. Their derivatives are $L'(z)=4/g$ and $R'(z)=-4/g$. Applying the product and chain rules to $f_a(z)=\chi_k(L(z))\chi_k(R(z))$ gives
\begin{gather*}
f_a'(z)=\frac{4}{g}\bigl[\chi_k'(L(z))\chi_k(R(z))-\chi_k(L(z))\chi_k'(R(z))\bigr],\\
f_a''(z)=\left(\frac{4}{g}\right)^2\bigl[\chi_k''(L(z))\chi_k(R(z))-2\chi_k'(L(z))\chi_k'(R(z))+\chi_k(L(z))\chi_k''(R(z))\bigr],\\
\vdots\\
f_a^{(j)}(z)=\left(\frac{4}{g}\right)^j\sum_{s=0}^j\binom{j}{s}(-1)^{j-s}\chi_k^{(s)}(L(z))\chi_k^{(j-s)}(R(z)).
\end{gather*}

In the last line, $s$ derivatives fall on the left factor and $j-s$ fall on the right, resulting in the sign $(-1)^{j-s}$. The triangle inequality gives, for $1\le j\le 2k$,
\[
\|f_a^{(j)}\|_\infty
\le \left(\frac{4}{g}\right)^j \sum_{s=0}^j \binom{j}{s}\|\chi_k^{(s)}\|_\infty\|\chi_k^{(j-s)}\|_\infty
= C_{k,j}\left(\frac{4}{g}\right)^j.
\]
The sum defining $C_{k,j}$ involves only the fixed cutoff $\chi_k$ and the derivative order $j$. Thus the bound depends on the gap $g$ between the group intervals and holds even when points within a group are arbitrarily close. Note that we also have $\|f_a\|_\infty\le1$ because both cutoff values lie in $[0,1]$.

\medskip
\noindent\emph{Step 3. Interpolate $f_a$ to obtain $T_a$.}

In this step, we construct $T_a$ separately for $N=1$ and $N\ge2$.

\begin{itemize}
\item \textbf{Case $N=1$.} If $N=1$, then $J=1$ and $\mathcal Z_1=\{z_1\}$. Choose $T_1(z)\equiv1$. This polynomial has degree $0=N-1$, satisfies $T_1(z_1)=\mathbf 1\{z_1\in\mathcal Z_1\}=1$, and has coefficient norm $\|T_1\|_{\mathrm{coef}}=1$.

\item \textbf{Case $N\ge2$.} In this case, we now use Lemma~\ref{lem:bounded-hermite-interpolation} to construct a polynomial that takes the value $f_a(z_i)$ at each $z_i$ and to bound its coefficient norm. The lemma requires $R>0$, which holds here because $[-R,R]$ contains at least two distinct points. By construction of the cutoff in~\eqref{eq:fixed-polynomial-cutoff} with $\nu=k$, we have $\chi_k\in C^{2k}(\mathbb R)$. Substituting either $(z-\min\mathcal Z_a+g/4)/(g/4)$ or $(\max\mathcal Z_a+g/4-z)/(g/4)$ into $\chi_k$ preserves this smoothness because both inputs are affine in $z$. The product rule then gives $f_a\in C^{2k}(\mathbb R)$. 

Since $N\le2k$, we apply Lemma~\ref{lem:bounded-hermite-interpolation} to $f_a$ with multiplicity one at each $z_i$. This gives a polynomial $T_a$ of degree at most $N-1$ whose values are
\[
T_a(z_i)=f_a(z_i)=\mathbf 1\{z_i\in\mathcal Z_a\},\qquad i=1,\ldots,N,
\]
where the last equality follows from Step~1. Furthermore, Lemma~\ref{lem:bounded-hermite-interpolation} also gives
\begin{align*}
\|T_a\|_{\mathrm{coef}}
&\le \|f_a\|_\infty+\sum_{j=1}^{N-1}\frac{(1+R)^j}{j!}\|f_a^{(j)}\|_\infty\\
&\overset{\mathrm{(i)}}{\le} 1+\sum_{j=1}^{N-1}\frac{C_{k,j}}{j!}\left(\frac{4(1+R)}{g}\right)^j\\
&\overset{\mathrm{(ii)}}{\le} 1+\sum_{j=1}^{2k-1}\frac{C_{k,j}}{j!}\left(\frac{4(1+R)}{g}\right)^j
=:C_{k,R,g}.
\end{align*}
Inequality \textup{(i)} uses the bounds from Step~2, and \textup{(ii)} extends the sum to $2k-1$ using $N\le2k$ and the nonnegativity of the summands. The constant depends only on $k$, $R$, and $g$. Since $C_{k,R,g}\ge1$, it also bounds $\|T_1\|_{\mathrm{coef}}$ in the case $N=1$. This completes the proof of Lemma~\ref{lem:group-polynomial-selector}.
\end{itemize}
\end{proof}

\subsection{Proof of Lemma~\ref{lem:cluster-global-inverse}}\label{proof:cluster-inverse}
In this subsection, we prove that, under the condition $h(p_G,p_{G_*})\le\varepsilon_{\mathrm{cl}}$, (i) each fitted mean lies near a unique true group and every true group has at least one fitted mean assigned to it, (ii) the fitted and true total weights of each group satisfy the discrepancy bound in~\eqref{eq:cluster-over-inverse}, and (iii) the cell discrepancies $D_\pi$, $D_B$, and $V_2$ and the Wasserstein distance $W_2(G,G_*)$ satisfy the remaining bounds in~\eqref{eq:cluster-over-inverse}. We also show that (iv) if $h(p_G,p_{G_*})\le c\Delta_{\mathrm{in}}^{2r_{\max}}$ in addition, then every true cell contains a fitted mean, and hence $m\ge k_*$.

\begin{proof}
In both cases, we take $\varepsilon_{\mathrm{cl}}\le\varepsilon_{\mathrm{esc}}$. Lemma~\ref{lem:escape} then ensures that both supports lie in the ball of radius $R=\max\{M,R_0(M,b)\}$.

We begin by treating $J=1$ separately. In this case, the sole true group contains all true means. For each fitted mean $\theta_i$, its distance to this group satisfies
\[
\min_{1\le j\le k_*}\|\theta_i-\theta_j^*\|_2
\le d_{\mathrm H}(\operatorname{supp}G,\operatorname{supp}G_*)
\le (b\wedge c_\pi)^{-1/2}W_2(G,G_*),
\]
where the first inequality is by definition of the Hausdorff distance and the second is the intermediate bound on the Hausdorff distance in~\eqref{trang_final}. By the separation-uniform Wasserstein bound in Proposition~\ref{prop:separation-inverse}, this distance is small when the Hellinger error is sufficiently small. Thus each fitted mean lies near the sole true group. Since there is at least one fitted mean, at least one is assigned to the sole true group, proving (i). Moreover, both mixing measures assign total mass one to this group, so the discrepancy in (ii) is zero. Because $r_{\max}=k_*$ and $\Delta_{\mathrm{in}}=\Delta_{\mathrm{sep}}$, Proposition~\ref{prop:separation-inverse} gives the bounds in (iii). Finally, for (iv), if a true cell $j$ contains no fitted mean, then its fitted weight is $w_j=0$ and its weight discrepancy is $|w_j-\pi_j^*|=\pi_j^*\ge c_\pi$. As an upper bound on every cell-weight discrepancy, $D_\pi$ must be at least $c_\pi$ whenever a true cell is empty. It therefore suffices to prove $D_\pi<c_\pi$. Let $C$ be the constant in the bound on $D_\pi$ from (iii) and choose $c=c_\pi/(2C)$. The additional condition $h(p_G,p_{G_*})\le c\Delta_{\mathrm{in}}^{2r_{\max}}$ then gives
\[
D_\pi
\le C\Delta_{\mathrm{in}}^{-2r_{\max}}h(p_G,p_{G_*})
\le Cc
= \frac{c_\pi}{2}
< c_\pi.
\]
Hence every true cell contains at least one fitted mean. Given each fitted mean is assigned to a single cell, the $k_*$ true cells require at least $k_*$ fitted means, so $m\ge k_*$.

\medskip
\noindent\textbf{Case $J\ge 2$.} We divide the proof into four steps corresponding to (i)--(iv). First, we use the Hausdorff bound to assign each fitted mean to its unique nearby true group and show that every true group has a fitted mean assigned to it. Second, we choose a projection that keeps the groups separated and apply Lemma~\ref{lem:group-polynomial-selector} to bound the difference between the fitted and true total weights of each group. Third, we use the same polynomials to bound the moment differences within each group. After dividing each measure by its group mass, we apply Lemma~\ref{lem:moment-geometric-inverse} to bound the cell discrepancies and the transport cost within each group. We then restore the original masses, sum the cell bounds, and obtain the Wasserstein bounds by combining the within-group couplings and transporting the remaining mass between groups. Fourth, we apply the argument for (iv) from the case $J=1$ using the bound on $D_\pi$ obtained in the third step.

\medskip
\noindent\emph{Step 1. Show that the group assignment is unique and covers every true group.}

We first establish uniqueness of the group assignment by showing that the distance from each fitted mean to its nearest true mean is less than $D_0/2$ and using the separation between true groups. By definition, we can write the Hausdorff as follows:
\[
d_{\mathrm H}(\operatorname{supp}G,\operatorname{supp}G_*)
=\max\left\{
\max_{1\le i\le m}\min_{1\le j\le k_*}\|\theta_i-\theta_j^*\|_2,\,
\max_{1\le j\le k_*}\min_{1\le i\le m}\|\theta_i-\theta_j^*\|_2
\right\}.
\]

\noindent With both supports in the common ball, we combine the intermediate bound on the Hausdorff distance in~\eqref{trang_final} with the separation-uniform Wasserstein bound in Proposition~\ref{prop:separation-inverse} to obtain $d_{\mathrm H}(\operatorname{supp}G,\operatorname{supp}G_*)\le C_H h(p_G,p_{G_*})^{1/(2k_*)}$. For $h(p_G,p_{G_*})\le 1$, the inequality $k_*\le k$ gives $h(p_G,p_{G_*})^{1/(2k_*)}\le h(p_G,p_{G_*})^{1/(2k)}$, so the Hausdorff distance satisfies
\[
d_{\mathrm H}(\operatorname{supp}G,\operatorname{supp}G_*)
\le C_H h(p_G,p_{G_*})^{1/(2k)}.
\]
Choose $\varepsilon_{\mathrm{cl}}\le\min\{1,\varepsilon_{\mathrm{esc}}\}$ small enough that $C_H\varepsilon_{\mathrm{cl}}^{1/(2k)}<D_0/2$. Then, whenever $h(p_G,p_{G_*})\le\varepsilon_{\mathrm{cl}}$, the first term in the definition of $d_{\mathrm H}$ satisfies
\[
\max_{1\le i\le m}\min_{1\le j\le k_*}\|\theta_i-\theta_j^*\|_2
\le d_{\mathrm H}(\operatorname{supp}G,\operatorname{supp}G_*)
\le C_H\varepsilon_{\mathrm{cl}}^{1/(2k)}
< \frac{D_0}{2}.
\]

\noindent Fix a fitted mean $\theta_i$. The bound above gives a true mean within distance $D_0/2$ of $\theta_i$. If two true means $\theta_j^*$ and $\theta_\ell^*$ from different groups were both within this distance of $\theta_i$, the triangle inequality would give
\[
D_0\le \|\theta_j^*-\theta_\ell^*\|_2
\le \|\theta_j^*-\theta_i\|_2+\|\theta_i-\theta_\ell^*\|_2
< D_0.
\]
The first inequality follows from the separation between true means in distinct groups in~\eqref{eq:cluster-inverse-geometry}. The inequalities give $D_0<D_0$, which is a contradiction. Thus exactly one true group contains a true mean at distance less than $D_0/2$ from $\theta_i$, and we assign $\theta_i$ to that group. This proves that the group assignment is unique for every fitted mean.

We next show that every true group has at least one fitted mean assigned to it. By uniqueness, it suffices to find a fitted mean at distance less than $D_0/2$ from one true mean in the group. For each group $a$, choose $j\in\mathcal C_a$. The second term in the definition of $d_{\mathrm H}$ bounds the distance from $\theta_j^*$ to its nearest fitted mean. Hence there is a fitted mean $\theta_i$ such that $\|\theta_i-\theta_j^*\|_2\le d_{\mathrm H}(\operatorname{supp}G,\operatorname{supp}G_*)<D_0/2$. This fitted mean is then assigned to group $a$, which completes the proof of (i).

\medskip
\noindent\emph{Step 2. Bound the sum $\sum_{a=1}^J |w_{\mathcal C_a}-w_{\mathcal C_a}^*|$ of the group-weight discrepancies.}

We start by bounding the weight discrepancy for a single group by expressing $w_{\mathcal C_a}-w_{\mathcal C_a}^*$ as the integral of a polynomial against $G-G_*$. This identity holds if the polynomial equals one at the fitted and true support points in group $a$ and zero at all other support points. Each projected point retains the group membership of its original support point, with fitted points assigned as in Step 1. Lemma~\ref{lem:group-polynomial-selector} constructs such a polynomial for groups of points on a line when the intervals containing the groups are separated by a positive gap. In our setting, the fitted and true support points lie in $\mathbb R^d$, so we first project them onto a line before applying this lemma. For a unit direction $v\in\mathbb R^d$, the projected coordinate of a support point $x$ is $v^\top x$. By Lemma~\ref{lem:finite-support-projection}, there exists a unit direction $v$ such that every pair of distinct points $x,y\in\operatorname{supp}G\cup\operatorname{supp}G_*$ satisfies
\[
c_k\|x-y\|_2\le |v^\top x-v^\top y|\le \|x-y\|_2,
\]
where the upper bound follows from the Cauchy--Schwarz inequality and $\|v\|_2=1$. In particular, the projections of any two true means from distinct groups are at least $c_kD_0$ apart by~\eqref{eq:cluster-inverse-geometry}. 

We show that the intervals containing the projected groups are separated by a positive distance. For each group $a$, choose one true mean $\theta_{j_a}^*$ with $j_a\in\mathcal C_a$. We use $v^\top\theta_{j_a}^*$ as a reference point and bound the distance from it to every projected point in group $a$. For an arbitrary true mean $\theta_j^*$ in group $a$, the diameter bound in~\eqref{eq:cluster-inverse-geometry} and the upper bound on projected distances give $|v^\top\theta_j^*-v^\top\theta_{j_a}^*|\le\|\theta_j^*-\theta_{j_a}^*\|_2\le\epsilon_kD_0$. Now consider a fitted mean $\theta_i$ assigned to group $a$, and let $\theta_\ell^*$ be a nearest true mean to $\theta_i$. The Hausdorff bound gives $\|\theta_i-\theta_\ell^*\|_2\le d_{\mathrm H}(\operatorname{supp}G,\operatorname{supp}G_*)<D_0/2$. By uniqueness of the group assignment in Step 1, $\ell\in\mathcal C_a$. The diameter bound for group $a$ therefore gives $\|\theta_\ell^*-\theta_{j_a}^*\|_2\le\epsilon_kD_0$. Combining these bounds, we obtain
\[
|v^\top\theta_i-v^\top\theta_{j_a}^*|
\le \|\theta_i-\theta_\ell^*\|_2+\|\theta_\ell^*-\theta_{j_a}^*\|_2
\le d_{\mathrm H}(\operatorname{supp}G,\operatorname{supp}G_*)+\epsilon_kD_0.
\]

\noindent The projected true means are within $\epsilon_kD_0$ of $v^\top\theta_{j_a}^*$, and the preceding inequality places the projected fitted means within $d_{\mathrm H}(\operatorname{supp}G,\operatorname{supp}G_*)+\epsilon_kD_0$ of the same point. Therefore, the latter bound applies to every projected point in group $a$, whether it comes from a true or fitted mean.  Note that the projected reference points of distinct groups are at least $c_kD_0$ apart, so the intervals containing the groups are separated by a positive distance whenever the common bound above is strictly less than $c_kD_0/2$. Let $\mathcal J_a$ be the smallest interval containing all projected points in group $a$. Both endpoints of $\mathcal J_a$ are projected support points, so they satisfy the bound above. Every point between these endpoints is also within $d_{\mathrm H}(\operatorname{supp}G,\operatorname{supp}G_*)+\epsilon_kD_0$ of $v^\top\theta_{j_a}^*$. Indeed, for any points $s$ and $t$ in the intervals for groups $a$ and $a'$, respectively, the triangle inequality gives
\begin{equation}
|s-t|
\ge |v^\top\theta_{j_a}^*-v^\top\theta_{j_{a'}}^*|
   -|s-v^\top\theta_{j_a}^*|-|t-v^\top\theta_{j_{a'}}^*|
\ge c_kD_0-2\bigl(d_{\mathrm H}(\operatorname{supp}G,\operatorname{supp}G_*)+\epsilon_kD_0\bigr)
\label{trang_1}
\end{equation}

\noindent Taking the minimum over $s\in\mathcal J_a$ and $t\in\mathcal J_{a'}$ in~\eqref{trang_1}, we obtain the same lower bound for $\operatorname{dist}(\mathcal J_a,\mathcal J_{a'})$. This lower bound is positive whenever $d_{\mathrm H}(\operatorname{supp}G,\operatorname{supp}G_*)+\epsilon_kD_0<c_kD_0/2$. The second term, $\epsilon_kD_0$, is the upper bound on the diameter of each true group in~\eqref{eq:cluster-inverse-geometry}. Choosing $\epsilon_k\le c_k/16$ gives $\epsilon_kD_0\le c_kD_0/16$. For the first term, the bound from Step 1 gives $d_{\mathrm H}(\operatorname{supp}G,\operatorname{supp}G_*)\le C_H\varepsilon_{\mathrm{cl}}^{1/(2k)}$ whenever $h(p_G,p_{G_*})\le\varepsilon_{\mathrm{cl}}$. We reduce $\varepsilon_{\mathrm{cl}}$ if necessary so that $C_H\varepsilon_{\mathrm{cl}}^{1/(2k)}\le c_kD_0/16$. Adding the two bounds gives $d_{\mathrm H}(\operatorname{supp}G,\operatorname{supp}G_*)+\epsilon_kD_0\le c_kD_0/8$. Substituting this into the lower bound for the distance between the intervals in~\eqref{trang_1} results in:
\[
\operatorname{dist}(\mathcal J_a,\mathcal J_{a'})
\ge c_kD_0-2\frac{c_kD_0}{8}
=\frac{3c_kD_0}{4} >0
\qquad\text{for all }a\ne a'.
\]
Hence, the projected group intervals satisfy the separation assumption of Lemma~\ref{lem:group-polynomial-selector} with $g=3c_kD_0/4$. 

We can now apply Lemma~\ref{lem:group-polynomial-selector} to the projected support points. Let $\mathcal Z_a$ be the set of projected support points in group $a$, and enumerate all distinct projected support points as $z_1,\ldots,z_N$. There are at most $m+k_*\le 2k$ such points, and each lies in $[-R,R]$ because $|v^\top x|\le\|x\|_2\le R$. By Lemma~\ref{lem:group-polynomial-selector}, we obtain for each group $a$ a polynomial $T_a$ of degree at most $N-1$ such that
\[
T_a(z_i)=\mathbf 1\{z_i\in\mathcal Z_a\}
\quad\text{for }i=1,\ldots,N,
\qquad
\|T_a\|_{\mathrm{coef}}\le C_{k,R,g}.
\]
For each original support point $x$, we evaluate $T_a$ at its projected coordinate $v^\top x$. This coordinate belongs to $\mathcal Z_a$ exactly when $x$ belongs to group $a$, so $T_a(v^\top x)$ equals one for points in group $a$ and zero for points in the other groups. As a result, integrating $T_a(v^\top x)$ against $G$ gives the fitted group weight $w_{\mathcal C_a}$, and integrating it against $G_*$ gives the true group weight $w_{\mathcal C_a}^*$. Hence
\[
w_{\mathcal C_a}-w_{\mathcal C_a}^*
=\int T_a(v^\top x)\,d(G-G_*)(x).
\]
Lemma~\ref{lem:polynomial-gaussian} provides an upper bound on the absolute value of this integral. More precisely, applying it to $T_a(v^\top x)$, which has degree at most $N-1\le 2k-1$, gives
\begin{equation}
|w_{\mathcal C_a}-w_{\mathcal C_a}^*|
= \left|\int T_a(v^\top x)\,d(G-G_*)(x)\right|
\le C_{k,R,2k-1}\,\|T_a(v^\top x)\|_{\mathrm{coef}}\,h(p_G,p_{G_*}).
\label{trang_3}
\end{equation}
It remains to bound $\|T_a(v^\top x)\|_{\mathrm{coef}}$. We compute this coefficient norm using the orthonormal coordinates fixed before Lemma~\ref{lem:polynomial-gaussian}. Write $T_a(z)=\sum_{r=0}^{N-1}b_{a,r}z^r$. Expanding $(v^\top x)^r=(\sum_{\ell=1}^D v_\ell x_\ell)^r$ by the multinomial theorem gives $\|(v^\top x)^r\|_{\mathrm{coef}}=(\sum_{\ell=1}^D |v_\ell|)^r$. By Cauchy--Schwarz, $\sum_{\ell=1}^D|v_\ell|\le\sqrt{D}\le\sqrt{2k}$. Since $r\le N-1\le 2k-1$, we obtain
\begin{equation}
\begin{aligned}
\|T_a(v^\top x)\|_{\mathrm{coef}}
&\overset{\mathrm{(a)}}{\le}
\sum_{r=0}^{N-1}|b_{a,r}|\,\|(v^\top x)^r\|_{\mathrm{coef}}\overset{\mathrm{(b)}}{\le}
\sum_{r=0}^{N-1}|b_{a,r}|(2k)^{r/2}\overset{\mathrm{(c)}}{\le}
(2k)^k\|T_a\|_{\mathrm{coef}}\overset{\mathrm{(d)}}{\le}
(2k)^k C_{k,R,g}.
\end{aligned}
\label{trang_2}
\end{equation}
Inequality \textup{(a)} applies the triangle inequality for the coefficient norm to the expansion $T_a(v^\top x)=\sum_{r=0}^{N-1}b_{a,r}(v^\top x)^r$. Inequality \textup{(b)} uses $\|(v^\top x)^r\|_{\mathrm{coef}}=(\sum_{\ell=1}^D|v_\ell|)^r$ and the bound $\sum_{\ell=1}^D|v_\ell|\le\sqrt{2k}$. In \textup{(c)}, we use $(2k)^{r/2}\le(2k)^k$ for every $0\le r\le N-1\le 2k-1$ and $\sum_{r=0}^{N-1}|b_{a,r}|=\|T_a\|_{\mathrm{coef}}$, the coefficient norm of the univariate polynomial $T_a(z)$. Inequality \textup{(d)} uses the coefficient bound from Lemma~\ref{lem:group-polynomial-selector}.

\noindent Substituting the coefficient bound~\eqref{trang_2} into the inequality~\eqref{trang_3} gives $|w_{\mathcal C_a}-w_{\mathcal C_a}^*|\le C h(p_G,p_{G_*})$ for every $a$, where $C$ depends only on $k,M,b,D_0$. Summing over the groups and using $J\le k_*\le k$, we obtain
\[
\sum_{a=1}^J |w_{\mathcal C_a}-w_{\mathcal C_a}^*|
\le JC h(p_G,p_{G_*})
\le kC h(p_G,p_{G_*}).
\]
Absorbing $k$ into the constant proves (ii).

\medskip
\noindent\emph{Step 3. Bound the cell discrepancies $D_\pi$, $D_B$, and $V_2$ and the Wasserstein distance $W_2(G,G_*)$.}

We first use the polynomials from Step 2 to bound the moment differences within each group. Since Lemma~\ref{lem:moment-geometric-inverse} requires probability measures, we divide the fitted and true measures in each group by their respective total masses before applying the lemma. We then restore the original group weights and sum the resulting cell bounds to control $D_\pi$, $D_B$, and $V_2$. We obtain the two bounds involving $W_2(G,G_*)$ in~\eqref{eq:cluster-over-inverse} by combining the within-group couplings and transporting the remaining mass across groups.

\medskip
\noindent\emph{3(a). Bound the moment differences within each group.}

In Step 2, integrating $T_a(v^\top x)$ against $G-G_*$ gave the difference in total mass for group $a$. We now multiply $T_a(v^\top x)$ by a polynomial $U(x)$ so that the integral gives the difference between the fitted and true weighted sums of $U(x)$ within that group. We bound this difference for every polynomial $U$ of degree at most $2q_a$, where $q_a=|\mathcal C_a|$ is the number of true means in group $a$. This gives all the moment bounds needed to apply Lemma~\ref{lem:moment-geometric-inverse} after normalization.

\noindent Let $G|_a$ and $G_*|_a$ denote the restrictions of $G$ and $G_*$ to the fitted and true support points in group $a$, respectively, with their original weights. The values of $T_a(v^\top x)$ on the two supports give
\[
\int U(x)\,d(G|_a-G_*|_a)(x)
=
\int T_a(v^\top x)U(x)\,d(G-G_*)(x).
\]
Applying Lemma~\ref{lem:polynomial-gaussian} to this product, we obtain
\begin{equation}
\label{eq:group-moment-extraction}
\begin{aligned}
\left|\int U(x)\,d(G|_a-G_*|_a)(x)\right|
&= \left|\int T_a(v^\top x)U(x)\,d(G-G_*)(x)\right|\\
&\le C_{k,R,4k-1}\,
      \|T_a(v^\top x)U(x)\|_{\mathrm{coef}}\,h(p_G,p_{G_*})\\
&\le C_{k,R,4k-1}\,
      \|T_a(v^\top x)\|_{\mathrm{coef}}\,
      \|U\|_{\mathrm{coef}}\,h(p_G,p_{G_*})
&&\text{(by~\eqref{eq:coefficient-norm-calculus})}\\
&\le C_{k,R,4k-1}(2k)^k C_{k,R,g}\,
      \|U\|_{\mathrm{coef}}\,h(p_G,p_{G_*})
&&\text{(by~\eqref{trang_2})}\\
&= C_{\mathrm{ext}}\,\|U\|_{\mathrm{coef}}\,h(p_G,p_{G_*}).
\end{aligned}
\end{equation}
Here $C_{\mathrm{ext}}=C_{k,R,4k-1}(2k)^k C_{k,R,g}$ depends only on $k$, $M$, $b$, and $D_0$.

\medskip
\noindent\emph{3(b). Normalize the group measures and apply Lemma~\ref{lem:moment-geometric-inverse}.}
The measures $G|_a$ and $G_*|_a$ have total masses $w_{\mathcal C_a}\ge b$ and $w_{\mathcal C_a}^*\ge c_\pi$, respectively. Lemma~\ref{lem:moment-geometric-inverse} requires probability measures, so it cannot be applied directly to $G|_a$ and $G_*|_a$. We therefore normalize these measures by defining
\[
G_a=\frac{G|_a}{w_{\mathcal C_a}},
\qquad
G_a^*=\frac{G_*|_a}{w_{\mathcal C_a}^*}.
\]
The bound in~\eqref{eq:group-moment-extraction} controls the difference between the two integrals before normalization. After normalization, the two integrals have different denominators. We add and subtract $\frac{1}{w_{\mathcal C_a}}\int U(x)\,d(G_*|_a)(x)$ so that the difference controlled by~\eqref{eq:group-moment-extraction} appears with the common factor $1/w_{\mathcal C_a}$ as follows:
\begin{equation}
\label{eq:proof-normalization-identity}
\begin{aligned}
\int U(x)\,d(G_a-G_a^*)(x)
&= \frac{1}{w_{\mathcal C_a}}\int U(x)\,d(G|_a)(x)
 - \frac{1}{w_{\mathcal C_a}^*}\int U(x)\,d(G_*|_a)(x)\\
&= \frac{1}{w_{\mathcal C_a}}\int U(x)\,d(G|_a-G_*|_a)(x)+
\frac{w_{\mathcal C_a}^*-w_{\mathcal C_a}}
     {w_{\mathcal C_a}w_{\mathcal C_a}^*}
\int U(x)\,d(G_*|_a)(x).
\end{aligned}
\end{equation}
We now bound the two terms on the last line of~\eqref{eq:proof-normalization-identity} separately.
\begin{itemize}
\item \textit{The first term.} This is the moment difference before normalization multiplied by $1/w_{\mathcal C_a}$. By~\eqref{eq:group-moment-extraction} and $w_{\mathcal C_a}\ge b$, we have
\begin{equation}
\left|\frac{1}{w_{\mathcal C_a}}\int U(x)\,d(G|_a-G_*|_a)(x)\right|
\le \frac{C_{\mathrm{ext}}}{b}\,\|U\|_{\mathrm{coef}}\,h(p_G,p_{G_*}).
\label{eq5}
\end{equation}

\item \textit{The second term.} This term accounts for the difference between the two group weights. By the definition of $G_a^*$, we have
\begin{equation}
\begin{aligned}
\left|
\frac{w_{\mathcal C_a}^*-w_{\mathcal C_a}}
     {w_{\mathcal C_a}w_{\mathcal C_a}^*}
\int U(x)\,d(G_*|_a)(x)
\right|
&=
\frac{|w_{\mathcal C_a}^*-w_{\mathcal C_a}|}{w_{\mathcal C_a}}
\left|
\int U(x)\,
\underbrace{\frac{d(G_*|_a)(x)}{w_{\mathcal C_a}^*}}_{=\,dG_a^*(x)}
\right|\\
&=
\frac{|w_{\mathcal C_a}^*-w_{\mathcal C_a}|}{w_{\mathcal C_a}}
\left|\int U(x)\,dG_a^*(x)\right|\\
&\le
\frac{1}{b}\,
\underbrace{|w_{\mathcal C_a}^*-w_{\mathcal C_a}|}
           _{\le C h(p_G,p_{G_*})\ \text{by Step 2}}\,
\underbrace{\sup_{x\in B_R}|U(x)|}
           _{\le (1+R)^{2q_a}\|U\|_{\mathrm{coef}}}\\
&\le
\frac{C}{b}(1+R)^{2q_a}\,\|U\|_{\mathrm{coef}}\,h(p_G,p_{G_*}).
\end{aligned}
\label{eq6}
\end{equation}
The first inequality uses $w_{\mathcal C_a}\ge b$ and the fact that $G_a^*$ is a probability measure supported in $B_R$. The last inequality uses the group-weight bound from Step 2 and the fact that every monomial of degree at most $2q_a$ has absolute value at most $(1+R)^{2q_a}$ on $B_R$. Indeed, for $x\in B_R$, each coordinate satisfies $|x_\ell|\le \|x\|_2\le R$. Thus a monomial $x^\alpha$ of degree $|\alpha|\le 2q_a$ satisfies
$|x^\alpha|=\prod_{\ell=1}^D|x_\ell|^{\alpha_\ell}\le (1+R)^{|\alpha|}\le (1+R)^{2q_a}$.
If $U(x)=\sum_\alpha u_\alpha x^\alpha$, then
\[
|U(x)|
\le \sum_\alpha |u_\alpha|\,|x^\alpha|
\le (1+R)^{2q_a}\sum_\alpha |u_\alpha|
= (1+R)^{2q_a}\|U\|_{\mathrm{coef}}.
\]
\end{itemize}
We apply the triangle inequality to~\eqref{eq:proof-normalization-identity} and substitute the bounds from~\eqref{eq5} and~\eqref{eq6} to obtain

\begin{equation}
\label{eq:normalized-group-moment-comparison}
\begin{aligned}
\left|\int U(x)\,d(G_a-G_a^*)(x)\right|
&\le \frac{C_{\mathrm{ext}}+C(1+R)^{2q_a}}{b}\,
       \|U\|_{\mathrm{coef}}\,h(p_G,p_{G_*})\\
&\le C_{\mathrm{mom}}\,\|U\|_{\mathrm{coef}}\,h(p_G,p_{G_*}).
\end{aligned}
\end{equation}
The last inequality uses $q_a\le k$, with $C_{\mathrm{mom}}=[C_{\mathrm{ext}}+C(1+R)^{2k}]/b$ depending only on $k$, $M$, $b$, and $D_0$.

\noindent The bound in~\eqref{eq:normalized-group-moment-comparison} verifies the moment condition of Lemma~\ref{lem:moment-geometric-inverse} for $F=G_a$ and $H=G_a^*$ with $q=q_a$ and $E=C_{\mathrm{mom}}h(p_G,p_{G_*})$. The lemma also requires both measures to have at most $k$ support points in $B_R$. The support of $G_a$ is a subset of the original fitted support, so it lies in $B_R$ and contains at most $m\le k$ points. The support of $G_a^*$ consists of the $q_a$ true means in group $a$, all of which lie in $B_R$, with $q_a\le k_*\le k$. We use the orthonormal coordinates on the span of all fitted and true means fixed before Lemma~\ref{lem:polynomial-gaussian}. The dimension of this span satisfies $1\le D\le m+k_*\le 2k$, where $D\ge 1$ follows from $J\ge 2$.

\noindent Let $\Delta_{\mathrm{sep},a}$ be the minimum distance between distinct true means in group $a$, truncated at one, and set $\Delta_{\mathrm{sep},a}=1$ if $q_a=1$. By the definition of $\Delta_{\mathrm{in}}$ following~\eqref{eq:cluster-inverse-geometry}, we have $\Delta_{\mathrm{sep},a}\ge\Delta_{\mathrm{in}}$ for every $a$. By Step 1, each fitted mean assigned to group $a$ is within distance $D_0/2$ of a true mean in $\mathcal C_a$, and every true mean outside $\mathcal C_a$ is at least $D_0/2$ away. For each $j\in\mathcal C_a$, the nearest-center rule restricted to group $a$ yields the same set $I_j$ of fitted indices as the nearest-center rule over all true means in~\eqref{eq:nearest-cells}. For each $j\in\mathcal C_a$, the fitted cell weight $\bar w_j$, true weight $\bar\pi_j^*$, and weighted displacement $\bar B_j$ after normalization are
\[
\bar w_j=\frac{w_j}{w_{\mathcal C_a}},\qquad \bar\pi_j^*=\frac{\pi_j^*}{w_{\mathcal C_a}^*},\qquad \bar B_j=\frac{B_j}{w_{\mathcal C_a}}.
\]
The corresponding cell discrepancies for $(G_a,G_a^*)$ are
\[
\bar D_{\pi,a}=\sum_{j\in\mathcal C_a}|\bar w_j-\bar\pi_j^*|,\quad \bar D_{B,a}=\sum_{j\in\mathcal C_a}\|\bar B_j\|_2,\quad \bar V_{2,a}=\sum_{j\in\mathcal C_a}\sum_{i\in I_j}\frac{\pi_i}{w_{\mathcal C_a}}\|\theta_i-\theta_j^*\|_2^2.
\]
Substituting $q=q_a$, $\Delta_{\mathrm{sep}}=\Delta_{\mathrm{sep},a}$, and $E=C_{\mathrm{mom}}h(p_G,p_{G_*})$ into~\eqref{eq:moment-geometric-inverse}, we obtain:
\begin{equation}\label{eq:normalized-group-inverse-bounds}
\begin{aligned}
\bar D_{\pi,a}&\le C\Delta_{\mathrm{sep},a}^{-2q_a}h(p_G,p_{G_*}),\\
\bar D_{B,a}&\le C\Delta_{\mathrm{sep},a}^{-(2q_a-1)}h(p_G,p_{G_*}),\\
\bar V_{2,a}+W_2^2(G_a,G_a^*)&\le C\Delta_{\mathrm{sep},a}^{-(2q_a-2)}h(p_G,p_{G_*}),\\
W_2^2(G_a,G_a^*)&\le C h(p_G,p_{G_*})^{1/q_a}.
\end{aligned}
\end{equation}
Note that these bounds hold in the original space $\mathbb R^d$. The orthonormal coordinate map preserves the mixing weights and all distances between support points. It therefore preserves the nearest-center assignments and the cost of each coupling. Accordingly, the cell discrepancies and the Wasserstein distance have the same values in both spaces.

\medskip
\noindent\emph{3(c). Bound $D_\pi$, $D_B$, and $V_2$ for the original mixing measures.}

We use the bounds for the normalized group measures in~\eqref{eq:normalized-group-inverse-bounds} to control $D_\pi$, $D_B$, and $V_2$ for the original mixing measures $G$ and $G_*$. Since $\Delta_{\mathrm{sep},a}\ge\Delta_{\mathrm{in}}$, $q_a\le r_{\max}$, and $0<\Delta_{\mathrm{in}}\le 1$, for each $s\in\{0,1,2\}$ we have
\begin{equation}
\Delta_{\mathrm{sep},a}^{-(2q_a-s)}
\le \Delta_{\mathrm{in}}^{-(2q_a-s)}
\le \Delta_{\mathrm{in}}^{-(2r_{\max}-s)}
\label{trang_11}
\end{equation}
\begin{itemize}
\item \emph{Bound on $D_\pi$.} For each $j\in\mathcal C_a$, the definitions of $\bar w_j$ and $\bar\pi_j^*$ give
\[
\begin{aligned}
w_j-\pi_j^*
&=w_{\mathcal C_a}\bar w_j-w_{\mathcal C_a}^*\bar\pi_j^*=w_{\mathcal C_a}\bar w_j-w_{\mathcal C_a}\bar\pi_j^*+w_{\mathcal C_a}\bar\pi_j^*-w_{\mathcal C_a}^*\bar\pi_j^*=w_{\mathcal C_a}(\bar w_j-\bar\pi_j^*)+(w_{\mathcal C_a}-w_{\mathcal C_a}^*)\bar\pi_j^*.
\end{aligned}
\]
We add and subtract $w_{\mathcal C_a}\bar\pi_j^*$ so that the first term contains the normalized cell-weight difference, which is controlled after summation by the first bound in~\eqref{eq:normalized-group-inverse-bounds}. More concretely, the triangle inequality and $\sum_{j\in\mathcal C_a}\bar\pi_j^*=1$ give
\[
\begin{aligned}
\sum_{j\in\mathcal C_a}|w_j-\pi_j^*|
&\le w_{\mathcal C_a}\sum_{j\in\mathcal C_a}|\bar w_j-\bar\pi_j^*|
+|w_{\mathcal C_a}-w_{\mathcal C_a}^*|\sum_{j\in\mathcal C_a}\bar\pi_j^*\\
&=w_{\mathcal C_a}\bar D_{\pi,a}+|w_{\mathcal C_a}-w_{\mathcal C_a}^*|\\
&\le Cw_{\mathcal C_a}\Delta_{\mathrm{sep},a}^{-2q_a}h(p_G,p_{G_*})+|w_{\mathcal C_a}-w_{\mathcal C_a}^*|
\qquad\text{(by the first bound in~\eqref{eq:normalized-group-inverse-bounds}).}
\end{aligned}
\]
We now sum this inequality over all groups to obtain the following upper bound for $D_\pi$:

\begin{equation}\label{eq:proof-group-cell-bounds}
\begin{aligned}
D_\pi = \sum_{a=1}^J\sum_{j\in\mathcal C_a}|w_j-\pi_j^*|
&\le \sum_{a=1}^J w_{\mathcal C_a}\bar D_{\pi,a}+\sum_{a=1}^J|w_{\mathcal C_a}-w_{\mathcal C_a}^*|\\
&\overset{\text{by~\eqref{eq:normalized-group-inverse-bounds}}}{\le} C h(p_G,p_{G_*})\sum_{a=1}^J w_{\mathcal C_a}\underbrace{\Delta_{\mathrm{sep},a}^{-2q_a}}_{\le\,\Delta_{\mathrm{in}}^{-2q_a}\,\le\,\Delta_{\mathrm{in}}^{-2r_{\max}}}+\underbrace{\sum_{a=1}^J|w_{\mathcal C_a}-w_{\mathcal C_a}^*|}_{\le\,C h(p_G,p_{G_*})\ \text{(by Step~2)}}\\
&\le C\Delta_{\mathrm{in}}^{-2r_{\max}}h(p_G,p_{G_*})\underbrace{\sum_{a=1}^J w_{\mathcal C_a}}_{=\,1}+C h(p_G,p_{G_*})\\
&=C\bigl(\Delta_{\mathrm{in}}^{-2r_{\max}}+1\bigr)h(p_G,p_{G_*})\overset{\mathrm{(b)}}{\le} 2C\Delta_{\mathrm{in}}^{-2r_{\max}}h(p_G,p_{G_*}).
\end{aligned}
\end{equation}
\item \emph{Bound on $D_B$.} By~\eqref{eq:cell-quantities}, $D_B$ sums $\|B_j\|_2$ over all $k_*$ true cells. The groups $\mathcal C_1,\ldots,\mathcal C_J$ partition these cells, and $B_j=w_{\mathcal C_a}\bar B_j$ for $j\in\mathcal C_a$. Thus
\[
\begin{aligned}
D_B
&=\sum_{j=1}^{k_*}\|B_j\|_2
=\sum_{a=1}^J\sum_{j\in\mathcal C_a}\|B_j\|_2\\
&=\sum_{a=1}^J w_{\mathcal C_a}\sum_{j\in\mathcal C_a}\|\bar B_j\|_2
=\sum_{a=1}^J w_{\mathcal C_a}\bar D_{B,a}\\
&\le C h(p_G,p_{G_*})\sum_{a=1}^J w_{\mathcal C_a}\underbrace{\Delta_{\mathrm{sep},a}^{-(2q_a-1)}}_{\le\,\Delta_{\mathrm{in}}^{-(2r_{\max}-1)}} \qquad \text{(by second bound in~\eqref{eq:normalized-group-inverse-bounds})}\\
&\le C\Delta_{\mathrm{in}}^{-(2r_{\max}-1)}h(p_G,p_{G_*})\underbrace{\sum_{a=1}^J w_{\mathcal C_a}}_{=\,1}.
\end{aligned}
\]

\item \emph{Bound on $V_2$.} By~\eqref{eq:cell-quantities} and the definition of $\bar V_{2,a}$, we have
\begin{equation}\label{eq:proof-group-V2-bound}
\begin{aligned}
V_2
&=\sum_{j=1}^{k_*}\sum_{i\in I_j}\pi_i\|\theta_i-\theta_j^*\|_2^2
=\sum_{a=1}^J\sum_{j\in\mathcal C_a}\sum_{i\in I_j}\pi_i\|\theta_i-\theta_j^*\|_2^2\\
&=\sum_{a=1}^J w_{\mathcal C_a}\sum_{j\in\mathcal C_a}\sum_{i\in I_j}\frac{\pi_i}{w_{\mathcal C_a}}\|\theta_i-\theta_j^*\|_2^2
=\sum_{a=1}^J w_{\mathcal C_a}\bar V_{2,a}\\
&\overset{\mathrm{(a)}}{\le} C h(p_G,p_{G_*})\sum_{a=1}^J w_{\mathcal C_a}\underbrace{\Delta_{\mathrm{sep},a}^{-(2q_a-2)}}_{\le\,\Delta_{\mathrm{in}}^{-(2r_{\max}-2)}}\\
&\overset{\mathrm{(b)}}{\le} C\Delta_{\mathrm{in}}^{-(2r_{\max}-2)}h(p_G,p_{G_*})\underbrace{\sum_{a=1}^J w_{\mathcal C_a}}_{=\,1}.
\end{aligned}
\end{equation}
Inequality \textup{(a)} uses the third bound in~\eqref{eq:normalized-group-inverse-bounds}, since $\bar V_{2,a}\le\bar V_{2,a}+W_2^2(G_a,G_a^*)$.
\end{itemize}

\medskip
\noindent\emph{3(d). Combine the group couplings to bound $W_2(G,G_*)$.}

We construct a coupling of $G$ and $G_*$ by matching as much mass as possible within each group and transporting the remaining mass across groups. The cost of this coupling gives both Wasserstein bounds in~\eqref{eq:cluster-over-inverse}. In group $a$, the fitted and true measures have total masses $w_{\mathcal C_a}$ and $w_{\mathcal C_a}^*$, respectively. The mass matched within this group cannot exceed either total, so we match $m_a^0=\min\{w_{\mathcal C_a},w_{\mathcal C_a}^*\}$. Let $\gamma_a$ be an optimal coupling of the normalized group measures $G_a$ and $G_a^*$. We multiply $\gamma_a$ by $m_a^0$ to transport mass $m_a^0$ within group $a$, with fitted marginal $m_a^0G_a$ and true marginal $m_a^0G_a^*$. After this within-group transport, the remaining fitted and true measures in group $a$ are $(w_{\mathcal C_a}-m_a^0)G_a$ and $(w_{\mathcal C_a}^*-m_a^0)G_a^*$, respectively. We sum these remaining measures over all groups and denote the resulting fitted and true measures by
\[
F_{\mathrm{rem}}=\sum_{a=1}^J(w_{\mathcal C_a}-m_a^0)G_a,\qquad H_{\mathrm{rem}}=\sum_{a=1}^J(w_{\mathcal C_a}^*-m_a^0)G_a^*.
\]

\noindent Because $G_a$ and $G_a^*$ each have total mass one, the total masses of the remaining measures are
\[
\begin{aligned}
F_{\mathrm{rem}}(\mathbb R^d)&=\sum_{a=1}^J(w_{\mathcal C_a}-m_a^0)=1-\sum_{a=1}^J m_a^0,\\
H_{\mathrm{rem}}(\mathbb R^d)&=\sum_{a=1}^J(w_{\mathcal C_a}^*-m_a^0)=1-\sum_{a=1}^J m_a^0.
\end{aligned}
\]
We denote this common total mass by $T$. The total remaining mass can be expressed in terms of the group-weight discrepancies. For each group $a$, the definition of $m_a^0$ gives $(w_{\mathcal C_a}-m_a^0)+(w_{\mathcal C_a}^*-m_a^0)=|w_{\mathcal C_a}-w_{\mathcal C_a}^*|$. Summing over all groups gives $\sum_{a=1}^J(w_{\mathcal C_a}-m_a^0)+\sum_{a=1}^J(w_{\mathcal C_a}^*-m_a^0)=T+T=2T$. Hence 
\begin{equation}
T=\frac12\sum_{a=1}^J|w_{\mathcal C_a}-w_{\mathcal C_a}^*|\le C h(p_G,p_{G_*}),
\label{trang_10}
\end{equation}
where the inequality follows from Step~2. 

\noindent If $T>0$, some fitted mass remains after the within-group transport, and we send it across groups to the true support points that still require mass. Each true support point $y$ still requires mass $H_{\mathrm{rem}}(\{y\})$, which is a proportion $H_{\mathrm{rem}}(\{y\})/T$ of the total remaining true mass. We send this same proportion of the remaining mass at each fitted support point $x$ to $y$. Thus the mass sent from $x$ to $y$ is
\[
\gamma_{\mathrm{rem}}(\{(x,y)\})=F_{\mathrm{rem}}(\{x\})\frac{H_{\mathrm{rem}}(\{y\})}{T}.
\]
The proportions $H_{\mathrm{rem}}(\{y\})/T$ sum to one over $y$, so each fitted support point $x$ sends all of its remaining mass. Each true support point $y$ receives this proportion of the total remaining fitted mass $T$, giving exactly $T\cdot H_{\mathrm{rem}}(\{y\})/T=H_{\mathrm{rem}}(\{y\})$. If $T=0$, no mass remains to be transported across groups, so we set $\gamma_{\mathrm{rem}}=0$. In either case, we combine the transport plans to obtain
\[
\gamma=\sum_{a=1}^J m_a^0\gamma_a+\gamma_{\mathrm{rem}}.
\]
Its fitted marginal is $\sum_{a=1}^J m_a^0G_a+F_{\mathrm{rem}}=G$, and its true marginal is $\sum_{a=1}^J m_a^0G_a^*+H_{\mathrm{rem}}=G_*$. Therefore, $\gamma$ is a coupling of $G$ and $G_*$.

\noindent The plan $m_a^0\gamma_a$ has squared transport cost $m_a^0W_2^2(G_a,G_a^*)$ because $\gamma_a$ is optimal for the normalized group measures. The remaining plan $\gamma_{\mathrm{rem}}$ transports mass $T$ between points in $B_R$, whose pairwise distances are at most $2R$. Its squared transport cost is therefore at most $4R^2T$. By the definition of $W_2$, the cost of $\gamma$ gives
\begin{equation}\label{eq:unequal-group-mass-coupling}
W_2^2(G,G_*)\le \int \|x-y\|_2^2\,d\gamma(x,y)\le \sum_{a=1}^J m_a^0W_2^2(G_a,G_a^*)+4R^2T.
\end{equation}
We use the coupling bound in~\eqref{eq:unequal-group-mass-coupling} to derive both Wasserstein bounds in~\eqref{eq:cluster-over-inverse}. In both cases, the cost of transporting the remaining mass satisfies $4R^2T\le Ch(p_G,p_{G_*})$ by~\eqref{trang_10}.

\begin{itemize}
\item \emph{Separation-dependent bound.} The third inequality in~\eqref{eq:normalized-group-inverse-bounds} gives $W_2^2(G_a,G_a^*)\le C\Delta_{\mathrm{sep},a}^{-(2q_a-2)}h(p_G,p_{G_*})$. Substituting this bound into~\eqref{eq:unequal-group-mass-coupling} gives
\[
\begin{aligned}
W_2^2(G,G_*)
&\le C h(p_G,p_{G_*})\sum_{a=1}^J m_a^0\Delta_{\mathrm{sep},a}^{-(2q_a-2)}+4R^2T\\
&\le C\Delta_{\mathrm{in}}^{-(2r_{\max}-2)}h(p_G,p_{G_*})\underbrace{\sum_{a=1}^J m_a^0}_{= 1- T\le\,1}+Ch(p_G,p_{G_*})\\
&\le C'\Delta_{\mathrm{in}}^{-(2r_{\max}-2)}h(p_G,p_{G_*}).
\end{aligned}
\]
The second inequality uses the separation comparison in~\eqref{trang_11} with $s=2$. The last uses $\Delta_{\mathrm{in}}^{-(2r_{\max}-2)}\ge1$. Adding the bound on $V_2$ in~\eqref{eq:proof-group-V2-bound} gives the bound on $V_2+W_2^2(G,G_*)$.

\item \emph{Separation-uniform bound.} The last inequality in~\eqref{eq:normalized-group-inverse-bounds} gives $W_2^2(G_a,G_a^*)\le Ch(p_G,p_{G_*})^{1/q_a}$. Substituting this bound into~\eqref{eq:unequal-group-mass-coupling} gives
\[
\begin{aligned}
W_2^2(G,G_*)
&\le C\sum_{a=1}^J m_a^0 h(p_G,p_{G_*})^{1/q_a}+4R^2T\\
&\le C h(p_G,p_{G_*})^{1/r_{\max}}\underbrace{\sum_{a=1}^J m_a^0}_{=1-T\le\,1}+Ch(p_G,p_{G_*})\\
&\le C' h(p_G,p_{G_*})^{1/r_{\max}}.
\end{aligned}
\]
Since $q_a\le r_{\max}$ and $0\le h(p_G,p_{G_*})\le1$, we have $h(p_G,p_{G_*})^{1/q_a}\le h(p_G,p_{G_*})^{1/r_{\max}}$ and $h(p_G,p_{G_*})\le h(p_G,p_{G_*})^{1/r_{\max}}$. Taking square roots gives the last bound in~\eqref{eq:cluster-over-inverse}.
\end{itemize}
\noindent This completes the proof of (iii).

\medskip
\noindent\emph{Step 4. Show that every true cell contains a fitted mean.}

We rule out empty true cells by showing that $D_\pi$ is smaller than the lower bound $c_\pi$ on the true component weights. Let $C_\pi$ be the constant in the upper bound for $D_\pi$ in~\eqref{eq:proof-group-cell-bounds}, and choose $c\le c_\pi/(2C_\pi)$. Under the additional condition $h(p_G,p_{G_*})\le c\Delta_{\mathrm{in}}^{2r_{\max}}$, we have
\[
D_\pi
\le C_\pi\Delta_{\mathrm{in}}^{-2r_{\max}}h(p_G,p_{G_*})
\le C_\pi c
\le \frac{c_\pi}{2}
<c_\pi.
\]
If true cell $j$ is empty, then $w_j=0$, and its contribution to $D_\pi$ is $|w_j-\pi_j^*|=\pi_j^*\ge c_\pi$, contradicting the bound $D_\pi<c_\pi$ above. Therefore, every true cell contains at least one fitted mean. By the uniqueness of the cell assignment in~\eqref{eq:nearest-cells}, each fitted index belongs to exactly one set $I_j$. Since every $I_j$ is nonempty, we have $m=\sum_{j=1}^{k_*}|I_j|\ge k_*$, which proves (iv). This completes the proof of all four claims in Lemma~\ref{lem:cluster-global-inverse} for both $J=1$ and $J\ge2$.
\end{proof}

\section{Additional Experimental Details}

This appendix gives the implementation and evaluation details for the numerical studies and the Reuters article experiment in Section~\ref{sec:sparse-experiments}.

\subsection{Numerical Experiments}
\label{app:sparse-numerics}

We describe how the simulated mixtures are fitted and evaluated in Section~\ref{sec:sparse-simulation}. For the mixture comparison in Section~\ref{sec:sharpness-separation}, we derive the candidate parameters and determine the limiting orders of the recovery ratios.

\subsubsection{Estimation from Simulated Data}
\label{trang_100}
\paragraph{Simulation and model fitting.}
We generate the data as described in Section~\ref{sec:sparse-simulation}. At each setting, run $r$ uses pseudorandom seed $71439+r$, with $r=0,\ldots,15$ in the convergence-rate and sparsity experiments and $r=0,\ldots,11$ in the separation experiment. At fixed $n$ and $d$, settings with the same run index share the simulated component labels and Gaussian noise. Across all fitted models, we constrain the mixing weights to be at least $0.05$ and the means to lie in $[-4,4]^d$. For one component, we soft-threshold the sample mean at $\lambda_n$ and clip each coordinate to the box. For $m=2,3$, we run $k$-means four times with $m$ clusters on the first $m$ principal component scores. Each partition gives initial means from the cluster averages in the original coordinates, clipped to the box, and initial weights from the cluster sizes subject to the weight constraint.

We run EM from each initialization with $m=2,3$. If $N_j$ is the sum of the responsibilities for component $j$, the mean update soft-thresholds the responsibility-weighted sample mean at $n\lambda_n/N_j$ and clips the result to the box. The weight update maximizes the expected complete-data log-likelihood subject to the weight constraint. Let $Q_t$ be the average negative log-likelihood relative to the standard Gaussian density plus the penalty at iteration $t$. We stop after three consecutive iterations satisfying $|Q_t-Q_{t-1}|<10^{-8}\max\{1,|Q_{t-1}|\}$ or after 2,000 iterations. We retain the mixture with the smallest penalized objective among the one-component solution and all mixtures obtained by EM.

\paragraph{Evaluation of the fitted mixtures.}
We compute the Hellinger distance after projecting onto the span of the fitted and true means. The densities share a standard Gaussian factor on the orthogonal complement, which integrates to one in the squared Hellinger distance. In the projected space, let $p$ and $q$ denote the true and fitted densities and set $g=(p+q)/2$. We use a scrambled Sobol sequence to generate $2^{15}$ points from $g$ and estimate $h^2$ by averaging $(\sqrt p-\sqrt q)^2/g$ at those points. We take the square root within each run before averaging the distances across runs. To compute $W_2(\widehat G_n,\vphantom{\widehat G_n}G_*)$, we solve the finite transport problem by linear programming, using squared Euclidean costs, the fitted weights as source masses, and a target mass of $1/2$ at each true mean. The distance is the square root of the minimum cost. For Table~\ref{tab:effect-separation}, we also assign each fitted mean to its nearest true mean and count the runs in which both true cells contain a fitted mean. We record the number of fitted components separately because two fitted means can be assigned to the same true mean.

\paragraph{Power-law regression and bootstrap intervals.}
For each error measure and each $s\in\{1,4\}$, we fit $\log\overline e(n)=a+b\log n$ by least squares over the six sample sizes, where $\overline e(n)$ is the mean error over 16 runs at sample size $n$. The dashed lines in Figure~\ref{fig:empirical-convergence-rates} plot $\exp(a)n^b$, with the fitted coefficient and exponent given in the legend. To compute the error bars, we draw 16 run indices with replacement in each of 10,000 bootstrap resamples and use the same indices across all six sample sizes. The endpoints are the $2.5^{\mathrm{th}}$ and $97.5^{\mathrm{th}}$ percentiles of the resampled means at each sample size. We use the same percentiles with 3,000 resamples for the shaded regions in Figures~\ref{fig:sparsity-effect} and~\ref{fig:separation-effect}. At each sample size, we resample run indices jointly across the sparsity or separation settings to preserve the pairing of the simulation draws.

\subsubsection{Moment-Matched Mixture Comparison}
\label{app:moment-matched}

\paragraph{Construction of the mixture pair.}
At unit separation, the true means are $-1/2$ and $1/2$, with equal weights. We place two candidate means at $u_1=-3/5$ and $u_2=-2/5$, at distance $1/10$ on either side of the left true mean, and write $u_3=c$ for the remaining location. For distinct locations, the normalization $\sum_j\pi_j=1$ and the first two moment conditions $\sum_j\pi_j u_j=0$ and $\sum_j\pi_j u_j^2=1/4$ determine the weights for a given $c$. Each $u_j$ is a root of $(u+3/5)(u+2/5)(u-c)$. Expanding the polynomial and summing the identities at the three roots with weights $\pi_j$ gives
\[
\sum_{j=1}^3\pi_j u_j^3
=\frac{c-1}{4}+\frac{6c}{25}
=\frac{49c-25}{100}.
\]
The true third moment is zero by symmetry, so matching it gives $c=25/49$. Substitution into the weight equations yields $\pi_1=225/1088$, $\pi_2=275/892$, and $\pi_3=117649/242624$. For separation $\Delta$, we multiply all true and candidate means by $\Delta$ and keep the weights fixed. The first three moments still match, and the fourth moment of $G$ exceeds that of $G_*$ by $(99/19600)\Delta^4$.

\paragraph{Evaluation and limiting orders of the recovery ratios.}
We compute $D_\pi$, $D_B$, and $V_2$ from~\eqref{eq:cell-quantities} using the nearest-center assignment. To compute the Hellinger distance, let $\phi$ be the standard Gaussian density and write $L_F=p_F/\phi$ for $F\in\{G,G_*\}$. We evaluate
\[
h^2(p_G,p_{G_*})
=\int_{\mathbb R}
\bigl(\sqrt{L_G(x)}-\sqrt{L_{G_*}(x)}\bigr)^2\phi(x)\,dx
\]
by 64-point Gauss--Hermite quadrature with respect to the standard Gaussian measure. Each dashed reference curve in Figure~\ref{fig:recovery-separation-exponents} is scaled to match the corresponding computed ratio at $\Delta=0.10$.

The fourth moment difference determines the leading term in the Hellinger distance. For a component mean $\Delta u$, the coefficient of $\Delta^\ell$ in the Taylor expansion of $\phi(x-\Delta u)/\phi(x)=\exp(\Delta ux-\Delta^2u^2/2)$ is $u^\ell H_\ell(x)/\ell!$, where $H_\ell$ is the probabilists' Hermite polynomial. The mixing measures have equal total mass and match through the third moment, so
\[
\lim_{\Delta\downarrow0}
\Delta^{-4}\bigl(L_G(x)-L_{G_*}(x)\bigr)
=\frac{99}{19600}\frac{H_4(x)}{4!}.
\]
In the Hellinger integral, the squared difference of square roots equals $(L_G-L_{G_*})^2/(\sqrt{L_G}+\sqrt{L_{G_*}})^2$. The denominator tends to $4$ and is bounded below by $L_{G_*}(x)=e^{-\Delta^2/8}\cosh(\Delta x/2)\ge e^{-1/8}$ for $0<\Delta\le1$. Taylor's remainder bounds $\Delta^{-4}|L_G(x)-L_{G_*}(x)|$ by a constant times $(1+|x|^4)e^{|x|}$, whose square is integrable against $\phi$. Dominated convergence and $\int H_4^2\phi=4!$ give
\[
\lim_{\Delta\downarrow0}\frac{h(p_G,p_{G_*})}{\Delta^4}
=\frac{99}{19600}\frac{1}{2\sqrt{4!}}>0.
\]

The numerators follow from the fixed weights and the scaling of the means. The right cell has weight $\pi_3<1/2$ throughout, so $D_\pi$ is a positive constant. Every displacement scales linearly with $\Delta$, and the right cell contains a single candidate mean distinct from the true mean. Thus $D_B$ is a positive constant times $\Delta$, and $V_2$ is a positive constant times $\Delta^2$. Dividing by the Hellinger distance gives $D_\pi/h\asymp\Delta^{-4}$, $D_B/h\asymp\Delta^{-3}$, and $V_2/h\asymp\Delta^{-2}$. Any smaller exponent in the corresponding inverse bound would fail along this family as $\Delta\to0$, which establishes sharpness of the three exponents for $k_*=2$.

\subsection{Reuters Article Experiment}
\label{app:sparse-real}

The DEXTER experiment uses the official training set to fit and tune the class-conditional mixtures. The same 300 articles from the official validation set serve as held-out data in all five splits.

\paragraph{Data splits and feature transformation.}
For split $r=0,\ldots,4$, we permute the 150 official training articles in each class using a pseudorandom stream with seed $717+r$. In each class, we reserve the first 40 articles for tuning and use the next $n$ articles for fitting, with $n=40$ or $80$. The two sample sizes use the same permutation within a split, so the 40 fitting articles are a subset of the 80 and the tuning articles are the same at both sample sizes.

We apply $\log(1+x)$ to the original feature counts. Let $\bar x_j$ and $\widehat\sigma_j$ be the mean and standard deviation of feature $j$ on the log scale, computed across the $2n$ articles used for fitting, with divisor $2n$ for the variance. We retain the coordinates in $J=\{j:\widehat\sigma_j>10^{-12}\}$ and let $d=|J|$. The common scale is
\[
\sigma_{\mathrm{com}}
=\left(\frac{1}{d}\sum_{j\in J}\widehat\sigma_j^2\right)^{1/2}.
\]
For \(j\in J\), we transform the log-scale value $x_j$ to $(x_j-\bar x_j)/a_j$, where
\[
a_j=
\begin{cases}
\sigma_{\mathrm{com}}, & \text{common scaling},\\
\max\{\widehat\sigma_j,\sigma_{\mathrm{com}}/4\},
& \text{coordinatewise scaling}.
\end{cases}
\]
The lower bound in coordinatewise scaling limits the amplification of features with small fitting standard deviations. Within each split and sample size, we apply the retained coordinates, means, and scales from the fitting articles to the tuning and held-out articles.

\paragraph{Mixture fitting and comparisons.}
Within each class, we fit Gaussian mixtures with one, two, and three components, covariance $I_d$, means in $[-4,4]^d$, and weights at least $0.05$. The one-component fit starts at the clipped class sample mean, and the two- and three-component fits each use four $k$-means initializations on the leading principal component scores, as in Appendix~\ref{app:sparse-numerics}. We run EM for at most 500 iterations and stop earlier if the absolute objective change is below $10^{-7}\max\{1,|Q_{\mathrm{prev}}|\}$ for three consecutive iterations, where $Q_{\mathrm{prev}}$ is the preceding penalized objective with the log-likelihood evaluated relative to the standard Gaussian density.

For a mixture with $m$ components, the penalties added to the average negative log-likelihood are $\lambda_n\sum_{j=1}^m\|\theta_j\|_1$ for the $\ell_1$-penalized estimator and $(\lambda_n/2)\sum_{j=1}^m\|\theta_j\|_2^2$ for ridge. We set $\lambda_n=c\sqrt{\log(nd)/n}$ with a common multiplier $c$ across the two classes and use the grid
\[
\{0.005,0.02,0.05\}\ \cup\ \{0.1\cdot 2^j:j=0,\ldots,10\}.
\]
For each multiplier, we retain the mixture with the smallest penalized fitting objective across component counts and starting values within each class. We choose the multiplier that maximizes mean log-likelihood on the tuning articles, evaluating each article under the mixture for its observed class. The unpenalized estimator with separately selected component counts sets $\lambda_n=0$ and selects the number of components by the fitting likelihood within each class.

For the two comparisons at fixed component counts, we use the number of components selected by $\ell_1$ in each class. The matched unpenalized estimator re-estimates the weights and means with $\lambda_n=0$. For pruned ridge, let $B$ be the total number of nonzero mean coefficients in the selected $\ell_1$ mixtures across both classes. For each candidate ridge penalty, we fit the mixtures at the fixed component counts, retain the $B$ largest mean coefficients in absolute value across the two mixtures, and set the rest to zero. The mixing weights stay at their fitted ridge values. We choose the ridge penalty by the mean tuning log-likelihood of the pruned mixtures.

\paragraph{Held-out evaluation.}
For each split, we evaluate the log-density of every held-out article under the fitted mixture for its observed class. The values in Table~\ref{tab:dexter-density} average these log-densities over the 300 held-out articles and then over the five splits. For the $\ell_1$ zeros column, we compute the percentage of fitted mean coefficients equal to zero across both classes within each split and average the percentages over the five splits. We compare log-likelihoods within each row because the retained features and their scales can differ across settings.

\clearpage
\bibliographystyle{plainnat}
\bibliography{references}
\end{document}